\documentclass[reqno,11pt]{amsart}
\usepackage{amssymb}
\usepackage{amsmath}
\usepackage{amsthm}
\usepackage{mathtools}
\usepackage{amsfonts}
\usepackage{xcolor}
\usepackage{graphicx}
\usepackage{tikz}
\usepackage{comment}
\usepackage{microtype}
\usepackage{enumitem}
\usepackage[alphabetic, initials, nobysame]{amsrefs}
\renewcommand{\MR}[1]{}
\usepackage[
    colorlinks = true, 
    linkcolor={black!30!blue},
	citecolor={black!30!blue},
	urlcolor={black!30!blue}
]{hyperref}
\title[Cumulative resonances]{Cumulative resonances of the almost Mathieu operators}

\author[J. \ He]{Jiawei He}
\address{[J. \ He]
   Fujian Key Laboratory of Financial Information Processing, Putian University, Putian, Fujian 351100, P.R. China.
}
\email{\href{mailto:hermit_well@163.com}{hermit\_well@163.com}}

\author[X.\ Wang]{Xueyin Wang}
\address{[X.\ Wang] Department of Mathematics, Texas A\&M University, College Station, TX 77843, USA}
\email{\href{mailto:xueyin@tamu.edu}{xueyin@tamu.edu}}

\author[J.\ You]{Jiangong You}
\address{[J.\ You] Chern Institute of Mathematics and LPMC, Nankai University, Tianjin 300071, China}
\email{\href{mailto:jyou@nankai.edu.cn}{jyou@nankai.edu.cn}}

\theoremstyle{plain}
\newtheorem{theorem}{Theorem}[section]

\newtheorem{corollary}[theorem]{Corollary}
\newtheorem{lemma}[theorem]{Lemma}
\newtheorem{proposition}[theorem]{Proposition}

\theoremstyle{definition}

\newtheorem{remark}[theorem]{Remark}

\numberwithin{equation}{section}

\begin{document}

\begin{abstract}
We establish a new threshold reflecting the cumulative resonances for almost Mathieu operator such that Anderson localization holds for the Lyapunov exponent exceeding this threshold, while pure singular continuous spectrum holds for the Lyapunov exponent below it. By combining the distributions and strengths of both resonances, this new threshold recovers the classical frequency and phase resonance exponents.
\end{abstract}

\maketitle	

\setcounter{tocdepth}{1}
\tableofcontents

\section{Introduction}

We consider the almost Mathieu operator  acting on $\ell^2(\mathbb Z)$,
\begin{equation*}
    [H_{\lambda,\alpha,\theta} \phi](n) = \phi(n+1) + \phi(n-1) + 2\lambda \cos 2\pi (\theta+n\alpha)\phi(n),
\end{equation*}
where $\theta \in \mathbb{T}\coloneqq\mathbb{R}/\mathbb{Z}$ is the phase, $\alpha \in \mathbb{R}\setminus \mathbb{Q}$ is the irrational frequency, and $\lambda \in \mathbb{R}$ is the coupling constant. 

The almost Mathieu operator has played a central role in the development of the spectral theory of quasi-periodic Schr\"odinger operators \cites{MR4567742,MR4840232}. In this paper, we establish a sharp arithmetic spectral transition between Anderson localization and purely singular continuous spectrum for every irrational frequency and every phase in the supercritical regime. To state our main result, we define the \emph{cumulative resonance exponent}
\begin{equation*}
    \zeta(\alpha,\theta)\coloneqq \limsup_{|N|\to\infty}\frac{-1}{|N|}\sum_{\substack{M\leqslant|k|\leqslant|N|\\kN>0}}\Big(\log|2\sin\pi k\alpha|+\log|2\sin\pi(2\theta+k\alpha)|\Big),
\end{equation*}
where $M\geqslant 1$ is fixed such that $2\theta+k\alpha\notin\mathbb{Z}$ for any $|k|\geqslant M$. In particular, one may choose $M=1$ for $2\theta\notin \alpha\mathbb{Z}+\mathbb{Z}$.

Our main result is the following sharp phase transition for $H_{\lambda,\alpha,\theta}$.
\begin{theorem}\label{main}
For every frequency $\alpha\in\mathbb{R}\setminus\mathbb{Q}$ and every phase $\theta\in\mathbb{T}$, the operator $H_{\lambda,\alpha,\theta}$ has purely singular continuous spectrum if $0<\log |\lambda|<\zeta(\alpha,\theta)$ and Anderson localization if $\log |\lambda|>\zeta(\alpha,\theta)$.
\end{theorem}

The definition of $\zeta(\alpha,\theta)$ is motivated by the classical frequency resonance exponent
\begin{equation*}
    \beta(\alpha)\coloneqq\limsup_{|k|\to\infty} -\frac{\log \|k\alpha\|_{\mathbb{R}/\mathbb{Z}}}{|k|}=\limsup_{|k|\to\infty} -\frac{\log |2\sin \pi k\alpha|}{|k|},
\end{equation*}
and the phase resonance exponent
\begin{equation*}
    \delta(\alpha,\theta)\coloneqq\limsup_{|k|\to\infty}-\frac{\log \|2\theta+k\alpha\|_{\mathbb{R}/\mathbb{Z}}}{|k|}=\limsup_{|k|\to\infty} -\frac{\log |2\sin \pi (2\theta+k\alpha)|}{|k|}.
\end{equation*}
While $\beta(\alpha)$ and $\delta(\alpha,\theta)$  measure the strengths of frequency and phase resonances separately, our $\zeta(\alpha,\theta)$ captures their cumulative effect.

Ya. G. Sinai once described localization as a game of resonances.
Two types of resonances play a central role in the spectral theory of quasi-periodic Schr\"odinger operators. Frequency resonances, arising from approximate periodicities of the potential, were first used by Avron and Simon~\cite{MR634437}, building on Gordon~\cite{MR458247}, to prove the absence of eigenvalues for sufficiently Liouville frequencies. Phase resonances, arising from approximate reflection symmetries, were introduced in~\cite{MR1298948} to rule out eigenvalues for quasi-periodic operators with even potentials. 
In the supercritical regime, the spectral type is determined by the competition between the  Lyapunov exponent and the combined effect of frequency and phase resonances.

Let us recall the known spectral picture. For every irrational frequency $\alpha$ and every
phase $\theta$, $H_{\lambda,\alpha,\theta}$ has purely absolutely continuous spectrum in the subcritical regime $(|\lambda|<1)$ \cites{MR1459260,MR1740982,MR2390290,MR2578605,avila2008absolutely}
and purely singular continuous spectrum in the critical regime $(|\lambda|=1)$ \cites{MR3698344,MR3801496,MR4322159}.

The supercritical regime $(|\lambda|>1)$ is considerably more subtle. Although the Lyapunov exponent is given by $L(E)=\log|\lambda|$ throughout the spectrum~\cite{MR1933451}, the spectral type depends
sensitively on the arithmetic properties of both the frequency and the phase. On the singular continuous side, it follows from \cites{MR3707287,MR3779957,MR4756946} that $H_{\lambda,\alpha,\theta}$ has purely singular continuous spectrum whenever $ 0<\log|\lambda|<\max\{\beta(\alpha),\delta(\alpha,\theta)\}.$ For completely resonant phases, i.e., $2\theta\in\alpha\mathbb{Z}+\mathbb{Z}$, Liu~\cite{liu2026doubled} recently established the complementary result that $H_{\lambda,\alpha,\theta}$ has purely singular continuous spectrum whenever  $0<\log|\lambda|<2\beta(\alpha)$.

On the localization side, several sharp results have been obtained in special arithmetic regimes. Specifically, $H_{\lambda,\alpha,\theta}$ exhibits Anderson localization if
\begin{enumerate}
    \item[\textup{(i)}] $\log|\lambda|>\beta(\alpha)$ and
    $\delta(\alpha,\theta)=0$~\cites{MR3707287,MR3779957} ;
    
    \item[\textup{(ii)}] $\log|\lambda|>\delta(\alpha,\theta)$ and
    $\beta(\alpha)=0$~\cite{MR4756946};
    
    \item[\textup{(iii)}] $\log|\lambda|>2\beta(\alpha)$ and
    $2\theta\in\alpha\mathbb{Z}+\mathbb{Z}$~\cite{MR4950602}.
\end{enumerate}
Recently, the sharp arithmetic spectral transition in frequency was also established for Type~I operators by Ge and Jitomirskaya, see~\cite{GJ24}. When either $\beta(\alpha)$ or $\delta(\alpha,\theta)$ vanishes, the maximum of the two exponents coincides with their sum. For completely resonant phases, we have $\delta(\alpha,\theta)=\beta(\alpha)$, so the transition threshold $2\beta(\alpha)$ is again given by the sum of the two exponents. One might therefore naturally expect that the spectral transition
occurs at $\log|\lambda|=\beta(\alpha)+\delta(\alpha,\theta)$ for every irrational frequency and every phase.

However, Liu~\cite{MR4686650} showed that this statement fails in general and that the relative distribution of frequency and phase resonances also plays a crucial role in determining the spectral type. More precisely, for any $\mu>0$ and $\kappa\geqslant 100\mu$, Liu constructed an irrational frequency $\alpha$ and a phase $\theta$ satisfying $\beta(\alpha)=\mu$ and $\delta(\alpha,\theta)=\kappa$ for which Anderson localization holds whenever $\log|\lambda|>\kappa$. In particular, the spectral transition in these examples occurs at $\log|\lambda|=\max\{\beta(\alpha),\delta(\alpha,\theta)\}$.
By arranging frequency and phase resonances at alternating scales, He and Wang~\cite{hewang2026} subsequently established the same transition threshold for arbitrary prescribed resonance exponents
$0<\mu,\kappa<\infty$.

The above example shows that the two classical resonance exponents alone are insufficient to determine the spectral transition. While $\beta(\alpha)$ and $\delta(\alpha,\theta)$ characterize the exponential strengths of frequency and phase resonances individually, $\zeta(\alpha,\theta)$ captures their cumulative
effect by taking into account both their strengths and their relative distribution.

We now describe several basic properties of the cumulative resonance exponent and its relation to the classical resonance exponents. First, $\zeta(\alpha,\theta)$ is invariant under translations
along the orbit, i.e. $\zeta(\alpha,\theta+m\alpha)=\zeta(\alpha,\theta)$ for any $m\in\mathbb{Z}$.
This is consistent with the unitary equivalence of the corresponding almost Mathieu operators. Moreover, for every irrational frequency $\alpha$ and every phase $\theta$, we have
\begin{equation}\label{eq:zeta-lower-bound}
    \zeta(\alpha,\theta)
    \geqslant\max\{\beta(\alpha),\delta(\alpha,\theta)\},
\end{equation}
as shown in \hyperref[doubleres]{Proposition~\ref*{doubleres}} and \hyperref[marginal]{Proposition~\ref*{marginal}}.

In the cases discussed above, we can determine $\zeta(\alpha,\theta)$ explicitly in terms of
$\beta(\alpha)$ and $\delta(\alpha,\theta)$.

\begin{enumerate}
    \item[\textup{(i)}] \emph{Single resonances.}
    Our new threshold recovers the classical frequency and phase resonance exponents. Indeed, by \hyperref[recovery]{Proposition~\ref*{recovery}}, we have
\begin{equation*}
    \zeta(\alpha,\theta)=
    \begin{cases}
        \beta(\alpha),&\text{if }\delta(\alpha,\theta)=0,\\
        \delta(\alpha,\theta),&\text{if }\beta(\alpha)=0.
    \end{cases}
\end{equation*}

    \item[\textup{(ii)}] \emph{Completely resonant phases.}
    If $2\theta\in\alpha\mathbb{Z}+\mathbb{Z}$, then frequency
    and phase resonances coincide up to a fixed shift of the
    indices. In this case, \hyperref[doubleres]{Proposition~\ref*{doubleres}} gives
    \begin{equation*}
        \zeta(\alpha,\theta)
        =\beta(\alpha)+\delta(\alpha,\theta)
        =2\beta(\alpha).
    \end{equation*}

    \item[\textup{(iii)}] \emph{Alternating resonances.}
    For the pairs $(\alpha,\theta)$ constructed
    in~\cite{MR4686650,hewang2026}, frequency and phase resonances occur
    at alternating scales. In this case, the lower bound
    in~\eqref{eq:zeta-lower-bound} is attained even though
    both resonance exponents are positive, i.e.,
    $\zeta(\alpha,\theta)
        =\max\{\beta(\alpha),\delta(\alpha,\theta)\}$.

\end{enumerate}
Thus, \hyperref[main]{Theorem~\ref*{main}}  unifies the previously known sharp arithmetic spectral transitions for the supercritical almost Mathieu operator and extends them to arbitrary irrational frequencies and phases, without imposing any restrictions on the strength or distribution of either type of resonance.

The main difficulty in proving \hyperref[main]{Theorem~\ref*{main}} is to obtain sharp estimates when frequency and phase resonances coexist with arbitrary strengths and relative distributions. Our approach combines techniques usually employed on opposite sides of the spectral transition.

We prove the purely singular continuous spectrum in \hyperref[thmsc]{Theorem~\ref*{thmsc}}. We first develop quantitative versions of the Gordon and palindromic arguments to  rule out eigenvalues. Suppose that $2\theta\notin\alpha\mathbb{Z}+\mathbb{Z}$ and $E$ is an eigenvalue. The usual Gordon and palindromic arguments give $\max\{\beta(\alpha),\delta(\alpha,\theta)\} \leqslant\log|\lambda|$. Both arguments use the Lyapunov exponent to bound the growth of transfer matrices on $[0,N]$, ignoring the effect of resonances inside this interval. We develop quantitative versions of both arguments in terms of Dirichlet determinants on subintervals of $[0,N]$ (see \hyperref[betadelta]{Proposition~\ref*{betadelta}}). By expanding these determinants at successive resonant sites, we improve their upper bounds and capture the cumulative effect of both types of resonances (see \hyperref[chain]{Proposition~\ref*{chain}}).

We prove the Anderson localization in \hyperref[thmal]{Theorem~\ref*{thmal}}.  The main obstacle arises when strong frequency and phase resonances coexist at the same scale. The Green's function expansion requires simultaneous control of the denominators, the numerators, and the boundary values of generalized eigenfunctions. While Lagrange interpolation provides lower bounds for the denominators, the standard upper bounds for the numerators in terms of the Lyapunov exponent are insufficient for sharpness. An important observation is that, at scale $q_n$, all relevant
frequency and phase resonances occur at sites of the form $\ell q_n$ and $\ell q_n+k$, respectively, where $\ell\in\mathbb{Z}$ and $k$ minimizes $\|2\theta+j\alpha\|_{\mathbb{R}/\mathbb{Z}}$ over $1\leqslant j\leqslant q_n$ (see \hyperref[alclasses]{Lemma~\ref*{alclasses}}). Inspired by the ideas in~\cites{han2022anti,MR4950602}, we combine transfer matrix estimates with the recurrence properties of the potential to obtain sharper upper bounds on the numerators of Green's functions, exploiting both approximate repetitions and reflections (see \hyperref[numerator]{Proposition~\ref*{numerator}}). Together with sharp estimates on the boundary values of generalized eigenfunctions, these bounds yield exponential decay at rate at least $\log|\lambda|-\zeta(\alpha,\theta)$.


\section{Preliminary}

In this paper, we use $\# I$ to represent the count of set $I$. Let $\operatorname{diam} I$ the diam of set $I$.

\subsection{Lyapunov exponent}

Denote \begin{equation*}
    A(\theta)=\begin{pmatrix}
    E-2\lambda \cos 2\pi \theta&-1\\1&0
\end{pmatrix}\in \mathrm{SL}(2,\mathbb{R}).
\end{equation*}
For $n\geqslant 1$, we define the $n$-step transfer matrix by
\begin{equation*}
    M_n(\theta)\coloneqq
    A(\theta+(n-1)\alpha)\cdots A(\theta+\alpha)A(\theta).
\end{equation*}
We also set $M_0(\theta)=\mathrm{I}$ and $M_{-n}(\theta)=M_n(\theta-n\alpha)^{-1}$.

Any formal solution of $H_{\lambda,\alpha,\theta}\phi=E\phi$
satisfies, for all $m,n\in\mathbb{Z}$,
\begin{equation}\label{preeigen}
    \begin{pmatrix}
        \phi(n)\\
        \phi(n-1)
    \end{pmatrix}
    =M_{n-m}(\theta+m\alpha)
    \begin{pmatrix}
        \phi(m)\\
        \phi(m-1)
    \end{pmatrix}.
\end{equation}
The Lyapunov exponent is defined by
\begin{equation*}
    L(E)\coloneqq\lim_{n\to\infty}\frac{1}{n}
    \int_{\mathbb{T}}\log\|M_n(\theta)\|\,\mathrm{d}\theta.
\end{equation*}
For the almost Mathieu operator, the Lyapunov exponent is explicitly known on the spectrum.

\begin{lemma}[\cite{MR1933451}]
For every $E\in\Sigma_{\lambda,\alpha}$, we have $L(E)=\max\{0,\log|\lambda|\}$.
\end{lemma}

Since the irrational rotation is uniquely ergodic, Furman's theorem implies that for any $\varepsilon>0$, there exists $N=N(\varepsilon,E)$ such that
\begin{equation}\label{prefur}
    \|M_n(\theta)\|\leqslant e^{(L(E)+\varepsilon)|n|},
    \qquad |n|>N,
\end{equation}
uniformly in $\theta\in\mathbb{T}$. It follows from \eqref{preeigen} and \eqref{prefur} that
for sufficiently large $|n-m|$,
\begin{equation}\label{transfermatrix}
    \bigg\|\begin{pmatrix}
        \phi(n)\\
        \phi(n-1)
    \end{pmatrix}\bigg\|
    \leqslant e^{(L(E)+\varepsilon)|n-m|}
    \bigg\|\begin{pmatrix}
        \phi(m)\\
        \phi(m-1)
    \end{pmatrix}\bigg\|.
\end{equation}

\subsection{Green function}
Denote
\begin{equation*}
    P_{n}(\theta)=\det (R_{[0, n-1]}(E-H_{\lambda, \alpha, \theta})R_{[0, n-1]} ),
\end{equation*}
where $R_{[x, y]}$ is the Dirichlet restriction to $I=[x, y]  \subseteq [0,N]$ and we define $P_{0}(\theta)=1, P_{-1}(\theta)=0$ for convention. Let $P_{[x,y]}(\theta)=P_{n}(\theta+x\alpha)$ where $n=y-x+1$. A direct computation shows that
\begin{equation}\label{matrix-p}
M_n(\theta)=\begin{pmatrix}
      P_{n}(\theta)&-P_{n-1}(\theta+\alpha) \\
      P_{n-1}(\theta) & -P_{n-2}(\theta+\alpha)
  \end{pmatrix}.
\end{equation}
For convenience, when the phase $\theta$ is fixed,  write
\begin{equation*}
    M_{[x,y]}\coloneqq M_{y-x}(\theta+x\alpha),
    \qquad x,y\in\mathbb{Z},\quad x\leqslant y.
\end{equation*}
 By \eqref{prefur}, for sufficiently large $|y-x+1|$,
\begin{equation}\label{upperbound}
    |P_{[x,y]}(\theta)| \leqslant e^{(L(E)+\varepsilon)|y-x+1|}.
\end{equation}
Denote $V(n)=2\lambda \cos 2\pi (\theta+n\alpha)$ and $H_{V}=H_{\lambda,\alpha,\theta}$.
For $w\in\ell^{2}(\mathbb{Z})$ with $H_{V}w=Ew$, it is well-known (see \cite[Proposition 2.2.9]{MR4567742}) that 
\begin{equation*}
    \begin{split}
        w(i)&=-G_{I}(i,x)w(x-1)-G_{I}(i,y)w(y+1)\\
        &=\frac{P_{[i+1,y]}}{P_{I}}w(x-1)+\frac{P_{[x,i-1]}}{P_{I}}w(y+1).
    \end{split}
\end{equation*}

For later use, we  provide the more general determinant expansion.
\begin{lemma}\label{detexp}
    Let $w\in \ell^{2}(\mathbb{Z})$ and $g=(E-H_{V})w$. Let $I=[x,y]\subseteq [0,N]$. Then for any $i\in I$,
    \begin{equation}\label{adj}
    \begin{split}
        P_{I}(E)w(i)&=P_{[i+1,y]}(E)w(x-1)+P_{[x,i-1]}(E)w(y+1)\\
        &\quad+\sum_{n=x}^{y}P_{[x,\min\{i,n\}-1]}(E)P_{[\max\{i,n\}+1,y]}(E)g(n).
    \end{split}
\end{equation}
This identity \eqref{adj} holds even when $P_{I}(E)=0$.
\end{lemma}

\begin{proof}
    Denote by $w_{I}$, $g_{I}$ and $H_{I}$ the restriction of $w, g, H_{V}$ to $I$. Since $g=(E-H_{V})w$, we have for every $n\in I$,
\begin{equation*}
    (E-V(n))w(n)-w(n-1)-w(n+1)=g(n),
\end{equation*}
thus
\begin{equation}\label{boundary}
    (E-H_{I})w_{I}=g_{I}+w(x-1)\delta_{x}+w(y+1)\delta_{y}.
\end{equation}
By the identity $\operatorname{adj}(A) A=\det (A) \operatorname{Id}$ for any $A\in M^{n\times n}$, we multiple $\operatorname{adj}(E-H_{I})$ to the both sides in \eqref{boundary},
\begin{equation*}
    P_{I}(E) w_{I}=\operatorname{adj}(E-H_{I}) g_{I}+w(x-1)\operatorname{adj}(E-H_{I})\delta_{x}+w(y+1)\operatorname{adj}(E-H_{I})\delta_{y}.
\end{equation*}
Denote $B=E-H_{I}$. By the expansion for $i\in I$,
\begin{equation*}
    P_{I}(E) w_{I}(i)= \sum_{n=x}^{y}\operatorname{adj}(B)_{i,n} g_{I}(n)+w(x-1) \operatorname{adj}(B)_{i,x}+w(y+1)\operatorname{adj}(B)_{i,y}.
\end{equation*}
Note that $\operatorname{adj}(B)_{i,n}=P_{[x,\min\{i,n\}-1]}(E)P_{[\max\{i,n\}+1,y]}(E)$, we have
\begin{equation*}
    \begin{split}
        P_{I}(E)w_{I}(i)&=P_{[i+1,y]}(E)w(x-1)+P_{[x,i-1]}(E)w(y+1)\\
        &\quad+\sum_{n=x}^{y}P_{[x,\min\{i,n\}-1]}(E)P_{[\max\{i,n\}+1,y]}(E)g(n).
    \end{split}
\end{equation*}
This proves \eqref{adj}.
\end{proof}

\subsection{Continued fractions and uniform distribution}

 Assume that
$\alpha\in(0,1)\setminus\mathbb{Q}$ and write its continued fraction expansion as
\begin{equation*}
    \alpha=[0;a_1,a_2,\ldots]
    =\cfrac{1}{a_1+\cfrac{1}{a_2+\cdots}}.
\end{equation*}
Let $p_n/q_n=[0;a_1,\ldots,a_n]$ be the $n$-th convergent of $\alpha$ in lowest terms. The sequences $\{p_n\}$ and $\{q_n\}$ are given by
\begin{equation*}
    p_{n+1}=a_{n+1}p_n+p_{n-1},\qquad
    q_{n+1}=a_{n+1}q_n+q_{n-1},\qquad n\geqslant 0,
\end{equation*}
with initial conditions $p_{-1}=q_0=1$ and $p_0=q_{-1}=0$.  For $n\geqslant 1$,  we have
\begin{equation*}
    \frac{1}{2q_{n+1}}
    <|q_n\alpha-p_n|
    =\|q_n\alpha\|_{\mathbb{R}/\mathbb{Z}}
    =\min_{1\leqslant |k|<q_{n+1}}
    \|k\alpha\|_{\mathbb{R}/\mathbb{Z}}
    <\frac{1}{q_{n+1}}.
\end{equation*}

\begin{lemma}[\cite{MR2521117}]\label{av}
For $\alpha \in \mathbb{R} \setminus \mathbb{Q}$, $x \in \mathbb{R}$ and $0 \leqslant j_{0} \leqslant q_{n}-1$  be such that
\begin{equation*}
    |\cos \pi (x+j_{0} \alpha )|=\inf _{0 \leqslant j \leqslant q_{n}-1}|\cos \pi(x+j \alpha)|,
\end{equation*}
then for some absolute constant $C >0$,
\begin{equation}\label{avila-tri}
    \bigg|\sum_{j=0, j \neq j_{0}}^{q_{n}-1} \log |\cos \pi(x+j\alpha)|+(q_{n}-1) \log 2\bigg| \leqslant C \log q_{n}.
\end{equation}
\end{lemma}

For intervals shorter than $q_{n}$, a similar convergence without quantitative estimates can be obtained  by using unique ergodicity.  We first provide the truncation estimate used in \cite[Lemma 11]{MR1740982}.

\begin{lemma}\label{fT}
For $T>0$, define $f_{T}(x)\coloneqq-\log\max\{|2\cos\pi x|,e^{-T}\}$.
Then
\begin{equation*}
    \lim_{T\to\infty}\int_{\mathbb{T}}f_{T}(x)\,\mathrm{d}x=0.
\end{equation*}
\end{lemma}

\begin{proof}
Let $X\coloneqq\{x\in[0,1]:|2\cos\pi x|<e^{-T}\}$. Since $\int_{0}^{1}-\log|2\cos\pi x|\,\mathrm{d}x=0$, we have
\begin{equation*}
    \begin{split}
        \int_{0}^{1}f_{T}(x)\,\mathrm{d}x
        &=\int_{X}T\,\mathrm{d}x+\int_{[0,1]\setminus X}-\log|2\cos\pi x|\,\mathrm{d}x\\
        &=\int_{X}\big(T+\log|2\cos\pi x|\big)\,\mathrm{d}x\leqslant0.
    \end{split}
\end{equation*}
Since $|2\cos\pi x|\geqslant4|x-1/2|$ for $x\in[0,1]$, we have $X\subseteq\{x\in[0,1]:|x-1/2|<e^{-T}/4\}$. Therefore,
\begin{equation*}
    -\frac{e^{-T}}{2}=2\int_{0}^{e^{-T}/4}\big(\log(4t)+T\big)\,\mathrm{d}t\leqslant\int_{\mathbb{T}}f_{T}(x)\,\mathrm{d}x\leqslant0.
\end{equation*}
Letting $T\to\infty$ proves the result.
\end{proof}

\begin{lemma}\label{short}
Let $I$ be a nonempty integer interval with $\# I\leqslant q_{n}$, and 
\begin{equation*}
    |\cos\pi(x+j_{0}\alpha)|=\inf_{j\in I} |\cos\pi(x+j\alpha)|,
\end{equation*}
Then uniformly in $x\in\mathbb{T}$ and $I$,
\begin{equation*}
    \sum_{j\in I\setminus\{j_{0}\}}\log|2\cos\pi(x+j\alpha)|=o(q_{n}).
\end{equation*}
\end{lemma}

\begin{proof}
For $T>0$, we define $f_{T}(x)\coloneqq-\log\max\{|2\cos\pi x|,e^{-T}\}$. Then $f_{T}$ is continuous on $\mathbb{T}$ and $-\log2\leqslant f_{T}\leqslant T$. 

Fix $\varepsilon>0$. By unique ergodicity of $x\mapsto x+\alpha$, there exists $r_{0}\geqslant1$ such that, for every $r\geqslant r_{0}$,
\begin{equation*}
    \sup_{x\in\mathbb{T}}\bigg|\sum_{j=0}^{r-1}f_{T}(x+j\alpha)-r\int_{\mathbb{T}}f_{T}(y)\,\mathrm{d}y\bigg|\leqslant\varepsilon r.
\end{equation*}
Combining the boundedness of $f_{T}$ gives that for every $r\geqslant 1$,
\begin{equation*}
    \sup_{x\in\mathbb{T}}\bigg|\sum_{j=0}^{r-1}f_{T}(x+j\alpha)-r\int_{\mathbb{T}}f_{T}(y)\,\mathrm{d}y\bigg|\leqslant \varepsilon r+2r_{0}\max\{T,\log2\}.
\end{equation*}
Consequently, dividing by $q_{n}$ and letting $n\to\infty$, and then letting $\varepsilon\to0$, we obtain
\begin{equation}\label{trunc}
    \sup_{x\in\mathbb{T}}\max_{0\leqslant r\leqslant q_{n}}\bigg|\sum_{j=0}^{r-1}f_{T}(x+j\alpha)-r\int_{\mathbb{T}}f_{T}(y)\,\mathrm{d}y\bigg|=o(q_{n}).
\end{equation}

Extend $I$ to an interval $J$ of length $q_{n}$.  Let $j_{1}\in J$ be such that
\begin{equation*}
    |\cos\pi(x+j_{1}\alpha)|=\inf_{j\in J}|\cos\pi(x+j\alpha)|.
\end{equation*}
If $j_{0}$ also attains this minimum, choose $j_{1}=j_{0}$. Then $I\setminus\{j_{0}\}\subseteq J\setminus\{j_{1}\}$.
It follows from \hyperref[av]{Lemma~\ref*{av}} and \eqref{trunc} that
\begin{equation*}
    \begin{split}
        0&\leqslant\sum_{j\in I\setminus\{j_{0}\}}\Big(-\log|2\cos\pi(x+j\alpha)|-f_{T}(x+j\alpha)\Big)\\
        &\leqslant\sum_{j\in J\setminus\{j_{1}\}}\Big(-\log|2\cos\pi(x+j\alpha)|-f_{T}(x+j\alpha)\Big)\\
        &\leqslant C\log q_{n}+q_{n}\bigg|\int_{\mathbb{T}}f_{T}(y)\,\mathrm{d}y\bigg|+o(q_{n})+\max\{T,\log2\}.
    \end{split}
\end{equation*}
Using \hyperref[fT]{Lemma~\ref*{fT}} and \eqref{trunc}, we obtain
\begin{equation*}
    \bigg|\sum_{j\in I\setminus\{j_{0}\}}\log|2\cos\pi(x+j\alpha)|\bigg|\leqslant q_{n}e^{-T}+o(q_{n})+C\log q_{n}+2\max\{T,\log2\}.
\end{equation*}
Dividing by $q_{n}$, first letting $n\to\infty$ with $T$ fixed, and then letting $T\to\infty$, proves the result.
\end{proof}

\subsection{Arithmetic estimates}
Define $S(N)=S_{1}(N)+S_{2}(N)$, where
\begin{equation*}
    \begin{split}
        S_{1}(N)&\coloneqq -\sum_{k=1}^{N}
    \log|2\sin\pi k\alpha|,\\
    S_{2}(N)&\coloneqq -\sum_{k=1}^{N}
    \log|2\sin\pi(2\theta+k\alpha)|.
    \end{split}
\end{equation*}
For $2\theta\notin\alpha\mathbb{Z}+\mathbb{Z}$, we define 
\begin{equation}\label{defGR}
    G(k)\coloneqq-\log\|k\alpha\|_{\mathbb{R}/\mathbb{Z}},\qquad R(k)\coloneqq-\log\|2\theta+k\alpha\|_{\mathbb{R}/\mathbb{Z}}.
\end{equation}
\begin{lemma}\label{albudget}
Suppose that $2\theta\notin\alpha\mathbb{Z}+\mathbb{Z}$ and $\zeta(\alpha,\theta)<\infty$. Then, for every $\varepsilon>0$, there exists $C_{\varepsilon}>0$ such that
\begin{equation*}
    R(j)\leqslant C_{\varepsilon}+(\zeta(\alpha,\theta)+\varepsilon)|j|,\qquad j\in\mathbb{Z}.
\end{equation*}
Moreover,
\begin{equation*}
    \frac{G(q_{n})+R_{*}(q_{n})}{q_{n}}\leqslant\zeta(\alpha,\theta)+o(1),
\end{equation*}
and, uniformly for $1\leqslant k<q_{n}$,
\begin{equation*}
    \frac{\min\{R(k),R(k-q_{n})\}}{q_{n}}\leqslant\zeta(\alpha,\theta)\min\bigg\{\frac{k}{q_{n}},1-\frac{k}{q_{n}}\bigg\}+o(1).
\end{equation*}
\end{lemma}

\begin{proof}
By \hyperref[marginal]{Proposition~\ref*{marginal}}, $\delta(\alpha,\theta)\leqslant\zeta(\alpha,\theta)$. For every $\varepsilon>0$, the definition of $\delta(\alpha,\theta)$ gives
\begin{equation*}
    R(j)\leqslant(\zeta(\alpha,\theta)+\varepsilon)|j|
\end{equation*}
for sufficiently large $|j|$.
Since $R(j)<\infty$ for every $j\in\mathbb{Z}$, absorbing the finitely many remaining values into $C_{\varepsilon}$ proves the first estimate.

Choose $k_{n}\in\{1,\ldots,q_{n}\}$ with $R(k_{n})=R_{*}(q_{n})$.
 Since
\begin{equation*}
    \|j\alpha\|_{\mathbb{R}/\mathbb{Z}}\geqslant\|q_{n}\alpha\|_{\mathbb{R}/\mathbb{Z}},\qquad 1\leqslant j\leqslant q_{n},
\end{equation*}
applying \hyperref[av]{Lemma~\ref*{av}} and using $4\|x\|_{\mathbb{R}/\mathbb{Z}}\leqslant|2\sin\pi x|\leqslant2\pi\|x\|_{\mathbb{R}/\mathbb{Z}}$ gives
\begin{equation*}
    \begin{split}
        S_{1}(q_{n})&=-\log|2\sin\pi q_{n}\alpha|+O(\log q_{n})=G(q_{n})+O(\log q_{n}),\\
        S_{2}(q_{n})&=-\log|2\sin\pi(2\theta+k_{n}\alpha)|+O(\log q_{n})=R_{*}(q_{n})+O(\log q_{n}).
    \end{split}
\end{equation*}
Consequently, the definition of $\zeta(\alpha,\theta)$ gives
\begin{equation*}
    \frac{G(q_{n})+R_{*}(q_{n})}{q_{n}}=\frac{S(q_{n})}{q_{n}}+O\bigg(\frac{\log q_{n}}{q_{n}}\bigg)\leqslant\zeta(\alpha,\theta)+o(1).
\end{equation*}
This proves the second estimate.

For $1\leqslant k<q_{n}$, the first estimate gives
\begin{equation*}
    R(k)\leqslant(\zeta(\alpha,\theta)+\varepsilon)k+C_{\varepsilon},\qquad R(k-q_{n})\leqslant(\zeta(\alpha,\theta)+\varepsilon)(q_{n}-k)+C_{\varepsilon}.
\end{equation*}
Taking the minimum and dividing by $q_{n}$, we obtain
\begin{equation*}
    \frac{\min\{R(k),R(k-q_{n})\}}{q_{n}}\leqslant\zeta(\alpha,\theta)\min\bigg\{\frac{k}{q_{n}},1-\frac{k}{q_{n}}\bigg\}+\frac{\varepsilon}{2}+\frac{C_{\varepsilon}}{q_{n}}.
\end{equation*}
The last two terms are independent of $k$. Taking the upper limit as $n\to\infty$ and then letting $\varepsilon\to0$ proves the uniform estimate.
\end{proof}

\section{Distributions and strengths for resonances}

\begin{lemma}\label{sine}
For every $\alpha\in\mathbb{R}\setminus\mathbb{Q}$,
\begin{equation*}
    \limsup_{N\to\infty}\frac{-1}{N}\sum_{k=1}^{N}\log|2\sin\pi k\alpha|=\beta(\alpha).
\end{equation*}
\end{lemma}

\begin{proof}
    Recall the following identity for $q$ not a root of unity (see \cite{MR1618963}):
    \begin{equation*}
        \liminf_{N\to\infty} \bigg|\prod_{k=1}^{N}(1-q^{k})\bigg|^{1/N}=\liminf_{N\to\infty} |1-q^{N}|^{1/N}.
    \end{equation*}
    Apply the identity for $q=e^{2\pi i\alpha}$. By $|1-q^{k}|=|2\sin \pi k\alpha|$ and 
    \begin{equation*}
        4\|N\alpha\|_{\mathbb{R}/\mathbb{Z}}\leqslant |1-q^{N}|\leqslant 2\pi \|N\alpha\|_{\mathbb{R}/\mathbb{Z}},
    \end{equation*}
    one has
    \begin{equation*}
        \liminf_{N\to\infty} \bigg(\prod_{k=1}^{N} |2\sin\pi k\alpha|\bigg)^{1/N}=\liminf_{N\to\infty}\exp\bigg(\frac{\log \|N\alpha\|_{\mathbb{R}/\mathbb{Z}}}{N}\bigg)=e^{-\beta(\alpha)}.
    \end{equation*}
    Taking the logarithm of both sides completes the proof.
\end{proof}

\begin{proposition}\label{doubleres}
If $\alpha\in\mathbb{R}\setminus\mathbb{Q}$ and $2\theta\in\alpha\mathbb{Z}+\mathbb{Z}$, then
\begin{equation*}
    \zeta(\alpha,\theta)=\zeta(\alpha,0)=2\beta(\alpha).
\end{equation*}
\end{proposition}

\begin{proof}
Write $2\theta=m\alpha+n$ for some $m,n\in\mathbb{Z}$, and fix an integer $M>|m|$. It suffices to consider $N>0$, as the case $N<0$ follows by a similar argument.

Define
\begin{equation*}
    s(n)\coloneqq-\sum_{j=1}^{n}\log|2\sin\pi j\alpha|,\qquad s(0)\coloneqq0.
\end{equation*}
Then, for $N\geqslant M$, we can write
\begin{equation*}
    \begin{split}
        S(N) &\coloneqq -\sum_{k=M}^{N}\Big(\log|2\sin\pi k\alpha|+\log|2\sin\pi(2\theta+ k\alpha)|\Big)\\
        &= \big(s(N)-s(M-1)\big)+\big(s(N+m)-s(M+m-1)\big).
    \end{split}
\end{equation*}
It follows that
\begin{equation*}
    \limsup_{N\to\infty}\frac{S(N)}{N}=\limsup_{N\to\infty} \frac{1}{N}\Big(s(N)+s(N+m)\Big).
\end{equation*}
Since $s(n+1)-s(n)\geqslant -\log 2$, we obtain
\begin{equation*}
    2s(N-|m|)-3|m|\log 2 \leqslant s(N)+s(N+m)\leqslant 2s(N+|m|)+3|m|\log 2.
\end{equation*}
Applying \hyperref[sine]{Lemma~\ref*{sine}}, we conclude that
\begin{equation*}
    \zeta(\alpha,\theta)=\limsup_{N\to\infty}\frac{S(N)}{N}= \limsup_{N\to\infty} \frac{2s(N\pm |m|)}{N}= 2\beta(\alpha).
\end{equation*}
\end{proof}

\begin{proposition}\label{marginal}
If $\alpha\in\mathbb{R}\setminus\mathbb{Q}$ and $2\theta\notin\alpha\mathbb{Z}+\mathbb{Z}$, then
\begin{equation*}
    \zeta(\alpha,\theta)\geqslant\max\{\beta(\alpha),\delta(\alpha,\theta)\}.
\end{equation*}
\end{proposition}

\begin{proof}
For $T>0$, define $f_{T}(x)\coloneqq-\log\max\{|2\sin\pi x|,e^{-T}\}$. Then $f_{T}$ is continuous on $\mathbb{T}$ and $-\log2\leqslant f_{T}\leqslant T$.

Fix $\varepsilon>0$. By unique ergodicity of $x\mapsto x+\alpha$, there exists $r_{0}\geqslant1$ such that, for every $r\geqslant r_{0}$,
\begin{equation*}
    \sup_{x\in\mathbb{T}}\bigg|\sum_{j=1}^{r}f_{T}(x+j\alpha)-r\int_{\mathbb{T}}f_{T}(y)\,\mathrm{d}y\bigg|\leqslant\varepsilon r.
\end{equation*}
For $1\leqslant r<r_{0}$, the bound $|f_{T}|\leqslant\max\{T,\log2\}$ gives
\begin{equation*}
    \sup_{x\in\mathbb{T}}\bigg|\sum_{j=1}^{r}f_{T}(x+j\alpha)-r\int_{\mathbb{T}}f_{T}(y)\,\mathrm{d}y\bigg|\leqslant2r_{0}\max\{T,\log2\}.
\end{equation*}
Thus, for every $N\geqslant1$,
\begin{equation*}
    \sup_{x\in\mathbb{T}}\bigg|\sum_{j=1}^{N}f_{T}(x+j\alpha)-N\int_{\mathbb{T}}f_{T}(y)\,\mathrm{d}y\bigg|\leqslant\varepsilon N+2r_{0}\max\{T,\log2\}.
\end{equation*}
Dividing by $N$, first letting $N\to\infty$ and then letting $\varepsilon\to0$, we obtain
\begin{equation*}
    \sup_{x\in\mathbb{T}}\bigg|\sum_{j=1}^{N}f_{T}(x+j\alpha)-N\int_{\mathbb{T}}f_{T}(y)\,\mathrm{d}y\bigg|=o(N).
\end{equation*}
Since $-\log|2\sin\pi x|\geqslant f_{T}(x)$, uniformly in $x\in\mathbb{T}$,
\begin{equation*}
    \begin{split}
        -\sum_{j=1}^{N}\log|2\sin\pi(x+j\alpha)|
        &\geqslant\sum_{j=1}^{N}f_{T}(x+j\alpha)\\
        &\geqslant N\int_{\mathbb{T}}f_{T}(y)\,\mathrm{d}y-o_{T}(N).
    \end{split}
\end{equation*}
By \hyperref[fT]{Lemma~\ref*{fT}} and the translation $x\mapsto x+1/2$, we have $\int_{\mathbb{T}}f_{T}(y)\,\mathrm{d}y\to0$ as $T\to\infty$. Dividing by $N$, first letting $N\to\infty$ with $T$ fixed and then letting $T\to\infty$, we obtain, uniformly in $x\in\mathbb{T}$,
\begin{equation}\label{trlow}
    -\sum_{j=1}^{N}\log|2\sin\pi(x+j\alpha)|\geqslant-o(N).
\end{equation}

Taking $x=2\theta$ in \eqref{trlow}, we have $S_{2}(N)\geqslant-o(N)$. By \hyperref[sine]{Lemma~\ref*{sine}} and the definition of $\zeta(\alpha,\theta)$,
\begin{equation}\label{zetabeta}
    \zeta(\alpha,\theta)\geqslant\limsup_{N\to\infty}\frac{S(N)}{N}\geqslant\limsup_{N\to\infty}\frac{S_{1}(N)}{N}=\beta(\alpha).
\end{equation}

Applying \eqref{trlow} with $x=0$ and $x=2\theta$, we also have
\begin{equation*}
    S_{1}(N)\geqslant-o(N),\qquad S_{2}(N-1)\geqslant-o(N).
\end{equation*}
Using $|2\sin\pi x|\leqslant2\pi\|x\|_{\mathbb{R}/\mathbb{Z}}$, we obtain
\begin{equation*}
    \begin{split}
        S(N)&=S_{1}(N)+S_{2}(N-1)-\log|2\sin\pi(2\theta+N\alpha)|\\
        &\geqslant R(N)-\log(2\pi)-o(N)\\
        &=R(N)-o(N).
    \end{split}
\end{equation*}
Replacing $\theta$ by $-\theta$ and using $|\sin\pi(-2\theta+j\alpha)|=|\sin\pi(2\theta-j\alpha)|$, we similarly obtain
\begin{equation*}
    -\sum_{j=1}^{N}\Big(\log|2\sin\pi j\alpha|+\log|2\sin\pi(2\theta-j\alpha)|\Big)\geqslant R(-N)-o(N).
\end{equation*}
By the definitions of $\zeta(\alpha,\theta)$ and $\delta(\alpha,\theta)$,
\begin{equation}\label{zetadelta}
    \zeta(\alpha,\theta)\geqslant\max\bigg\{\limsup_{N\to\infty}\frac{R(N)}{N},\limsup_{N\to\infty}\frac{R(-N)}{N}\bigg\}=\delta(\alpha,\theta).
\end{equation}
Combining \eqref{zetabeta} with \eqref{zetadelta} finishes the proof.
\end{proof}

\begin{proposition}\label{recovery}
For every $\alpha\in\mathbb{R}\setminus\mathbb{Q}$ and $\theta\in\mathbb{T}$, we have
\begin{equation*}
    \zeta(\alpha,\theta)=
    \begin{cases}
        \beta(\alpha),&\text{if }\delta(\alpha,\theta)=0,\\
        \delta(\alpha,\theta),&\text{if }\beta(\alpha)=0.
    \end{cases}
\end{equation*}
\end{proposition}

\begin{proof}
Suppose that $\min\{\beta(\alpha),\delta(\alpha,\theta)\}=0$. Let $M$ be as in the definition of $\zeta(\alpha,\theta)$. Fix $\sigma\in\{1,-1\}$ and let $q_{n}\leqslant N<q_{n+1}$.

We decompose $[M,N]$ into consecutive disjoint intervals $J_{1},\ldots,J_{m}$ with $\#J_{i}=q_{n}$ for $1\leqslant i<m$ and $1\leqslant\#J_{m}\leqslant q_{n}$. For each $J_{i}$, choose $k_{i}\in J_{i}$ such that
\begin{equation*}
    \|2\theta+\sigma k_{i}\alpha\|_{\mathbb{R}/\mathbb{Z}}=\min_{k\in J_{i}}\|2\theta+\sigma k\alpha\|_{\mathbb{R}/\mathbb{Z}}.
\end{equation*}
Let $d_{1}\leqslant\cdots\leqslant d_{m}$ be the increasing rearrangement of $\|2\theta+\sigma k_{i}\alpha\|_{\mathbb{R}/\mathbb{Z}}$, $i=1,\ldots,m$. Applying \hyperref[short]{Lemma~\ref*{short}} to each $J_{i}$ and using $mq_{n}\leqslant2N$, we obtain
\begin{equation*}
    -\sum_{k=M}^{N}\log|2\sin\pi(2\theta+\sigma k\alpha)|=-\sum_{i=1}^{m}\log d_{i}+o(N).
\end{equation*}

We estimate $-\sum_{i=2}^{m}\log d_{i}$. Let
\begin{equation*}
    D_{n}\coloneqq\min_{M\leqslant k<M+q_{n}}\|2\theta+\sigma k\alpha\|_{\mathbb{R}/\mathbb{Z}}.
\end{equation*}
Since $0<|k_{i}-k_{j}|<q_{n+1}$ for $i\neq j$, we have
\begin{equation*}
    \|(k_{i}-k_{j})\alpha\|_{\mathbb{R}/\mathbb{Z}}\geqslant\|q_{n}\alpha\|_{\mathbb{R}/\mathbb{Z}}.
\end{equation*}
Thus $2d_{i}\geqslant(i-1)\|q_{n}\alpha\|_{\mathbb{R}/\mathbb{Z}}$ for $2\leqslant i\leqslant m$. On the other hand, since $k_{j}-(j-1)q_{n}\in[M,M+q_{n}-1]$ for every $1\leqslant j\leqslant m$, we have
\begin{equation*}
    D_{n}\leqslant d_{1}+(m-1)\|q_{n}\alpha\|_{\mathbb{R}/\mathbb{Z}}.
\end{equation*}
Combining these estimates, for $2\leqslant i\leqslant m$, we obtain
\begin{equation*}
    d_{i}\geqslant\frac{i-1}{3m}\max\{D_{n},\|q_{n}\alpha\|_{\mathbb{R}/\mathbb{Z}}\}.
\end{equation*}
By the definitions of $\beta(\alpha)$ and $\delta(\alpha,\theta)$, since $\min\{\beta(\alpha),\delta(\alpha,\theta)\}=0$, we have
\begin{equation*}
    -\log\max\{D_{n},\|q_{n}\alpha\|_{\mathbb{R}/\mathbb{Z}}\}=o(q_{n}).
\end{equation*}
Thus by Stirling's formula,
\begin{equation*}
    0\leqslant-\sum_{i=2}^{m}\log d_{i}\leqslant(m-1)o(q_{n})+\sum_{i=2}^{m}\log\frac{3m}{i-1}\leqslant(m-1)o(q_{n})+Cm=o(N).
\end{equation*}
Consequently,
\begin{equation}\label{phasezero}
    -\sum_{k=M}^{N}\log|2\sin\pi(2\theta+\sigma k\alpha)|=\max_{M\leqslant k\leqslant N}\big\{-\log\|2\theta+\sigma k\alpha\|_{\mathbb{R}/\mathbb{Z}}\big\}+o(N).
\end{equation}

If $\delta(\alpha,\theta)=0$, the right hand side of \eqref{phasezero} is $o(N)$ for $\sigma=\pm1$. Thus by \hyperref[sine]{Lemma~\ref*{sine}} and the definition of $\zeta(\alpha,\theta)$, we have $\zeta(\alpha,\theta)=\beta(\alpha)$.

If $\beta(\alpha)=0$, by \hyperref[sine]{Lemma~\ref*{sine}} and \eqref{trlow}, we have
\begin{equation*}
    -\sum_{k=M}^{N}\log|2\sin\pi k\alpha|=o(N).
\end{equation*}
Thus by \eqref{phasezero},
\begin{equation*}
    \zeta(\alpha,\theta)=\limsup_{N\to\infty}\frac{1}{N}\max_{M\leqslant|k|\leqslant N}\big\{-\log\|2\theta+k\alpha\|_{\mathbb{R}/\mathbb{Z}}\big\}=\delta(\alpha,\theta).
\end{equation*}
This proves the result.
\end{proof}

\section{Absence of eigenvalues}
In this section, we rule out the point spectrum and show the following pure singular continuous spectrum result.

\begin{theorem}\label{thmsc}
For every $\alpha\in\mathbb{R}\setminus\mathbb{Q}$ and $\theta\in\mathbb{T}$, the operator $H_{\lambda,\alpha,\theta}$ has purely singular continuous spectrum if $0<\log|\lambda|<\zeta(\alpha,\theta)$.
\end{theorem}

Classical methods for ruling out eigenvalues rely on the Gordon argument for frequency resonances \cite{MR458247,MR3707287} and the palindromic argument for phase resonances \cite{MR634437,MR4756946,liu2026doubled}. To overcome the accumulation of resonances along different scales, we need to develop corresponding quantitative versions of these techniques.

We first treat $2\theta\notin\alpha\mathbb{Z}+\mathbb{Z}$. 
Let 
\begin{equation}\label{GammaN}
    \Gamma_{N}(E)\coloneqq\log\bigg(2\max_{I\subseteq[0,N]}|P_{I}(E)|\bigg),
\end{equation}
where the maximum is over integer intervals and includes the empty interval.

\subsection{Quantitative resonance estimate}

\begin{proposition}\label{betadelta}
    Let $|\lambda|>1$ and $2\theta\notin\alpha\mathbb{Z}+\mathbb{Z}$. Assume that $\phi\in\ell^{2}(\mathbb{Z})$ satisfies $H_{V}\phi=E\phi$ and $\phi(0)=1$. Then
    \begin{equation*}
        \max\{G(N),R(N)\}\leqslant \Gamma_{N}(E)+\log N+C_{\phi,\lambda},\quad N\geqslant N_{0}.
    \end{equation*}
    In particular, $\max\{\beta(\alpha),\delta(\alpha,\theta)\}\leqslant \log |\lambda|$.
\end{proposition}

The proof of \hyperref[betadelta]{Proposition~\ref*{betadelta}} is the combination of the following \hyperref[qgordon]{Lemma~\ref*{qgordon}} with \hyperref[qparlin]{Lemma~\ref*{qparlin}}.

\subsubsection{Quantitative Gordon argument}

\begin{lemma}\label{qgordon}
Assume that $|\lambda|>1$ and $0\neq\phi\in\ell^{2}(\mathbb{Z})$ satisfies $H_{\lambda,\alpha,\theta}\phi=E\phi$. Then 
\begin{equation*}
    G(N)\leqslant \Gamma_{N}(E)+\log N +C_{\phi,\lambda},\quad N\geqslant N_{0}.
\end{equation*}
In particular, $\beta(\alpha)\leqslant \log |\lambda|$.
\end{lemma}

\begin{proof}
 Recall the fact in \eqref{matrix-p}, for $[x,y]\subseteq [0,N]$ with $y\geqslant x+2$,  we have
\begin{equation*}
    M_{[x,y]}=\begin{pmatrix}
        P_{[x,y-1]}(E)&-P_{[x+1,y-1]}(E)\\
        P_{[x,y-2]}(E)&-P_{[x+1,y-2]}(E)
    \end{pmatrix}.
\end{equation*}
By $\det M_{[x,y]}=1$, and \eqref{GammaN}, for any $[x,y]\subseteq [0,N]$,
\begin{equation}\label{Mbound}
    \|M_{[x,y]}\|=\|(M_{[x,y]})^{-1}\|\leqslant e^{\Gamma_{N}(E)}.
\end{equation}


Assume $\big(|\phi(0)|^{2}+|\phi(-1)|^{2}\big)^{1/2}=1$ for simplicity. Since $(E-H_{V})\phi=0$, at site $n\pm N$, one has
\begin{equation}\label{eigphi}
    E\phi(n\pm N)-\phi(n\pm N-1)-\phi(n\pm N+1)=V(n\pm N)\phi(n\pm N).
\end{equation}
Let $w_{\pm}(n)\coloneqq \phi(n\pm N)$ and $g_{\pm}\coloneqq (E-H_{V})w_{\pm}$. Then \eqref{eigphi} shows
\begin{equation*}
    \begin{split}
        g_{\pm}(n)&=Ew_{\pm}(n)-w_{\pm}(n+1)-w_{\pm}(n-1)-V(n)w_{\pm}(n)\\
        &=E\phi(n\pm N)-\phi(n\pm N-1)-\phi(n\pm N+1)-V(n)\phi(n\pm N)\\
        &=\big(V(n\pm N)-V(n)\big)\phi(n\pm N).
    \end{split}
\end{equation*}
By $\|N\alpha\|_{\mathbb{R}/\mathbb{Z}}=e^{-G(N)}$ and 
\begin{equation*}
    \begin{split}
        |V(n\pm N)-V(n)|&=4|\lambda| \cdot |\sin \pi N\alpha|\cdot |\sin (2\pi(\theta+n\alpha)\pm \pi N\alpha)|\\
        &\leqslant 4|\lambda|\cdot |\sin \pi N\alpha|\\
        &\leqslant 4\pi |\lambda|\cdot \|N\alpha\|_{\mathbb{R}/\mathbb{Z}},
    \end{split}
\end{equation*}
we have
\begin{equation}\label{gbound}
    \|g_{\pm}\|_{\infty}\leqslant4\pi|\lambda|e^{-G(N)}\|\phi\|_{\infty}.
\end{equation}


Let $B=M_{[0,N]}$ and $\Phi(n)\coloneqq\begin{pmatrix}\phi(n)\\\phi(n-1)\end{pmatrix}$. Since
\begin{equation*}
    \Phi(2N)=M_{[N,2N]} \Phi(N),\qquad \Phi(-N)=(M_{[-N,0]})^{-1} \Phi(0),
\end{equation*}
one may rewrite $\Phi(2N)$ and $\Phi(-N)$ as
\begin{equation}\label{varPhi}
    \Phi(2N)=B\Phi(N)+\varepsilon_{N}^{+},\qquad \Phi(-N)=B^{-1}\Phi(0)+\varepsilon_{N}^{-},
\end{equation}
where
\begin{equation*}
    \begin{aligned}
        \varepsilon_{N}^{+}&=-\sum_{n=0}^{N-1}M_{[n+1,N]}\begin{pmatrix}g_{+}(n)\\0\end{pmatrix},\\
        \varepsilon_{N}^{-}&=\sum_{n=0}^{N-1}(M_{[0,n+1]})^{-1}\begin{pmatrix}g_{-}(n)\\0\end{pmatrix}.
    \end{aligned}
\end{equation*}
Combing \eqref{Mbound} with \eqref{gbound} gives
\begin{equation}\label{errorub}
    \|\varepsilon_{N}^{+}\|+\|\varepsilon_{N}^{-}\|\leqslant C_{\phi,\lambda}N e^{\Gamma_{N}(E)-G(N)}.
\end{equation}
By Cayley-Hamilton Theorem, we have
\begin{equation*}
    B-\operatorname{tr}(B)\operatorname{I}+ B^{-1}=0.
\end{equation*}
By $\Phi(N)=B\Phi(0)$ and \eqref{varPhi}, we have
\begin{equation*}
    \begin{aligned}
        \Phi(0)+\Phi(2N)-\operatorname{tr}(B)\Phi(N)&=\varepsilon_{N}^{+},\\
        \Phi(N)+\Phi(-N)-\operatorname{tr}(B)\Phi(0)&=\varepsilon_{N}^{-}.
    \end{aligned}
\end{equation*}
Because $\|\Phi(0)\|\geqslant 1$ and $\Phi(\pm N),\Phi(2N)\to 0$, for sufficiently large $N$,
\begin{equation}\label{errorlb}
    \begin{split}
        \|\varepsilon_{N}^{+}\|+\|\varepsilon_{N}^{-}\|&\geqslant1+|\operatorname{tr}B|(1-\|\Phi(N)\|)\\
        &\quad-\|\Phi(2N)\|-\|\Phi(N)\|-\|\Phi(-N)\|>\frac{1}{2}.
    \end{split}
\end{equation}
By \eqref{errorub} and \eqref{errorlb},
\begin{equation*}
    G(N)\leqslant \Gamma_{N}(E)+\log N+C_{\phi,\lambda}.
\end{equation*}
In particular,
\begin{equation*}
    \beta(\alpha)=\limsup_{N\to\infty} \frac{G(N)}{N}\leqslant \limsup_{N\to\infty} \frac{\Gamma_{N}(E)}{N}\leqslant \log|\lambda|.
\end{equation*}
\end{proof}

\subsubsection{Quantitative palindromic argument}

\begin{lemma}\label{qparlin}
Assume that $|\lambda|>1$ and $0\neq\phi\in\ell^{2}(\mathbb{Z})$ satisfies $H_{\lambda,\alpha,\theta}\phi=E\phi$. Then
    \begin{equation*}
    R(N)\leqslant\Gamma_{N}(E)+\frac{1}{2}\log N+C_{\phi,\lambda},\quad N\geqslant N_{1}.
\end{equation*}
In particular, $\delta(\alpha,\theta)\leqslant \log |\lambda|$.
\end{lemma}

\begin{proof}
    Choose $j\in\{0,1\}$ with $\phi(j)\neq0$. Assume $\phi(j)=1$ for simplicity. Since $(E-H_{V})\phi=0$, at site $N-n$, one has
    \begin{equation*}
        E\phi(N-n)-\phi(N-n+1)-\phi(N-n-1)=V(N-n)\phi(N-n).
    \end{equation*}
    Let $w(n)\coloneqq \phi(N-n)$ and $g\coloneqq (E-H_{V})w$. Then
    \begin{equation*}
        \begin{split}
            g(n)&=Ew(n)-w(n+1)-w(n-1)-V(n)w(n)\\
            &=E\phi(N-n)-\phi(N-n-1)-\phi(N-n+1)-V(n)\phi(N-n)\\
            &=\big(V(N-n)-V(n)\big)\phi(N-n).
        \end{split}
    \end{equation*}
    By $\|2\theta+N\alpha\|_{\mathbb{R}/\mathbb{Z}}=e^{-R(N)}$ and
    \begin{equation*}
        \begin{split}
            |V(N-n)-V(n)|&=4|\lambda|\cdot |\sin \pi (2\theta+N\alpha)|\cdot |\sin\pi (N-2n)\alpha|\\
            &\leqslant 4|\lambda|\cdot |\sin \pi (2\theta+N\alpha)|\\
            &\leqslant 4\pi |\lambda| \|2\theta+N\alpha\|_{\mathbb{R}/\mathbb{Z}},
        \end{split}
    \end{equation*}
    we have
    \begin{equation}\label{gn}
        |g(n)|\leqslant 4\pi |\lambda|e^{-R(N)}|\phi(N-n)|,\quad n\in\mathbb{Z}.
    \end{equation}

    The Wronskian of $\phi,w$ is defined as $W(n)=\phi(n+1)w(n)-w(n+1)\phi(n)$. 
    Define $u(n)=w(n)-\phi(N-j)\phi(n)$ and $U(n)\coloneqq \begin{pmatrix}
        u(n)\\u(n-1)
    \end{pmatrix}$. It is obvious that $u(j)=0$ and $u(j-1)=W(j-1)$. By $(E-H_{V})\phi=0$ and $(E-H_{V})w=g$, we have
    \begin{equation*}
        (E-H_{V})u=(E-H_{V})w-\phi(N-j)(E-H_{V})\phi=g.
    \end{equation*}
    Therefore,
    \begin{equation*}
        U(n+1)=A(n)U(n)-\begin{pmatrix}
            g(n)\\0
        \end{pmatrix}.
    \end{equation*}
    By iteration from $n=j$ to $n=N-j-1$ with initial vector $U(j)=\begin{pmatrix}
        0\\W(j-1)
    \end{pmatrix}$, one has
    \begin{equation*}
        U(N-j)=M_{[j,N-j]} \begin{pmatrix}
        0\\W(j-1)
    \end{pmatrix}-\sum_{n=j}^{N-j-1}M_{[n+1,N-j]}\begin{pmatrix}
            g(n)\\0
        \end{pmatrix}
    \end{equation*}
    Thus by \eqref{GammaN},
    \begin{equation}\label{Uub}
            \|U(N-j)\|\leqslant e^{\Gamma_{N}(E)} \bigg(|W(j-1)|+\sum_{n=0}^{N-1}|g(n)|\bigg).
    \end{equation}
    To estimate $|W(j-1)|$, we use 
    \begin{equation*}
        W(j-1)=\sum_{n=-\infty}^{j-1} \big(W(n)-W(n-1)\big).
    \end{equation*}
    The direct calculation gives
    \begin{equation*}
        \begin{split}
            W(n)-W(n-1)&=\big(\phi(n+1)+\phi(n-1)\big)w(n)\\
            &\qquad -\phi(n)\big(w(n+1)+w(n-1)\big)\\
            &=\phi(n)g(n).
        \end{split}
    \end{equation*}
    Similarly, by \eqref{gn} and the H\"older inequality,
    \begin{equation}\label{W1}
        \begin{split}
            |W(j-1)|&\leqslant \sum_{n=-\infty}^{j-1}|\phi(n)g(n)|\\
            &\leqslant 4\pi |\lambda| e^{-R(N)}\sum_{n=-\infty}^{j-1}|\phi(n)|\cdot|\phi(N-n)|\\
            &\leqslant 4\pi |\lambda| e^{-R(N)}\bigg(\sum_{n=-\infty}^{j-1}|\phi(n)|^{2}\bigg)^{1/2}\bigg(\sum_{n=-\infty}^{j-1}|\phi(N-n)|^{2}\bigg)^{1/2}\\
            &\leqslant 4\pi |\lambda| e^{-R(N)} \|\phi\|^{2}.
        \end{split}
    \end{equation}
    By \eqref{gn} and the H\"older inequality,
    \begin{equation}\label{gs}
        \begin{split}
            \sum_{n=0}^{N-1}|g(n)|&\leqslant 4\pi |\lambda| e^{-R(N)} \sum_{n=0}^{N-1}|\phi(N-n)|\\
            &=4\pi |\lambda| e^{-R(N)} \sum_{n=1}^{N}|\phi(n)|\\
            &\leqslant 4\pi |\lambda| e^{-R(N)} \sqrt{N} \bigg(\sum_{n=1}^{N}|\phi(n)|^{2}\bigg)^{1/2}\\
            &\leqslant 4\pi |\lambda| e^{-R(N)} \sqrt{N} \|\phi\|.
        \end{split}
    \end{equation}
    Substitute \eqref{W1} and \eqref{gs} into \eqref{Uub}, we have
    \begin{equation}\label{U}
        \|U(N-j)\|\leqslant 4\pi |\lambda| (\|\phi\|^{2}+\sqrt{N}\|\phi\|)e^{\Gamma_{N}(E)-R(N)}.
    \end{equation}
    On the other hand, by $\phi(j)=1$ and $\phi(N-j)\to 0$, for sufficently large $N$,
    \begin{equation}\label{Uhalf}
        \|U(N-j)\|\geqslant |u(N-j)|=|\phi(j)-\phi(N-j)^{2}|\geqslant \frac{1}{2}.
    \end{equation}
    Combine \eqref{U} with \eqref{Uhalf}, we have
    \begin{equation*}
        R(N)\leqslant \Gamma_{N}(E)+\frac{1}{2}\log N+C_{\phi,\lambda}.
    \end{equation*}
    Applying the estimate to $\phi(-n)$ at phase $-\theta$ also bounds $R(-N)$. In particular,
    \begin{equation*}
        \delta(\alpha,\theta)=\max\bigg\{\limsup_{N\to\infty}\frac{R(N)}{N},\limsup_{N\to\infty}\frac{R(-N)}{N}\bigg\}\leqslant\log|\lambda|.
    \end{equation*}
\end{proof}

\subsection{Resonances chain}

Fix $\varepsilon>0$ and choose a constant
\begin{equation}\label{CC}
    C\geqslant\max\{2,C_{E,\varepsilon},\|\phi\|_{\infty},4\pi|\lambda|\|\phi\|_{\infty}\}.
\end{equation}

\begin{proposition}\label{chain}
Let $0<t_{1}<\cdots<t_{r}<N$, $t_{0}\coloneqq-1$, $t_{r+1}\coloneqq N+1$, and $D\coloneqq\max_{j} (t_{j}-t_{j-1})$. Assume that 
\begin{enumerate}
    \item (Resonance strength) for every $1\leqslant j\leqslant r$,
\begin{equation*}
    \max\{G(t_{j}),R(t_{j})\}\geqslant \sigma\geqslant 0,
\end{equation*}

\item (Resonance spacing) for every $1\leqslant j\leqslant r+1$,
\begin{equation}\label{log2}
    (\log |\lambda|+\varepsilon)(t_{j}-t_{j-1})-\sigma\geqslant \log 2.
\end{equation}
\end{enumerate}
Then
\begin{equation}\label{chainbound}
    \Gamma_{N}(E)\leqslant (\log|\lambda|+\varepsilon)(N+2)-r(\sigma-\log(10C^{2}D))+\log(2C).
\end{equation}
\end{proposition}

\begin{proof}
Define a constant $K=10C^{2}D$ where $C$ is in \eqref{CC}. By \eqref{GammaN}, one needs to estimates $P_{I}(E)$ for any $I\coloneqq [x,y]\subseteq [0,N]$. We will use induction to show, for any $I\subseteq (t_{a-1}, t_{b+1})$ with  $T\coloneqq \#\{t_{j}\in I\}\geqslant 0$, 
\begin{equation}\label{PT}
    |P_{I}(E)|\leqslant C  K^{T}e^{(\log |\lambda|+\varepsilon)(t_{b+1}-t_{a-1})} e^{-\sigma T}.
\end{equation}

\textbf{Initial step:} $T=0$. There exists $j$ such that $I\subseteq (t_{j-1}, t_{j})$, which means that $|I|\leqslant |t_{j}-t_{j-1}|$. Then
\begin{equation}\label{T0}
    |P_{I}(E)|\leqslant Ce^{(\log |\lambda|+\varepsilon)|t_{j}-t_{j-1}|}\leqslant Ce^{(\log |\lambda|+\varepsilon)|t_{b+1}-t_{a-1}|}.
\end{equation}
Thus \eqref{PT} holds for $T=0$.

\textbf{Inductive step:} Assume that \eqref{PT} holds for every $0\leqslant T\leqslant T'$. For $T=T'+1$, i.e. $\#\{t_{j}\in I\}=b-a+1\eqqcolon T'+1$, 
we assume that
\begin{equation*}
    t_{a-1}<x\leqslant t_{a}\leqslant t_{b}\leqslant y<t_{b+1}.
\end{equation*}

We choose a suitable $w\in \ell^{2}(\mathbb{Z})$ according to the resonances at $t_{a}$. Define
\begin{equation*}
    w(n)=\begin{cases}
        \phi(n-t_{a}),&G(t_{a})\geqslant \sigma,\\
        \phi(t_{a}-n),&R(t_{a})\geqslant \sigma.
    \end{cases}
\end{equation*}
If both $G(t_{a}),R(t_{a})\geqslant \sigma$, we choose any one definition. Then
\begin{equation}\label{wta}
    w(t_{a})=\phi(0)=1.
\end{equation}
Let $g=(E-H_{V})w$. The direct calculation gives
\begin{equation*}
    g(n)=\begin{cases}
        \big(V(n-t_{a})-V(n)\big)\phi(n-t_{a}),&G(t_{a})\geqslant\sigma,\\
        \big(V(t_{a}-n)-V(n)\big)\phi(t_{a}-n),&R(t_{a})\geqslant \sigma.
    \end{cases}
\end{equation*}
Thus
\begin{equation}\label{gsigma}
    \|g\|_{\infty}\leqslant 4\pi|\lambda| e^{-\sigma}\|\phi\|_{\infty}.
\end{equation}
By \hyperref[detexp]{Lemma~\ref*{detexp}}, \eqref{wta} and \eqref{gsigma},
\begin{equation}\label{expansion}
    \begin{split}
        |P_{I}|&\leqslant \|\phi\|_{\infty}|P_{[t_{a}+1,y]}|+\|\phi\|_{\infty}|P_{[x,t_{a}-1]}| \\
        &\qquad+4\pi |\lambda|e^{-\sigma}\|\phi\|_{\infty}\sum_{n=x}^{y}|P_{[x,\min\{t_{a},n\}-1]} P_{[\max\{t_{a},n\}+1,y]}|.
    \end{split}
\end{equation}

We first estimate $|P_{[t_{a}+1,y]}|$ in \eqref{expansion}. Since $\#\{t_{j}\in [t_{a}+1,y]\}=\#\{t_{a+1},\dots,t_{b}\}=T'$, by the induction assumption and \eqref{log2},
\begin{equation}\label{Pa}
    \begin{split}
        |P_{[t_{a}+1,y]}|&\leqslant CK^{T'}e^{(\log |\lambda|+\varepsilon)(t_{b+1}-t_{a})}e^{-\sigma T'}\\
        &= C\frac{e^{\sigma-(\log |\lambda|+\varepsilon)(t_{a}-t_{a-1})}}{K}K^{T'+1}e^{(\log |\lambda|+\varepsilon)(t_{b+1}-t_{a-1})}e^{-\sigma (T'+1)}\\
        &\leqslant \frac{C}{2K} K^{T'+1}e^{(\log |\lambda|+\varepsilon)(t_{b+1}-t_{a-1})}e^{-\sigma (T'+1)},
    \end{split}
\end{equation}

Next we estimate  $P_{[x,t_{a}-1]}$ in \eqref{expansion}. Note that $\#\{t_{j}\in[x,t_{a}-1]\}=0$, by the induction assumption, we have
\begin{equation}\label{Pb}
    \begin{split}
        |P_{[x,t_{a}-1]}|&\leqslant C e^{(\log |\lambda|+\varepsilon)|t_{a}-t_{a-1}|}\\
        &= C \frac{e^{\sigma(T'+1)-(\log |\lambda|+\varepsilon)(t_{b+1}-t_{a})}}{K^{T'+1}}K^{T'+1}e^{(\log |\lambda|+\varepsilon)(t_{b+1}-t_{a-1})}e^{-\sigma (T'+1)}\\
        &\leqslant \frac{C}{2K} K^{T'+1}e^{(\log |\lambda|+\varepsilon)(t_{b+1}-t_{a-1})}e^{-\sigma (T'+1)},
    \end{split}
\end{equation}
where the last step comes from \eqref{log2} and  $T'\geqslant 0$,
\begin{equation*}
    \begin{split}
        \frac{e^{\sigma(T'+1)-(\log|\lambda|+\varepsilon)(t_{b+1}-t_{a})}}{K^{T'+1}}&=\frac{1}{K^{T'+1}}\exp\bigg(\sum_{j=a+1}^{b+1}\big(\sigma-(\log|\lambda|+\varepsilon)(t_{j}-t_{j-1})\big)\bigg)\\
        &\leqslant \frac{1}{(2K)^{T'+1}}
        \leqslant\frac{1}{2K}.
    \end{split}
\end{equation*}

Finally, we estimate the sum term in \eqref{expansion}. Since $\#\{t_{j}\in [x,\min\{t_{a},n\}-1]\}=0$, by the induction assumption,
\begin{equation*}
    |P_{[x,\min\{t_{a},n\}-1]}|\leqslant C e^{(\log |\lambda|+\varepsilon)(t_{a}-t_{a-1})}.
\end{equation*}
Denote $\hat{n}\coloneqq \#\{j:t_{a+1}\leqslant t_{j}\leqslant n\}$. Then $\#\{t_{j}\in [\max\{t_{a},n\}+1,y]\}=\#\{t_{a+\hat{n}+1},\dots,t_{b}\}=T'-\hat{n}$. Thus by the inductive assumption,
\begin{equation*}
    |P_{[\max\{t_{a},n\}+1,y]}|\leqslant C K^{T'-\hat{n}} e^{(\log |\lambda|+\varepsilon)(t_{b+1}-t_{a+\hat{n}})}e^{-\sigma(T'-\hat{n})}.
\end{equation*}
Thus
\begin{equation}\label{PI}
    \begin{split}
        &e^{-\sigma}\sum_{n=x}^{y}|P_{[x,\min\{t_{a},n\}-1]} P_{[\max\{t_{a},n\}+1,y]}|\\
        &\leqslant C^{2} \sum_{n=x}^{y}K^{T'-\hat{n}}e^{(\log |\lambda|+\varepsilon)(t_{a}-t_{a-1}+t_{b+1}-t_{a+\hat{n}})} e^{-\sigma(T'-\hat{n}+1)}\\
        &=\bigg(C^{2}\sum_{n=x}^{y}\frac{e^{\sigma\hat{n}-(\log |\lambda|+\varepsilon)(t_{a+\hat{n}}-t_{a})}}{K^{\hat{n}+1}}\bigg)K^{T'+1}e^{(\log |\lambda|+\varepsilon)(t_{b+1}-t_{a-1})}e^{-\sigma (T'+1)}.
    \end{split}
\end{equation}
By \eqref{log2}, one has
\begin{equation*}
    \begin{split}
        \sigma\hat{n}-(\log|\lambda|+\varepsilon)(t_{a+\hat{n}}-t_{a})
        &=-\sum_{j=a+1}^{a+\hat{n}}\big((\log|\lambda|+\varepsilon)(t_{j}-t_{j-1})-\sigma\big)\\
        &\leqslant-\hat{n}\log2,
    \end{split}
\end{equation*}
where the sum is zero when $\hat{n}=0$. Thus
\begin{equation*}
    \sum_{n=x}^{y}\frac{e^{\sigma\hat{n}-(\log |\lambda|+\varepsilon)(t_{a+\hat{n}}-t_{a})}}{K^{\hat{n}+1}}\leqslant \frac{1}{K}\sum_{j=0}^{T'}\sum_{\hat{n}=j} \frac{1}{(2K)^{\hat{n}}}.
\end{equation*}
By the the spacing of $\{t_{j}\}$, we have
\begin{equation*}
    \#\{n\in I:\hat{n}=0\}\leqslant \#\{t_{a-1}\leqslant n<t_{a+1}\}\leqslant 2D,
\end{equation*}
and for each $1\leqslant j\leqslant T'$,
\begin{equation*}
    \#\{n\in I:\hat{n}=j\} \leqslant \#\{t_{a+j}\leqslant n<t_{a+j+1}\}\leqslant D.
\end{equation*}
Consequently,
\begin{equation}\label{PIc}
    \begin{split}
        \sum_{n=x}^{y}\frac{e^{\sigma\hat{n}-(\log|\lambda|+\varepsilon)(t_{a+\hat{n}}-t_{a})}}{K^{\hat{n}+1}}
        &\leqslant\frac{1}{K}\bigg(2D+D\sum_{j=1}^{T'}(2K)^{-j}\bigg)\\
        &\leqslant\frac{D}{K}\bigg(2+\sum_{j=1}^{\infty}2^{-j}\bigg)
        \leqslant \frac{3D}{K}.
    \end{split}
\end{equation}

Substituting \eqref{Pa}, \eqref{Pb}, \eqref{PI} and \eqref{PIc} into \eqref{expansion} gives
\begin{equation*}
    \frac{|P_{I}(E)|}{K^{T'+1}e^{(\log|\lambda|+\varepsilon)(t_{b+1}-t_{a-1})-\sigma(T'+1)}}\leqslant \frac{C\|\phi\|_{\infty}}{K}+ 4\pi |\lambda| \|\phi\|_{\infty} \frac{3C^{2}D}{K}.
\end{equation*}
By \eqref{CC} and $K=10C^{2}D$, we have
\begin{equation*}
    \frac{C\|\phi\|_{\infty}}{K}+ 4\pi |\lambda| \|\phi\|_{\infty} \frac{3C^{2}D}{K}\leqslant \frac{C}{10}+\frac{3C}{10}\leqslant C.
\end{equation*}
This proves \eqref{PT} for $T=T'+1$ and completes the induction.

We finally estimate $\Gamma_{N}(E)$ in \eqref{chainbound}. By \eqref{GammaN}, we only need to show
\begin{equation}\label{aim}
    |P_{I}|\leqslant C K^{r} e^{(\log |\lambda|+\varepsilon)(N+2)-r\sigma}.
\end{equation}
Suppose first that $\{t_{j}\in I\}=\{t_{a},\dots,t_{b}\}$, so that $T=b-a+1$. Compare \eqref{PT} with the RHS of \eqref{aim}, by  \eqref{log2},
\begin{equation*}
    \begin{split}
        &\frac{CK^{r} e^{(\log |\lambda|+\varepsilon)(N+2)-r\sigma}}{CK^{T}e^{(\log |\lambda|+\varepsilon)(t_{b+1}-t_{a-1})} e^{-\sigma T}}\\
        &=\prod_{j=1}^{a-1}\Big(Ke^{(\log|\lambda|+\varepsilon)(t_{j}-t_{j-1})-\sigma}\Big)
        \prod_{j=b+2}^{r+1}\Big(Ke^{(\log|\lambda|+\varepsilon)(t_{j}-t_{j-1})-\sigma}\Big)
        \geqslant 1.
    \end{split}
\end{equation*}
This proves \eqref{aim}.
If $\{t_{j}\in I\}=\emptyset$ and $I\subseteq (t_{j-1},t_{j})$, then compare \eqref{T0} with the RHS of \eqref{aim}, by \eqref{log2},
\begin{equation*}
    \begin{split}
        &\frac{CK^{r} e^{(\log |\lambda|+\varepsilon)(N+2)-r\sigma}}{Ce^{(\log |\lambda|+\varepsilon)|t_{j}-t_{j-1}|}}=\prod_{\substack{1\leqslant s\leqslant r+1\\s\neq j}}
    \Big(Ke^{(\log|\lambda|+\varepsilon)(t_{s}-t_{s-1}))-\sigma}\Big)
    \geqslant1.
    \end{split}
\end{equation*}
This also proves \eqref{aim}.
\end{proof}

\subsection{Improved resonance estimate}
In \hyperref[betadelta]{Proposition~\ref*{betadelta}}, one of the frequency resonance and phase resonance is dominated by $\log |\lambda|$. In this subsection, we prove the following improved estimate. Let
\begin{equation*}
    R_{*}(N)\coloneqq\max_{1\leqslant k\leqslant N}R(k).
\end{equation*}

\begin{lemma}\label{weak}
Let $|\lambda|>1$ and $2\theta\notin\alpha\mathbb{Z}+\mathbb{Z}$. Assume that $\phi\in\ell^{2}(\mathbb{Z})$ satisfies $H_{V}\phi=E\phi$ and $\phi(0)=1$. Let $\{p_{n}/q_{n}\}$ be the continued-fraction approximants of $\alpha\in\mathbb{R}\setminus\mathbb{Q}$. Then
\begin{equation}\label{weakbound}
    \limsup_{n\to\infty}\frac{G(q_{n})+\min\{G(q_{n}),R_{*}(q_{n})\}}{q_{n}}\leqslant\log|\lambda|.
\end{equation}
And \eqref{weakbound} holds with $R_{*}(q_{n})$ replaced by $\max_{1\leqslant s\leqslant q_{n}}R(-s)$.
\end{lemma}

\begin{proof}
Otherwise, there exist $\epsilon>0$ and a subsequence, still denoted by $q_{n}$, such that for sufficiently large $n$,
\begin{equation*}
    \frac{G(q_{n})+\min\{G(q_{n}),R_{*}(q_{n})\}}{q_{n}}\geqslant\log|\lambda|+\epsilon.
\end{equation*}
By \hyperref[betadelta]{Proposition~\ref*{betadelta}}, $G(q_{n})/q_{n}$ is bounded. Since the second term is nonnegative and bounded by $G(q_{n})/q_{n}$, passing to a further subsequence gives $0\leqslant b\leqslant a$ with $a+b\geqslant\log|\lambda|+\epsilon$ such that
\begin{equation}\label{ab}
    \frac{G(q_{n})}{q_{n}}\to a\quad \text{and}\quad\frac{\min\{G(q_{n}),R_{*}(q_{n})\}}{q_{n}}\to b.
\end{equation}
Moreover, \hyperref[betadelta]{Proposition~\ref*{betadelta}} gives
\begin{equation}\label{bp}
    b\geqslant \log|\lambda|-a+\epsilon\geqslant\log|\lambda|-\beta(\alpha)+\epsilon\geqslant \epsilon>0.
\end{equation}

Fix sufficiently large $n$. Choose any $s_{n}\in\{1,\ldots,q_{n}\}$ satisfying $R(s_{n})=R_{*}(q_{n})$. By \eqref{ab},
\begin{equation}\label{ts}
    R(s_{n})\geqslant\min\{G(q_{n}),R(s_{n})\}\geqslant bq_{n}-o(q_{n}).
\end{equation}
By \eqref{defGR},
\begin{equation*}
    \begin{split}
        \|2\theta+(s_{n}-q_{n})\alpha\|_{\mathbb{R}/\mathbb{Z}}
        &\leqslant\|2\theta+s_{n}\alpha\|_{\mathbb{R}/\mathbb{Z}}+\|q_{n}\alpha\|_{\mathbb{R}/\mathbb{Z}}\\
        &\leqslant2e^{-\min\{G(q_{n}),R(s_{n})\}}.
    \end{split}
\end{equation*}
Consequently,
\begin{equation}\label{tsq}
    R(s_{n}-q_{n})\geqslant\min\{G(q_{n}),R(s_{n})\}-\log2\geqslant bq_{n}-o(q_{n}).
\end{equation}

Denote $d_{n}\coloneqq  \min\{s_{n},q_{n}-s_{n}\}\in[0,q_{n}/2]$. We claim that $d_{n}\to\infty$. Otherwise, there exists a fixed integer $d\geqslant0$ and a subsequence along which $d_{n}\leqslant d$. Since $R(s)$ is finite at every fixed integer $s$, \eqref{ts} and \eqref{tsq} give
\begin{equation*}
    \infty>\max_{|s|\leqslant d}R(s)\geqslant\max\{R(d_{n}),R(-d_{n})\}\geqslant bq_{n}-o(q_{n})\to\infty,
\end{equation*}
which is a contradiction.

Passing to a further subsequence, assume $d_{n}/q_{n}\to\eta\in[0,1/2]$ and that either $s_{n}=d_{n}$ for every $n$ or $s_{n}-q_{n}=-d_{n}$ for every $n$. By \hyperref[betadelta]{Proposition~\ref*{betadelta}}, \eqref{ts} and \eqref{tsq},
\begin{equation*}
    \begin{split}
        b&\leqslant\limsup_{n\to\infty}\frac{\max\{R(d_{n}),R(-d_{n})\}}{q_{n}}\\
        &=\eta\limsup_{n\to\infty}\frac{\max\{R(d_{n}),R(-d_{n})\}}{d_{n}}\\
        &\leqslant\eta\delta(\alpha,\theta)\leqslant\eta\log|\lambda|.
    \end{split}
\end{equation*}
Moreover, we have $\eta>0$ by \eqref{bp}.

Let
\begin{equation*}
    \sigma\coloneqq\min\{G(q_{n}),R(s_{n}),R(s_{n}-q_{n})\}.
\end{equation*}
By \eqref{tsq}, we have
\begin{equation*}
    \min\{G(q_{n}),R(s_{n})\}-\log2\leqslant\sigma\leqslant\min\{G(q_{n}),R(s_{n})\}.
\end{equation*}
Thus \eqref{ab} implies
\begin{equation}\label{sig}
    \sigma=bq_{n}+o(q_{n}).
\end{equation}
In particular, $\sigma>0$ for sufficiently large $n$.

Choose $0<\varepsilon<a+b-\log|\lambda|$. If $s_{n}=d_{n}$, then $R(d_{n})\geqslant\sigma$. If $s_{n}-q_{n}=-d_{n}$, replace $\phi(n)$ and $V(n)$ with $\phi(-n)$ and $V(-n)$. The phase becomes $-\theta$, and
\begin{equation*}
    -\log\|-2\theta+d_{n}\alpha\|_{\mathbb{R}/\mathbb{Z}}=R(-d_{n})\geqslant\sigma.
\end{equation*}
Thus $R(d_{n})\geqslant\sigma$ in either case.

We apply \hyperref[chain]{Proposition~\ref*{chain}} with
\begin{equation*}
    N=q_{n},\qquad r=1,\qquad t_{0}=-1,\qquad t_{1}=d_{n},\qquad t_{2}=q_{n}+1.
\end{equation*}
We have $t_{j}-t_{j-1}\geqslant d_{n}+1$ for $j=1,2$. By \eqref{sig}, $d_{n}=\eta q_{n}+o(q_{n})$, and $b\leqslant\eta\log|\lambda|$, for sufficiently large $n$, we have
\begin{equation*}
    \begin{split}
        (\log|\lambda|+\varepsilon)(t_{j}-t_{j-1})-\sigma&\geqslant (\log|\lambda|+\varepsilon)(d_{n}+1)-\sigma\\
        &\geqslant \big((\log|\lambda|+\varepsilon)\eta-b\big)q_{n}-o(q_{n})\\
        &\geqslant\varepsilon\eta q_{n}-o(q_{n})>\log2.
    \end{split}
\end{equation*}
Hence all hypotheses of \hyperref[chain]{Proposition~\ref*{chain}} hold.

Since $D\coloneqq \max_{j}\{t_{j}-t_{j-1}\}\leqslant q_{n}+1$, \hyperref[chain]{Proposition~\ref*{chain}} gives
\begin{equation}\label{Gq}
    \begin{split}
        \Gamma_{q_{n}}(E)
        &\leqslant(\log|\lambda|+\varepsilon)(q_{n}+2)-\sigma+\log(2C)+\log(10C^{2}D)\\
        &\leqslant (\log|\lambda|+\varepsilon-b)q_{n}+o(q_{n}).
    \end{split}
\end{equation}
On the other hand, applying \hyperref[betadelta]{Proposition~\ref*{betadelta}} and \eqref{Gq} yields
\begin{equation*}
    \begin{split}
        G(q_{n})
        &\leqslant\Gamma_{q_{n}}(E)+\log q_{n}+C_{\phi,\lambda}\leqslant(\log|\lambda|+\varepsilon-b)q_{n}+o(q_{n}).
    \end{split}
\end{equation*}
Divide by $q_{n}$ and use \eqref{ab} to obtain $a+b\leqslant\log|\lambda|+\varepsilon$, which contradicts $\varepsilon<a+b-\log |\lambda|$. This proves \eqref{weakbound}.

Finally, for the original phase $\theta$, apply the proved assertion to the reflected eigenfunction $\phi(-n)$ and the phase $-\theta$. Its phase resonance function at $s$ is
\begin{equation*}
    -\log\|-2\theta+s\alpha\|_{\mathbb{R}/\mathbb{Z}}=-\log\|2\theta-s\alpha\|_{\mathbb{R}/\mathbb{Z}}=R(-s).
\end{equation*}
This proves the assertion with $R_{*}(q_{n})$ replaced by $\max_{1\leqslant s\leqslant q_{n}}R(-s)$.
\end{proof}

\subsection{Estimates of cumulative resonances}

Define $S(N)=S_{1}(N)+S_{2}(N)$, where
\begin{equation*}
    \begin{split}
        S_{1}(N)&\coloneqq -\sum_{k=1}^{N}
    \log|2\sin\pi k\alpha|,\\
    S_{2}(N)&\coloneqq -\sum_{k=1}^{N}
    \log|2\sin\pi(2\theta+k\alpha)|.
    \end{split}
\end{equation*}

\subsubsection{Large scale case}

\begin{lemma}\label{longsum}
Suppose $\beta(\alpha)<\infty$. Let $N\to\infty$ and $q_{n}\leqslant N<q_{n+1}$. Assume that $N/q_{n}\to\infty$. Let
\begin{equation}\label{KN}
    \beta_{N}\coloneqq\frac{G(q_{n})-\log(N/q_{n})}{q_{n}}.
\end{equation}
Then
\begin{equation}\label{longS1}
    S_{1}(N)=N\beta_{N}+o(N).
\end{equation}
\end{lemma}

\begin{proof}
Write $N=sq_{n}+r$, where $s=\lfloor N/q_{n}\rfloor$ and $0\leqslant r\leqslant q_{n}-1$. We decompose $S_{1}(N)$ as
\begin{equation*}
    -S_{1}(N)=\Sigma_{1}+\Sigma_{2} \coloneqq \bigg(\sum_{k=1}^{sq_{n}}+\sum_{k=sq_{n}+1}^{N}\bigg) \log |2\sin \pi k\alpha|.
\end{equation*}

We first estimate $\Sigma_{1}$. Let $J_{i}\coloneqq\{(i-1)q_{n}+1,\ldots,iq_{n}\}$ for $i=1,\ldots,s$. Applying \hyperref[av]{Lemma~\ref*{av}} to each $J_{i}$ yields
\begin{equation}\label{Sg1}
    \bigg|\Sigma_{1}-\sum_{i=1}^{s} \log |2\sin \pi k_{i}\alpha|\bigg|\leqslant Cs\log q_{n},
\end{equation}
where $k_{i}\in J_{i}$ is chosen such that
\begin{equation*}
    |2\sin \pi k_{i}\alpha|= \inf_{k\in J_{i}} |2\sin \pi k\alpha|.
\end{equation*}

Since $1\leqslant k_{i}<q_{n+1}$, we have
\begin{equation*}
    \|k_{i}\alpha\|_{\mathbb{R}/\mathbb{Z}}\geqslant \|q_{n}\alpha\|_{\mathbb{R}/\mathbb{Z}},
\end{equation*}
and for $i\neq j$,
\begin{equation*}
    \|(k_{i}-k_{j})\alpha\|_{\mathbb{R}/\mathbb{Z}}\geqslant \|q_{n}\alpha\|_{\mathbb{R}/\mathbb{Z}}.
\end{equation*}
Let $\eta_{1}<\cdots<\eta_{s}$ be the increasing rearrangement of $\|k_{i}\alpha\|_{\mathbb{R}/\mathbb{Z}}$ for $i=1,\dots,s$. Then $\eta_{i}\geqslant \frac{i}{2}\|q_{n}\alpha\|_{\mathbb{R}/\mathbb{Z}}$, which implies
\begin{equation}\label{Sg1lb}
    \begin{split}
        \sum_{i=1}^{s} \log |2\sin \pi k_{i}\alpha|&= \sum_{i=1}^{s} \log (2\sin \pi \eta_{i})\\
        &\geqslant \sum_{i=1}^{s}\log (2i\|q_{n}\alpha\|_{\mathbb{R}/\mathbb{Z}})\\
        &=-sG(q_{n})+\log (s!)+s\log 2.
    \end{split}
\end{equation}
On the other hand, by the choice of $k_{i}$,
\begin{equation*}
    |2\sin \pi k_{i}\alpha|\leqslant |2\sin \pi iq_{n}\alpha|\leqslant 2\pi i\|q_{n}\alpha\|_{\mathbb{R}/\mathbb{Z}}.
\end{equation*}
Consequently,
\begin{equation}\label{Sg1ub}
    \sum_{i=1}^{s} \log |2\sin \pi k_{i}\alpha|\leqslant -sG(q_{n})+\log (s!)+Cs.
\end{equation}
Combining \eqref{Sg1lb} with \eqref{Sg1ub} yields
\begin{equation*}
    \sum_{i=1}^{s} \log |2\sin \pi k_{i}\alpha|= -sG(q_{n})+\log (s!)+O(s).
\end{equation*}
By \eqref{Sg1} and Stirling's formula, we obtain
\begin{equation}\label{Sigma11}
    \Sigma_{1}=-s(G(q_{n})-\log s)+O(s\log q_{n}).
\end{equation}

Next, we estimate $\Sigma_{2}$. If $r=0$, then $\Sigma_{2}=0$. Suppose that $r\geqslant1$, and choose $k_{s+1}\in\{sq_{n}+1,\ldots,N\}$ minimizing $|\sin\pi k\alpha|$. Applying \hyperref[short]{Lemma~\ref*{short}} to the integer interval $\{sq_{n}+1,\ldots,N\}$ gives
\begin{equation*}
    \Sigma_{2}=\log|2\sin\pi k_{s+1}\alpha|+o(q_{n}).
\end{equation*}
Since $1\leqslant k_{s+1}\leqslant N<q_{n+1}$,
\begin{equation*}
    \|k_{s+1}\alpha\|_{\mathbb{R}/\mathbb{Z}}\geqslant\|q_{n}\alpha\|_{\mathbb{R}/\mathbb{Z}}.
\end{equation*}
Using $4\|x\|_{\mathbb{R}/\mathbb{Z}}\leqslant|2\sin\pi x|\leqslant2$, we obtain
\begin{equation*}
    -G(q_{n})+\log4\leqslant\log|2\sin\pi k_{s+1}\alpha|\leqslant\log2.
\end{equation*}
Since $\beta(\alpha)<\infty$, we have $G(q_{n})=O(q_{n})$. Hence, in either case,
\begin{equation}\label{Sigma22}
    \Sigma_{2}=O(q_{n}).
\end{equation}

It follows from \eqref{Sigma11} and \eqref{Sigma22} that
\begin{equation*}
    S_{1}(N)=s(G(q_{n})-\log s)+O(s\log q_{n})+O(q_{n}).
\end{equation*}
Finally, we compare terms by writing
\begin{equation*}
    \begin{split}
        &s(G(q_{n})-\log s)-\frac{G(q_{n})-\log (N/q_{n})}{q_{n}/N}\\
        &\quad=-\frac{r}{q_{n}}(G(q_{n})-\log s)+\frac{N}{q_{n}} \log \bigg(1+\frac{r}{sq_{n}}\bigg)\coloneqq \mathrm{(I)} +\mathrm{(II)}.
    \end{split}
\end{equation*}
Since $s<q_{n+1}$ and $\log q_{n+1}<G(q_{n})=O(q_{n})$, we have
\begin{equation*}
    0\leqslant G(q_{n})-\log s\leqslant G(q_{n})=O(q_{n}).
\end{equation*}
Thus, $\mathrm{(I)}=O(q_{n})$. Using $\log (1+x)\leqslant x$ for $x\geqslant 0$, we find
\begin{equation*}
    0\leqslant\mathrm{(II)}\leqslant \frac{N}{q_{n}} \frac{r}{sq_{n}}\leqslant \bigg(\frac{sq_{n}}{q_{n}}+\frac{r}{q_{n}}\bigg)\frac{r}{sq_{n}}\leqslant 2.
\end{equation*}
Hence, $\mathrm{(II)}=O(1)$, and we obtain
\begin{equation*}
    S_{1}(N)=\frac{G(q_{n})-\log (N/q_{n})}{q_{n}/N}+O(s\log q_{n})+O(q_{n}).
\end{equation*}
Since $s\log q_{n}=o(N)$ and $q_{n}=o(N)$, this completes the proof.
\end{proof}


Next we estimate $S_{2}(N)$.

\begin{lemma}\label{longsum2}
Under the assumptions of \hyperref[longsum]{Lemma~\ref*{longsum}},
\begin{equation}\label{longS2}
    S_{2}(N)=N\min\bigg\{\beta_{N},\frac{R_{*}(N)}{q_{n}}\bigg\}+R_{*}(N)+o(N).
\end{equation}
\end{lemma}

\begin{proof}
Write $N=sq_{n}+r$, where $s=\lfloor N/q_{n}\rfloor$ and $0\leqslant r\leqslant q_{n}-1$. Thus
\begin{equation*}
    -S_{2}(N)=\widetilde{\Sigma}_{1}+\widetilde{\Sigma}_{2}\coloneqq\bigg(\sum_{k=1}^{sq_{n}}+\sum_{k=sq_{n}+1}^{N}\bigg)\log|2\sin\pi(2\theta+k\alpha)|.
\end{equation*}
We first evaluate $\widetilde{\Sigma}_{1}$. Let $J_{i}\coloneqq\{(i-1)q_{n}+1,\ldots,iq_{n}\}$ for $i=1,\ldots,s$, and choose $k_{i}\in J_{i}$ such that
\begin{equation*}
    |2\sin\pi(2\theta+k_{i}\alpha)|=\min_{k\in J_{i}}|2\sin\pi(2\theta+k\alpha)|.
\end{equation*}
Applying \hyperref[av]{Lemma~\ref*{av}} to each $J_{i}$ gives
\begin{equation}\label{phblock}
    \bigg|\widetilde{\Sigma}_{1}-\sum_{i=1}^{s}\log|2\sin\pi(2\theta+k_{i}\alpha)|\bigg|\leqslant Cs\log q_{n}.
\end{equation}

Let $\widetilde{\eta}_{1}\leqslant\cdots\leqslant\widetilde{\eta}_{s}$ be the increasing rearrangement of $\|2\theta+k_{i}\alpha\|_{\mathbb{R}/\mathbb{Z}}$, $i=1,\ldots,s$. By the choice of $k_{i}$,
\begin{equation}\label{eta1}
    \widetilde{\eta}_{1}=\min_{1\leqslant k\leqslant sq_{n}}\|2\theta+k\alpha\|_{\mathbb{R}/\mathbb{Z}}\eqqcolon \|2\theta+k_{i_{0}}\alpha\|_{\mathbb{R}/\mathbb{Z}}.
\end{equation}
Hence
\begin{equation}\label{phfirst}
    \log(2\sin\pi\widetilde{\eta}_{1})=-R_{*}(sq_{n})+O(1).
\end{equation}

We next estimate $\sum_{i=2}^{s}\log(2\sin\pi\widetilde{\eta}_{i})$. By $k_{i_{0}}+(i-i_{0})q_{n}\in J_{i}$ and \eqref{eta1},
\begin{equation*}
    \begin{split}
        \|2\theta+k_{i}\alpha\|_{\mathbb{R}/\mathbb{Z}}&\leqslant\|2\theta+(k_{i_{0}}+(i-i_{0})q_{n})\alpha\|_{\mathbb{R}/\mathbb{Z}}\\
        &\leqslant\widetilde{\eta}_{1}+|i-i_{0}|\|q_{n}\alpha\|_{\mathbb{R}/\mathbb{Z}}\\
        &\leqslant\widetilde{\eta}_{1}+s\|q_{n}\alpha\|_{\mathbb{R}/\mathbb{Z}}.
    \end{split}
\end{equation*}
It follows that
\begin{equation*}
    \widetilde{\eta}_{i}\leqslant2\max\big\{\widetilde{\eta}_{1},s\|q_{n}\alpha\|_{\mathbb{R}/\mathbb{Z}}\big\},\qquad i=2,\ldots,s.
\end{equation*}
Using $2\sin(\pi\widetilde{\eta}_{i})\leqslant2\pi\widetilde{\eta}_{i}$, we obtain
\begin{equation}\label{phub}
    \sum_{i=2}^{s}\log(2\sin\pi\widetilde{\eta}_{i})\leqslant(s-1)\log\max\big\{\widetilde{\eta}_{1},s\|q_{n}\alpha\|_{\mathbb{R}/\mathbb{Z}}\big\}+Cs.
\end{equation}
For the lower bound, first suppose that $\widetilde{\eta}_{1}\geqslant s\|q_{n}\alpha\|_{\mathbb{R}/\mathbb{Z}}$.
Since $\widetilde{\eta}_{i}\geqslant\widetilde{\eta}_{1}$ for $i=2,\ldots,s$ and $2\sin(\pi\widetilde{\eta}_{i})\geqslant4\widetilde{\eta}_{i}$, we have
\begin{equation*}
    \sum_{i=2}^{s}\log(2\sin\pi\widetilde{\eta}_{i})\geqslant(s-1)\log\widetilde{\eta}_{1}-Cs.
\end{equation*}
Now suppose that $\widetilde{\eta}_{1}<s\|q_{n}\alpha\|_{\mathbb{R}/\mathbb{Z}}$.
For $i\neq j$, we have $0<|k_{i}-k_{j}|<q_{n+1}$, and therefore
\begin{equation*}
    \|(k_{i}-k_{j})\alpha\|_{\mathbb{R}/\mathbb{Z}}\geqslant\|q_{n}\alpha\|_{\mathbb{R}/\mathbb{Z}}.
\end{equation*}
Thus $2\widetilde{\eta}_{i}\geqslant(i-1)\|q_{n}\alpha\|_{\mathbb{R}/\mathbb{Z}}$ for $2\leqslant i\leqslant s$. By Stirling's formula,
\begin{equation*}
    \begin{split}
        \sum_{i=2}^{s}\log(2\sin\pi\widetilde{\eta}_{i})&\geqslant\sum_{i=2}^{s}\log\big(2(i-1)\|q_{n}\alpha\|_{\mathbb{R}/\mathbb{Z}}\big)\\
        &\geqslant(s-1)\log (\|q_{n}\alpha\|_{\mathbb{R}/\mathbb{Z}})+\log((s-1)!)\\
        &\geqslant(s-1)\log\big(s\|q_{n}\alpha\|_{\mathbb{R}/\mathbb{Z}}\big)-Cs.
    \end{split}
\end{equation*}
Combining the two cases, we obtain
\begin{equation}\label{phlb}
    \sum_{i=2}^{s}\log(2\sin\pi\widetilde{\eta}_{i})\geqslant(s-1)\log\max\big\{\widetilde{\eta}_{1},s\|q_{n}\alpha\|_{\mathbb{R}/\mathbb{Z}}\big\}-Cs.
\end{equation}
Since
\begin{equation*}
    0\leqslant\min\{R_{*}(sq_{n}),G(q_{n})-\log s\}\leqslant G(q_{n})=O(q_{n}),
\end{equation*}
combining \eqref{phub} with \eqref{phlb}, and using \eqref{phfirst}, we obtain
\begin{equation*}
    \begin{split}
        \sum_{i=1}^{s}\log|2\sin\pi(2\theta+k_{i}\alpha)|&=-s\min\{R_{*}(sq_{n}),G(q_{n})-\log s\}\\
        &\qquad -R_{*}(sq_{n})+O(s)+O(q_{n}).
    \end{split}
\end{equation*}
By \eqref{phblock}, using $s\log q_{n}=o(N)$ and $q_{n}=o(N)$, we obtain
\begin{equation}\label{phfull}
    \widetilde{\Sigma}_{1}=-s\min\{R_{*}(sq_{n}),G(q_{n})-\log s\}-R_{*}(sq_{n})+o(N).
\end{equation}

Next we estimate $\widetilde{\Sigma}_{2}$. If $r=0$, then $\widetilde{\Sigma}_{2}=0$. Suppose that $r\geqslant1$, and choose $k_{s+1}\in\{sq_{n}+1,\ldots,N\}$ such that
\begin{equation*}
    \|2\theta+k_{s+1}\alpha\|_{\mathbb{R}/\mathbb{Z}}=\min_{sq_{n}<k\leqslant N}\|2\theta+k\alpha\|_{\mathbb{R}/\mathbb{Z}}.
\end{equation*}
Applying \hyperref[short]{Lemma~\ref*{short}} to the integer interval $\{sq_{n}+1,\ldots,N\}$ gives
\begin{equation}\label{phtail}
    \widetilde{\Sigma}_{2}=\log|2\sin\pi(2\theta+k_{s+1}\alpha)|+o(q_{n})=-R(k_{s+1})+o(q_{n}).
\end{equation}
It follows from \eqref{phfull} and \eqref{phtail} that
\begin{equation}\label{fulltail}
    \begin{split}
        S_{2}(N)&=s\min\{R_{*}(sq_{n}),G(q_{n})-\log s\}\\
        &\qquad +R_{*}(sq_{n})+R(k_{s+1})+o(N).
    \end{split}
\end{equation}

Choose $k_{*}\in\{1,\ldots,sq_{n}\}$ such that $R(k_{*})=R_{*}(sq_{n})$. Then
\begin{equation*}
    \|q_{n}\alpha\|_{\mathbb{R}/\mathbb{Z}}\leqslant\|(k_{*}-k_{s+1})\alpha\|_{\mathbb{R}/\mathbb{Z}}\leqslant\|2\theta+k_{*}\alpha\|_{\mathbb{R}/\mathbb{Z}}+\|2\theta+k_{s+1}\alpha\|_{\mathbb{R}/\mathbb{Z}}.
\end{equation*}
Hence $\min\{R(k_{*}),R(k_{s+1})\}\leqslant G(q_{n})+\log2=O(q_{n})$.
On the other hand, we have $\max\{R(k_{*}),R(k_{s+1})\}=R_{*}(N)$, thus
\begin{equation}\label{phmax}
    R_{*}(sq_{n})+R(k_{s+1})=R_{*}(N)+O(q_{n}).
\end{equation}
Substituting \eqref{phmax} into \eqref{fulltail} gives
\begin{equation}\label{S2s}
    S_{2}(N)=s\min\{R_{*}(sq_{n}),G(q_{n})-\log s\}+R_{*}(N)+o(N).
\end{equation}
When $r=0$, \eqref{S2s} follows directly from \eqref{phfull} and $R_{*}(sq_{n})=R_{*}(N)$.

It remains to replace $R_{*}(sq_{n})$ by $R_{*}(N)$ inside the minimum. There is nothing to prove if $R_{*}(N)=R_{*}(sq_{n})$. Otherwise, $R(k_{s+1})=R_{*}(N)$ and $k_{s+1}-q_{n}\in\{1,\ldots,sq_{n}\}$. Therefore
\begin{equation*}
    \begin{split}
        e^{-R_{*}(sq_{n})}&\leqslant\|2\theta+(k_{s+1}-q_{n})\alpha\|_{\mathbb{R}/\mathbb{Z}}\\
        &\leqslant e^{-R_{*}(N)}+\|q_{n}\alpha\|_{\mathbb{R}/\mathbb{Z}}\\
        &\leqslant\bigg(1+\frac{1}{s}\bigg)\max\big\{e^{-R_{*}(N)},s\|q_{n}\alpha\|_{\mathbb{R}/\mathbb{Z}}\big\}.
    \end{split}
\end{equation*}
It follows that
\begin{equation}\label{1s}
    1\leqslant \frac{\max\{e^{-R_{*}(sq_{n})},s\|q_{n}\alpha\|_{\mathbb{R}/\mathbb{Z}}\}}{\max\big\{e^{-R_{*}(N)},s\|q_{n}\alpha\|_{\mathbb{R}/\mathbb{Z}}\big\}}\leqslant 1+\frac{1}{s}.
\end{equation}
Combining \eqref{S2s} with \eqref{1s}, and using $s\log(1+1/s)\leqslant1$, gives
\begin{equation}\label{partS2}
    S_{2}(N)=s\min\{R_{*}(N),G(q_{n})-\log s\}+R_{*}(N)+o(N).
\end{equation}

Finally,
\begin{equation*}
    \begin{split}
        &\bigg|\min\{R_{*}(N),G(q_{n})-\log s\}-\min\bigg\{R_{*}(N),G(q_{n})-\log\frac{N}{q_{n}}\bigg\}\bigg|\\
        &\qquad\leqslant\log\frac{N}{sq_{n}}=\log\bigg(1+\frac{r}{sq_{n}}\bigg)\leqslant\frac{r}{sq_{n}}.
    \end{split}
\end{equation*}
Using $N/q_{n}-s=r/q_{n}$ and
\begin{equation*}
    0\leqslant\min\bigg\{R_{*}(N),G(q_{n})-\log\frac{N}{q_{n}}\bigg\}\leqslant G(q_{n}),
\end{equation*}
we get
\begin{equation*}
    \begin{split}
        &\bigg|s\min\{R_{*}(N),G(q_{n})-\log s\}-\frac{N}{q_{n}}\min\bigg\{R_{*}(N),G(q_{n})-\log\frac{N}{q_{n}}\bigg\}\bigg|\\
        &\qquad\leqslant\frac{r}{q_{n}}+\frac{r}{q_{n}}G(q_{n})=O(q_{n})=o(N).
    \end{split}
\end{equation*}
By the definition of $\beta_{N}$,
\begin{equation}\label{sKN}
    s\min\{R_{*}(N),G(q_{n})-\log s\}=N\min\bigg\{\beta_{N},\frac{R_{*}(N)}{q_{n}}\bigg\}+o(N).
\end{equation}
Substituting \eqref{sKN} into \eqref{partS2} proves the result.
\end{proof}

\begin{remark}
    In fact, the upper bounds for $S_{1}(N)$ and $S_{2}(N)$ are enough for completing the subsequent proof.
\end{remark}

\subsubsection{Small scale case}

\begin{lemma}\label{shortsum1}
Let $N\to\infty$ with $q_{n}\leqslant N<q_{n+1}$ and $N/q_{n}$ bounded. Then
\begin{equation*}
    S_{1}(N)=\sum_{\substack{l\geqslant1\\lq_{n}\leqslant N}}G(lq_{n})+o(q_{n}).
\end{equation*}
\end{lemma}

\begin{proof}
Write $N=sq_{n}+r$, where $s=\lfloor N/q_{n}\rfloor$ is bounded and $0\leqslant r\leqslant q_{n}-1$. We decompose $S_{1}(N)$ as
\begin{equation*}
    -S_{1}(N)=\Sigma_{1}+\Sigma_{2}\coloneqq\bigg(\sum_{k=1}^{sq_{n}}+\sum_{k=sq_{n}+1}^{N}\bigg)\log|2\sin\pi k\alpha|.
\end{equation*}

We first estimate $\Sigma_{1}$. For $1\leqslant i\leqslant s$, let $J_{i}\coloneqq\{(i-1)q_{n}+1,\ldots,iq_{n}\}$ and choose $k_{i}\in J_{i}$ minimizing $|\sin\pi k\alpha|$. By the choice of $k_{i}$,
\begin{equation*}
    \|q_{n}\alpha\|_{\mathbb{R}/\mathbb{Z}}\leqslant\|k_{i}\alpha\|_{\mathbb{R}/\mathbb{Z}}\leqslant\|iq_{n}\alpha\|_{\mathbb{R}/\mathbb{Z}}\leqslant i\|q_{n}\alpha\|_{\mathbb{R}/\mathbb{Z}}.
\end{equation*}
Combining the above estimate with $4\|x\|_{\mathbb{R}/\mathbb{Z}}\leqslant|2\sin\pi x|\leqslant2\pi\|x\|_{\mathbb{R}/\mathbb{Z}}$, we obtain
\begin{equation*}
    -\log|2\sin\pi k_{i}\alpha|=G(iq_{n})+O(1).
\end{equation*}
Applying \hyperref[av]{Lemma~\ref*{av}} to each $J_{i}$ and using $s$ is bounded, we get
\begin{equation*}
    \Sigma_{1}=\sum_{i=1}^{s}\log|2\sin\pi k_{i}\alpha|+O(\log q_{n})=-\sum_{i=1}^{s}G(iq_{n})+O(\log q_{n}).
\end{equation*}

We next estimate $\Sigma_{2}$. If $r=0$, we have $\Sigma_{2}=0$. If $r\geqslant1$, choose $k_{s+1}\in\{sq_{n}+1,\ldots,N\}$ minimizing $|\sin\pi k\alpha|$. Applying \hyperref[short]{Lemma~\ref*{short}} to the interval $I\coloneqq\{sq_{n}+1,\ldots,N\}$ with $\# I=r<q_{n}$ gives
\begin{equation*}
    \Sigma_{2}=\log|2\sin\pi k_{s+1}\alpha|+o(q_{n}).
\end{equation*}
Write $k_{s+1}=sq_{n}+j$ for some $1\leqslant j\leqslant r$. Then
\begin{equation*}
    \frac{1}{2q_{n}}\leqslant\|j\alpha\|_{\mathbb{R}/\mathbb{Z}}\leqslant\|k_{s+1}\alpha\|_{\mathbb{R}/\mathbb{Z}}+s\|q_{n}\alpha\|_{\mathbb{R}/\mathbb{Z}}\leqslant(s+1)\|k_{s+1}\alpha\|_{\mathbb{R}/\mathbb{Z}}.
\end{equation*}
Using $4\|x\|_{\mathbb{R}/\mathbb{Z}}\leqslant|2\sin\pi x|\leqslant2$, we obtain
\begin{equation*}
    \log\frac{2}{(s+1)q_{n}}\leqslant\log|2\sin\pi k_{s+1}\alpha|\leqslant\log2.
\end{equation*}
Since $s$ is bounded, we have $\log|2\sin\pi k_{s+1}\alpha|=O(\log q_{n})$, and hence
\begin{equation*}
    \Sigma_{2}=O(\log q_{n})+o(q_{n})=o(q_{n}).
\end{equation*}
Combining the estimates for $\Sigma_{1}$ and $\Sigma_{2}$ gives
\begin{equation*}
    S_{1}(N)=\sum_{i=1}^{s}G(iq_{n})+o(q_{n})=\sum_{\substack{l\geqslant1\\lq_{n}\leqslant N}}G(lq_{n})+o(q_{n}).
\end{equation*}
\end{proof}

\begin{lemma}\label{shortsum2}
Under the assumptions of \hyperref[shortsum1]{Lemma~\ref*{shortsum1}}, suppose that $G(q_{n})/q_{n}\to\beta\in[0,\infty)$. If $\beta=0$, then
\begin{equation*}
    S_{2}(N)=R_{*}(N)+o(q_{n}).
\end{equation*}
If $\beta>0$, choose $k\in\{1,\ldots,q_{n}\}$ with $R(k)=R_{*}(q_{n})$. Then
\begin{equation*}
    S_{2}(N)=\sum_{\substack{j\geqslant0\\k+jq_{n}\leqslant N}}R(k+jq_{n})+o(q_{n}).
\end{equation*}
\end{lemma}

\begin{proof}
Write $N=sq_{n}+r$, where $s=\lfloor N/q_{n}\rfloor$ is bounded and $0\leqslant r\leqslant q_{n}-1$. We decompose $S_{2}(N)$ as
\begin{equation*}
    -S_{2}(N)=\widetilde{\Sigma}_{1}+\widetilde{\Sigma}_{2}\coloneqq\bigg(\sum_{j=1}^{sq_{n}}+\sum_{j=sq_{n}+1}^{N}\bigg)\log|2\sin\pi(2\theta+j\alpha)|.
\end{equation*}

We first estimate $\widetilde{\Sigma}_{1}$. For $1\leqslant i\leqslant s$, let $J_{i}\coloneqq\{(i-1)q_{n}+1,\ldots,iq_{n}\}$ and choose $k_{i}\in J_{i}$ with $R(k_{i})=\max_{j\in J_{i}}R(j)$. Applying \hyperref[av]{Lemma~\ref*{av}} to each $J_{i}$, we obtain
\begin{equation*}
    \widetilde{\Sigma}_{1}=\sum_{i=1}^{s}\log|2\sin\pi(2\theta+k_{i}\alpha)|+O(\log q_{n})=-\sum_{i=1}^{s}R(k_{i})+O(\log q_{n}).
\end{equation*}

We next estimate $\widetilde{\Sigma}_{2}$. If $r=0$, then $\widetilde{\Sigma}_{2}=0$. If $r\geqslant1$, let $J_{s+1}\coloneqq\{sq_{n}+1,\ldots,N\}$ and choose $k_{s+1}\in J_{s+1}$ with $R(k_{s+1})=\max_{j\in J_{s+1}}R(j)$. Applying \hyperref[short]{Lemma~\ref*{short}} to $J_{s+1}$ gives
\begin{equation*}
    \widetilde{\Sigma}_{2}=-R(k_{s+1})+o(q_{n}).
\end{equation*}
Combining the estimates for $\widetilde{\Sigma}_{1}$ and $\widetilde{\Sigma}_{2}$, we obtain
\begin{equation}\label{S2b}
    S_{2}(N)=\sum_{i=1}^{\lceil N/q_{n}\rceil}R(k_{i})+o(q_{n}).
\end{equation}

First suppose that $\beta=0$. Then $G(q_{n})=o(q_{n})$. For $i\neq j$ with $1\leqslant i,j\leqslant\lceil N/q_{n}\rceil$, we have $0<|k_{i}-k_{j}|<q_{n+1}$, so
\begin{equation*}
    e^{-G(q_{n})}\leqslant\|(k_{i}-k_{j})\alpha\|_{\mathbb{R}/\mathbb{Z}}\leqslant e^{-R(k_{i})}+e^{-R(k_{j})}.
\end{equation*}
Thus at most one of the values $R(k_{i})$ exceeds $G(q_{n})+\log2$. Since $R(k_{i})\geqslant\log2$, $\max_{1\leqslant i\leqslant\lceil N/q_{n}\rceil}R(k_{i})=R_{*}(N)$, and $\lceil N/q_{n}\rceil$ is bounded, we obtain
\begin{equation*}
    \sum_{i=1}^{\lceil N/q_{n}\rceil}R(k_{i})=R_{*}(N)+O(G(q_{n})+1)=R_{*}(N)+o(q_{n}).
\end{equation*}
Together with \eqref{S2b}, this implies
\begin{equation*}
    S_{2}(N)=R_{*}(N)+o(q_{n}).
\end{equation*}

Now suppose that $\beta>0$. Choose $k\in\{1,\ldots,q_{n}\}$ with $R(k)=R_{*}(q_{n})$. For $1\leqslant i\leqslant\lceil N/q_{n}\rceil$, if $k_{i}\in k+q_{n}\mathbb{Z}$, then $R(k_{i})=R(k+(i-1)q_{n})$. If $k_{i}\notin k+q_{n}\mathbb{Z}$, then, whenever $k+(i-1)q_{n}\leqslant N$,
\begin{equation}\label{sanR}
    \log2\leqslant R(k+(i-1)q_{n})\leqslant R(k_{i}).
\end{equation}
For $k_{i}\notin k+q_{n}\mathbb{Z}$, write $k_{i}=j+hq_{n}$, where $1\leqslant j\leqslant q_{n}$, $j\neq k$ and $0\leqslant h\leqslant s$. By the choice of $k$, we have
\begin{equation*}
    \frac{1}{2q_{n}}\leqslant\|(j-k)\alpha\|_{\mathbb{R}/\mathbb{Z}}\leqslant\|2\theta+j\alpha\|_{\mathbb{R}/\mathbb{Z}}+\|2\theta+k\alpha\|_{\mathbb{R}/\mathbb{Z}}\leqslant2\|2\theta+j\alpha\|_{\mathbb{R}/\mathbb{Z}}.
\end{equation*}
Since $s$ is bounded and $G(q_{n})=\beta q_{n}+o(q_{n})$, for sufficiently large $N$,
\begin{equation*}
    \begin{split}
        \|2\theta+k_{i}\alpha\|_{\mathbb{R}/\mathbb{Z}}
        &\geqslant\|2\theta+j\alpha\|_{\mathbb{R}/\mathbb{Z}}-h\|q_{n}\alpha\|_{\mathbb{R}/\mathbb{Z}}\\
        &\geqslant\frac{1}{4q_{n}}-se^{-G(q_{n})}\\
        &=\frac{1}{4q_{n}}-se^{-\beta q_{n}+o(q_{n})}\geqslant\frac{1}{8q_{n}}.
    \end{split}
\end{equation*}
Thus, whenever $k_{i}\notin k+q_{n}\mathbb{Z}$,
\begin{equation*}
    \log2\leqslant R(k_{i})\leqslant\log(8q_{n}),
\end{equation*}
so $R(k_{i})=O(\log q_{n})$. For $k_{i}\notin k+q_{n}\mathbb{Z}$ and $k+(i-1)q_{n}\leqslant N$, \eqref{sanR} also gives
\begin{equation*}
    R(k+(i-1)q_{n})=O(\log q_{n}).
\end{equation*}

Since  $\# J_{i}\cap (k+q_{n}\mathbb{Z})\leqslant 1$ and $\lceil N/q_{n}\rceil$ is bounded, we obtain
\begin{equation*}
    \begin{split}
        \sum_{i=1}^{\lceil N/q_{n}\rceil}R(k_{i})
        &=\sum_{\substack{1\leqslant i\leqslant\lceil N/q_{n}\rceil\\k_{i}\in k+q_{n}\mathbb{Z}}}R(k_{i})+O(\log q_{n})\\
        &=\sum_{\substack{j\geqslant0\\k+jq_{n}\leqslant N}}R(k+jq_{n})+O(\log q_{n}).
    \end{split}
\end{equation*}
Substituting into \eqref{S2b} gives
\begin{equation*}
    S_{2}(N)=\sum_{\substack{j\geqslant0\\k+jq_{n}\leqslant N}}R(k+jq_{n})+o(q_{n}).
\end{equation*}
\end{proof}

\subsection{Completion of the proof}
\begin{proposition}\label{sumupper}
Let $|\lambda|>1$ and $2\theta\notin\alpha\mathbb{Z}+\mathbb{Z}$. Assume that $\phi\in\ell^{2}(\mathbb{Z})$ satisfies $H_{V}\phi=E\phi$ and $\phi(0)=1$. Then
\begin{equation*}
    \limsup_{N\to\infty}\frac{S(N)}{N}\leqslant\log|\lambda|.
\end{equation*}
The same conclusion holds with $\theta$ replaced by $-\theta$.
\end{proposition}

\begin{proof}
Suppose that for some fixed $\epsilon>0$ and a sequence $N\to\infty$,
\begin{equation}\label{excess}
    S(N)\geqslant(\log|\lambda|+4\epsilon)N.
\end{equation}
For each $N$ in this sequence, let $n$ satisfy $q_{n}\leqslant N<q_{n+1}$. After passing to a subsequence, either $N/q_{n}\to\infty$ (large scale case) or $N/q_{n}$ converges to a finite limit (small scale case). We derive a contradiction in each case.

\noindent\textbf{Case 1: Large scale case.} Suppose that $N/q_{n}\to\infty$. Choose $\ell\in\{1,\ldots,N\}$ with $R(\ell)=R_{*}(N)$, and write $\ell=k+mq_{n}$ with $1\leqslant k\leqslant q_{n}$ and $m\geqslant0$. Then
\begin{equation*}
    \begin{split}
        e^{-R(k)}=\|2\theta+k\alpha\|_{\mathbb{R}/\mathbb{Z}}&\leqslant\|2\theta+\ell\alpha\|_{\mathbb{R}/\mathbb{Z}}+m\|q_{n}\alpha\|_{\mathbb{R}/\mathbb{Z}}\\
        &\leqslant e^{-R_{*}(N)}+\frac{N}{q_{n}}e^{-G(q_{n})}\\
        &\leqslant2e^{-\min\{R_{*}(N),q_{n}\beta_{N}\}},
    \end{split}
\end{equation*}
where $\beta_{N}$ is given by \eqref{KN}. Thus
\begin{equation*}
    \min\{R_{*}(N),q_{n}\beta_{N}\}\leqslant R(k)+\log2\leqslant R_{*}(q_{n})+\log2.
\end{equation*}
On the other hand, since $N/q_{n}\geqslant1$,
\begin{equation*}
    \min\{R_{*}(N),q_{n}\beta_{N}\}\leqslant q_{n}\beta_{N}\leqslant G(q_{n}).
\end{equation*}
Combining these two bounds, we obtain
\begin{equation*}
    \min\{R_{*}(N),q_{n}\beta_{N}\}\leqslant\min\{G(q_{n}),R_{*}(q_{n})\}+\log2.
\end{equation*}
Using $\beta_{N}\leqslant G(q_{n})/q_{n}$ and applying \hyperref[weak]{Lemma~\ref*{weak}}, we get
\begin{equation}\label{weakclip}
    \begin{split}
        \beta_{N}+\min\bigg\{\beta_{N},\frac{R_{*}(N)}{q_{n}}\bigg\}
        &\leqslant\frac{G(q_{n})+\min\{G(q_{n}),R_{*}(q_{n})\}+\log2}{q_{n}}\\
        &\leqslant\log|\lambda|+o(1).
    \end{split}
\end{equation}
By \hyperref[betadelta]{Proposition~\ref*{betadelta}}, $\beta(\alpha)\leqslant\log|\lambda|<\infty$. By \hyperref[longsum]{Lemma~\ref*{longsum}} and \hyperref[longsum2]{Lemma~\ref*{longsum2}},
\begin{equation}\label{SNsum}
    \frac{S(N)}{N}=\beta_{N}+\min\bigg\{\beta_{N},\frac{R_{*}(N)}{q_{n}}\bigg\}+\frac{R_{*}(N)}{N}+o(1).
\end{equation}
Together with \eqref{excess} and \eqref{weakclip}, this gives that for sufficiently large $N$,
\begin{equation}\label{3e}
    \frac{R(\ell)}{N}=\frac{R_{*}(N)}{N}\geqslant4\epsilon+o(1)\geqslant3\epsilon.
\end{equation}
Since $\min\{\beta_{N},R_{*}(N)/q_{n}\}\leqslant \beta_{N}$, \eqref{SNsum} gives
\begin{equation}\label{Slarge}
    \frac{S(N)}{N}\leqslant2\beta_{N}+\frac{R(\ell)}{N}+o(1).
\end{equation}
By \hyperref[betadelta]{Proposition~\ref*{betadelta}}, $\delta(\alpha,\theta)\leqslant\log|\lambda|$. For every $\varepsilon>0$ there exists $C_{\varepsilon}>0$ such that
\begin{equation}\label{Rlinear}
    R(j)\leqslant(\log|\lambda|+\varepsilon)|j|+C_{\varepsilon},\qquad j\in\mathbb{Z}.
\end{equation}
Using \eqref{3e} and applying \eqref{Rlinear} with $\varepsilon=\epsilon$ at $\ell$, we obtain
\begin{equation}\label{lN}
    3\epsilon\leqslant\frac{R(\ell)}{N}\leqslant(\log|\lambda|+\epsilon)\frac{\ell}{N}+\frac{C_{\epsilon}}{N}\leqslant\log|\lambda|+\epsilon+\frac{C_{\epsilon}}{N}.
\end{equation}
Combining \eqref{lN} with \eqref{excess} and \eqref{Slarge} yields
\begin{equation}\label{2KN}
    2\beta_{N}\geqslant\frac{S(N)}{N}-\frac{R(\ell)}{N}+o(1)\geqslant3\epsilon+o(1).
\end{equation}

Let
\begin{equation*}
    \sigma\coloneqq G(q_{n})-\log(m+2).
\end{equation*}
Since $m\leqslant N/q_{n}$ and $N/q_{n}\geqslant1$, we have $m+2\leqslant3N/q_{n}$. Therefore, by \eqref{2KN},
\begin{equation}\label{sigK}
    \frac{\sigma}{q_{n}}=\beta_{N}+\frac{1}{q_{n}}\log\frac{N/q_{n}}{m+2}\geqslant \beta_{N}-\frac{\log3}{q_{n}}\geqslant\frac{3\epsilon}{2}+o(1).
\end{equation}
Thus $\sigma\geqslant\epsilon q_{n}$ for sufficiently large $N$.

By \eqref{3e} and $N/q_{n}\to\infty$,
\begin{equation*}
    \frac{R(\ell)}{q_{n}}=\frac{R_{*}(N)}{N}\frac{N}{q_{n}}\geqslant3\epsilon\frac{N}{q_{n}}\to\infty.
\end{equation*}
Since $\beta(\alpha)<\infty$, we have $G(q_{n})/q_{n}=O(1)$. Consequently, for sufficiently large $N$,
\begin{equation}\label{extract}
    R(\ell)>G(q_{n})+\log2.
\end{equation}

We first exclude $k=q_{n}$. In that case $\ell=(m+1)q_{n}$, and
\begin{equation*}
    \|2\theta\|_{\mathbb{R}/\mathbb{Z}}\leqslant e^{-R(\ell)}+(m+1)e^{-G(q_{n})}\leqslant(m+2)e^{-G(q_{n})}=e^{-\sigma}\to0.
\end{equation*}
This contradicts $2\theta\notin\alpha\mathbb{Z}+\mathbb{Z}$. Thus $1\leqslant k<q_{n}$ for sufficiently large $N$.

By \eqref{lN}, for sufficiently large $N$ with $C_{\epsilon}/N\leqslant\epsilon$,
\begin{equation*}
    \frac{\ell}{N}\geqslant\frac{2\epsilon}{\log|\lambda|+\epsilon}>0.
\end{equation*}
Since $N/q_{n}\to\infty$, we have $\ell/q_{n}\to\infty$, and hence $m\geqslant\ell/q_{n}-1\geqslant1$ for sufficiently large $N$.

We now verify the two conditions of \hyperref[chain]{Proposition~\ref*{chain}}.

Let
\begin{equation*}
    t_{2j-1}\coloneqq k+(j-1)q_{n},\qquad t_{2j}\coloneqq jq_{n},\qquad 1\leqslant j\leqslant m.
\end{equation*}
Since $1\leqslant k<q_{n}$,
\begin{equation*}
    0<t_{1}<\cdots<t_{2m}<\ell.
\end{equation*}

\medskip

\textbf{Verification of resonance strength.}

By \eqref{extract}, $e^{-R(\ell)}<e^{-G(q_{n})}/2$. Thus, for $0\leqslant j\leqslant m-1$,
\begin{equation}\label{Rtj}
    \begin{split}
        \|2\theta+(k+jq_{n})\alpha\|_{\mathbb{R}/\mathbb{Z}}
        &\leqslant e^{-R(\ell)}+(m-j)e^{-G(q_{n})}\\
        &\leqslant\bigg(m-j+\frac{1}{2}\bigg)e^{-G(q_{n})}\\
        &\leqslant(m+2)e^{-G(q_{n})}=e^{-\sigma},
    \end{split}
\end{equation}
which implies that $R(t_{2j-1})\geqslant\sigma$ for $1\leqslant j\leqslant m$. Also, for $1\leqslant j\leqslant m$,
\begin{equation*}
    \|jq_{n}\alpha\|_{\mathbb{R}/\mathbb{Z}}\leqslant j\|q_{n}\alpha\|_{\mathbb{R}/\mathbb{Z}}\leqslant me^{-G(q_{n})}\leqslant e^{-\sigma},
\end{equation*}
which implies that $G(t_{2j})\geqslant\sigma$ for $1\leqslant j\leqslant m$. Combining these estimates with \eqref{sigK}, we obtain
\begin{equation*}
    \max\{G(t_{j}),R(t_{j})\}\geqslant\sigma\geqslant0,\qquad 1\leqslant j\leqslant2m.
\end{equation*}
This verifies the resonance strength condition.

\medskip

\textbf{Verification of resonance spacing.}

With $t_{0}=-1$ and $t_{2m+1}=\ell+1$, we have $t_{1}-t_{0}=t_{2m+1}-t_{2m}=k+1$ and $t_{j}-t_{j-1}\in\{k,q_{n}-k\}$ for $2\leqslant j\leqslant2m$. Consequently, for $1\leqslant j\leqslant2m+1$,
\begin{equation*}
    (\log|\lambda|+\epsilon)(t_{j}-t_{j-1})\geqslant(\log|\lambda|+\epsilon)\min\{k,q_{n}-k\}.
\end{equation*}
By \eqref{Rtj}, $R(k)=R(t_{1})\geqslant\sigma$. Moreover, as in \eqref{Rtj},
\begin{equation*}
    \begin{split}
        \|2\theta+(k-q_{n})\alpha\|_{\mathbb{R}/\mathbb{Z}}&\leqslant e^{-R(\ell)}+(m+1)e^{-G(q_{n})}\\
        &\leqslant(m+2)e^{-G(q_{n})}=e^{-\sigma},
    \end{split}
\end{equation*}
so $R(k-q_{n})\geqslant\sigma$. Thus, by \eqref{sigK},
\begin{equation}\label{lowRkq}
    \min\{R(k),R(k-q_{n})\}\geqslant\sigma\geqslant\epsilon q_{n}.
\end{equation}
Applying \eqref{Rlinear} with $\varepsilon=\epsilon/2$, we obtain
\begin{equation}\label{uppRkq}
    \min\{R(k),R(k-q_{n})\}\leqslant\bigg(\log|\lambda|+\frac{\epsilon}{2}\bigg)\min\{k,q_{n}-k\}+C_{\epsilon/2}.
\end{equation}
Combining \eqref{lowRkq} with \eqref{uppRkq} gives
\begin{equation*}
    \sigma\leqslant\bigg(\log|\lambda|+\frac{\epsilon}{2}\bigg)\min\{k,q_{n}-k\}+C_{\epsilon/2}.
\end{equation*}
Thus for $1\leqslant j\leqslant2m+1$ we obtain
\begin{equation*}
    \begin{split}
        (\log|\lambda|+\epsilon)(t_{j}-t_{j-1})-\sigma
        &\geqslant(\log|\lambda|+\epsilon)\min\{k,q_{n}-k\}-\sigma\\
        &\geqslant\frac{\epsilon}{2}\min\{k,q_{n}-k\}-C_{\epsilon/2}.
    \end{split}
\end{equation*}
Moreover, it follows from \eqref{lowRkq} and \eqref{uppRkq} that
\begin{equation*}
    \min\{k,q_{n}-k\}\geqslant\frac{\epsilon q_{n}-C_{\epsilon/2}}{\log|\lambda|+\epsilon/2}\to\infty.
\end{equation*}
Thus $(\log|\lambda|+\epsilon)(t_{j}-t_{j-1})-\sigma\geqslant\log2$ for sufficiently large $N$. This verifies the resonance spacing condition \eqref{log2}.

Thus all hypotheses of \hyperref[chain]{Proposition~\ref*{chain}} hold with $N=\ell$, $r=2m$ and $\varepsilon=\epsilon$. Choose $C$ as in \eqref{CC} for this fixed $\epsilon$, and let $D\coloneqq\max_{1\leqslant j\leqslant2m+1}(t_{j}-t_{j-1})\leqslant q_{n}$. Since $m\geqslant1$, we obtain
\begin{equation*}
    \begin{split}
        \Gamma_{\ell}(E)
        &\leqslant(\log|\lambda|+\epsilon)(\ell+2)-2m\big(\sigma-\log(10C^{2}D)\big)+\log(2C)\\
        &\leqslant(\log|\lambda|+\epsilon)\ell-2m\sigma+O(m\log q_{n})\\
        &\leqslant(\log|\lambda|+\epsilon)\ell-2m\sigma+o(\ell),
    \end{split}
\end{equation*}
where the last inequality follows from $\frac{m\log q_{n}}{\ell}\leqslant\frac{\log q_{n}}{q_{n}}\to0$.

By \hyperref[qparlin]{Lemma~\ref*{qparlin}}, we have
\begin{equation*}
    R(\ell)\leqslant\Gamma_{\ell}(E)+o(\ell)\leqslant(\log|\lambda|+\epsilon)\ell-2m\sigma+o(\ell).
\end{equation*}
Since $\ell\leqslant N$, \eqref{Slarge} and \eqref{sigK} give
\begin{equation*}
    \begin{split}
        \frac{S(N)}{N}
        &\leqslant\log|\lambda|+\epsilon+2\beta_{N}-\frac{2m\sigma}{\ell}+o(1)\\
        &\leqslant\log|\lambda|+\epsilon+\frac{2\sigma}{q_{n}}-\frac{2m\sigma}{\ell}+o(1)\\
        &\leqslant \log|\lambda|+\epsilon+\frac{2\sigma}{\ell}+o(1).
    \end{split}
\end{equation*}
By $\ell/q_{n}\to\infty$ and $G(q_{n})=O(q_{n})$,
\begin{equation*}
    \frac{\sigma}{\ell}=\frac{\sigma}{q_{n}} \frac{q_{n}}{\ell} \leqslant \frac{G(q_{n})}{q_{n}}\frac{q_{n}}{\ell} \to 0.
\end{equation*}
Consequently,
\begin{equation*}
    \frac{S(N)}{N}\leqslant \log|\lambda|+\epsilon+o(1),
\end{equation*}
which contradicts to \eqref{excess}. This complete the proof for the case $N/q_{n}\to\infty$.

\medskip

\noindent\textbf{Case 2: Small scale case.} Suppose that $N/q_{n}$ is bounded. Passing to a subsequence, assume that
\begin{equation*}
    \frac{G(q_{n})}{q_{n}}\to\beta\in[0,\log|\lambda|].
\end{equation*}

We claim that $\beta>0$. Otherwise, combining \hyperref[shortsum1]{Lemma~\ref*{shortsum1}} with \hyperref[shortsum2]{Lemma~\ref*{shortsum2}} gives
\begin{equation*}
    \begin{split}
        S(N)&=\sum_{\substack{l\geqslant1\\lq_{n}\leqslant N}}G(lq_{n})+R_{*}(N)+o(q_{n})\\
        &\leqslant\frac{N}{q_{n}}G(q_{n})+R_{*}(N)+o(q_{n})=R_{*}(N)+o(q_{n}).
    \end{split}
\end{equation*}
By \eqref{Rlinear}, we have
\begin{equation*}
    S(N)\leqslant(\log|\lambda|+\epsilon)N+C_{\epsilon}+o(N),
\end{equation*}
which contradicts \eqref{excess}.

Choose $k\in\{1,\ldots,q_{n}\}$ with $R(k)=R_{*}(q_{n})$. By \hyperref[shortsum1]{Lemma~\ref*{shortsum1}} and \hyperref[shortsum2]{Lemma~\ref*{shortsum2}},
\begin{equation}\label{SNb}
    S(N)=\sum_{\substack{l\geqslant1\\lq_{n}\leqslant N}}G(lq_{n})+\sum_{\substack{j\geqslant0\\k+jq_{n}\leqslant N}}R(k+jq_{n})+o(q_{n}).
\end{equation}

Let $s\coloneqq\lfloor N/q_{n}\rfloor$ and write $N=sq_{n}+r$, where $0\leqslant r\leqslant q_{n}-1$. Since $N/q_{n}$ is bounded, we may pass to a further subsequence and assume that $s$ is fixed and either $r<k$ for every $N$ or $r\geqslant k$ for every $N$. By \eqref{Rlinear}, $k/q_{n}$ and $R(k+jq_{n})/q_{n}$ are bounded for $-1\leqslant j\leqslant s$. Passing to a further subsequence, we obtain
\begin{equation}\label{sublimit}
    \frac{k}{q_{n}}\to\eta\in[0,1],\qquad \frac{R(k+jq_{n})}{q_{n}}\to c_{j}\geqslant0,\qquad -1\leqslant j\leqslant s.
\end{equation}
Since $s$ is fixed, $s\|q_{n}\alpha\|_{\mathbb{R}/\mathbb{Z}}<\frac{1}{2}$ for sufficiently large $N$. Hence, for $1\leqslant l\leqslant s$,
\begin{equation*}
    G(lq_{n})=G(q_{n})-\log l=\beta q_{n}+o(q_{n}).
\end{equation*}

\begin{lemma}[Unique strong phase resonance]\label{uniqueres}
There exists a unique integer $m\geqslant1$ with $k+mq_{n}\leqslant N$ such that $c_{m}>\beta$. Moreover, $c_{j}=\beta$ for every $j\in\{-1,\ldots,s\}\setminus\{m\}$.
\end{lemma}

\begin{proof}
We first prove existence. Suppose that $c_{j}\leqslant\beta$ for $1\leqslant j\leqslant s-1$ if $r<k$, and for $1\leqslant j\leqslant s$ if $r\geqslant k$. For every such $j$,
\begin{equation*}
    \|2\theta+k\alpha\|_{\mathbb{R}/\mathbb{Z}}\leqslant\|2\theta+(k+jq_{n})\alpha\|_{\mathbb{R}/\mathbb{Z}}+j\|q_{n}\alpha\|_{\mathbb{R}/\mathbb{Z}},
\end{equation*}
and thus
\begin{equation*}
    e^{-R(k)}\leqslant(j+1)e^{-\min\{R(k+jq_{n}),G(q_{n})\}}.
\end{equation*}
By \eqref{sublimit}, letting $N\to\infty$ gives $c_{0}\geqslant\min\{c_{j},\beta\}=c_{j}$. By \eqref{SNb},
\begin{equation}\label{Sb}
    \frac{S(N)}{q_{n}}\leqslant\begin{cases}
        s(\beta+c_{0})+o(1),&\text{if }r<k,\\
        s(\beta+c_{0})+c_{0}+o(1),&\text{if }r\geqslant k.
    \end{cases}
\end{equation}
We claim that $\beta+c_{0}\leqslant\log|\lambda|$. In fact, if $c_{0}\leqslant\beta$, combining \hyperref[weak]{Lemma~\ref*{weak}} with $R(k)=R_{*}(q_{n})$ gives $\beta+c_{0}\leqslant\log|\lambda|$. If $c_{0}>\beta$, then
\begin{equation*}
    e^{-R(k-q_{n})}\leqslant e^{-R(k)}+e^{-G(q_{n})}\leqslant2e^{-\min\{R(k),G(q_{n})\}},
\end{equation*}
so $c_{-1}\geqslant\beta$ by \eqref{sublimit}. For every $\varepsilon>0$, \eqref{Rlinear} gives
\begin{equation*}
    \begin{split}
        R(k)+R(k-q_{n})&\leqslant(\log|\lambda|+\varepsilon)k+C_{\varepsilon}+(\log|\lambda|+\varepsilon)(q_{n}-k)+C_{\varepsilon}\\
        &=(\log|\lambda|+\varepsilon)q_{n}+2C_{\varepsilon}.
    \end{split}
\end{equation*}
Dividing by $q_{n}$ and letting $N\to\infty$, then $\varepsilon\to0$, also gives
\begin{equation*}
    \beta+c_{0}\leqslant c_{-1}+c_{0}\leqslant\log|\lambda|.
\end{equation*}
This proves $\beta+c_{0}\leqslant\log|\lambda|$.

If $r<k$, by \eqref{excess}, \eqref{Sb} and $N\geqslant sq_{n}$, one has
\begin{equation*}
    \frac{S(N)}{N}\leqslant\frac{S(N)}{sq_{n}}\leqslant\beta+c_{0}+o(1)\leqslant\log|\lambda|+o(1),
\end{equation*}
which contradicts \eqref{excess}.

If $r\geqslant k$, \eqref{Rlinear} gives, for every $\varepsilon>0$,
\begin{equation*}
    \frac{R(k)}{q_{n}}\leqslant(\log|\lambda|+\varepsilon)\frac{k}{q_{n}}+\frac{C_{\varepsilon}}{q_{n}}.
\end{equation*}
By \eqref{sublimit}, letting $N\to\infty$ and then $\varepsilon\to0$ gives $c_{0}\leqslant\eta\log|\lambda|$. By \eqref{Sb} and $N\geqslant sq_{n}+k$, we have
\begin{equation*}
    \frac{S(N)}{N}\leqslant\frac{s(\beta+c_{0})+c_{0}}{s+\eta}+o(1)\leqslant\log|\lambda|+o(1),
\end{equation*}
which also contradicts \eqref{excess}. Therefore, there exists $m\geqslant1$ with $k+mq_{n}\leqslant N$ such that $c_{m}>\beta$.

We prove uniqueness. For $j\in\{-1,\ldots,s\}\setminus\{m\}$, we have $|j-m|\|q_{n}\alpha\|_{\mathbb{R}/\mathbb{Z}}<\frac{1}{2}$ for sufficiently large $N$. Thus
\begin{equation}\label{jm}
    \|(j-m)q_{n}\alpha\|_{\mathbb{R}/\mathbb{Z}}=|j-m|\|q_{n}\alpha\|_{\mathbb{R}/\mathbb{Z}}=|j-m|e^{-G(q_{n})}.
\end{equation}
If $c_{j}>\beta$, for sufficiently large $N$,
\begin{equation*}
    \begin{split}
        |j-m|&=e^{G(q_{n})}\|(j-m)q_{n}\alpha\|_{\mathbb{R}/\mathbb{Z}}\\
        &\leqslant e^{G(q_{n})-R(k+jq_{n})}+e^{G(q_{n})-R(k+mq_{n})}\to0,
    \end{split}
\end{equation*}
which contradicts $|j-m|\geqslant1$.

Finally, for $j\in\{-1,\ldots,s\}\setminus\{m\}$, we have
\begin{equation*}
    \big|\|2\theta+(k+jq_{n})\alpha\|_{\mathbb{R}/\mathbb{Z}}-\|(j-m)q_{n}\alpha\|_{\mathbb{R}/\mathbb{Z}}\big|\leqslant\|2\theta+(k+mq_{n})\alpha\|_{\mathbb{R}/\mathbb{Z}}.
\end{equation*}
By \eqref{jm}, we have
\begin{equation*}
    |e^{-R(k+jq_{n})}-|j-m|e^{-G(q_{n})}|\leqslant e^{-R(k+mq_{n})}.
\end{equation*}
Since $c_{m}>\beta$, multiplying by $e^{G(q_{n})}$ and then letting $N\to\infty$ gives
\begin{equation*}
    \big|e^{G(q_{n})-R(k+jq_{n})}-|j-m|\big|\leqslant e^{G(q_{n})-R(k+mq_{n})}\to0.
\end{equation*}
Since $|j-m|>0$, taking logarithms gives
\begin{equation*}
    R(k+jq_{n})=G(q_{n})-\log|j-m|+o(1)=\beta q_{n}+o(q_{n}).
\end{equation*}
By \eqref{sublimit}, we have $c_{j}=\beta$ for every $j\in\{-1,\ldots,s\}\setminus\{m\}$.
\end{proof}

Let $m$ be given by \hyperref[uniqueres]{Lemma~\ref*{uniqueres}}. For every $\varepsilon>0$, \eqref{Rlinear} gives
\begin{equation*}
    \frac{\min\{R(k),R(k-q_{n})\}}{q_{n}}\leqslant(\log|\lambda|+\varepsilon)\min\bigg\{\frac{k}{q_{n}},1-\frac{k}{q_{n}}\bigg\}+\frac{C_{\varepsilon}}{q_{n}}.
\end{equation*}
Since $c_{0}=c_{-1}=\beta$ by \hyperref[uniqueres]{Lemma~\ref*{uniqueres}}, using \eqref{sublimit} and letting $N\to\infty$, then $\varepsilon\to0$, gives
\begin{equation}\label{abounds}
    0<\beta\leqslant\min\{\eta,1-\eta\}\log|\lambda|.
\end{equation}
Thus we must have $0<\eta<1$.

Let $\ell\coloneqq k+mq_{n}\leqslant N$ and
\begin{equation*}
    t_{2j-1}\coloneqq k+(j-1)q_{n},\qquad t_{2j}\coloneqq jq_{n},\qquad 1\leqslant j\leqslant m.
\end{equation*}
Since $k/q_{n}\to\eta\in(0,1)$, we have $1\leqslant k<q_{n}$ for sufficiently large $N$. Therefore,
\begin{equation*}
    0<t_{1}<\cdots<t_{2m}<\ell.
\end{equation*}
We now verify the two conditions of \hyperref[chain]{Proposition~\ref*{chain}}.

\medskip

\textbf{Verification of resonance strength.}

Let
\begin{equation*}
    \sigma\coloneqq G(q_{n})-\log(m+2).
\end{equation*}
Since $m$ is fixed, $\sigma/q_{n}\to\beta>0$, so $\sigma>0$ for sufficiently large $N$. Moreover, $(R(\ell)-G(q_{n}))/q_{n}\to c_{m}-\beta>0$, and hence $e^{-R(\ell)}<e^{-G(q_{n})}/2$ for sufficiently large $N$. Thus, for $0\leqslant j\leqslant m-1$,
\begin{equation*}
    \begin{split}
        \|2\theta+(k+jq_{n})\alpha\|_{\mathbb{R}/\mathbb{Z}}&\leqslant e^{-R(\ell)}+(m-j)e^{-G(q_{n})}\\
        &\leqslant\bigg(m-j+\frac{1}{2}\bigg)e^{-G(q_{n})}\\
        &\leqslant(m+2)e^{-G(q_{n})}=e^{-\sigma},
    \end{split}
\end{equation*}
which implies that $R(t_{2j+1})\geqslant\sigma$ for $0\leqslant j\leqslant m-1$. Also, for $1\leqslant j\leqslant m$,
\begin{equation*}
    \|jq_{n}\alpha\|_{\mathbb{R}/\mathbb{Z}}\leqslant j\|q_{n}\alpha\|_{\mathbb{R}/\mathbb{Z}}\leqslant me^{-G(q_{n})}\leqslant e^{-\sigma},
\end{equation*}
which implies that $G(t_{2j})\geqslant\sigma$ for $1\leqslant j\leqslant m$. Therefore,
\begin{equation*}
    \max\{G(t_{j}),R(t_{j})\}\geqslant\sigma\geqslant0,\qquad 1\leqslant j\leqslant2m.
\end{equation*}
This verifies the resonance strength condition.

\medskip

\textbf{Verification of resonance spacing.}

With $t_{0}=-1$ and $t_{2m+1}=\ell+1$, we have $t_{1}-t_{0}=t_{2m+1}-t_{2m}=k+1$ and $t_{j}-t_{j-1}\in\{k,q_{n}-k\}$ for $2\leqslant j\leqslant2m$. Since $k/q_{n}\to\eta$ and $\sigma/q_{n}\to\beta$, \eqref{abounds} gives that, for $1\leqslant j\leqslant2m+1$,
\begin{equation*}
    \begin{split}
        (\log|\lambda|+\epsilon)(t_{j}-t_{j-1})-\sigma
        &\geqslant(\log|\lambda|+\epsilon)\min\{k,q_{n}-k\}-\sigma\\
        &=\big((\log|\lambda|+\epsilon)\min\{\eta,1-\eta\}-\beta+o(1)\big)q_{n}\\
        &\geqslant\big(\epsilon\min\{\eta,1-\eta\}+o(1)\big)q_{n}\to\infty.
    \end{split}
\end{equation*}
Thus $(\log|\lambda|+\epsilon)(t_{j}-t_{j-1})-\sigma\geqslant\log2$ for sufficiently large $N$. This verifies the resonance spacing condition \eqref{log2}.

Thus all hypotheses of \hyperref[chain]{Proposition~\ref*{chain}} hold with $N=\ell$, $r=2m$ and $\varepsilon=\epsilon$. Let $C$ be the constant in \hyperref[chain]{Proposition~\ref*{chain}} for this fixed $\epsilon$, and set $D\coloneqq\max_{1\leqslant j\leqslant2m+1}(t_{j}-t_{j-1})\leqslant q_{n}$. Since $m\geqslant1$, we obtain
\begin{equation*}
    \begin{split}
        \Gamma_{\ell}(E)&\leqslant(\log|\lambda|+\epsilon)(\ell+2)-2m\big(\sigma-\log(10C^{2}D)\big)+\log(2C)\\
        &\leqslant(\log|\lambda|+\epsilon)\ell-2m\sigma+O(m\log q_{n})\\
        &\leqslant(\log|\lambda|+\epsilon)\ell-2m\sigma+o(\ell),
    \end{split}
\end{equation*}
where the last inequality follows from $\frac{m\log q_{n}}{\ell}\leqslant\frac{\log q_{n}}{q_{n}}\to0$.

By \hyperref[betadelta]{Proposition~\ref*{betadelta}}, we have
\begin{equation*}
    R(\ell)\leqslant\Gamma_{\ell}(E)+o(\ell)\leqslant(\log|\lambda|+\epsilon)\ell-2m\sigma+o(\ell).
\end{equation*}
Since $\sigma/q_{n}\to\beta$, $R(\ell)/q_{n}\to c_{m}$, and $\ell/q_{n}\to m+\eta$, we have
\begin{equation}\label{Bm}
    2m\beta+c_{m}\leqslant(\log|\lambda|+\epsilon)(m+\eta).
\end{equation}

By \eqref{abounds}, $2\beta\leqslant\log|\lambda|$ and $\beta\leqslant(1-\eta)\log|\lambda|$. If $r<k$, then $m\leqslant s-1$ and $N\geqslant sq_{n}$. By \eqref{SNb}, \eqref{Bm} and \hyperref[uniqueres]{Lemma~\ref*{uniqueres}},
\begin{equation*}
    \begin{split}
        \frac{S(N)}{N}
        &\leqslant\frac{(2s-1)\beta+c_{m}}{s}+o(1)\\
        &=\frac{2m\beta+c_{m}+2(s-m-1)\beta+\beta}{s}+o(1)\\
        &\leqslant\frac{(m+\eta)(\log|\lambda|+\epsilon)+(s-m-\eta)\log|\lambda|}{s}+o(1)\\
        &\leqslant\log|\lambda|+\epsilon+o(1).
    \end{split}
\end{equation*}
If $r\geqslant k$, then $m\leqslant s$ and $N\geqslant sq_{n}+k$. By \eqref{SNb} and \eqref{Bm},
\begin{equation*}
    \begin{split}
        \frac{S(N)}{N}
        &\leqslant\frac{2s\beta+c_{m}}{s+\eta}+o(1)\\
        &=\frac{2m\beta+c_{m}+2(s-m)\beta}{s+\eta}+o(1)\\
        &\leqslant\frac{(m+\eta)(\log|\lambda|+\epsilon)+(s-m)\log|\lambda|}{s+\eta}+o(1)\\
        &\leqslant\log|\lambda|+\epsilon+o(1).
    \end{split}
\end{equation*}
Both cases contradict \eqref{excess}. 
\end{proof}

Now we prove \hyperref[thmsc]{Theorem~\ref*{thmsc}}.

\begin{proof}[Proof of {\hyperref[thmsc]{Theorem~\ref*{thmsc}}}]
Since $H_{\lambda,\alpha,\theta}$ has no absolutely continuous spectrum for $|\lambda|>1$, it suffices to rule out eigenvalues.

We first suppose that $2\theta\notin\alpha\mathbb{Z}+\mathbb{Z}$. Suppose that $H_{\lambda,\alpha,\theta}$ has an eigenfunction $\phi\in\ell^{2}(\mathbb{Z})$. Since $\zeta(\alpha,\theta+\alpha)=\zeta(\alpha,\theta)$, without loss of generality, we assume that $\phi(0)=1$. By \hyperref[sumupper]{Proposition~\ref*{sumupper}}, we have
\begin{equation*}
    \limsup_{N\to\infty}\frac{-1}{N}\sum_{j=1}^{N}\Big(\log|2\sin\pi j\alpha|+\log|2\sin\pi(2\theta\pm j\alpha)|\Big)\leqslant\log|\lambda|.
\end{equation*}
Thus by the definition of $\zeta(\alpha,\theta)$, we obtain $\zeta(\alpha,\theta)\leqslant\log|\lambda|$, which contradicts the hypothesis.

Finally, suppose that $2\theta\in\alpha\mathbb{Z}+\mathbb{Z}$. By \hyperref[doubleres]{Proposition~\ref*{doubleres}}, we have
\begin{equation*}
    0<\log|\lambda|<\zeta(\alpha,\theta)=2\beta(\alpha).
\end{equation*}
By \cite{liu2026doubled}, $H_{\lambda,\alpha,\theta}$ has no eigenvalues under this condition. This completes the proof.
\end{proof}

\section{Recurrence estimates for  eigenfunctions}

In the following, we first assume $2\theta\notin\alpha\mathbb{Z}+\mathbb{Z}$. Let $L\coloneqq\log|\lambda|>0$ and $E\in\sigma(H_{\lambda,\alpha,\theta})$. Consider a generalized eigenfunction of $H_{\lambda,\alpha,\theta}\phi=E\phi$ satisfying $\phi(0)=1$ and
\begin{equation}\label{alphi}
    |\phi(n)|\leqslant C_{\phi}(1+|n|),\qquad n\in\mathbb{Z}.
\end{equation}

\subsection{Lagrange estimates}

For a finite set $J\subseteq\mathbb{Z}$, let $\theta_{j}\coloneqq\theta+j\alpha$ for $j\in J$. Define
\begin{equation*}
    \operatorname{Lag}_{i}\coloneqq\log\max_{x\in[-1,1]}\prod_{j\in J\setminus\{i\}}\frac{|x-\cos2\pi\theta_{j}|}{|\cos2\pi\theta_{i}-\cos2\pi\theta_{j}|},\quad i\in J.
\end{equation*}
We have the following estimate for the determinant.
\begin{lemma}[\cite{MR4108908}]\label{lowlag}
Let $J\subseteq\mathbb{Z}$ with $\#J=n+1$. There exists $m\in J$ such that
\begin{equation*}
    \bigg|P_{n}\bigg(\theta_{m}-\frac{n-1}{2}\alpha\bigg)\bigg|\geqslant\frac{e^{nL-\operatorname{Lag}_{m}}}{n+1}.
\end{equation*}
\end{lemma}

We define the resonant sets as follows:
\begin{equation*}
    \begin{split}
        \Lambda_{1}(i)&\coloneqq\{j\in\mathbb{Z}\setminus\{i\}:\|(i-j)\alpha\|_{\mathbb{R}/\mathbb{Z}}<1/(100q_{n})\},\\
        \Lambda_{2}(i)&\coloneqq\{j\in\mathbb{Z}\setminus\{i\}:\|2\theta+(i+j)\alpha\|_{\mathbb{R}/\mathbb{Z}}<1/(100q_{n})\}.
    \end{split}
\end{equation*}

\begin{lemma}\label{allag}
Let $\alpha\in\mathbb{R}\setminus\mathbb{Q}$ and assume that $2\theta\notin\alpha\mathbb{Z}+\mathbb{Z}$. Let $J=\bigcup_{\nu=1}^{s}I_{\nu}$ where $I_{\nu}$ are disjoint integer intervals with $\# I_{\nu}\leqslant q_{n}$. For $i\in J$,
\begin{equation*}
    \operatorname{Lag}_{i}\leqslant\sum_{j\in J\cap\Lambda_{1}(i)}G(i-j)+\sum_{j\in J\cap\Lambda_{2}(i)}R(i+j)+o(sq_{n}).
\end{equation*}
\end{lemma}

\begin{proof}
Fix $i\in J$. For $x=\cos2\pi a$, we have
\begin{equation}\label{lagratio}
    \begin{split}
        &\log \prod_{j\in J\setminus\{i\}} \frac{|x-\cos2\pi\theta_{j}|}{|\cos2\pi\theta_{i}-\cos2\pi\theta_{j}|}\\
        &=\sum_{j\in J\setminus\{i\}} \log |\cos 2\pi a-\cos 2\pi\theta_{j}|-\sum_{j\in J\setminus\{i\}} \log |\cos 2\pi \theta_{i}-\cos 2\pi\theta_{j}|.
    \end{split}
\end{equation}

For $1\leqslant \nu\leqslant s$, write
\begin{equation*}
    \sum_{j\in I_{\nu}\setminus\{i\}} \log |\cos 2\pi a-\cos 2\pi\theta_{j}|=\Sigma_{1}+\Sigma_{2}-\#(I_{\nu}\setminus\{i\})\log 2,
\end{equation*}
where
\begin{equation*}
    \begin{split}
        \Sigma_{1}&\coloneqq\sum_{j\in I_{\nu}\setminus\{i\}}\log |2\sin \pi (\theta_{j}+a)|,\\
        \Sigma_{2}&\coloneqq\sum_{j\in I_{\nu}\setminus\{i\}}\log |2\sin \pi (\theta_{j}-a)|.
    \end{split}
\end{equation*}
To estimate $\Sigma_{1}$, we choose $j_{\nu}\in I_{\nu}$ such that 
\begin{equation*}
    |\sin\pi(\theta_{j_{\nu}}+a)|=\min_{j\in I_{\nu}}|\sin\pi(\theta_{j}+a)|.
\end{equation*}
Applying \hyperref[short]{Lemma~\ref*{short}} with $I=I_{\nu}$ gives
\begin{equation*}
    \Sigma_{1}\leqslant \log 2+\sum_{j\in I_{\nu}\setminus\{j_{\nu}\}}\log|2\sin\pi(\theta_{j}+a)|=o(q_{n}).
\end{equation*}
To estimate $\Sigma_{2}$, we choose $j_{\nu}\in I_{\nu}$ such that
\begin{equation*}
    |\sin\pi(\theta_{j_{\nu}}-a)|=\min_{j\in I_{\nu}}|\sin\pi(\theta_{j}-a)|.
\end{equation*}
Applying \hyperref[short]{Lemma~\ref*{short}} with $I=I_{\nu}$ gives
\begin{equation*}
    \Sigma_{2}\leqslant\log2+\sum_{j\in I_{\nu}\setminus\{j_{\nu}\}}\log|2\sin\pi(\theta_{j}-a)|=o(q_{n}).
\end{equation*}
Consequently,
\begin{equation*}
    \sum_{j\in I_{\nu}\setminus\{i\}} \log |\cos 2\pi a-\cos 2\pi\theta_{j}|\leqslant-\#(I_{\nu}\setminus\{i\})\log 2+o(q_{n}).
\end{equation*}
Since $J=\bigcup_{\nu=1}^{s}I_{\nu}$, we have
\begin{equation*}
    \sum_{j\in J\setminus\{i\}} \log |\cos 2\pi a-\cos 2\pi\theta_{j}|\leqslant-(\#J-1)\log2+o(sq_{n}).
\end{equation*}

Similarly, for $1\leqslant \nu\leqslant s$, write
\begin{equation*}
    \sum_{j\in I_{\nu}\setminus\{i\}}\log|\cos2\pi\theta_{i}-\cos2\pi\theta_{j}|=\widetilde{\Sigma}_{1}+\widetilde{\Sigma}_{2}-\#(I_{\nu}\setminus\{i\})\log2,
\end{equation*}
where
\begin{equation*}
    \begin{split}
        \widetilde{\Sigma}_{1}&\coloneqq\sum_{j\in I_{\nu}\setminus\{i\}}\log|2\sin\pi(i-j)\alpha|,\\
        \widetilde{\Sigma}_{2}&\coloneqq\sum_{j\in I_{\nu}\setminus\{i\}}\log|2\sin\pi(2\theta+(i+j)\alpha)|.
    \end{split}
\end{equation*}
To estimate $\widetilde{\Sigma}_{1}$, we choose $j_{\nu}\in I_{\nu}$ such that
\begin{equation*}
    |\sin\pi(i-j_{\nu})\alpha|=\min_{j\in I_{\nu}}|\sin\pi(i-j)\alpha|.
\end{equation*}
For $j\in I_{\nu}\setminus\{j_{\nu}\}$, we have
\begin{equation*}
    \begin{split}
        \frac{1}{2q_{n}}\leqslant\|(j-j_{\nu})\alpha\|_{\mathbb{R}/\mathbb{Z}}&\leqslant\|(i-j)\alpha\|_{\mathbb{R}/\mathbb{Z}}+\|(i-j_{\nu})\alpha\|_{\mathbb{R}/\mathbb{Z}}\\
        &\leqslant2\|(i-j)\alpha\|_{\mathbb{R}/\mathbb{Z}}.
    \end{split}
\end{equation*}
Thus $I_{\nu}\cap\Lambda_{1}(i)\subseteq\{j_{\nu}\}$. Applying \hyperref[short]{Lemma~\ref*{short}} with $I=I_{\nu}$ gives
\begin{equation*}
    \sum_{j\in I_{\nu}\setminus\{j_{\nu}\}}\log|2\sin\pi(i-j)\alpha|=o(q_{n}).
\end{equation*}
We consider two sub-cases. If $j_{\nu}\notin \Lambda_{1}(i)$, by the definition of $\Lambda_{1}(i)$, we have either $j_{\nu}=i$ for $i\in I_{\nu}$, or $\|(j_{\nu}-i)\alpha\|_{\mathbb{R}/\mathbb{Z}}\geqslant 1/(100q_{n})$ for $i\notin I_{\nu}$. For both cases,
\begin{equation*}
    \widetilde{\Sigma}_{1}\geqslant -C\log q_{n}+o(q_{n})\geqslant-\sum_{j\in I_{\nu}\cap\Lambda_{1}(i)}G(i-j)-o(q_{n}).
\end{equation*}
If $j_{\nu}\in \Lambda_{1}(i)$, then $j_{\nu}\neq i$ and hence $i\notin I_{\nu}$. Consequently, we also have
\begin{equation*}
    \widetilde{\Sigma}_{1}\geqslant-G(i-j_{\nu})-o(q_{n})=-\sum_{j\in I_{\nu}\cap\Lambda_{1}(i)}G(i-j)-o(q_{n}).
\end{equation*}

To estimate $\widetilde{\Sigma}_{2}$, we choose $j_{\nu}\in I_{\nu}$ such that
\begin{equation*}
    |\sin\pi(2\theta+(i+j_{\nu})\alpha)|=\min_{j\in I_{\nu}}|\sin\pi(2\theta+(i+j)\alpha)|.
\end{equation*}
For $j\in I_{\nu}\setminus\{j_{\nu}\}$, we have
\begin{equation*}
    \begin{split}
        \frac{1}{2q_{n}}\leqslant\|(j-j_{\nu})\alpha\|_{\mathbb{R}/\mathbb{Z}}&\leqslant\|2\theta+(i+j)\alpha\|_{\mathbb{R}/\mathbb{Z}}+\|2\theta+(i+j_{\nu})\alpha\|_{\mathbb{R}/\mathbb{Z}}\\
        &\leqslant2\|2\theta+(i+j)\alpha\|_{\mathbb{R}/\mathbb{Z}}.
    \end{split}
\end{equation*}
Thus $I_{\nu}\cap\Lambda_{2}(i)\subseteq\{j_{\nu}\}$. Applying \hyperref[short]{Lemma~\ref*{short}} with $I=I_{\nu}$ gives
\begin{equation*}
    \sum_{j\in I_{\nu}\setminus\{j_{\nu}\}}\log|2\sin\pi(2\theta+(i+j)\alpha)|=o(q_{n}).
\end{equation*}
We consider two sub-cases. If $j_{\nu}\notin \Lambda_{2}(i)$, by the definition of $\Lambda_{2}(i)$, we have either $j_{\nu}=i$, or $\|2\theta+(i+j_{\nu})\alpha\|_{\mathbb{R}/\mathbb{Z}}\geqslant 1/(100q_{n})$. For both cases,
\begin{equation*}
    \widetilde{\Sigma}_{2}\geqslant -C\log q_{n}+o(q_{n})\geqslant-\sum_{j\in I_{\nu}\cap\Lambda_{2}(i)}R(i+j)-o(q_{n}).
\end{equation*}
If $j_{\nu}\in \Lambda_{2}(i)$, then $j_{\nu}\neq i$. Consequently, we also have
\begin{equation*}
    \begin{split}
        \widetilde{\Sigma}_{2}&\geqslant\sum_{j\in I_{\nu}}\log|2\sin\pi(2\theta+(i+j)\alpha)|-\log2\\
        &\geqslant-R(i+j_{\nu})-o(q_{n})=-\sum_{j\in I_{\nu}\cap\Lambda_{2}(i)}R(i+j)-o(q_{n}).
    \end{split}
\end{equation*}

Substituting $\widetilde{\Sigma}_{1}$ and $\widetilde{\Sigma}_{2}$ gives
\begin{equation*}
    \begin{split}
        \sum_{j\in I_{\nu}\setminus\{i\}}\log|\cos2\pi\theta_{i}-\cos2\pi\theta_{j}|&\geqslant-\sum_{j\in I_{\nu}\cap\Lambda_{1}(i)}G(i-j)-\sum_{j\in I_{\nu}\cap\Lambda_{2}(i)}R(i+j)\\
        &\qquad-\#(I_{\nu}\setminus\{i\})\log2-o(q_{n}).
    \end{split}
\end{equation*}
Since $J=\bigcup_{\nu=1}^{s}I_{\nu}$, we have
\begin{equation*}
    \begin{split}
        \sum_{j\in J\setminus\{i\}}\log|\cos2\pi\theta_{i}-\cos2\pi\theta_{j}|&\geqslant-\sum_{j\in J\cap\Lambda_{1}(i)}G(i-j)-\sum_{j\in J\cap\Lambda_{2}(i)}R(i+j)\\
        &\qquad-(\#J-1)\log2-o(sq_{n}).
    \end{split}
\end{equation*}
Substituting the numerator and denominator estimates into \eqref{lagratio}, we obtain
\begin{equation*}
    \operatorname{Lag}_{i}\leqslant\sum_{j\in J\cap\Lambda_{1}(i)}G(i-j)+\sum_{j\in J\cap\Lambda_{2}(i)}R(i+j)+o(sq_{n}).
\end{equation*}
\end{proof}

\begin{lemma}\label{alclasses}
Let $\alpha\in\mathbb{R}\setminus\mathbb{Q}$ and assume $2\theta\notin\alpha\mathbb{Z}+\mathbb{Z}$. Let $k\in\{1,\ldots,q_{n}\}$ with $R(k)=R_{*}(q_{n})$. Suppose that 
\begin{equation}\label{limitQ}
    \bigg(\frac{Q}{q_{n}}+1\bigg)\leqslant 10^{-1}\frac{q_{n+1}}{q_{n}}.
\end{equation}
For any $j\in\mathbb{Z}$ with $|j|\leqslant Q$, we have
\begin{equation*}
    \begin{split}
        &\|j\alpha\|_{\mathbb{R}/\mathbb{Z}}\geqslant\frac{1}{100q_{n}}\quad\text{if }j\notin q_{n}\mathbb{Z},\\
        &\|2\theta+j\alpha\|_{\mathbb{R}/\mathbb{Z}}\geqslant\frac{1}{100q_{n}}\quad\text{if }j\notin k+q_{n}\mathbb{Z}.
    \end{split}
\end{equation*}
Consequently, if $J$ is a union of a fixed number of integer intervals with $\#J=O(q_{n})$ and $|i-j|,|i+j|\leqslant Q$ for $i,j\in J$, then, for $i\in J$,
\begin{equation}\label{classlag}
    \operatorname{Lag}_{i}\leqslant\sum_{\substack{j\in J\setminus\{i\}\\i-j\in q_{n}\mathbb{Z}}}G(i-j)+\sum_{\substack{j\in J\setminus\{i\}\\i+j\in k+q_{n}\mathbb{Z}}}R(i+j)+o(q_{n}).
\end{equation}
\end{lemma}

\begin{proof}
For any $|j|\leqslant Q$, we write $j=l_{1}+l_{2}q_{n}$, where $1\leqslant l_{1}\leqslant q_{n}$ and $l_{2}\in\mathbb{Z}$. Since $|l_{2}|\leqslant Q/q_{n}+1$, \eqref{limitQ} implies that
\begin{equation}\label{l2Q}
    \|l_{2}q_{n}\alpha\|_{\mathbb{R}/\mathbb{Z}}\leqslant|l_{2}|\|q_{n}\alpha\|_{\mathbb{R}/\mathbb{Z}}\leqslant\bigg(\frac{Q}{q_{n}}+1\bigg) \frac{1}{q_{n+1}}\leqslant\frac{1}{10q_{n}}.
\end{equation}

If $j\notin q_{n}\mathbb{Z}$, then $1\leqslant l_{1}<q_{n}$. By \eqref{l2Q}, one has
\begin{equation*}
    \begin{split}
        \|j\alpha\|_{\mathbb{R}/\mathbb{Z}}
        &\geqslant\|l_{1}\alpha\|_{\mathbb{R}/\mathbb{Z}}-\|l_{2}q_{n}\alpha\|_{\mathbb{R}/\mathbb{Z}}\\
        &\geqslant\frac{1}{2q_{n}}-\frac{1}{10q_{n}}\geqslant\frac{1}{10q_{n}}.
    \end{split}
\end{equation*}

If $j\notin k+q_{n}\mathbb{Z}$, then $0<|l_{1}- k|<q_{n}$. By $R(k)=R_{*}(q_{n})$, we have
\begin{equation*}
    \frac{1}{2q_{n}}\leqslant\|(l_{1}-k)\alpha\|_{\mathbb{R}/\mathbb{Z}}\leqslant\|2\theta+l_{1}\alpha\|_{\mathbb{R}/\mathbb{Z}}+\|2\theta+k\alpha\|_{\mathbb{R}/\mathbb{Z}}\leqslant2\|2\theta+l_{1}\alpha\|_{\mathbb{R}/\mathbb{Z}}.
\end{equation*}
Combine with \eqref{l2Q}, one has
\begin{equation*}
    \begin{split}
        \|2\theta+j\alpha\|_{\mathbb{R}/\mathbb{Z}}
        &\geqslant\|2\theta+l_{1}\alpha\|_{\mathbb{R}/\mathbb{Z}}-\|l_{2}q_{n}\alpha\|_{\mathbb{R}/\mathbb{Z}}\\
        &\geqslant\frac{1}{4q_{n}}-\frac{1}{10q_{n}}\geqslant\frac{1}{10q_{n}}.
    \end{split}
\end{equation*}

Fix $i\in J$. Since $|i-j|,|i+j|\leqslant Q$ for $j\in J$, applying the preceding estimates to $i-j$ and $i+j$ and using the definitions of $\Lambda_{1}(i)$ and $\Lambda_{2}(i)$ gives
\begin{equation*}
    \begin{split}
        J\cap\Lambda_{1}(i)&\subseteq\{j\in J\setminus\{i\}:i-j\in q_{n}\mathbb{Z}\},\\
        J\cap\Lambda_{2}(i)&\subseteq\{j\in J\setminus\{i\}:i+j\in k+q_{n}\mathbb{Z}\}.
    \end{split}
\end{equation*}
The assumptions on $\theta$ and $J$ ensure that all hypotheses of \hyperref[allag]{Lemma~\ref*{allag}} hold. Applying that estimate and using $G(i-j),R(i+j)\geqslant\log2$ for $j\in J\setminus\{i\}$, we obtain
\begin{equation*}
    \begin{split}
        \operatorname{Lag}_{i}
        &\leqslant\sum_{j\in J\cap\Lambda_{1}(i)}G(i-j)+\sum_{j\in J\cap\Lambda_{2}(i)}R(i+j)+o(q_{n})\\
        &\leqslant\sum_{\substack{j\in J\setminus\{i\}\\i-j\in q_{n}\mathbb{Z}}}G(i-j)+\sum_{\substack{j\in J\setminus\{i\}\\i+j\in k+q_{n}\mathbb{Z}}}R(i+j)+o(q_{n}).
    \end{split}
\end{equation*}
This proves \eqref{classlag}.
\end{proof}

\subsection{Green function numerator estimates}
Write $V(n)\coloneqq2\lambda\cos2\pi(\theta+n\alpha)$ and $H_{V}\coloneqq H_{\lambda,\alpha,\theta}$.

Let $W$ be a finite integer interval and the resonant sites $t_{1}<\cdots<t_{r}$ belong to $W$. 
For $a,b\in W$, let
\begin{equation}\label{rab}
    r_{[a,b]}\coloneqq
    \begin{cases}
        \#\{t_{j}\in[a,b]\},&\text{if }a\leqslant b,\\
        \#\{t_{j}\in[b,a]\},&\text{if }a>b.
    \end{cases}
\end{equation}
In particular, $r_{[t_{i},t_{j}]}=|i-j|+1$.

For $\varepsilon>0$ and $\tau\geqslant0$, define
\begin{equation*}
    \mathcal{E}(I)\coloneqq\max_{J\subseteq I}\big((L+\varepsilon)\#J-\tau r_{J}\big),
\end{equation*}
where the maximum is taken over all integer subintervals $J$ of $I$ and the empty interval.
For $I=\emptyset$, we let $P_{\emptyset}(E)=1$, $r_{\emptyset}=0$ and $\mathcal{E}(\emptyset)=0$.

\begin{proposition}\label{numerator}
Let $\alpha\in\mathbb{R}\setminus\mathbb{Q}$, $\theta\in\mathbb{R}/\mathbb{Z}$ and $\lambda\in\mathbb{R}$ with $|\lambda|>1$, and let $E\in\sigma(H_{\lambda,\alpha,\theta})$.
Fix $\varepsilon>0$ and $\tau\geqslant0$. Fix $C_{0},c_{0},c_{1},C_{1}>0$. Suppose that
\begin{enumerate}
    \item For $1\leqslant j<r$,
    \begin{equation*}
    c_{1}q_{n}\leqslant t_{j+1}-t_{j}\leqslant C_{1}q_{n},
\end{equation*}
and $\max\{t_{1}-\min W,\max W-t_{r}\}\leqslant C_{1}q_{n}$.

\item For $1\leqslant j\leqslant r$, there exists $\phi_{j}(\cdot):\mathbb{Z}\to\mathbb{C}$ satisfies $\phi_{j}(t_{j})=1$,
\begin{equation}\label{polytj}
    |\phi_{j}(n)|\leqslant C_{0}(1+|n-t_{j}|),\quad\text{for }n\in W\cup\partial W,
\end{equation}
and
\begin{equation}\label{polytau}
    |((E-H_{V})\phi_{j})(n)|\leqslant C_{0}e^{-\tau}(1+|n-t_{j}|),\quad\text{for }n\in W.
\end{equation}

\item For $1\leqslant j<r$,
\begin{equation}\label{gapt}
    (L+\varepsilon)(t_{j+1}-t_{j})-\tau\geqslant c_{0}q_{n}.
\end{equation}
\end{enumerate}
Then there exist $C_{\varepsilon},C>1$ such that for sufficiently large $q_{n}$ and every interval $I\subseteq W$,
\begin{equation*}
    |P_{I}(E)|\leqslant C_{\varepsilon}[C(1+q_{n})^{2}]^{r_{I}} e^{\mathcal{E}(I)}.
\end{equation*}

\end{proposition}

\begin{proof}
For any $\varepsilon>0$, there exists $C_{\varepsilon}>1$ such that for any interval $I$,
\begin{equation}\label{detP}
    |P_{I}(E)|\leqslant C_{\varepsilon}e^{(L+\varepsilon)\#I}.
\end{equation}
We use induction on $r_{I}$ to prove the  following
\begin{equation}\label{inductionP}
    |P_{I}(E)|\leqslant C_{\varepsilon}[C(1+q_{n})^{2}]^{r_{I}} e^{\mathcal{E}(I)},
\end{equation}
where
\begin{equation*}
    C\coloneqq40C_{\varepsilon}^{2}(1+C_{0})(1+C_{1})^{2}.
\end{equation*}

\medskip

\textbf{Initial step.} If $r_{I}=0$, then $\mathcal{E}(I)=(L+\varepsilon)\#I$. By \eqref{detP}, for sufficiently large $q_{n}$,
\begin{equation*}
    |P_{I}(E)|\leqslant C_{\varepsilon}e^{\mathcal{E}(I)}\leqslant C_{\varepsilon}[C(1+q_{n})^{2}]^{r_{I}}e^{\mathcal{E}(I)}.
\end{equation*}
This proves \eqref{inductionP} when $r_{I}=0$.

\medskip

\textbf{Inductive step.} Suppose that $r_{I}\geqslant1$ and that \eqref{inductionP} holds for every interval $J\subseteq W$ with $r_{J}<r_{I}$. Write $I=[x,y]$ and $\partial I=\{x-1,y+1\}$. Denote $\{t_{j}\in I\}=\{t_{s_{1}},\dots,t_{s_{2}}\}$
with $s_{2}-s_{1}+1=r_{I}$. By the assumption, we have $t_{s_{1}}-x\leqslant C_{1}q_{n}$ and $y-t_{s_{2}}\leqslant C_{1}q_{n}$. Moreover, $y-t_{s_{1}}\leqslant C_{1}r_{I}q_{n}$.

Let $g\coloneqq(E-H_{V})w$, where
\begin{equation*}
    w(n)\coloneqq\begin{cases}
        \phi_{s_{1}}(n),&n\in I\cup\partial I,\\
        0,&n\notin I\cup\partial I.
    \end{cases}
\end{equation*}
Then $w\in\ell^{2}(\mathbb{Z})$. Applying \hyperref[detexp]{Lemma~\ref*{detexp}} after translation gives
\begin{equation*}
    \begin{split}
        P_{I}(E)w(t_{s_{1}})&=P_{[t_{s_{1}}+1,y]}(E)w(x-1)+P_{[x,t_{s_{1}}-1]}(E)w(y+1)\\
        &\qquad+\sum_{n=x}^{y}P_{[x,\min\{t_{s_{1}},n\}-1]}(E)P_{[\max\{t_{s_{1}},n\}+1,y]}(E)g(n).
    \end{split}
\end{equation*}
By $w(t_{s_{1}})=\phi_{s_{1}}(t_{s_{1}})=1$, we obtain
\begin{equation}\label{numexp}
    \begin{split}
        |P_{I}(E)|&\leqslant|w(x-1)|\,|P_{[t_{s_{1}}+1,y]}(E)|+|w(y+1)|\,|P_{[x,t_{s_{1}}-1]}(E)|\\
        &\qquad+\sum_{n=x}^{t_{s_{1}}}|g(n)|\,|P_{[x,n-1]}(E)|\,|P_{[t_{s_{1}}+1,y]}(E)|\\
        &\qquad+\sum_{n=t_{s_{1}}+1}^{y}|g(n)|\,|P_{[x,t_{s_{1}}-1]}(E)|\,|P_{[n+1,y]}(E)|\\
        &\eqqcolon (\mathrm{I})+(\mathrm{II})+(\mathrm{III})+(\mathrm{IV}).
    \end{split}
\end{equation}

We estimate $(\mathrm{I})$. By \eqref{polytj} and $t_{s_{1}}-x\leqslant C_{1}q_{n}$,
\begin{equation*}
    |w(x-1)|=|\phi_{s_{1}}(x-1)|\leqslant C_{0}(1+|x-1-t_{s_{1}}|)\leqslant C_{0}(2+C_{1})(1+q_{n}).
\end{equation*}
Since $r_{[t_{s_{1}}+1,y]}=r_{I}-1$ and $\mathcal{E}([t_{s_{1}}+1,y])\leqslant\mathcal{E}(I)$, by the induction hypothesis, we have
\begin{equation*}
    \begin{split}
        |P_{[t_{s_{1}}+1,y]}(E)|&\leqslant C_{\varepsilon}[C(1+q_{n})^{2}]^{r_{I}-1}e^{\mathcal{E}([t_{s_{1}}+1,y])}\\
        &\leqslant C_{\varepsilon}[C(1+q_{n})^{2}]^{r_{I}-1}e^{\mathcal{E}(I)}.
    \end{split}
\end{equation*}
Thus, for sufficiently large $q_{n}$,
\begin{equation*}
    \begin{split}
        (\mathrm{I})&\leqslant C_{0}(2+C_{1})C_{\varepsilon} (1+q_{n})[C(1+q_{n})^{2}]^{r_{I}-1} e^{\mathcal{E}(I)}\\
        &\leqslant \frac{1}{10}C_{\varepsilon}[C(1+q_{n})^{2}]^{r_{I}}e^{\mathcal{E}(I)}.
    \end{split}
\end{equation*}

We estimate $(\mathrm{II})$. By \eqref{polytj} and $y-t_{s_{1}}\leqslant C_{1}r_{I} q_{n}$
\begin{equation*}
    |w(y+1)|=|\phi_{s_{1}}(y+1)|\leqslant C_{0}(1+|y+1-t_{s_{1}}|)\leqslant C_{0}(2+C_{1})(1+r_{I}q_{n}).
\end{equation*}
By the definition of $\mathcal{E}(I)$ and \eqref{gapt},
\begin{equation*}
    \begin{split}
        \mathcal{E}([x,t_{s_{2}}-1])&\geqslant(L+\varepsilon)(t_{s_{1}}-x)+\sum_{i=s_{1}}^{s_{2}-1}\big((L+\varepsilon)(t_{i+1}-t_{i})-\tau\big)\\
        &\geqslant(L+\varepsilon)(t_{s_{1}}-x)+(r_{I}-1)c_{0}q_{n},
    \end{split}
\end{equation*}
which implies that
\begin{equation}\label{numbdry}
    \begin{split}
        (L+\varepsilon)(t_{s_{1}}-x)&\leqslant \mathcal{E}([x,t_{s_{2}}-1])-(r_{I}-1)c_{0}q_{n}\\
        &\leqslant \mathcal{E}(I)-(r_{I}-1)c_{0}q_{n}.
    \end{split}
\end{equation}
Combining \eqref{numbdry} with \eqref{detP} on $[x,t_{s_{1}}-1]$, we obtain
\begin{equation*}
    |P_{[x,t_{s_{1}}-1]}(E)|\leqslant C_{\varepsilon} e^{(L+\varepsilon) (t_{s_{1}}-x)}\leqslant C_{\varepsilon}e^{-(r_{I}-1)c_{0}q_{n}}e^{\mathcal{E}(I)}.
\end{equation*}
Thus, for sufficiently large $q_{n}$,
\begin{equation*}
    \begin{split}
        (\mathrm{II})&\leqslant C_{\varepsilon}C_{0}(2+C_{1})(1+r_{I}q_{n})e^{-(r_{I}-1)c_{0}q_{n}}e^{\mathcal{E}(I)}\\
        &\leqslant C_{\varepsilon}C_{0}(2+C_{1})(1+q_{n})e^{\mathcal{E}(I)}\\
        &\leqslant \frac{1}{10}C_{\varepsilon}[C(1+q_{n})^{2}]^{r_{I}}e^{\mathcal{E}(I)}.
    \end{split}
\end{equation*}

In the following, we estimate $(\mathrm{III})$ and $(\mathrm{IV})$.  Fix $m\in [t_{s_{1}},y]$, we 
claim that
\begin{equation}\label{numjoin}
    \mathcal{E}(I)\geqslant(L+\varepsilon)(t_{s_{1}}-x)+\mathcal{E}([m+1,y])-\tau+c_{0}q_{n} r_{[t_{s_{1}}+1,m]}.
\end{equation}
If $\mathcal{E}([m+1,y])$ is attained on a nonempty interval $[a_{1},a_{2}]\subseteq [m+1,y]$, i.e.
\begin{equation*}
    \mathcal{E}([m+1,y])=(L+\varepsilon)(a_{2}-a_{1}+1)-\tau r_{[a_{1},a_{2}]}.
\end{equation*}
Hence
\begin{equation*}
    \begin{split}
        \mathcal{E}(I)&\geqslant(L+\varepsilon)(a_{1}-x)-\tau r_{[x,a_{1}-1]}+\mathcal{E}([m+1,y])\\
        &\geqslant(L+\varepsilon)(t_{s_{1}}-x)-\tau+\mathcal{E}([m+1,y])\\
        &\qquad+\sum_{i=s_{1}}^{s_{1}+r_{[t_{s_{1}}+1,a_{1}-1]}-1}\big((L+\varepsilon)(t_{i+1}-t_{i})-\tau\big)\\
        &\geqslant(L+\varepsilon)(t_{s_{1}}-x)+\mathcal{E}([m+1,y])-\tau+c_{0}q_{n} r_{[t_{s_{1}}+1,m]},
    \end{split}
\end{equation*}
which proves \eqref{numjoin}. If the maximum is attained on the empty interval, then $\mathcal{E}([m+1,y])=0$. Since $[x,t_{s_{1}+r_{[t_{s_{1}}+1,m]}}-1]\subseteq I$, we have 
\begin{equation*}
    \begin{split}
        \mathcal{E}(I)&\geqslant (L+\varepsilon)(t_{s_{1}+r_{[t_{s_{1}}+1,m]}}-x)-\tau r_{[t_{s_{1}}+1,m]}\\
        &=(L+\varepsilon)(t_{s_{1}}-x)+\sum_{i=s_{1}}^{s_{1}+r_{[t_{s_{1}}+1,m]}-1}\big((L+\varepsilon)(t_{i+1}-t_{i})-\tau\big)\\
        &\geqslant(L+\varepsilon)(t_{s_{1}}-x)+c_{0}q_{n} r_{[t_{s_{1}}+1,m]},
    \end{split}
\end{equation*}
which also proves \eqref{numjoin}.

Now we estimate $(\mathrm{III})$. By \eqref{polytau} and the definition of $g$, for any $n\in I$, one has 
\begin{equation*}
    |g(n)|=|[(E-H_{V})\phi_{s_{1}}](n)|\leqslant C_{0}e^{-\tau}(1+|n-t_{s_{1}}|).
\end{equation*}
Moreover, by \eqref{detP},
\begin{equation*}
    |P_{[x,n-1]}(E)|\leqslant C_{\varepsilon}e^{(L+\varepsilon)(n-x)}.
\end{equation*}
By the induction hypothesis,
\begin{equation*}
    |P_{[t_{s_{1}}+1,y]}(E)|\leqslant C_{\varepsilon}[C(1+q_{n})^{2}]^{r_{I}-1}e^{\mathcal{E}([t_{s_{1}}+1,y])}.
\end{equation*}
Thus
\begin{equation*}
    \begin{split}
        (\mathrm{III})&\leqslant C_{\varepsilon}^{2}C_{0}[C(1+q_{n})^{2}]^{r_{I}-1} e^{\mathcal{E}([t_{s_{1}}+1,y])}\sum_{n=x}^{t_{s_{1}}}e^{-\tau}(1+|n-t_{s_{1}}|) e^{(L+\varepsilon)(n-x)}\\
        &\leqslant C_{\varepsilon}^{2} C_{0}[C(1+q_{n})^{2}]^{r_{I}-1} e^{(L+\varepsilon)(t_{s_{1}}-x)+\mathcal{E}([t_{s_{1}}+1,y])-\tau}\sum_{n=x}^{t_{s_{1}}} (1+t_{s_{1}}-n).
    \end{split}
\end{equation*}
By $t_{s_{1}}-x\leqslant C_{1}q_{n}$, 
\begin{equation*}
    \sum_{n=x}^{t_{s_{1}}} (1+t_{s_{1}}-n)\leqslant (1+t_{s_{1}}-x)^{2}\leqslant (1+C_{1}q_{n})^{2}\leqslant (1+C_{1})^{2}(1+q_{n})^{2}.
\end{equation*}
We apply \eqref{numjoin} with $m=t_{s_{1}}$, thus
\begin{equation*}
    e^{(L+\varepsilon)(t_{s_{1}}-x)+\mathcal{E}([t_{s_{1}}+1,y])-\tau}\leqslant e^{\mathcal{E}(I)}.
\end{equation*}
Hence
\begin{equation*}
    \begin{split}
        (\mathrm{III})&\leqslant C_{\varepsilon}^{2}C_{0}(1+C_{1})^{2}(1+q_{n})^{2}[C(1+q_{n})^{2}]^{r_{I}-1} e^{\mathcal{E}(I)}\\
        &\leqslant \frac{1}{10}C_{\varepsilon}[C(1+q_{n})^{2}]^{r_{I}}e^{\mathcal{E}(I)}.
    \end{split}
\end{equation*}

Finally, we estimate $(\mathrm{IV})$. By \eqref{polytau} and the definition of $g$, for any $n\in[t_{s_{1}}+1,y]$, one has
\begin{equation*}
    |g(n)|=|[(E-H_{V})\phi_{s_{1}}](n)|\leqslant C_{0}e^{-\tau}(1+n-t_{s_{1}}).
\end{equation*}
Moreover, by \eqref{detP},
\begin{equation*}
    |P_{[x,t_{s_{1}}-1]}(E)|\leqslant C_{\varepsilon}e^{(L+\varepsilon)(t_{s_{1}}-x)}.
\end{equation*}
Since $r_{[n+1,y]}=r_{I}-1-r_{[t_{s_{1}}+1,n]}\leqslant r_{I}-1$, by the induction hypothesis,
\begin{equation*}
    |P_{[n+1,y]}(E)|\leqslant C_{\varepsilon}[C(1+q_{n})^{2}]^{r_{I}-1}e^{\mathcal{E}([n+1,y])}.
\end{equation*}
Thus
\begin{equation*}
    (\mathrm{IV})\leqslant C_{\varepsilon}^{2}C_{0} [C(1+q_{n})^{2}]^{r_{I}-1} \sum_{n=t_{s_{1}}+1}^{y} (1+n-t_{s_{1}}) e^{(L+\varepsilon)(t_{s_{1}}-x)+\mathcal{E}([n+1,y])-\tau}
\end{equation*}
Applying \eqref{numjoin} gives that for any $n\in [t_{s_{1}},y]$,
\begin{equation*}
    e^{(L+\varepsilon)(t_{s_{1}}-x)+\mathcal{E}([n+1,y])-\tau}\leqslant e^{\mathcal{E}(I)}e^{-c_{0}q_{n} r_{[t_{s_{1}}+1,n]}}.
\end{equation*}
Hence
\begin{equation*}
    \begin{split}
        (\mathrm{IV})&\leqslant C_{\varepsilon}^{2}C_{0}[C(1+q_{n})^{2}]^{r_{I}-1}e^{\mathcal{E}(I)}\sum_{n=t_{s_{1}}+1}^{y}(1+n-t_{s_{1}})e^{-c_{0}q_{n}r_{[t_{s_{1}}+1,n]}}.
    \end{split}
\end{equation*}
For $0\leqslant j\leqslant r_{I}-1$ and $n\in[t_{s_{1}}+1,y]$ with $r_{[t_{s_{1}}+1,n]}=j$, by the assumptions, we have $n-t_{s_{1}+j}\leqslant C_{1}q_{n}$ and $t_{s_{1}+j}-t_{s_{1}}\leqslant C_{1}jq_{n}$.
Consequently,
\begin{equation*}
    \begin{split}
        \#\{n\in[t_{s_{1}}+1,y]:r_{[t_{s_{1}}+1,n]}=j\}&\leqslant1+C_{1}q_{n},\\
        1+n-t_{s_{1}}\leqslant1+C_{1}(j+1)q_{n}&\leqslant(j+1)(1+C_{1}q_{n}).
    \end{split}
\end{equation*}
Therefore, for sufficiently large $q_{n}$,
\begin{equation*}
    \begin{split}
        \sum_{n=t_{s_{1}}+1}^{y}(1+n-t_{s_{1}})e^{-c_{0}q_{n}r_{[t_{s_{1}}+1,n]}}
        &\leqslant(1+C_{1}q_{n})^{2}\sum_{j=0}^{\infty}(j+1)e^{-jc_{0}q_{n}}\\
        &\leqslant 4(1+C_{1}q_{n})^{2}\leqslant 4(1+C_{1})^{2}(1+q_{n})^{2}.
    \end{split}
\end{equation*}
Hence
\begin{equation*}
    \begin{split}
        (\mathrm{IV})&\leqslant 4C_{\varepsilon}^{2} C_{0}(1+C_{1})^{2}(1+q_{n})^{2}[C(1+q_{n})^{2}]^{r_{I}-1}e^{\mathcal{E}(I)}\\
        &\leqslant \frac{1}{10}C_{\varepsilon}[C(1+q_{n})^{2}]^{r_{I}}e^{\mathcal{E}(I)}.
    \end{split}
\end{equation*}

Substituting the estimates of $(\mathrm{I})$, $(\mathrm{II})$, $(\mathrm{III})$ and $(\mathrm{IV})$ into \eqref{numexp}, we prove \eqref{inductionP} and thus proves the proposition.
\end{proof}

\begin{corollary}\label{numerator2}
Under the assumptions of \hyperref[numerator]{Proposition~\ref*{numerator}}, if $\{t_{1},\ldots,t_{r}\}=(q_{n}\mathbb{Z}\cup(k+q_{n}\mathbb{Z}))\cap W$ for $1\leqslant k<q_{n}$, then, for sufficiently large $n$ and every interval $I\subseteq W$,
\begin{equation*}
    \log|P_{I}(E)|\leqslant \max\bigg\{L+\varepsilon-\frac{2\tau}{q_{n}},0\bigg\}\#I+(L+\varepsilon)q_{n}+C\bigg(\frac{\#I}{q_{n}}+1\bigg)\log q_{n}.
\end{equation*}
\end{corollary}

\begin{proof}
By \hyperref[numerator]{Proposition~\ref*{numerator}}, we have for any $I\subseteq W$,
\begin{equation}\label{num2p}
    \log|P_{I}(E)|\leqslant\max_{J\subseteq I}\big((L+\varepsilon)\#J-\tau r_{J}\big)+\log C_{\varepsilon}+C r_{I}\log q_{n},
\end{equation}
where the maximum is taken over all integer subintervals $J$ of $I$ and the empty interval. By $\{t_{1},\ldots,t_{r}\}=(q_{n}\mathbb{Z}\cup(k+q_{n}\mathbb{Z}))\cap W$, one has 
\begin{equation}\label{rJ}
    2\#J/q_{n}-2\leqslant r_{J}\leqslant 2\#J/q_{n}+2
\end{equation} 
for every integer interval $J\subseteq I$.

If $2\tau\leqslant(L+\varepsilon)q_{n}$, then by \eqref{rJ},
\begin{equation*}
    \begin{split}
        \max_{J\subseteq I}\big((L+\varepsilon)\#J-\tau r_{J}\big)
        &\leqslant\max_{J\subseteq I}\big((L+\varepsilon-2\tau/q_{n})\#J+2\tau\big)\\
        &\leqslant (L+\varepsilon-2\tau/q_{n} )\#I+2\tau\\
        &\leqslant (L+\varepsilon- 2\tau/q_{n} )\#I+(L+\varepsilon)q_{n}.
    \end{split}
\end{equation*}

If $2\tau>(L+\varepsilon)q_{n}$, then by \eqref{rJ},
\begin{equation*}
    \begin{split}
        (L+\varepsilon)\#J-\tau r_{J}
        &\leqslant(L+\varepsilon)\#J-\frac{(L+\varepsilon)q_{n}}{2}r_{J}\\
        &\leqslant(L+\varepsilon)\#J-\frac{(L+\varepsilon)q_{n}}{2}\bigg(\frac{2\#J}{q_{n}}-2\bigg)\\
        &=(L+\varepsilon)q_{n}.
    \end{split}
\end{equation*}
Thus, for both cases,
\begin{equation}\label{num2m}
    \max_{J\subseteq I}\big((L+\varepsilon)\#J-\tau r_{J}\big)\leqslant\max\bigg\{L+\varepsilon-\frac{2\tau}{q_{n}},0\bigg\}\#I+(L+\varepsilon)q_{n}.
\end{equation}
By substituting \eqref{num2m} into \eqref{num2p} and using \eqref{rJ}, we obtain
\begin{equation*}
    \begin{split}
        \log|P_{I}(E)|&\leqslant\max\bigg\{L+\varepsilon-\frac{2\tau}{q_{n}},0\bigg\}\#I+(L+\varepsilon)q_{n}+\log C_{\varepsilon}+Cr_{I}\log q_{n}\\
        &\leqslant\max\bigg\{L+\varepsilon-\frac{2\tau}{q_{n}},0\bigg\}\#I+(L+\varepsilon)q_{n}+C\bigg(\frac{\#I}{q_{n}}+1\bigg)\log q_{n}.
    \end{split}
\end{equation*}
This proves the corollary.
\end{proof}
Choose $k\in\{1,\ldots,q_{n}\}$ with $R(k)=R_{*}(q_{n})$. Write $\eta\coloneqq k/q_{n}$. Here $\eta$ depends on $n$. In estimates requiring $0<\eta<1$, assume $k<q_{n}$.

Choose $C_{\phi}>0$ such that $|\phi(n)|\leqslant C_{\phi}(1+|n|)$.
\begin{enumerate}
    \item For $t\in q_{n}\mathbb{Z}$, let $w(n)\coloneqq\phi(n-t)$ and $g\coloneqq(E-H_{V})w$. If $t\neq0$, we have
    \begin{equation*}
        \begin{split}
            |g(n)|&=|V(n-t)-V(n)|\,|\phi(n-t)|\\
            &\leqslant4\pi|\lambda|C_{\phi}e^{-G(t)}(1+|n-t|).
        \end{split}
    \end{equation*}
    If $t=0$, then $w=\phi$ and $g=0$.

    \item For $t\in k+q_{n}\mathbb{Z}$, let $w(n)\coloneqq\phi(t-n)$ and $g\coloneqq(E-H_{V})w$. We have
    \begin{equation*}
        \begin{split}
            |g(n)|&=|V(t-n)-V(n)|\,|\phi(t-n)|\\
            &\leqslant4\pi|\lambda|C_{\phi}e^{-R(t)}(1+|n-t|).
        \end{split}
    \end{equation*}
\end{enumerate}
In both cases, we have
\begin{equation*}
    w(t)=\phi(0)=1,\qquad |w(n)|\leqslant C_{\phi}(1+|n-t|).
\end{equation*}
In the following formulas, $x_{+}\coloneqq\max\{x,0\}$.

Let $W$ be an interval. For each $t\in(q_{n}\mathbb{Z}\cup(k+q_{n}\mathbb{Z}))\cap W$, use the functions $w$ and $g=(E-H_{V})w$ defined above. Let $X\in q_{n}\mathbb{Z}\cup(k+q_{n}\mathbb{Z})$ and set
\begin{equation*}
    I\coloneqq [x_{1},x_{2}]=[X+(\mu-1)q_{n}+1,X+(\mu+1)q_{n}-1]\subseteq W,
\end{equation*}
where $|\mu|\leqslant1/2$ and $\mu q_{n}\in\mathbb{Z}$.
For fixed $0<\varepsilon<\frac{1}{40}\min\{\eta,1-\eta\}$, let $X'\in I$ satisfy
\begin{equation*}
    |X'-X|\leqslant10\varepsilon q_{n}.
\end{equation*}

\begin{lemma}\label{alminor}
Denote $L=\log|\lambda|$. Fix $0<b<L\min\{\eta,1-\eta\}$. Suppose that
\begin{equation*}
    |g(z)|\leqslant e^{-bq_{n}+o(q_{n})}(1+|z-t|)
\end{equation*}
uniformly for $t\in(q_{n}\mathbb{Z}\cup(k+q_{n}\mathbb{Z}))\cap W$ and $z\in W$. Then there exists $C=C(\lambda)>0$ such that the following estimates hold for sufficiently large $n$.
\begin{enumerate}
    \item If $X\in q_{n}\mathbb{Z}$,  we have
    \begin{equation*}
        \begin{split}
            \log|P_{[x_{1},X'-1]}(E)|
            &\leqslant L(X-x_{1})-q_{n}\begin{cases}
                b+\min\{-L\mu,b\},&\mu\leqslant0,\\
                \min\{b,L(\eta-\mu)_{+}\},&\mu\geqslant0,
            \end{cases}\\
            &\qquad+C\varepsilon q_{n},
        \end{split}
    \end{equation*}
    and
    \begin{equation*}
        \begin{split}
            \log|P_{[X'+1,x_{2}]}(E)|
            &\leqslant L(x_{2}-X)-q_{n}\begin{cases}
                \min\{b,L(1+\mu-\eta)_{+}\},&\mu\leqslant0,\\
                b+\min\{L\mu,b\},&\mu\geqslant0,
            \end{cases}\\
            &\qquad+C\varepsilon q_{n}.
        \end{split}
    \end{equation*}

    \item If $X\in k+q_{n}\mathbb{Z}$,  we have
    \begin{equation*}
        \begin{split}
            \log|P_{[x_{1},X'-1]}(E)|
            &\leqslant L(X-x_{1})-q_{n}\begin{cases}
                b+\min\{-L\mu,b\},&\mu\leqslant0,\\
                \min\{b,L(1-\eta-\mu)_{+}\},&\mu\geqslant0,
            \end{cases}\\
            &\qquad+C\varepsilon q_{n},
        \end{split}
    \end{equation*}
    and
    \begin{equation*}
        \begin{split}
            \log|P_{[X'+1,x_{2}]}(E)|
            &\leqslant L(x_{2}-X)-q_{n}\begin{cases}
                \min\{b,L(\eta+\mu)_{+}\},&\mu\leqslant0,\\
                b+\min\{L\mu,b\},&\mu\geqslant0,
            \end{cases}\\
            &\qquad+C\varepsilon q_{n}.
        \end{split}
    \end{equation*}
\end{enumerate}
\end{lemma}

\begin{proof}
We restrict $W$ to $I$ and write
\begin{equation*}
    \{t_{1},\ldots,t_{r}\}=(q_{n}\mathbb{Z}\cup(k+q_{n}\mathbb{Z}))\cap W,\qquad t_{1}<\cdots<t_{r}.
\end{equation*}
Since $\#W=2q_{n}-1$, each of $q_{n}\mathbb{Z}$ and $k+q_{n}\mathbb{Z}$ contains at most two integers in $W$. Thus, for every integer interval $A\subseteq W$,
\begin{equation*}
    \#A<2q_{n},\qquad r_{A}\leqslant4.
\end{equation*}

To apply \hyperref[numerator]{Proposition~\ref*{numerator}}, fix $0<\varepsilon_{0}<\min\{b/2,L\varepsilon/24\}$ and take $\tau=(b-\varepsilon_{0})q_{n}$. By the definitions of $w$, we have
\begin{equation*}
    w(t)=1,\qquad |w(z)|\leqslant C_{\phi}(1+|z-t|),\qquad z\in W\cup\partial W.
\end{equation*}
Since the error in the assumed bound on $g$ is uniform, for sufficiently large $n$,
\begin{equation*}
    |g(z)|\leqslant e^{-(b-\varepsilon_{0})q_{n}}(1+|z-t|),\qquad z\in W.
\end{equation*}
The consecutive differences $t_{j+1}-t_{j}$ are $k$ or $q_{n}-k$, and
\begin{equation*}
    \max\{t_{1}-\min W,\max W-t_{r}\}\leqslant q_{n}.
\end{equation*}
Since $b<L\min\{\eta,1-\eta\}$ and $\eta=k/q_{n}$,
\begin{equation*}
    \frac{b}{L}q_{n}\leqslant\min\{k,q_{n}-k\}\leqslant t_{j+1}-t_{j}\leqslant q_{n}.
\end{equation*}
Moreover,
\begin{equation*}
    \begin{split}
        (L+\varepsilon_{0})(t_{j+1}-t_{j})-(b-\varepsilon_{0})q_{n}
        &=L(t_{j+1}-t_{j})-bq_{n}+\varepsilon_{0}(t_{j+1}-t_{j}+q_{n})\\
        &\geqslant L\min\{k,q_{n}-k\}-bq_{n}+\varepsilon_{0}q_{n}\\
        &\geqslant\varepsilon_{0}q_{n}.
    \end{split}
\end{equation*}
Thus all hypotheses of \hyperref[numerator]{Proposition~\ref*{numerator}} hold with $\varepsilon=\varepsilon_{0}$, $\tau=(b-\varepsilon_{0})q_{n}$, $C_{0}=C_{\phi}$, $c_{1}=b/L$, $c_{0}=\varepsilon_{0}$ and $C_{1}=1$. Taking logarithms in its conclusion and using $r_{A}\leqslant4$, we have
\begin{equation}\label{minorenv}
    \begin{split}
        \log|P_{A}(E)|
        &\leqslant\max_{J\subseteq A}\big((L+\varepsilon_{0})\#J-(b-\varepsilon_{0})q_{n}r_{J}\big)+C_{\varepsilon_{0}}\log q_{n}\\
        &\leqslant\max_{J\subseteq A}\big(L\#J-bq_{n}r_{J}\big)+\max_{J\subseteq A}\big(\varepsilon_{0}(\#J+q_{n}r_{J})\big)+C\varepsilon q_{n}\\
        &\leqslant\max_{J\subseteq A}\big(L\#J-bq_{n}r_{J}\big)+C\varepsilon q_{n}.
    \end{split}
\end{equation}

Applying \eqref{minorenv} with $A=[x_{1},X'-1]$, we obtain
\begin{equation*}
    \log|P_{[x_{1},X'-1]}(E)|\leqslant\max_{J\subseteq[x_{1},X'-1]}\big(L\#J-bq_{n}r_{J}\big)+C\varepsilon q_{n}.
\end{equation*}
For any $J\subseteq[x_{1},X'-1]$, let $J_{1}\coloneqq J\cap[x_{1},X-1]$. Then $r_{J}\geqslant r_{J_{1}}$ and
\begin{equation*}
    0\leqslant\#J-\# J_{1} \leqslant|X'-X|\leqslant10\varepsilon q_{n}.
\end{equation*}
Consequently,
\begin{equation*}
    \begin{split}
        L\#J-bq_{n}r_{J}
        &=L\# J_{1}-bq_{n}r_{J_{1}}+L(\#J-\# J_{1})-bq_{n}(r_{J}-r_{J_{1}})\\
        &\leqslant L\# J_{1}-bq_{n}r_{J_{1}}+C\varepsilon q_{n}\\
        &\leqslant\max_{J_{1}\subseteq[x_{1},X-1]}\big(L\#J_{1}-bq_{n}r_{J_{1}}\big)+C\varepsilon q_{n}.
    \end{split}
\end{equation*}
Thus
\begin{equation}\label{minorl}
    \log|P_{[x_{1},X'-1]}(E)|\leqslant\max_{J\subseteq[x_{1},X-1]}\big(L\#J-bq_{n}r_{J}\big)+C\varepsilon q_{n}.
\end{equation}

Similarly, applying \eqref{minorenv} with $A=[X'+1,x_{2}]$, we obtain
\begin{equation*}
    \log|P_{[X'+1,x_{2}]}(E)|\leqslant\max_{J\subseteq[X'+1,x_{2}]}\big(L\#J-bq_{n}r_{J}\big)+C\varepsilon q_{n}.
\end{equation*}
For any $J\subseteq[X'+1,x_{2}]$, let $J_{2}\coloneqq J\cap[X+1,x_{2}]$. Then $r_{J}\geqslant r_{J_{2}}$ and
\begin{equation*}
    0\leqslant\#J-\# J_{2}\leqslant|X'-X|\leqslant10\varepsilon q_{n}.
\end{equation*}
Consequently,
\begin{equation*}
    \begin{split}
        L\#J-bq_{n}r_{J}
        &=L\# J_{2}-bq_{n}r_{J_{2}}+L(\#J-\#J_{2})-bq_{n}(r_{J}-r_{J_{2}})\\
        &\leqslant L\# J_{2}-bq_{n}r_{J_{2}}+C\varepsilon q_{n}\\
        &\leqslant\max_{J_{2}\subseteq[X+1,x_{2}]}\big(L\# J_{2}-bq_{n}r_{J_{2}}\big)+C\varepsilon q_{n}.
    \end{split}
\end{equation*}
Thus
\begin{equation}\label{minorr}
    \log|P_{[X'+1,x_{2}]}(E)|\leqslant\max_{J\subseteq[X+1,x_{2}]}\big(L\#J-bq_{n}r_{J}\big)+C\varepsilon q_{n}.
\end{equation}

To estimate the maxima in \eqref{minorl} and \eqref{minorr}, first let $A=[X-q_{n}+1,X-1]$ when $\mu\leqslant0$, or $A=[X+1,X+q_{n}-1]$ when $\mu\geqslant0$. Then $A\subseteq W$ contains exactly one $t_{j}$. If $J\subseteq A$ contains this integer, then
\begin{equation*}
    L\#J-bq_{n}r_{J}\leqslant L(q_{n}-1)-bq_{n}\leqslant(L-b)q_{n}.
\end{equation*}
If $J$ does not contain it, then $r_{J}=0$ and $\#J\leqslant\max\{k,q_{n}-k\}$. Since $\eta=k/q_{n}$ and $b<L\min\{\eta,1-\eta\}$, for sufficiently large $n$,
\begin{equation*}
    \begin{split}
        L\#J-bq_{n}r_{J}
        &\leqslant L\max\{k,q_{n}-k\}\\
        &=Lq_{n}-L\min\{k,q_{n}-k\}\\
        &<(L-b)q_{n}.
    \end{split}
\end{equation*}
Thus
\begin{equation}\label{minorcell}
    \max_{J\subseteq A}\big(L\#J-bq_{n}r_{J}\big)\leqslant(L-b)q_{n}.
\end{equation}

For $\mu\leqslant0$, let $J\subseteq[x_{1},X-1]$ be nonempty.
\begin{enumerate}
    \item If $\max J<X-q_{n}$, then
    \begin{equation*}
        \#J\leqslant X-q_{n}-x_{1}=-\mu q_{n}-1\leqslant-\mu q_{n}.
    \end{equation*}
    Since $r_{J}\geqslant0$, we have
    \begin{equation*}
        L\#J-bq_{n}r_{J}\leqslant-L\mu q_{n}.
    \end{equation*}

    \item If $\min J>X-q_{n}$, then $J\subseteq[X-q_{n}+1,X-1]$. By \eqref{minorcell},
    \begin{equation*}
        L\#J-bq_{n}r_{J}\leqslant(L-b)q_{n}.
    \end{equation*}

    \item If $X-q_{n}\in J$, then
    \begin{equation*}
        \#(J\cap[x_{1},X-q_{n}])\leqslant X-q_{n}-x_{1}+1=-\mu q_{n},\qquad r_{J\cap[x_{1},X-q_{n}]}\geqslant1.
    \end{equation*}
    By \eqref{minorcell},
    \begin{equation*}
        \begin{split}
            L\#J-bq_{n}r_{J}
            &=L\#(J\cap[x_{1},X-q_{n}])-bq_{n}r_{J\cap[x_{1},X-q_{n}]}\\
            &\qquad+L\#(J\cap[X-q_{n}+1,X-1])-bq_{n}r_{J\cap[X-q_{n}+1,X-1]}\\
            &\leqslant-L\mu q_{n}-bq_{n}+(L-b)q_{n}\\
            &=\big((1-\mu)L-2b\big)q_{n}.
        \end{split}
    \end{equation*}
\end{enumerate}
The empty interval contributes $0$. Since $-\mu\leqslant1/2$ and $b<L/2$, we have $-L\mu\leqslant L/2<L-b$. Consequently,
\begin{equation}\label{minorll}
    \begin{split}
        &\max_{J\subseteq[x_{1},X-1]}\big(L\#J-bq_{n}r_{J}\big)\\
        &\quad\leqslant q_{n}\max\big\{-L\mu,L-b,(1-\mu)L-2b\big\}\\
        &\quad=q_{n}\max\big\{L-b,(1-\mu)L-2b\big\}\\
        &\quad=(1-\mu)Lq_{n}-q_{n}\min\{-L\mu+b,2b\}\\
        &\quad=L(X-x_{1})-q_{n}\big(b+\min\{-L\mu,b\}\big)+L.
    \end{split}
\end{equation}

For $\mu\geqslant0$, let $J\subseteq[X+1,x_{2}]$ be nonempty.
\begin{enumerate}
    \item If $\max J<X+q_{n}$, then $J\subseteq[X+1,X+q_{n}-1]$. By \eqref{minorcell},
    \begin{equation*}
        L\#J-bq_{n}r_{J}\leqslant(L-b)q_{n}.
    \end{equation*}

    \item If $\min J>X+q_{n}$, then
    \begin{equation*}
        \#J\leqslant x_{2}-X-q_{n}=\mu q_{n}-1\leqslant\mu q_{n}.
    \end{equation*}
    Since $r_{J}\geqslant0$, we have
    \begin{equation*}
        L\#J-bq_{n}r_{J}\leqslant L\mu q_{n}.
    \end{equation*}

    \item If $X+q_{n}\in J$, then
    \begin{equation*}
        \#(J\cap[X+q_{n},x_{2}])\leqslant x_{2}-X-q_{n}+1=\mu q_{n},\qquad r_{J\cap[X+q_{n},x_{2}]}\geqslant1.
    \end{equation*}
    By \eqref{minorcell},
    \begin{equation*}
        \begin{split}
            L\#J-bq_{n}r_{J}
            &=L\#(J\cap[X+1,X+q_{n}-1])-bq_{n}r_{J\cap[X+1,X+q_{n}-1]}\\
            &\qquad+L\#(J\cap[X+q_{n},x_{2}])-bq_{n}r_{J\cap[X+q_{n},x_{2}]}\\
            &\leqslant(L-b)q_{n}+L\mu q_{n}-bq_{n}\\
            &=\big((1+\mu)L-2b\big)q_{n}.
        \end{split}
    \end{equation*}
\end{enumerate}
Since $L\mu\leqslant L/2<L-b$, we obtain
\begin{equation}\label{minorrr}
    \begin{split}
        &\max_{J\subseteq[X+1,x_{2}]}\big(L\#J-bq_{n}r_{J}\big)\\
        &\quad\leqslant q_{n}\max\big\{L\mu,L-b,(1+\mu)L-2b\big\}\\
        &\quad=q_{n}\max\big\{L-b,(1+\mu)L-2b\big\}\\
        &\quad=(1+\mu)Lq_{n}-q_{n}\min\{L\mu+b,2b\}\\
        &\quad=L(x_{2}-X)-q_{n}\big(b+\min\{L\mu,b\}\big)+L.
    \end{split}
\end{equation}

It remains to estimate the maximum in \eqref{minorl} when $\mu\geqslant0$, and the maximum in \eqref{minorr} when $\mu\leqslant0$. Since $|\mu|\leqslant1/2$ and $b<L/2$, we have
\begin{equation*}
    L(1-\mu)q_{n}-bq_{n}>0,\qquad L(1+\mu)q_{n}-bq_{n}>0.
\end{equation*}
Thus the empty interval does not increase the upper bounds below.

\begin{enumerate}
    \item Suppose that $X\in q_{n}\mathbb{Z}$.

    For $\mu\geqslant0$, the only possible $t_{j}$ in $[x_{1},X-1]$ is $X-q_{n}+k$. For a nonempty $J\subseteq[x_{1},X-1]$, we have
    \begin{equation*}
        \#J\leqslant\begin{cases}
            (1-\mu)q_{n}-1,&X-q_{n}+k\in J,\\
            (k-\mu q_{n}-1)_{+},&\max J<X-q_{n}+k,\\
            \min\{q_{n}-k-1,(1-\mu)q_{n}-1\},&\min J>X-q_{n}+k.
        \end{cases}
    \end{equation*}
    In the first case $r_{J}=1$, and in the other two cases $r_{J}=0$. Therefore,
    \begin{equation*}
        \begin{split}
            &\max_{J\subseteq[x_{1},X-1]}\big(L\#J-bq_{n}r_{J}\big)\\
            &\quad\leqslant\max\big\{L(1-\mu)q_{n}-bq_{n},L(k-\mu q_{n})_{+},L\min\{q_{n}-k,(1-\mu)q_{n}\}\big\}.
        \end{split}
    \end{equation*}
    Since $bq_{n}<L(q_{n}-k)$,
    \begin{equation*}
        L(1-\mu)q_{n}-bq_{n}-L(k-\mu q_{n})_{+}
        =\begin{cases}
            L(1-\mu)q_{n}-bq_{n},&k\leqslant\mu q_{n},\\
            L(q_{n}-k)-bq_{n},&k>\mu q_{n},
        \end{cases}
        >0.
    \end{equation*}
    Moreover,
    \begin{equation*}
        \min\{q_{n}-k,(1-\mu)q_{n}\}=(1-\mu)q_{n}-(k-\mu q_{n})_{+}.
    \end{equation*}
    Hence
    \begin{equation*}
        \begin{split}
            &\max_{J\subseteq[x_{1},X-1]}\big(L\#J-bq_{n}r_{J}\big)\\
            &\quad\leqslant\max\big\{L(1-\mu)q_{n}-bq_{n},L(1-\mu)q_{n}-L(k-\mu q_{n})_{+}\big\}\\
            &\quad=L(1-\mu)q_{n}-\min\{bq_{n},L(k-\mu q_{n})_{+}\}.
        \end{split}
    \end{equation*}
    Since
    \begin{equation*}
        \begin{split}
            &\big|\min\{bq_{n},L(k-\mu q_{n})_{+}\}-q_{n}\min\{b,L(\eta-\mu)_{+}\}\big|\\
            &\quad\leqslant L\big|(k-\mu q_{n})_{+}-q_{n}(\eta-\mu)_{+}\big|\\
            &\quad\leqslant L|k-\eta q_{n}|,
        \end{split}
    \end{equation*}
    and $(1-\mu)q_{n}=X-x_{1}+1$, we obtain
    \begin{equation*}
        \max_{J\subseteq[x_{1},X-1]}\big(L\#J-bq_{n}r_{J}\big)\leqslant L(X-x_{1})-q_{n}\min\{b,L(\eta-\mu)_{+}\}+L|k-\eta q_{n}|+L.
    \end{equation*}

    For $\mu\leqslant0$, the only possible $t_{j}$ in $[X+1,x_{2}]$ is $X+k$. For a nonempty $J\subseteq[X+1,x_{2}]$, we have
    \begin{equation*}
        \#J\leqslant\begin{cases}
            (1+\mu)q_{n}-1,&X+k\in J,\\
            \min\{k-1,(1+\mu)q_{n}-1\},&\max J<X+k,\\
            ((1+\mu)q_{n}-k-1)_{+},&\min J>X+k.
        \end{cases}
    \end{equation*}
    In the first case $r_{J}=1$, and in the other two cases $r_{J}=0$. Therefore,
    \begin{equation*}
        \begin{split}
            &\max_{J\subseteq[X+1,x_{2}]}\big(L\#J-bq_{n}r_{J}\big)\\
            &\quad\leqslant\max\big\{L(1+\mu)q_{n}-bq_{n},L((1+\mu)q_{n}-k)_{+},L\min\{k,(1+\mu)q_{n}\}\big\}.
        \end{split}
    \end{equation*}
    Since $bq_{n}<Lk$,
    \begin{equation*}
        L(1+\mu)q_{n}-bq_{n}-L((1+\mu)q_{n}-k)_{+}
        =\begin{cases}
            L(1+\mu)q_{n}-bq_{n},&(1+\mu)q_{n}\leqslant k,\\
            Lk-bq_{n},&(1+\mu)q_{n}>k,
        \end{cases}
        >0.
    \end{equation*}
    Moreover,
    \begin{equation*}
        \min\{k,(1+\mu)q_{n}\}=(1+\mu)q_{n}-((1+\mu)q_{n}-k)_{+}.
    \end{equation*}
    Hence
    \begin{equation*}
        \begin{split}
            &\max_{J\subseteq[X+1,x_{2}]}\big(L\#J-bq_{n}r_{J}\big)\\
            &\quad\leqslant\max\big\{L(1+\mu)q_{n}-bq_{n},L(1+\mu)q_{n}-L((1+\mu)q_{n}-k)_{+}\big\}\\
            &\quad=L(1+\mu)q_{n}-\min\{bq_{n},L((1+\mu)q_{n}-k)_{+}\}.
        \end{split}
    \end{equation*}
    Since
    \begin{equation*}
        \begin{split}
            &\big|\min\{bq_{n},L((1+\mu)q_{n}-k)_{+}\}-q_{n}\min\{b,L(1+\mu-\eta)_{+}\}\big|\\
            &\quad\leqslant L\big|((1+\mu)q_{n}-k)_{+}-q_{n}(1+\mu-\eta)_{+}\big|\\
            &\quad\leqslant L|k-\eta q_{n}|,
        \end{split}
    \end{equation*}
    and $(1+\mu)q_{n}=x_{2}-X+1$, we obtain
    \begin{equation*}
        \max_{J\subseteq[X+1,x_{2}]}\big(L\#J-bq_{n}r_{J}\big)\leqslant L(x_{2}-X)-q_{n}\min\{b,L(1+\mu-\eta)_{+}\}+L|k-\eta q_{n}|+L.
    \end{equation*}

    \item Suppose that $X\in k+q_{n}\mathbb{Z}$.

    For $\mu\geqslant0$, the only possible $t_{j}$ in $[x_{1},X-1]$ is $X-k$. For a nonempty $J\subseteq[x_{1},X-1]$, we have
    \begin{equation*}
        \#J\leqslant\begin{cases}
            (1-\mu)q_{n}-1,&X-k\in J,\\
            (q_{n}-k-\mu q_{n}-1)_{+},&\max J<X-k,\\
            \min\{k-1,(1-\mu)q_{n}-1\},&\min J>X-k.
        \end{cases}
    \end{equation*}
    In the first case $r_{J}=1$, and in the other two cases $r_{J}=0$. Therefore,
    \begin{equation*}
        \begin{split}
            &\max_{J\subseteq[x_{1},X-1]}\big(L\#J-bq_{n}r_{J}\big)\\
            &\quad\leqslant\max\big\{L(1-\mu)q_{n}-bq_{n},L(q_{n}-k-\mu q_{n})_{+},L\min\{k,(1-\mu)q_{n}\}\big\}.
        \end{split}
    \end{equation*}
    Since $bq_{n}<Lk$,
    \begin{equation*}
        L(1-\mu)q_{n}-bq_{n}-L(q_{n}-k-\mu q_{n})_{+}
        =\begin{cases}
            L(1-\mu)q_{n}-bq_{n},&(1-\mu)q_{n}\leqslant k,\\
            Lk-bq_{n},&(1-\mu)q_{n}>k,
        \end{cases}
        >0.
    \end{equation*}
    Moreover,
    \begin{equation*}
        \min\{k,(1-\mu)q_{n}\}=(1-\mu)q_{n}-(q_{n}-k-\mu q_{n})_{+}.
    \end{equation*}
    Hence
    \begin{equation*}
        \begin{split}
            &\max_{J\subseteq[x_{1},X-1]}\big(L\#J-bq_{n}r_{J}\big)\\
            &\quad\leqslant\max\big\{L(1-\mu)q_{n}-bq_{n},L(1-\mu)q_{n}-L(q_{n}-k-\mu q_{n})_{+}\big\}\\
            &\quad=L(1-\mu)q_{n}-\min\{bq_{n},L(q_{n}-k-\mu q_{n})_{+}\}.
        \end{split}
    \end{equation*}
    Since
    \begin{equation*}
        \begin{split}
            &\big|\min\{bq_{n},L(q_{n}-k-\mu q_{n})_{+}\}-q_{n}\min\{b,L(1-\eta-\mu)_{+}\}\big|\\
            &\quad\leqslant L\big|(q_{n}-k-\mu q_{n})_{+}-q_{n}(1-\eta-\mu)_{+}\big|\\
            &\quad\leqslant L|k-\eta q_{n}|,
        \end{split}
    \end{equation*}
    and $(1-\mu)q_{n}=X-x_{1}+1$, we obtain
    \begin{equation*}
        \max_{J\subseteq[x_{1},X-1]}\big(L\#J-bq_{n}r_{J}\big)\leqslant L(X-x_{1})-q_{n}\min\{b,L(1-\eta-\mu)_{+}\}+L|k-\eta q_{n}|+L.
    \end{equation*}

    For $\mu\leqslant0$, the only possible $t_{j}$ in $[X+1,x_{2}]$ is $X+q_{n}-k$. For a nonempty $J\subseteq[X+1,x_{2}]$, we have
    \begin{equation*}
        \#J\leqslant\begin{cases}
            (1+\mu)q_{n}-1,&X+q_{n}-k\in J,\\
            \min\{q_{n}-k-1,(1+\mu)q_{n}-1\},&\max J<X+q_{n}-k,\\
            (k+\mu q_{n}-1)_{+},&\min J>X+q_{n}-k.
        \end{cases}
    \end{equation*}
    In the first case $r_{J}=1$, and in the other two cases $r_{J}=0$. Therefore,
    \begin{equation*}
        \begin{split}
            &\max_{J\subseteq[X+1,x_{2}]}\big(L\#J-bq_{n}r_{J}\big)\\
            &\quad\leqslant\max\big\{L(1+\mu)q_{n}-bq_{n},L(k+\mu q_{n})_{+},L\min\{q_{n}-k,(1+\mu)q_{n}\}\big\}.
        \end{split}
    \end{equation*}
    Since $bq_{n}<L(q_{n}-k)$,
    \begin{equation*}
        L(1+\mu)q_{n}-bq_{n}-L(k+\mu q_{n})_{+}
        =\begin{cases}
            L(1+\mu)q_{n}-bq_{n},&k+\mu q_{n}\leqslant0,\\
            L(q_{n}-k)-bq_{n},&k+\mu q_{n}>0,
        \end{cases}
        >0.
    \end{equation*}
    Moreover,
    \begin{equation*}
        \min\{q_{n}-k,(1+\mu)q_{n}\}=(1+\mu)q_{n}-(k+\mu q_{n})_{+}.
    \end{equation*}
    Hence
    \begin{equation*}
        \begin{split}
            &\max_{J\subseteq[X+1,x_{2}]}\big(L\#J-bq_{n}r_{J}\big)\\
            &\quad\leqslant\max\big\{L(1+\mu)q_{n}-bq_{n},L(1+\mu)q_{n}-L(k+\mu q_{n})_{+}\big\}\\
            &\quad=L(1+\mu)q_{n}-\min\{bq_{n},L(k+\mu q_{n})_{+}\}.
        \end{split}
    \end{equation*}
    Since
    \begin{equation*}
        \begin{split}
            &\big|\min\{bq_{n},L(k+\mu q_{n})_{+}\}-q_{n}\min\{b,L(\eta+\mu)_{+}\}\big|\\
            &\quad\leqslant L\big|(k+\mu q_{n})_{+}-q_{n}(\eta+\mu)_{+}\big|\\
            &\quad\leqslant L|k-\eta q_{n}|,
        \end{split}
    \end{equation*}
    and $(1+\mu)q_{n}=x_{2}-X+1$, we obtain
    \begin{equation*}
        \max_{J\subseteq[X+1,x_{2}]}\big(L\#J-bq_{n}r_{J}\big)\leqslant L(x_{2}-X)-q_{n}\min\{b,L(\eta+\mu)_{+}\}+L|k-\eta q_{n}|+L.
    \end{equation*}
\end{enumerate}

Combining these four bounds with \eqref{minorll} and \eqref{minorrr}, and substituting into \eqref{minorl} and \eqref{minorr}, gives the four asserted estimates with error at most $C\varepsilon q_{n}+L|k-\eta q_{n}|+L$.
Since $\eta=k/q_{n}$ and $\varepsilon>0$ is fixed, for sufficiently large $n$,
\begin{equation*}
    |k-\eta q_{n}|+1\leqslant\frac{\varepsilon q_{n}}{2}.
\end{equation*}
Therefore,
\begin{equation*}
    C\varepsilon q_{n}+L|k-\eta q_{n}|+L\leqslant\bigg(C+\frac{L}{2}\bigg)\varepsilon q_{n}.
\end{equation*}
Increasing $C$ proves (1) and (2). All estimates are uniform in $X,\mu,X'$.
\end{proof}

\subsection{Recurrence estimates}

Let $J\subseteq\mathbb{Z}$ with $\#J=2D+2$. For any $m\in J$, define the interval
\begin{equation*}
    I_{m}\coloneqq [m-D,m+D ].
\end{equation*}
By \hyperref[lowlag]{Lemma~\ref*{lowlag}}, there exists $m\in J$ such that
\begin{equation}\label{alselect}
    \log|P_{I_{m}}(E)|\geqslant \# I_{m} L-\operatorname{Lag}_{m}-C\log q_{n}.
\end{equation}
Write $I_{m}=[a,b]$. For $x\in I_{m}$, Cramer's rule, the uniform determinant upper bound and \eqref{alselect} give
\begin{equation}\label{algreen}
    \begin{split}
        |G_{I_{m}}(x,a)|&=\frac{|P_{[x+1,b]}(E)|}{|P_{I_{m}}(E)|}\leqslant e^{-L|x-a+1|+\operatorname{Lag}_{m}+o(q_{n})},\\
        |G_{I_{m}}(x,b)|&=\frac{|P_{[a,x-1]}(E)|}{|P_{I_{m}}(E)|}\leqslant e^{-L|b-x+1|+\operatorname{Lag}_{m}+o(q_{n})}.
    \end{split}
\end{equation}

Choose $k\in\{1,\ldots,q_{n}\}$ with $R(k)=R_{*}(q_{n})$, and set
\begin{equation*}
    b_{n}\coloneqq\frac{\min\{R(k),R(k-q_{n})\}}{q_{n}}.
\end{equation*}
Let $\hat{k}\coloneqq\min\{k,q_{n}-k\}$. For fixed $\varepsilon>0$ and $\ell\in\mathbb{Z}$, define
\begin{equation*}
    \begin{split}
        &r_{\ell}=r_{\ell}^{\varepsilon,n}\coloneqq\sup_{|x-\ell q_{n}|\leqslant10\varepsilon\hat{k}}|\phi(x)|,\\
        &r_{\ell+\eta}=r_{\ell+\eta}^{\varepsilon,n}\coloneqq\sup_{|x-\ell q_{n}-k|\leqslant10\varepsilon\hat{k}}|\phi(x)|.
    \end{split}
\end{equation*}
The uniform transfer matrix upper bound therefore gives, for $p\in q_{n}\mathbb{Z}\cup(k+q_{n}\mathbb{Z})$ and $z\in\mathbb{Z}$,
\begin{equation}\label{radtrans}
    |\phi(z)|\leqslant C_{\varepsilon}e^{(L+\varepsilon)|z-p|}r_{p/q_{n}}.
\end{equation}

For $\tau>0$ and $d\in\mathbb{N}$, we say that $y$ is $(\tau,d)$-regular if there exists $I=[x_{1},x_{2}]$ containing $y$ with $\# I=d$  such that
\begin{equation*}
    |G_{I}(y,x_{i})|<e^{-\tau|y-x_{i}|}\quad \text{and}\quad |y-x_{i}|\geqslant \frac{d}{40}.
\end{equation*}

We recall the following statement from \cite[Theorem 3.3]{MR4756946}.

\begin{theorem}\label{alblock}
Let $y_{1},y_{2}\in\mathbb{Z}$ and $K\coloneqq y_{2}-y_{1}>0$. Suppose every  $y\in[y_{1}+\gamma K,y_{2}-\gamma K]$ is $(\tau,d)$-regular for some $\frac{\gamma K}{20}<d \leqslant\frac{1}{2}\min\{|y-y_{1}|,|y-y_{2}|\}$. Let $R_{y}\coloneqq\sup_{|\sigma|\leqslant 10\gamma}|\phi(y+\sigma K)|$. Then for large enough $K$ (depending on $\tau,\gamma$),
\begin{equation*}
    R_{y}\leqslant\max\big\{R_{y_{1}}e^{-\tau(|y-y_{1}|-3\gamma K)},R_{y_{2}}e^{-\tau(|y-y_{2}|-3\gamma K)}\big\}
\end{equation*}
for every $y\in [y_{1}+10\gamma K,y_{2}-10\gamma K]$.
\end{theorem}

\subsubsection{Non-resonant steps}

\begin{proposition}\label{albetween}
Suppose that $L>0$. 
Let $\varepsilon>0$ be sufficiently small and $\min\{\eta,1-\eta\}>\varepsilon$. Assume 
\begin{equation*}
    (|\ell|+1)\leqslant 10^{-2}\frac{q_{n+1}}{q_{n}}.
\end{equation*}
For sufficiently large $q_{n}$, we have
\begin{enumerate}
    \item For $\ell q_{n}\leqslant y\leqslant\ell q_{n}+k$,
    \begin{equation}\label{betweenest}
        |\phi(y)|\leqslant r_{\ell}e^{-(L-\varepsilon)(y-\ell q_{n}-\varepsilon q_{n})}+r_{\ell+\eta}e^{-(L-\varepsilon)(\ell q_{n}+k-y-\varepsilon q_{n})}.
    \end{equation}
    \item For $\ell q_{n}+k\leqslant y\leqslant(\ell+1)q_{n}$,
    \begin{equation}\label{between2}
        |\phi(y)|\leqslant r_{\ell+\eta}e^{-(L-\varepsilon)(y-\ell q_{n}-k-\varepsilon q_{n})}+r_{\ell+1}e^{-(L-\varepsilon)((\ell+1)q_{n}-y-\varepsilon q_{n})}.
    \end{equation}
\end{enumerate}
\end{proposition}

\begin{proof}
We first prove (1). Fix $y\in [\ell q_{n},\ell q_{n}+k]$. By the definitions of $r_{\ell}$ and $r_{\ell+\eta}$, if $\min\{y-\ell q_{n},\ell q_{n}+k-y\}\leqslant  \varepsilon^{2}q_{n}$, then
\begin{equation*}
    |\phi(y)|\leqslant r_{\ell}e^{-(L-\varepsilon)(y-\ell q_{n}-\varepsilon q_{n})}+r_{\ell+\eta}e^{-(L-\varepsilon)(\ell q_{n}+k-y-\varepsilon q_{n})}.
\end{equation*}
We first prove regularity when
\begin{equation}\label{gapx}
    \min\{y-\ell q_{n},\ell q_{n}+k-y\}\geqslant \frac{\varepsilon k}{10}.
\end{equation}
Let $S\coloneqq\lfloor \varepsilon k/500 \rfloor$. It follows from $\eta>\varepsilon$ that $k>\varepsilon q_{n}$.
\begin{itemize}
    \item If $y\leqslant \ell q_{n}+\frac{k}{2}$, we define
    \begin{equation*}
        J_{1}\coloneqq[-2S,2S-1],\qquad J_{2}=[y-2S,y-1].
    \end{equation*}

    \item If $y> \ell q_{n}+\frac{k}{2}$, we define
    \begin{equation*}
        J_{1}\coloneqq[-2S,2S-1],\qquad J_{2}=[y+1,y+2S].
    \end{equation*}
\end{itemize}
Let $J\coloneqq J_{1}\cup J_{2}$. Since $|y|\geqslant\varepsilon k/10\geqslant 10S$, we have $J_{1}\cap J_{2}=\emptyset$ and $\#J=6S$.

To apply \hyperref[alclasses]{Lemma~\ref*{alclasses}}, we denote $Q\coloneqq 2(|\ell|+1)q_{n}$. For $i,j\in J$, we have
\begin{equation*}
    |i-j|,|i+j|\leqslant2(|y|+2S)\leqslant Q.
\end{equation*}
Moreover,
\begin{equation*}
    \bigg(\frac{Q}{q_{n}}+1\bigg)=2|\ell|+3\leqslant  10^{-1}\frac{q_{n+1}}{q_{n}}.
\end{equation*}
By \hyperref[alclasses]{Lemma~\ref*{alclasses}}, we have that for every $i\in J$,
\begin{equation}\label{lagJ}
    \operatorname{Lag}_{i}\leqslant\sum_{\substack{j\in J\setminus\{i\}\\i-j\in q_{n}\mathbb{Z}}}G(i-j)+\sum_{\substack{j\in J\setminus\{i\}\\ i+j\in k+q_{n}\mathbb{Z}}}R(i+j)+o(q_{n}).
\end{equation}

We first estimate $\sum_{j} G(i-j)$. According to the choice of $S$, for distinct $i,j\in J_{1}$ or $i,j\in J_{2}$, we have $0<|i-j|\leqslant 4S<q_{n}$. If $i\in J_{1}$ and $j\in J_{2}$, then
\begin{equation*}
    |i-j+y|\leqslant|i|+|j-y|\leqslant 4S.
\end{equation*}
By \eqref{gapx} and $S=\lfloor \varepsilon k/500\rfloor$, we obtain
\begin{equation*}
    \min_{l\in\mathbb{Z}}|i-j-lq_{n}|
        \geqslant\min_{l\in\mathbb{Z}}|y+lq_{n}|-|i-j+y|\geqslant \varepsilon k/10-4S>0.
\end{equation*}
Thus $i-j\notin q_{n}\mathbb{Z}$ for distinct $i,j\in J$. Consequently,
\begin{equation}\label{Gj0}
    \sum_{\substack{j\in J\setminus\{i\}\\i-j\in q_{n}\mathbb{Z}}}G(i-j)=0.
\end{equation}

We next estimate $\sum_{j}R(i+j)$. Since $\eta=k/q_{n}$ and $0<\varepsilon<\min\{\eta,1-\eta\}$, we have $\min\{k,q_{n}-k\}>\varepsilon q_{n}$. For $i,j\in J_{1}$, we have 
\begin{equation*}
    \min_{l\in\mathbb{Z}}|i+j-k-lq_{n}|\geqslant\min_{l\in\mathbb{Z}}|k+lq_{n}|-|i+j|\geqslant \varepsilon q_{n}-4S>0.
\end{equation*}
If $i\in J_{1}$ and $j\in J_{2}$, then
\begin{equation*}
    |i+j-y|\leqslant|i|+|j-y|\leqslant 4S.
\end{equation*}
By \eqref{gapx} and $S=\lfloor \varepsilon k/500\rfloor$, we obtain
\begin{equation*}
    \min_{l\in\mathbb{Z}}|i+j-k-lq_{n}|\geqslant\min_{l\in\mathbb{Z}}|y-k-lq_{n}|-|i+j-y|\geqslant \varepsilon k/10 -4S>0.
\end{equation*}
For $i,j\in J_{2}$, we have
\begin{equation*}
    |i+j-2y|\leqslant |i-y|+|j-y|\leqslant 4S.
\end{equation*}
Let $k'\coloneqq 2\ell q_{n}+k\in k+q_{n}\mathbb{Z}$. By $\min \{k,q_{n}-k\}>\varepsilon q_{n}$, one has
\begin{equation*}
    2\leqslant|i+j-k'|=|i+j-2y|+|2y-k'|\leqslant 4S+k<q_{n}.
\end{equation*}
Thus $i+j\notin k+q_{n}\mathbb{Z}$ for any $i,j\in J$. Hence
\begin{equation}\label{Rj0}
    \sum_{\substack{j\in J\setminus\{i\}\\i+j\in k+q_{n}\mathbb{Z}}}R(i+j)=0.
\end{equation}

Combining \eqref{lagJ} with \eqref{Gj0} and \eqref{Rj0}, we have
\begin{equation*}
    \operatorname{Lag}_{i}\leqslant\varepsilon^{3}k\qquad \text{for any } i\in J.
\end{equation*}
Denote $I_{i}=[i-3S+1,i+3S-1]$. By \hyperref[lowlag]{Lemma~\ref*{lowlag}}, there exists $m\in J$ such that
\begin{equation*}
    \log |P_{I_{m}}(E)|\geqslant (6S-1)L-\operatorname{Lag}_{m}-C\log q_{n}\geqslant 6SL-C\varepsilon^{3}k.
\end{equation*}
Denote by $I_{m}=[x_{1},x_{2}]$.
Let $x_{1}'=x_{1}-1$ and $x_{2}'=x_{2}+1$. For any $x\in I_{m}$,
\begin{equation*}
    |\phi(x)|\leqslant \sum_{i=1,2}e^{-L|x-x_{i}|+C\varepsilon^{3} k}|\phi(x_{i}')|.
\end{equation*}

If $m\in J_{1}$, then $0\in I_{m}$ and
\begin{equation*}
    \begin{split}
        x_{1}'&=m-3S\in [-5S, -S-1],\\
        x_{2}'&=m+3S\in [S,5S-1].
    \end{split}
\end{equation*}
We have $S\leqslant |x_{i}'|\leqslant 5S$.
Combine with $|\phi(x_{i}')|\leqslant C(1+|x_{i}'|)$, one has, as $q_{n}\to\infty$,
\begin{equation*}
    |\phi(0)|\leqslant  \sum_{i=1,2}e^{-L|x_{i}|+C\varepsilon^{3} k}|\phi(x_{i}')| \leqslant C(1+5S)e^{-LS+C\varepsilon^{3} k}\to 0,
\end{equation*}
which contradicts to $\phi(0)=1$. Hence $m\in J_{2}$.

By the construction of $J_{2}$, we have
\begin{equation*}
    \begin{split}
        x_{1}'&=m-3S\in [y-5S,y-S],\\
        x_{2}'&=m+3S\in [y+S,y+5S].
    \end{split}
\end{equation*}
Thus $y\in I_{m}$ and $\min\{y-x_{1},x_{2}-y\}\geqslant S-1\geqslant(6S-1)/40$ for sufficiently large $q_{n}$. Thus
\begin{equation*}
    |G_{[x_{1},x_{2}]}(y,x_{i})|\leqslant e^{-L(|y-x_{i}|)+C\varepsilon^{3}k}<e^{-(L-\varepsilon)|y-x_{i}|},\qquad i=1,2.
\end{equation*}
Thus every $y$ in $[\ell q_{n}+\varepsilon k/10,\ell q_{n}+k-\varepsilon k/10]$ is $(L-\varepsilon,6S-1)$-regular.

Use the preceding regularity estimate with $\varepsilon^{2}$ in place of $\varepsilon$, so that $S=\lfloor\varepsilon^{2}k/500\rfloor$. Apply \hyperref[alblock]{Theorem~\ref*{alblock}} with $y_{1}=\ell q_{n}$, $y_{2}=\ell q_{n}+k$, and $\gamma=\varepsilon^{2}/10$. Then $K=y_{2}-y_{1}=k$. Thus every $y\in [y_{1}+\gamma K,y_{2}-\gamma K]$ is $(L-\varepsilon, 6S-1)$-regular. Moreover, for sufficiently large $q_{n}$,
\begin{equation*}
    \frac{\gamma K}{20}=\frac{\varepsilon^{2}k}{200}<6S-1
    \leqslant \frac{\varepsilon^{2}k}{20}
    \leqslant\frac{1}{2}\min\{y-y_{1},y_{2}-y\}.
\end{equation*}
Since $10\gamma K=\varepsilon^{2}k\leqslant\varepsilon^{2}q_{n}<10\varepsilon\hat{k}$, by \hyperref[alblock]{Theorem~\ref*{alblock}}, we have
\begin{equation*}
    \begin{split}
        |\phi(y)|&\leqslant\max\big\{r_{\ell}e^{-(L-\varepsilon)(y-y_{1}-3\gamma K)},r_{\ell+\eta}e^{-(L-\varepsilon)(y_{2}-y-3\gamma K)}\big\}\\
        &\leqslant r_{\ell}e^{-(L-\varepsilon)(y-\ell q_{n}-\varepsilon q_{n})}+r_{\ell+\eta}e^{-(L-\varepsilon)(\ell q_{n}+k-y-\varepsilon q_{n})},
    \end{split}
\end{equation*}
for every $y\in [\ell q_{n}+\varepsilon^{2}q_{n},\ell q_{n}+k-\varepsilon^{2}q_{n}]$. This proves \eqref{betweenest}.
\medskip

We now prove (2). Fix $y\in[\ell q_{n}+k,(\ell+1)q_{n}]$. By the definitions of $r_{\ell+\eta}$ and $r_{\ell+1}$, if $\min\{y-\ell q_{n}-k,(\ell+1)q_{n}-y\}\leqslant\varepsilon^{2}q_{n}$, then
\begin{equation*}
    |\phi(y)|\leqslant r_{\ell+\eta}e^{-(L-\varepsilon)(y-\ell q_{n}-k-\varepsilon q_{n})}+r_{\ell+1}e^{-(L-\varepsilon)((\ell+1)q_{n}-y-\varepsilon q_{n})}.
\end{equation*}
We first prove regularity when
\begin{equation}\label{gapx2}
    \min\{y-\ell q_{n}-k,(\ell+1)q_{n}-y\}\geqslant\frac{\varepsilon(q_{n}-k)}{10}.
\end{equation}
Let $S\coloneqq\lfloor\varepsilon(q_{n}-k)/500\rfloor$. It follows from $1-\eta>\varepsilon$ that $q_{n}-k>\varepsilon q_{n}$.
\begin{itemize}
    \item If $y\leqslant\ell q_{n}+\frac{q_{n}+k}{2}$, we define
    \begin{equation*}
        J_{1}\coloneqq[-2S,2S-1],\qquad J_{2}\coloneqq[y-2S,y-1].
    \end{equation*}

    \item If $y>\ell q_{n}+\frac{q_{n}+k}{2}$, we define
    \begin{equation*}
        J_{1}\coloneqq[-2S,2S-1],\qquad J_{2}\coloneqq[y+1,y+2S].
    \end{equation*}
\end{itemize}
Let $J\coloneqq J_{1}\cup J_{2}$. Since $|y|\geqslant\varepsilon(q_{n}-k)/10\geqslant10S$, we have $J_{1}\cap J_{2}=\emptyset$ and $\#J=6S$.

To apply \hyperref[alclasses]{Lemma~\ref*{alclasses}}, we denote $Q\coloneqq2(|\ell|+1)q_{n}$. For $i,j\in J$, we have
\begin{equation*}
    |i-j|,|i+j|\leqslant2(|y|+2S)\leqslant Q.
\end{equation*}
Moreover,
\begin{equation*}
    \bigg(\frac{Q}{q_{n}}+1\bigg)=2|\ell|+3 \leqslant 10^{-1}\frac{q_{n+1}}{q_{n}}.
\end{equation*}
By \hyperref[alclasses]{Lemma~\ref*{alclasses}}, for every $i\in J$,
\begin{equation}\label{lagJ2}
    \operatorname{Lag}_{i}\leqslant\sum_{\substack{j\in J\setminus\{i\}\\i-j\in q_{n}\mathbb{Z}}}G(i-j)+\sum_{\substack{j\in J\setminus\{i\}\\i+j\in k+q_{n}\mathbb{Z}}}R(i+j)+o(q_{n}).
\end{equation}

We first estimate $\sum_{j}G(i-j)$. For distinct $i,j$ in $J_{1}$ or in $J_{2}$, we have $0<|i-j|\leqslant4S<q_{n}$. If $i\in J_{1}$ and $j\in J_{2}$, then $|i-j+y|\leqslant|i|+|j-y|\leqslant4S$. By \eqref{gapx2},
\begin{equation*}
    \min_{l\in\mathbb{Z}}|i-j-lq_{n}|\geqslant\min_{l\in\mathbb{Z}}|y+lq_{n}|-|i-j+y|\geqslant\frac{\varepsilon(q_{n}-k)}{10}-4S>0.
\end{equation*}
Thus $i-j\notin q_{n}\mathbb{Z}$ for distinct $i,j\in J$.

We next estimate $\sum_{j}R(i+j)$. Since $\min\{k,q_{n}-k\}>\varepsilon q_{n}$, for $i,j\in J_{1}$, we have
\begin{equation*}
    \min_{l\in\mathbb{Z}}|i+j-k-lq_{n}|\geqslant\min_{l\in\mathbb{Z}}|k+lq_{n}|-|i+j|\geqslant\varepsilon q_{n}-4S>0.
\end{equation*}
If $i\in J_{1}$ and $j\in J_{2}$, then $|i+j-y|\leqslant|i|+|j-y|\leqslant4S$. By \eqref{gapx2},
\begin{equation*}
    \min_{l\in\mathbb{Z}}|i+j-k-lq_{n}|\geqslant\min_{l\in\mathbb{Z}}|y-k-lq_{n}|-|i+j-y|\geqslant\frac{\varepsilon(q_{n}-k)}{10}-4S>0.
\end{equation*}
For $i,j\in J_{2}$, let $k'\coloneqq(2\ell+1)q_{n}+k$. If $2y\leqslant k'$, then $i+j-2y\leqslant-2$. If $2y>k'$, then $i+j-2y\geqslant2$. Since $|2y-k'|\leqslant q_{n}-k$ and $4S<k$, we have
\begin{equation*}
    2\leqslant|i+j-k'|=|i+j-2y|+|2y-k'|\leqslant4S+q_{n}-k<q_{n}.
\end{equation*}
Thus $i+j\notin k+q_{n}\mathbb{Z}$ for any $i,j\in J$.

Both sums in \eqref{lagJ2} vanish. Since $q_{n}-k>\varepsilon q_{n}$, for sufficiently large $q_{n}$,
\begin{equation*}
    \operatorname{Lag}_{i}\leqslant\varepsilon^{3}(q_{n}-k),\qquad i\in J.
\end{equation*}
Denote $I_{i}=[i-3S+1,i+3S-1]$. By \hyperref[lowlag]{Lemma~\ref*{lowlag}}, there exists $m\in J$ such that
\begin{equation*}
    \log|P_{I_{m}}(E)|\geqslant(6S-1)L-\operatorname{Lag}_{m}-C\log q_{n}\geqslant6SL-C\varepsilon^{3}(q_{n}-k).
\end{equation*}
Write $I_{m}=[x_{1},x_{2}]$. Let $x_{1}'=x_{1}-1$ and $x_{2}'=x_{2}+1$. By Cramer's rule and \eqref{detP} with $\varepsilon^{2}$, for any $x\in I_{m}$,
\begin{equation*}
    |G_{I_{m}}(x,x_{i})|\leqslant e^{-L|x-x_{i}|+C\varepsilon^{3}(q_{n}-k)},\qquad i=1,2.
\end{equation*}
Thus
\begin{equation*}
    |\phi(x)|\leqslant\sum_{i=1,2}e^{-L|x-x_{i}|+C\varepsilon^{3}(q_{n}-k)}|\phi(x_{i}')|.
\end{equation*}

If $m\in J_{1}$, then $0\in I_{m}$ and
\begin{equation*}
    \begin{split}
        x_{1}'&=m-3S\in[-5S,-S-1],\\
        x_{2}'&=m+3S\in[S,5S-1].
    \end{split}
\end{equation*}
Since $|\phi(x_{i}')|\leqslant C(1+|x_{i}'|)$, as $q_{n}\to\infty$,
\begin{equation*}
    |\phi(0)|\leqslant\sum_{i=1,2}e^{-L|x_{i}|+C\varepsilon^{3}(q_{n}-k)}|\phi(x_{i}')|
    \leqslant C(1+5S)e^{-LS+C\varepsilon^{3}(q_{n}-k)}\to0,
\end{equation*}
which contradicts $\phi(0)=1$. Hence $m\in J_{2}$.

By the construction of $J_{2}$, we have
\begin{equation*}
    \begin{split}
        x_{1}'&=m-3S\in[y-5S,y-S],\\
        x_{2}'&=m+3S\in[y+S,y+5S].
    \end{split}
\end{equation*}
Thus $y\in I_{m}$ and $\min\{y-x_{1},x_{2}-y\}\geqslant S-1\geqslant(6S-1)/40$ for sufficiently large $q_{n}$. Since $C\varepsilon^{3}(q_{n}-k)<\varepsilon(S-1)$ for sufficiently small $\varepsilon$ and sufficiently large $q_{n}$,
\begin{equation*}
    |G_{I_{m}}(y,x_{i})|\leqslant e^{-L|y-x_{i}|+C\varepsilon^{3}(q_{n}-k)}<e^{-(L-\varepsilon)|y-x_{i}|},\qquad i=1,2.
\end{equation*}
Thus every $y$ satisfying \eqref{gapx2} in $[\ell q_{n}+k,(\ell+1)q_{n}]$ is $(L-\varepsilon,6S-1)$-regular.

Use the preceding regularity estimate with $\varepsilon^{2}$ in place of $\varepsilon$, so that $S=\lfloor\varepsilon^{2}(q_{n}-k)/500\rfloor$. Apply \hyperref[alblock]{Theorem~\ref*{alblock}} with $y_{1}=\ell q_{n}+k$, $y_{2}=(\ell+1)q_{n}$ and $\gamma=\varepsilon^{2}/10$. Then $K=y_{2}-y_{1}=q_{n}-k$. Thus every $y\in[y_{1}+\gamma K,y_{2}-\gamma K]$ is $(L-\varepsilon,6S-1)$-regular. Moreover, for sufficiently large $q_{n}$,
\begin{equation*}
    \frac{\gamma K}{20}=\frac{\varepsilon^{2}(q_{n}-k)}{200}<6S-1
    \leqslant\frac{\varepsilon^{2}(q_{n}-k)}{20}
    \leqslant\frac{1}{2}\min\{y-y_{1},y_{2}-y\}.
\end{equation*}
Since $10\gamma K=\varepsilon^{2}(q_{n}-k)\leqslant\varepsilon^{2}q_{n}<10\varepsilon\hat{k}$, by \hyperref[alblock]{Theorem~\ref*{alblock}}, we have
\begin{equation*}
    \begin{split}
        |\phi(y)|&\leqslant\max\big\{r_{\ell+\eta}e^{-(L-\varepsilon)(y-y_{1}-3\gamma K)},r_{\ell+1}e^{-(L-\varepsilon)(y_{2}-y-3\gamma K)}\big\}\\
        &\leqslant r_{\ell+\eta}e^{-(L-\varepsilon)(y-\ell q_{n}-k-\varepsilon q_{n})}+r_{\ell+1}e^{-(L-\varepsilon)((\ell+1)q_{n}-y-\varepsilon q_{n})},
    \end{split}
\end{equation*}
for every $y\in[\ell q_{n}+k+\varepsilon^{2}q_{n},(\ell+1)q_{n}-\varepsilon^{2}q_{n}]$. This proves \eqref{between2}.
\end{proof}

On the contrary, if phase resonance is close to frequency resonances, 

\begin{proposition}\label{alfreqint}
Suppose that $L>\zeta(\alpha,\theta)>0$. Let $\varepsilon>0$ be sufficiently small. Assume 
\begin{equation}\label{freqlimit}
    (|\ell|+1)\leqslant10^{-2}\frac{q_{n+1}}{q_{n}}.
\end{equation}
Let $\ell q_{n}\leqslant y\leqslant (\ell+1)q_{n}$.
If $\min\{\eta,1-\eta\}\leqslant\varepsilon$ or $\max_{|z|\leqslant (|\ell|+1)q_{n}} R(z)\leqslant \varepsilon^{2}q_{n}$, for sufficiently large $q_{n}$, 
\begin{equation}\label{freqint}
    |\phi(y)|\leqslant r_{\ell}e^{-(L-\varepsilon)(y-\ell q_{n}-10\varepsilon q_{n})}+r_{\ell+1}e^{-(L-\varepsilon)((\ell+1)q_{n}-y-10\varepsilon q_{n})}.
\end{equation}
\end{proposition}

\begin{proof}
First suppose that $\min\{\eta,1-\eta\}\leqslant \varepsilon$. Fix $y\in [\ell q_{n},(\ell+1)q_{n}]$. By \eqref{radtrans} and $C_{\varepsilon}e^{(L+\varepsilon)\varepsilon q_{n}}\leqslant e^{9(L-\varepsilon)\varepsilon q_{n}}$ for sufficiently large $q_{n}$, if $\min\{y-\ell q_{n},(\ell+1)q_{n}-y\}\leqslant  \varepsilon q_{n}$, then
\begin{equation*}
    |\phi(y)|\leqslant r_{\ell}e^{-(L-\varepsilon)(y-\ell q_{n}-10\varepsilon q_{n})}+r_{\ell+1}e^{-(L-\varepsilon)((\ell+1)q_{n}-y-10\varepsilon q_{n})}.
\end{equation*}
Therefore, we only need to consider the case
\begin{equation}\label{freqfar}
    \min\{y-\ell q_{n},(\ell+1)q_{n}-y\}>\varepsilon q_{n}.
\end{equation}

If $\varepsilon^{2}<\min\{\eta,1-\eta\}\leqslant\varepsilon$, we apply \hyperref[albetween]{Proposition~\ref*{albetween}} with $\varepsilon^{2}$ in place of $\varepsilon$ and bound the endpoint suprema by $r_{\ell},r_{\ell+\eta},r_{\ell+1}$, since $10\varepsilon^{2}\hat{k}\leqslant10\varepsilon\hat{k}$. If $k\leqslant\varepsilon q_{n}$, then \eqref{freqfar} gives $y\in[\ell q_{n}+k,(\ell+1)q_{n}]$. In (2), $r_{\ell+\eta}$ is bounded by $C_{\varepsilon}e^{2(L+\varepsilon)\varepsilon q_{n}}r_{\ell}$ by \eqref{radtrans}, since $k+10\varepsilon\hat{k}\leqslant2\varepsilon q_{n}$. If $q_{n}-k\leqslant\varepsilon q_{n}$, then \eqref{freqfar} gives $y\in[\ell q_{n},\ell q_{n}+k]$. In (1), $r_{\ell+\eta}$ is bounded by $C_{\varepsilon}e^{2(L+\varepsilon)\varepsilon q_{n}}r_{\ell+1}$ by \eqref{radtrans}, since $q_{n}-k+10\varepsilon\hat{k}\leqslant2\varepsilon q_{n}$. Thus
\begin{equation*}
    \begin{split}
        |\phi(y)|\leqslant C_{\varepsilon}e^{2(L+\varepsilon)\varepsilon q_{n}}\big(&r_{\ell}e^{-(L-\varepsilon^{2})(y-\ell q_{n}-(\varepsilon+\varepsilon^{2})q_{n})}\\
        &+r_{\ell+1}e^{-(L-\varepsilon^{2})((\ell+1)q_{n}-y-(\varepsilon+\varepsilon^{2})q_{n})}\big),
    \end{split}
\end{equation*}
which gives \eqref{freqint} by \eqref{freqfar}.

It remains to consider $\min\{\eta,1-\eta\}\leqslant\varepsilon^{2}$. Choose $t\in\{k,k-q_{n}\}$ with $|t|=\min\{k,q_{n}-k\}\leqslant\varepsilon^{2}q_{n}$. We consider every $y$ satisfying
\begin{equation}\label{freqgap}
    \min\{y-\ell q_{n},(\ell+1)q_{n}-y\}\geqslant \frac{\varepsilon q_{n}}{10}.
\end{equation}
Let $S\coloneqq\lfloor \varepsilon q_{n}/500 \rfloor$.
\begin{itemize}
    \item If $y\leqslant \ell q_{n}+\frac{q_{n}+t}{2}$, we define
    \begin{equation*}
        J_{1}\coloneqq[-2S,2S-1],\qquad J_{2}=[y-2S,y-1].
    \end{equation*}

    \item If $y> \ell q_{n}+\frac{q_{n}+t}{2}$, we define
    \begin{equation*}
        J_{1}\coloneqq[-2S,2S-1],\qquad J_{2}=[y+1,y+2S].
    \end{equation*}
\end{itemize}
Let $J\coloneqq J_{1}\cup J_{2}$. Since $|y|\geqslant\varepsilon q_{n}/10\geqslant 10S$, we have $J_{1}\cap J_{2}=\emptyset$ and $\#J=6S$.

To apply \hyperref[alclasses]{Lemma~\ref*{alclasses}}, we denote $Q\coloneqq2(|\ell|+2)q_{n}$. For $i,j\in J$, we have
\begin{equation*}
    |i-j|,|i+j|\leqslant2(|y|+5S)\leqslant Q.
\end{equation*}
By \eqref{freqlimit},
\begin{equation*}
    \bigg(\frac{Q}{q_{n}}+2\bigg)e^{-G(q_{n})}=(2|\ell|+6)e^{-G(q_{n})}\leqslant\frac{1}{8q_{n}}.
\end{equation*}
By \hyperref[alclasses]{Lemma~\ref*{alclasses}}, we have that for every $i\in J$,
\begin{equation}\label{freqlag}
    \operatorname{Lag}_{i}\leqslant\sum_{\substack{j\in J\setminus\{i\}\\i-j\in q_{n}\mathbb{Z}}}G(i-j)+\sum_{\substack{j\in J\setminus\{i\}\\ i+j\in k+q_{n}\mathbb{Z}}}R(i+j)+o(q_{n}).
\end{equation}

We first estimate $\sum_{j} G(i-j)$. According to the choice of $S$, for distinct $i,j\in J_{1}$ or $i,j\in J_{2}$, we have $0<|i-j|\leqslant 4S<q_{n}$. If $i\in J_{1}$ and $j\in J_{2}$, then
\begin{equation*}
    |i-j+y|\leqslant|i|+|j-y|\leqslant 4S.
\end{equation*}
By \eqref{freqgap} and $S=\lfloor \varepsilon q_{n}/500\rfloor$, we obtain
\begin{equation*}
    \min_{l\in\mathbb{Z}}|i-j-lq_{n}|
        \geqslant\min_{l\in\mathbb{Z}}|y+lq_{n}|-|i-j+y|\geqslant \varepsilon q_{n}/10-4S>0.
\end{equation*}
Thus $i-j\notin q_{n}\mathbb{Z}$ for distinct $i,j\in J$. Consequently,
\begin{equation}\label{freqG}
    \sum_{\substack{j\in J\setminus\{i\}\\i-j\in q_{n}\mathbb{Z}}}G(i-j)=0.
\end{equation}

We next estimate $\sum_{j}R(i+j)$. For $i,j\in J_{1}$, we have $|i+j|\leqslant4S$. Since $4S+|t|<q_{n}$, the condition $i+j\in k+q_{n}\mathbb{Z}$ implies $i+j=t$. For each $i\in J_{1}$, there exists at most one $j\in J_{1}$ satisfying $i+j=t$. Since $\delta(\alpha,\theta)\leqslant\zeta(\alpha,\theta)<\infty$, we have
\begin{equation*}
    R(t)\leqslant \zeta(\alpha,\theta)|t|+O(1)\leqslant C\varepsilon^{2}q_{n}.
\end{equation*}
If $i\in J_{1}$ and $j\in J_{2}$, then
\begin{equation*}
    |i+j-y|\leqslant|i|+|j-y|\leqslant 4S.
\end{equation*}
By \eqref{freqgap} and $S=\lfloor \varepsilon q_{n}/500\rfloor$, we obtain
\begin{equation*}
    \begin{split}
        \min_{l\in\mathbb{Z}}|i+j-t-lq_{n}|&\geqslant\min_{l\in\mathbb{Z}}|y-lq_{n}|-|t|-|i+j-y|\\
        &\geqslant\frac{\varepsilon q_{n}}{10}-\varepsilon^{2}q_{n}-4S>0.
    \end{split}
\end{equation*}
For $i,j\in J_{2}$, we have
\begin{equation*}
    |i+j-2y|\leqslant |i-y|+|j-y|\leqslant 4S.
\end{equation*}
Let $k'\coloneqq (2\ell+1)q_{n}+t\in k+q_{n}\mathbb{Z}$. By the construction of $J_{2}$ and \eqref{freqgap}, one has
\begin{equation*}
    \begin{split}
        2\leqslant|i+j-k'|&=|i+j-2y|+|2y-k'|\\
        &\leqslant4S+q_{n}-2\min\{y-\ell q_{n},(\ell+1)q_{n}-y\}+|t|\\
        &\leqslant4S+q_{n}-\frac{\varepsilon q_{n}}{5}+\varepsilon^{2}q_{n}<q_{n}.
    \end{split}
\end{equation*}
Thus $i+j\notin k+q_{n}\mathbb{Z}$ if $i\in J_{2}$ or $j\in J_{2}$. Hence
\begin{equation}\label{freqR}
    \sum_{\substack{j\in J\setminus\{i\}\\i+j\in k+q_{n}\mathbb{Z}}}R(i+j)\leqslant
    \begin{cases}
        R(t),&i\in J_{1},\\
        0,&i\in J_{2}.
    \end{cases}
\end{equation}

Combining \eqref{freqlag} with \eqref{freqG} and \eqref{freqR}, we have
\begin{equation*}
    \operatorname{Lag}_{i}\leqslant 
    \begin{cases}
        C\varepsilon^{2}q_{n},&i\in J_{1},\\
        \varepsilon^{3}q_{n},&i\in J_{2}.
    \end{cases}
\end{equation*}
Denote $I_{i}=[i-3S+1,i+3S-1]$. By \hyperref[lowlag]{Lemma~\ref*{lowlag}}, there exists $m\in J$ such that
\begin{equation*}
    \log |P_{I_{m}}(E)|\geqslant (6S-1)L-\operatorname{Lag}_{m}-C\log q_{n}.
\end{equation*}
Write $I_{m}=[x_{1},x_{2}]$.
Let $x_{1}'=x_{1}-1$ and $x_{2}'=x_{2}+1$. For any $x\in I_{m}$,
\begin{equation*}
    |\phi(x)|\leqslant \sum_{i=1,2}e^{-L|x-x_{i}|+\operatorname{Lag}_{m}+C\varepsilon^{3} q_{n}}|\phi(x_{i}')|.
\end{equation*}

If $m\in J_{1}$, then $0\in I_{m}$ and
\begin{equation*}
    \begin{split}
        x_{1}'&=m-3S\in [-5S, -S-1],\\
        x_{2}'&=m+3S\in [S,5S-1].
    \end{split}
\end{equation*}
We have $S\leqslant |x_{i}'|\leqslant 5S$.
Since $|\phi(x_{i}')|\leqslant C(1+|x_{i}'|)$, one has, as $q_{n}\to\infty$,
\begin{equation*}
    |\phi(0)|\leqslant  \sum_{i=1,2}e^{-L|x_{i}|+C\varepsilon^{2} q_{n}}|\phi(x_{i}')| \leqslant C(1+5S)e^{-LS+C\varepsilon^{2} q_{n}}\to 0,
\end{equation*}
which contradicts $\phi(0)=1$. Hence $m\in J_{2}$.

By the construction of $J_{2}$, we have
\begin{equation*}
    \begin{split}
        x_{1}'&=m-3S\in [y-5S,y-S],\\
        x_{2}'&=m+3S\in [y+S,y+5S].
    \end{split}
\end{equation*}
Thus $y\in I_{m}$ and $\min\{y-x_{1},x_{2}-y\}\geqslant S-1\geqslant(6S-1)/40$ for sufficiently large $q_{n}$. Thus
\begin{equation*}
    |G_{[x_{1},x_{2}]}(y,x_{i})|\leqslant e^{-L(|y-x_{i}|)+C\varepsilon^{3}q_{n}}<e^{-(L-\varepsilon)|y-x_{i}|},\qquad i=1,2.
\end{equation*}
Thus every $y$ in $[\ell q_{n}+\varepsilon q_{n}/10,(\ell+1)q_{n}-\varepsilon q_{n}/10]$ is $(L-\varepsilon,6S-1)$-regular.

Apply \hyperref[alblock]{Theorem~\ref*{alblock}} with $y_{1}=\ell q_{n}$, $y_{2}=(\ell+1)q_{n}$, and $\gamma=\varepsilon/10$. Then $K=y_{2}-y_{1}=q_{n}$. Thus every $y\in [y_{1}+\gamma K,y_{2}-\gamma K]$ is $(L-\varepsilon, 6S-1)$-regular. Moreover, for sufficiently large $q_{n}$,
\begin{equation*}
    \frac{\gamma K}{20}=\frac{\varepsilon q_{n}}{200}<6S-1
    \leqslant \frac{\varepsilon q_{n}}{20}
    \leqslant\frac{1}{2}\min\{y-y_{1},y_{2}-y\}.
\end{equation*}
The endpoint suprema have radius $\varepsilon q_{n}$. By \eqref{radtrans} and \hyperref[alblock]{Theorem~\ref*{alblock}}, we have
\begin{equation*}
    \begin{split}
        |\phi(y)|&\leqslant C_{\varepsilon}e^{(L+\varepsilon)\varepsilon q_{n}}\max\big\{r_{\ell}e^{-(L-\varepsilon)(y-y_{1}-3\gamma K)},r_{\ell+1}e^{-(L-\varepsilon)(y_{2}-y-3\gamma K)}\big\}\\
        &\leqslant r_{\ell}e^{-(L-\varepsilon)(y-\ell q_{n}-10\varepsilon q_{n})}+r_{\ell+1}e^{-(L-\varepsilon)((\ell+1)q_{n}-y-10\varepsilon q_{n})},
    \end{split}
\end{equation*}
for every $y\in [\ell q_{n}+\varepsilon q_{n},(\ell+1)q_{n}-\varepsilon q_{n}]$. This proves \eqref{freqint}.

Now suppose that $\max_{|z|\leqslant (|\ell|+1)q_{n}} R(z)\leqslant \varepsilon^{2}q_{n}$ holds. By the first case we may assume $\hat{k}>\varepsilon q_{n}$. Fix $y\in [\ell q_{n},(\ell+1)q_{n}]$. By \eqref{radtrans}, if $\min\{y-\ell q_{n},(\ell+1)q_{n}-y\}\leqslant\varepsilon q_{n}$, then
\begin{equation*}
    |\phi(y)|\leqslant r_{\ell}e^{-(L-\varepsilon)(y-\ell q_{n}-10\varepsilon q_{n})}+r_{\ell+1}e^{-(L-\varepsilon)((\ell+1)q_{n}-y-10\varepsilon q_{n})}.
\end{equation*}
If $\hat{k}\leqslant4\varepsilon q_{n}$, then \eqref{radtrans} gives $r_{\ell+\eta}\leqslant C_{\varepsilon}e^{(L+\varepsilon)(1+10\varepsilon)\hat{k}}r_{\ell}$ when $k=\hat{k}$, and the same bound with $r_{\ell+1}$ when $q_{n}-k=\hat{k}$. Since
\begin{equation*}
    \log(2+2C_{\varepsilon})+(L+\varepsilon)(1+10\varepsilon)\hat{k}+(L-\varepsilon)(\hat{k}+\varepsilon q_{n})\leqslant10(L-\varepsilon)\varepsilon q_{n}
\end{equation*}
for sufficiently small fixed $\varepsilon$ and sufficiently large $q_{n}$, \hyperref[albetween]{Proposition~\ref*{albetween}} and the triangle inequality give \eqref{freqint}.

Suppose that $\hat{k}>4\varepsilon q_{n}$. We consider every $y$ satisfying $|y-k-\ell q_{n}|\leqslant10\varepsilon\hat{k}$. Let $S\coloneqq\lfloor\hat{k}/6\rfloor$. Choose $k'\in k+q_{n}\mathbb{Z}$ nearest to $2y$, so that $|2y-k'|\leqslant q_{n}/2$.
\begin{itemize}
    \item If $2y\leqslant k'$, we define
    \begin{equation*}
        J_{1}\coloneqq[-2S,2S-1],\qquad J_{2}=[y-2S,y-1].
    \end{equation*}
    \item If $2y>k'$, we define
    \begin{equation*}
        J_{1}\coloneqq[-2S,2S-1],\qquad J_{2}=[y+1,y+2S].
    \end{equation*}
\end{itemize}
Let $J\coloneqq J_{1}\cup J_{2}$. The distance from $y$ to $q_{n}\mathbb{Z}$ is at least $(1-10\varepsilon)\hat{k}>4S$. In particular, $|y|>4S$, so $J_{1}\cap J_{2}=\emptyset$ and $\#J=6S$.

To apply \hyperref[alclasses]{Lemma~\ref*{alclasses}}, let $Q\coloneqq2(|\ell|+1)q_{n}$. Since $J_{2}\subseteq[\ell q_{n},(\ell+1)q_{n}]$ and $|i|\leqslant2S$ for $i\in J_{1}$, we have $|i-j|,|i+j|\leqslant Q$ for $i,j\in J$. By \eqref{freqlimit},
\begin{equation*}
    \frac{Q}{q_{n}}+1=2|\ell|+3\leqslant\frac{q_{n+1}}{10q_{n}}.
\end{equation*}
Thus \hyperref[alclasses]{Lemma~\ref*{alclasses}} gives \eqref{freqlag} for this choice of $J$.

We first estimate the frequency sum. For distinct $i,j$ in the same interval, $0<|i-j|\leqslant4S<q_{n}$. If $i\in J_{1}$ and $j\in J_{2}$, then $|i-j+y|\leqslant4S$ and
\begin{equation*}
    \min_{l\in\mathbb{Z}}|i-j-lq_{n}|
    \geqslant\min_{l\in\mathbb{Z}}|y-lq_{n}|-4S
    \geqslant(1-10\varepsilon)\hat{k}-4S>0.
\end{equation*}
Hence the frequency sum in \eqref{freqlag} is zero for every $i\in J$.

We next estimate the phase sum. For $i,j\in J_{2}$, the choice of $J_{2}$ gives
\begin{equation*}
    2\leqslant |i+j-k'|=|i+j-2y|+|2y-k'|
    \leqslant4S+\frac{q_{n}}{2}<q_{n}.
\end{equation*}
Thus $i+j\notin k+q_{n}\mathbb{Z}$. For $i,j\in J_{1}$, we have $|i+j|\leqslant4S$. For $i\in J_{1}$ and $j\in J_{2}$, we have $|i+j-y|\leqslant4S$, so $i+j\in[\ell q_{n},(\ell+1)q_{n}]$. In both cases $|i+j|\leqslant(|\ell|+1)q_{n}$, and hence $R(i+j)\leqslant\varepsilon^{2}q_{n}$ by the phase height assumption. For fixed $i$, the indices $j$ with $i+j\in k+q_{n}\mathbb{Z}$ belong to a single residue class modulo $q_{n}$. Each of $J_{1}$ and $J_{2}$ therefore contains at most one such $j$. It follows from \eqref{freqlag} that
\begin{equation*}
    \operatorname{Lag}_{i}\leqslant
    \begin{cases}
        2\varepsilon^{2}q_{n}+o(q_{n}),&i\in J_{1},\\
        \varepsilon^{2}q_{n}+o(q_{n}),&i\in J_{2}.
    \end{cases}
\end{equation*}

Denote $I_{i}=[i-3S+1,i+3S-1]$. By \hyperref[lowlag]{Lemma~\ref*{lowlag}}, there exists $m\in J$ such that
\begin{equation*}
    \log|P_{I_{m}}(E)|\geqslant(6S-1)L-\operatorname{Lag}_{m}-\log(6S).
\end{equation*}
Write $I_{m}=[x_{1},x_{2}]$ and let $x_{1}'=x_{1}-1$, $x_{2}'=x_{2}+1$. By \eqref{algreen}, for sufficiently large $q_{n}$,
\begin{equation*}
    |G_{I_{m}}(x,x_{i})|\leqslant e^{-L|x-x_{i}'|+3\varepsilon^{2}q_{n}},
    \qquad x\in I_{m},\quad i=1,2.
\end{equation*}
If $m\in J_{1}$, then $0\in I_{m}$ and $S\leqslant|x_{i}'|\leqslant5S$. By Green's formula at $0$ and \eqref{alphi},
\begin{equation*}
    1=|\phi(0)|\leqslant2C_{\phi}(1+5S)e^{-LS+3\varepsilon^{2}q_{n}}\to0
\end{equation*}
for sufficiently small fixed $\varepsilon$, since $S\geqslant2\varepsilon q_{n}/3-1$. Hence $m\in J_{2}$. Then $|m-y|\leqslant2S$, so $y\in I_{m}$ and $S\leqslant|y-x_{i}'|\leqslant5S$ for $i=1,2$. Since $10\varepsilon\hat{k}<S$ and $5S+10\varepsilon\hat{k}<\hat{k}$, we have
\begin{equation*}
    \ell q_{n}\leqslant x_{1}'<k+\ell q_{n}<x_{2}'\leqslant(\ell+1)q_{n}.
\end{equation*}
Applying \hyperref[albetween]{Proposition~\ref*{albetween}} at $x_{1}',x_{2}'$ we get that $|y-x_{i}'|+|x_{i}'-k-\ell q_{n}|\geqslant2S-10\varepsilon\hat{k}$ for $i=1,2$. By Green's formula, we have
\begin{equation*}
    \begin{split}
        r_{\ell+\eta}&\leqslant e^{3\varepsilon^{2}q_{n}+(L-\varepsilon)(\varepsilon q_{n}+10\varepsilon\hat{k})}\big(e^{-(L-\varepsilon)k}r_{\ell}
        +2e^{-2(L-\varepsilon)S}r_{\ell+\eta}+e^{-(L-\varepsilon)(q_{n}-k)}r_{\ell+1}\big).
    \end{split}
\end{equation*}
Since $2S-10\varepsilon\hat{k}-\varepsilon q_{n}\geqslant\varepsilon q_{n}/4$ for sufficiently small fixed $\varepsilon$ and sufficiently large $q_{n}$,  one has
\begin{equation*}
    e^{3\varepsilon^{2}q_{n}+(L-\varepsilon)(\varepsilon q_{n}+10\varepsilon\hat{k})}2e^{-2(L-\varepsilon)S}\leqslant \frac{1}{2}.
\end{equation*}
By $\hat{k}\leqslant q_{n}/2$, we obtain
\begin{equation*}
    r_{\ell+\eta}\leqslant e^{7(L-\varepsilon)\varepsilon q_{n}}\big(e^{-(L-\varepsilon)k}r_{\ell}+e^{-(L-\varepsilon)(q_{n}-k)}r_{\ell+1}\big).
\end{equation*}
For every $y\in[\ell q_{n},(\ell+1)q_{n}]$, applying \hyperref[albetween]{Proposition~\ref*{albetween}} gives
\begin{equation*}
    |\phi(y)|\leqslant2e^{8(L-\varepsilon)\varepsilon q_{n}}\big(r_{\ell}e^{-(L-\varepsilon)(y-\ell q_{n})}+r_{\ell+1}e^{-(L-\varepsilon)((\ell+1)q_{n}-y)}\big).
\end{equation*}
This proves \eqref{freqint}.
\end{proof}

\subsubsection{Resonant steps}
\begin{proposition}\label{alfreq}
Suppose that $L>\zeta(\alpha,\theta)>0$. Let $\varepsilon>0$ be sufficiently small. Assume that $\ell\neq 0$ and
\begin{equation}\label{freqrecwindow}
    (|\ell|+1)\leqslant 10^{-2}\frac{q_{n+1}}{q_{n}}.
\end{equation}
Assume that
\begin{equation*}
    \max_{|z|\leqslant(2|\ell|+1)q_{n}}R(z)\leqslant\varepsilon^{2}q_{n}.
\end{equation*}
For sufficiently large $q_{n}$,
\begin{equation}\label{freqrec}
    r_{\ell}\leqslant
    e^{-(L-\zeta(\alpha,\theta)-C\varepsilon) q_{n}}
    (r_{\ell-1}+r_{\ell+1}).
\end{equation}
\end{proposition}

\begin{proof}
Let $S\coloneqq\lfloor q_{n}/2\rfloor$. Define two intervals
\begin{equation*}
    \begin{split}
        J_{1}&=[-S,q_{n}-1-S],\\
        J_{2}&=[\ell q_{n}-S,\ell q_{n}+q_{n}-1-S].
    \end{split}
\end{equation*}
Let $J\coloneqq J_{1}\cup J_{2}$. Since $\ell\neq0$, we have
$J_{1}\cap J_{2}=\emptyset$ and $\#J=2q_{n}$.

To apply \hyperref[alclasses]{Lemma~\ref*{alclasses}}, we let
$Q\coloneqq(2|\ell|+1)q_{n}$. For any $i,j\in J$, we have
\begin{equation*}
    |i-j|,|i+j|\leqslant(2|\ell|+1)q_{n}=Q.
\end{equation*}
Moreover,
\begin{equation*}
    \bigg(\frac{Q}{q_{n}}+1\bigg)
    =2|\ell|+2
    \leqslant 10^{-1}\frac{q_{n+1}}{q_{n}}.
\end{equation*}
By \hyperref[alclasses]{Lemma~\ref*{alclasses}}, for any $i\in J$,
\begin{equation}\label{freqlagrange}
    \operatorname{Lag}_{i}
    \leqslant
    \sum_{\substack{j\in J\setminus\{i\}\\ i-j\in q_{n}\mathbb{Z}}}G(i-j)
    +\sum_{\substack{j\in J\setminus\{i\}\\ i+j\in k+q_{n}\mathbb{Z}}}R(i+j)
    +o(q_{n}).
\end{equation}

We first estimate $\sum_{j}G(i-j)$. If $i\neq j$ belong to the same
interval $J_{1}$ or $J_{2}$, then $0<|i-j|\leqslant q_{n}-1$.
If $i\in J_{1}$ and $j\in J_{2}$, then
\begin{equation*}
    |i-j+\ell q_{n}|\leqslant q_{n}-1.
\end{equation*}
Thus $i-j\in q_{n}\mathbb{Z}$ implies $j=i+\ell q_{n}$.
Conversely, for every $i\in J_{1}$, this $j$ belongs to $J_{2}$.
Similarly, for $i\in J_{2}$, the only such $j$ is
$i-\ell q_{n}\in J_{1}$. Consequently,
\begin{equation*}
    \sum_{\substack{j\in J\setminus\{i\}\\i-j\in q_{n}\mathbb{Z}}}
    G(i-j)=G(\ell q_{n}).
\end{equation*}
By \eqref{freqrecwindow},
$|\ell|\,\|q_{n}\alpha\|_{\mathbb{R}/\mathbb{Z}}<1/2$.
By
\hyperref[marginal]{Proposition~\ref*{marginal}}, for sufficiently large $q_{n}$,
\begin{equation*}
    G(\ell q_{n})=G(q_{n})-\log|\ell|
    \leqslant G(q_{n})
    \leqslant\big(\zeta(\alpha,\theta)+\varepsilon^{2}\big)q_{n}.
\end{equation*}

We next estimate $\sum_{j}R(i+j)$. For each $i\in J$, the condition
$i+j\in k+q_{n}\mathbb{Z}$ implies $j\equiv k-i\pmod{q_{n}}$.
Since each of $J_{1}$ and $J_{2}$ contains $q_{n}$ consecutive integers,
each interval contains at most one such $j$. Since
$|i+j|\leqslant(2|\ell|+1)q_{n}$, we have
\begin{equation*}
    \sum_{\substack{j\in J\setminus\{i\}\\i+j\in k+q_{n}\mathbb{Z}}}R(i+j)
    \leqslant2\max_{|z|\leqslant(2|\ell|+1)q_{n}}R(z)
    \leqslant2\varepsilon^{2}q_{n}.
\end{equation*}
By \eqref{freqlagrange}, we obtain that for every $i\in J$,
\begin{equation*}
    \operatorname{Lag}_{i}
    \leqslant\zeta(\alpha,\theta)q_{n}+4\varepsilon^{2}q_{n}.
\end{equation*}

Applying \hyperref[lowlag]{Lemma~\ref*{lowlag}} with $\#J-1=2q_{n}-1$,
there exists $m\in J$ such that, for
$I_{m}=[m-q_{n}+1,m+q_{n}-1]\eqqcolon[x_{1},x_{2}]$,
\begin{equation*}
    \begin{split}
        \log|P_{I_{m}}(E)|
        &\geqslant(2q_{n}-1)L-\operatorname{Lag}_{m}-\log(2q_{n})\\
        &\geqslant(2q_{n}-1)L-\zeta(\alpha,\theta)q_{n}
        -C\varepsilon^{2}q_{n}.
    \end{split}
\end{equation*}
By Green's formula and \eqref{algreen},
for $x\in I_{m}$, we have
\begin{equation}\label{freqgreen}
    \begin{split}
        |\phi(x)|
        &\leqslant
        |G_{I_{m}}(x,x_{1})|\,|\phi(x_{1}-1)|
        +|G_{I_{m}}(x,x_{2})|\,|\phi(x_{2}+1)|\\
        &\leqslant
        \sum_{i=1,2}
        e^{\zeta(\alpha,\theta)q_{n}-L|x-x_{i}|+C\varepsilon^{2}q_{n}}
        |\phi(x_{i}')|,
    \end{split}
\end{equation}
where $x_{1}'=x_{1}-1=m-q_{n}$ and $x_{2}'=x_{2}+1=m+q_{n}$.


We first assume that $m\in J_{1}$. Then $0\in I_{m}$.

\textbf{Case 1: $m\in J_{1}\cap[-\infty,-1]$.} Then
\begin{equation*}
    \begin{split}
        x_{1}'&=m-q_{n}\in[-3q_{n}/2,-q_{n}],\\
        x_{2}'&=m+q_{n}\in[q_{n}/2,q_{n}].
    \end{split}
\end{equation*}
Thus by the transfer matrix upper bound at $-q_{n}$ and
\hyperref[alfreqint]{Proposition~\ref*{alfreqint}},
\begin{equation*}
    \begin{split}
        |\phi(x_{1}')|
        &\leqslant r_{-1}e^{L(-q_{n}-x_{1}')+C\varepsilon q_{n}},\\
        |\phi(x_{2}')|
        &\leqslant r_{0}e^{-(L-\varepsilon)(x_{2}'-10\varepsilon q_{n})}
        +r_{1}e^{-(L-\varepsilon)(q_{n}-x_{2}'-10\varepsilon q_{n})}.
    \end{split}
\end{equation*}
Combining \eqref{freqgreen} with $x_{1}'\leqslant-q_{n}$ and
$2x_{2}'\geqslant q_{n}$, one has, as $n\to\infty$,
\begin{equation*}
    \begin{split}
        |\phi(0)|
        &\leqslant e^{-(L-\zeta(\alpha,\theta)-C\varepsilon)q_{n}}
        (r_{-1}+r_{0}+r_{1})\\
        &\leqslant C(1+2q_{n})
        e^{-(L-\zeta(\alpha,\theta)-C\varepsilon)q_{n}}\to0,
    \end{split}
\end{equation*}
which contradicts $\phi(0)=1$.

\textbf{Case 2: $m\in J_{1}\cap[0,0]$.} Then $x_{1}'=-q_{n}$ and $x_{2}'=q_{n}$.
By the definitions of $r_{-1}$ and $r_{1}$, we have
\begin{equation*}
    |\phi(x_{1}')|\leqslant r_{-1},\qquad
    |\phi(x_{2}')|\leqslant r_{1}.
\end{equation*}
Combining this with \eqref{freqgreen}, one has, as $n\to\infty$,
\begin{equation*}
    \begin{split}
        |\phi(0)|
        &\leqslant e^{-(L-\zeta(\alpha,\theta)-C\varepsilon)q_{n}}
        (r_{-1}+r_{1})\\
        &\leqslant C(1+2q_{n})
        e^{-(L-\zeta(\alpha,\theta)-C\varepsilon)q_{n}}\to0,
    \end{split}
\end{equation*}
which contradicts $\phi(0)=1$.

\textbf{Case 3: $m\in J_{1}\cap[1,\infty]$.} Then
\begin{equation*}
    \begin{split}
        x_{1}'&=m-q_{n}\in[-q_{n},-q_{n}/2],\\
        x_{2}'&=m+q_{n}\in[q_{n},3q_{n}/2].
    \end{split}
\end{equation*}
Thus by \hyperref[alfreqint]{Proposition~\ref*{alfreqint}} and
the transfer matrix upper bound at $q_{n}$,
\begin{equation*}
    \begin{split}
        |\phi(x_{1}')|
        &\leqslant r_{-1}e^{-(L-\varepsilon)(x_{1}'+q_{n}-10\varepsilon q_{n})}
        +r_{0}e^{-(L-\varepsilon)(-x_{1}'-10\varepsilon q_{n})},\\
        |\phi(x_{2}')|
        &\leqslant r_{1}e^{L(x_{2}'-q_{n})+C\varepsilon q_{n}}.
    \end{split}
\end{equation*}
Combining \eqref{freqgreen} with $-2x_{1}'\geqslant q_{n}$ and
$x_{2}'\geqslant q_{n}$, one has, as $n\to\infty$,
\begin{equation*}
    \begin{split}
        |\phi(0)|
        &\leqslant e^{-(L-\zeta(\alpha,\theta)-C\varepsilon)q_{n}}
        (r_{-1}+r_{0}+r_{1})\\
        &\leqslant C(1+2q_{n})
        e^{-(L-\zeta(\alpha,\theta)-C\varepsilon)q_{n}}\to0,
    \end{split}
\end{equation*}
which contradicts $\phi(0)=1$.

It follows from \textbf{Case 1}, \textbf{Case 2} and \textbf{Case 3}
that $m\in J_{2}$.

Fix $x$ with $|x-\ell q_{n}|\leqslant10\varepsilon\hat{k}$.
Since $|m-\ell q_{n}|\leqslant q_{n}/2$ and $10\varepsilon<1/2$,
we have $x\in I_{m}$ for sufficiently large $n$.

\textbf{Case 1': $m\in J_{2}\cap[-\infty,\ell q_{n}-1]$.} Then
\begin{equation*}
    \begin{split}
        x_{1}'&=m-q_{n}\in[\ell q_{n}-3q_{n}/2,(\ell-1)q_{n}],\\
        x_{2}'&=m+q_{n}\in[\ell q_{n}+q_{n}/2,(\ell+1)q_{n}].
    \end{split}
\end{equation*}
Thus by the transfer matrix upper bound at $(\ell-1)q_{n}$ and
\hyperref[alfreqint]{Proposition~\ref*{alfreqint}},
\begin{equation*}
    \begin{split}
        |\phi(x_{1}')|
        &\leqslant r_{\ell-1}
        e^{L((\ell-1)q_{n}-x_{1}')+C\varepsilon q_{n}},\\
        |\phi(x_{2}')|
        &\leqslant r_{\ell}
        e^{-(L-\varepsilon)(x_{2}'-\ell q_{n}-10\varepsilon q_{n})}
        +r_{\ell+1}
        e^{-(L-\varepsilon)((\ell+1)q_{n}-x_{2}'-10\varepsilon q_{n})}.
    \end{split}
\end{equation*}
Combining \eqref{freqgreen} with $x_{1}'\leqslant(\ell-1)q_{n}$,
$2(x_{2}'-\ell q_{n})\geqslant q_{n}$ and
$|x-\ell q_{n}|\leqslant10\varepsilon\hat{k}$, one has
\begin{equation*}
    |\phi(x)|\leqslant
    e^{-(L-\zeta(\alpha,\theta)-C\varepsilon)q_{n}}
    (r_{\ell-1}+r_{\ell}+r_{\ell+1}).
\end{equation*}

\textbf{Case 2': $m\in J_{2}\cap[\ell q_{n},\ell q_{n}]$.} Then $x_{1}'=(\ell-1)q_{n}$
and $x_{2}'=(\ell+1)q_{n}$. By the definitions of
$r_{\ell-1}$ and $r_{\ell+1}$, we have
\begin{equation*}
    |\phi(x_{1}')|\leqslant r_{\ell-1},\qquad
    |\phi(x_{2}')|\leqslant r_{\ell+1}.
\end{equation*}
Combining \eqref{freqgreen} with
$|x-\ell q_{n}|\leqslant10\varepsilon\hat{k}$, one has
\begin{equation*}
    |\phi(x)|\leqslant
    e^{-(L-\zeta(\alpha,\theta)-C\varepsilon)q_{n}}
    (r_{\ell-1}+r_{\ell+1}).
\end{equation*}

\textbf{Case 3': $m\in J_{2}\cap[\ell q_{n}+1,\infty]$.} Then
\begin{equation*}
    \begin{split}
        x_{1}'&=m-q_{n}\in[(\ell-1)q_{n},\ell q_{n}-q_{n}/2],\\
        x_{2}'&=m+q_{n}\in[(\ell+1)q_{n},\ell q_{n}+3q_{n}/2].
    \end{split}
\end{equation*}
Thus by \hyperref[alfreqint]{Proposition~\ref*{alfreqint}} and
the transfer matrix upper bound at $(\ell+1)q_{n}$,
\begin{equation*}
    \begin{split}
        |\phi(x_{1}')|
        &\leqslant r_{\ell-1}
        e^{-(L-\varepsilon)(x_{1}'-(\ell-1)q_{n}-10\varepsilon q_{n})}
        +r_{\ell}
        e^{-(L-\varepsilon)(\ell q_{n}-x_{1}'-10\varepsilon q_{n})},\\
        |\phi(x_{2}')|
        &\leqslant r_{\ell+1}
        e^{L(x_{2}'-(\ell+1)q_{n})+C\varepsilon q_{n}}.
    \end{split}
\end{equation*}
Combining \eqref{freqgreen} with $2(\ell q_{n}-x_{1}')\geqslant q_{n}$,
$x_{2}'\geqslant(\ell+1)q_{n}$ and
$|x-\ell q_{n}|\leqslant10\varepsilon\hat{k}$, one has
\begin{equation*}
    |\phi(x)|\leqslant
    e^{-(L-\zeta(\alpha,\theta)-C\varepsilon)q_{n}}
    (r_{\ell-1}+r_{\ell}+r_{\ell+1}).
\end{equation*}

Combining \textbf{Case 1'}, \textbf{Case 2'} and \textbf{Case 3'}
and taking the supremum over $|x-\ell q_{n}|\leqslant10\varepsilon\hat{k}$,
one has
\begin{equation*}
    r_{\ell}\leqslant
    e^{-(L-\zeta(\alpha,\theta)-C\varepsilon)q_{n}}
    (r_{\ell-1}+r_{\ell}+r_{\ell+1}).
\end{equation*}
Since $L>\zeta(\alpha,\theta)$, for sufficiently small $\varepsilon$
and sufficiently large $n$,
\begin{equation*}
    e^{-(L-\zeta(\alpha,\theta)-C\varepsilon)q_{n}}\leqslant\frac{1}{2}.
\end{equation*}
Absorbing the $r_{\ell}$ term and increasing $C$, one has
\begin{equation*}
    r_{\ell}\leqslant
    e^{-(L-\zeta(\alpha,\theta)-C\varepsilon)q_{n}}
    (r_{\ell-1}+r_{\ell+1}).
\end{equation*}
This finishes the proof.
\end{proof}

\begin{proposition}\label{alweak}
Suppose that $0<b<L\min\{\eta,1-\eta\}$ and
\begin{equation*}
    (|\ell|+1)\leqslant 10^{-2}\frac{q_{n+1}}{q_{n}}.
\end{equation*}
Fix sufficiently small $\varepsilon>0$. If $R(k+\ell q_{n})\leqslant bq_{n}+o(q_{n})$, for sufficiently large $q_{n}$,
\begin{equation*}
    r_{\ell+\eta}\leqslant e^{bq_{n}+C\varepsilon q_{n}}\big(r_{\ell}e^{-Lk}+r_{\ell+1}e^{-L(q_{n}-k)}\big).
\end{equation*}
If $L\hat{k}/q_{n}-b$ has a fixed positive lower bound, then
\begin{equation*}
    r_{\ell+\eta}\leqslant e^{bq_{n}+10L\varepsilon\hat{k}+o(q_{n})}\big(r_{\ell}e^{-Lk}+r_{\ell+1}e^{-L(q_{n}-k)}\big).
\end{equation*}
\end{proposition}

\begin{proof}
Let $\kappa\in\mathbb{R}$ be such that 
\begin{equation}\label{kappa1}
    \frac{b}{L}<2\kappa<\min\{\eta,1-\eta\}.
\end{equation}
Fix sufficiently small $0<\varepsilon<\kappa/20$ and denote by $\gamma\coloneqq\log|\lambda|-\varepsilon>0$.

Let $S\coloneqq\lfloor\kappa q_{n}\rfloor$. Define two intervals
\begin{equation*}
    \begin{split}
        J_{1}&=[-S,S-1],\\
        J_{2}&=[k+\ell q_{n}-S,k+\ell q_{n}+S-1].
    \end{split}
\end{equation*}
Let $J\coloneqq J_{1}\cup J_{2}$. By \eqref{kappa1} and $\eta=k/q_{n}$, we have 
\begin{equation*}
    \frac{\min \{k,q_{n}-k\}}{q_{n}}=\min\{\eta,1-\eta\}>2\kappa.
\end{equation*}
Thus for sufficiently large $n$,
\begin{equation}\label{ineqSk}
    2S\leqslant 2\kappa q_{n}<\min \{k,q_{n}-k\},
\end{equation}
which means $J_{1}\cap J_{2}=\emptyset$ and $\#J=4S$.

To apply \hyperref[alclasses]{Lemma~\ref*{alclasses}}, we let $Q\coloneqq 2(|\ell|+1)q_{n}$. For any $m,j\in J$, we have
\begin{equation*}
    |m-j|,|m+j|\leqslant 2|\ell| q_{n}+2k+2S\leqslant Q.
\end{equation*}
Moreover,
\begin{equation*}
    \bigg(\frac{Q}{q_{n}}+1\bigg)=2|\ell|+3\leqslant  10^{-1}\frac{q_{n+1}}{q_{n}}.
\end{equation*}
Since $R(k)=R_{*}(q_{n})$, $J$ consists of two intervals and $\#J=O(q_{n})$, all hypotheses of \hyperref[alclasses]{Lemma~\ref*{alclasses}} hold. Therefore, for $m\in J$,
\begin{equation}\label{wlag}
    \operatorname{Lag}_{m}\leqslant\sum_{\substack{j\in J\setminus\{m\}\\m-j\in q_{n}\mathbb{Z}}}G(m-j)+\sum_{\substack{j\in J\setminus\{m\}\\m+j\in k+q_{n}\mathbb{Z}}}R(m+j)+o(q_{n}).
\end{equation}

We first estimate $\sum_{j}G(m-j)$. If $m\neq j$ belong to the same interval $J_{1}$ or $J_{2}$, then $0<|m-j|<2S<q_{n}$. If $m\in J_{1}$ and $j\in J_{2}$, then
\begin{equation*}
    |m-j+k+\ell q_{n}|\leqslant2S.
\end{equation*}
Combining this with \eqref{ineqSk}, one has
\begin{equation*}
    \begin{split}
        \min_{s\in\mathbb{Z}}|m-j-sq_{n}|&\geqslant \min_{s\in\mathbb{Z}}|k+(\ell+s)q_{n}|-|m-j+(k+\ell q_{n})|\\
        &\geqslant\min\{k,q_{n}-k\}-2S>0.
    \end{split}
\end{equation*}
Thus $m-j\notin q_{n}\mathbb{Z}$ for distinct $m,j\in J$. Consequently,
\begin{equation*}
    \sum_{\substack{j\in J\setminus\{m\}\\m-j\in q_{n}\mathbb{Z}}}G(m-j)=0.
\end{equation*}

We next estimate $\sum_{j}R(m+j)$. If $m,j\in J_{1}$, then $|m+j|\leqslant 2S$. Thus by \eqref{ineqSk},
\begin{equation*}
    \begin{split}
        \min_{s\in\mathbb{Z}}|m+j-(k+sq_{n})|&\geqslant\min_{s\in\mathbb{Z}}|k+sq_{n}|-|m+j|\\
        &\geqslant \min \{k,q_{n}-k\}-2S>0.
    \end{split}
\end{equation*}
Thus $m+j\notin k+q_{n}\mathbb{Z}$. If $m,j\in J_{2}$, then $|m+j-2(k+\ell q_{n})|\leqslant 2S$. Thus by \eqref{ineqSk} again,
\begin{equation*}
    \begin{split}
        \min_{s\in\mathbb{Z}}|m+j-(k+sq_{n})|&\geqslant\min_{s\in\mathbb{Z}}|k+(2\ell-s)q_{n}|-|m+j-2(k+\ell q_{n})|\\
        &\geqslant \min \{k,q_{n}-k\}-2S>0.
    \end{split}
\end{equation*}
Thus $m+j\notin k+q_{n}\mathbb{Z}$. If $m\in J_{1}$ and $j\in J_{2}$, then $|m+j-(k+\ell q_{n})|\leqslant2S<q_{n}$. Consequently, $m+j\in k+q_{n}\mathbb{Z}$ implies $m+j=k+\ell q_{n}$, which implies that there exists at most one $j$ for each $m$. Therefore,
\begin{equation*}
    \sum_{\substack{j\in J\setminus\{m\}\\m+j\in k+q_{n}\mathbb{Z}}}R(m+j)\leqslant R(k+\ell q_{n}).
\end{equation*}
By \eqref{wlag}, we obtain
\begin{equation*}
    \operatorname{Lag}_{m}\leqslant R(k+\ell q_{n})+o(q_{n})\leqslant bq_{n}+\frac{\varepsilon^{2}q_{n}}{4},\qquad m\in J.
\end{equation*}
Increase the threshold for $n$ so that $\log(4S)\leqslant\varepsilon^{2}q_{n}/4$ and the uniform error in the determinant numerator bound is at most $\varepsilon^{2}q_{n}/2$.

Applying \hyperref[lowlag]{Lemma~\ref*{lowlag}}, there exists $m\in J$ such that, for $I_{m}=[m-2S+1,m+2S-1]\eqqcolon [x_{1},x_{2}]$,
\begin{equation*}
    \begin{split}
        \log|P_{I_{m}}(E)|&\geqslant(4S-1)\log|\lambda|-\operatorname{Lag}_{m}-\log(4S)\\
        &\geqslant(4S-1)\log|\lambda|-bq_{n}-\frac{\varepsilon^{2}q_{n}}{2}.
    \end{split}
\end{equation*}
By Green's formula and \eqref{algreen}, for $x\in I_{m}$, we have
\begin{equation}\label{weakg}
    \begin{split}
        |\phi(x)|
        &\leqslant|G_{I_{m}}(x,x_{1})|\,|\phi(x_{1}-1)|+|G_{I_{m}}(x,x_{2})|\,|\phi(x_{2}+1)|\\
        &\leqslant\sum_{i=1,2}e^{bq_{n}-(\log|\lambda|)|x-x_{i}|+\varepsilon^{2}q_{n}}|\phi(x_{i}')|,
    \end{split}
\end{equation}
where $x_{1}'=x_{1}-1$ and $x_{2}'=x_{2}+1$.

For any $y\in \{x_{1}', x_{2}'\}$, we denote $s\coloneqq\lfloor y/q_{n}\rfloor$ and thus $y\in [sq_{n}, (s+1)q_{n}]$. Since $m\in J$, we have 
\begin{equation*}
    |s|q_{n}\leqslant|y|+q_{n}\leqslant|k+\ell q_{n}|+3S+q_{n}\leqslant|k+\ell q_{n}|+3q_{n}.
\end{equation*}
Hence
\begin{equation*}
    (2|s|+6)e^{-G(q_{n})}\leqslant\bigg(\frac{2|k+\ell q_{n}|}{q_{n}}+12\bigg)e^{-G(q_{n})}\leqslant\frac{1}{8q_{n}}.
\end{equation*}
Since $|s|\leqslant|\ell|+3$, we have $10(2|s|+3)q_{n}\leqslant100(|\ell|+1)q_{n}\leqslant q_{n+1}$. This gives \eqref{limitQ} with $Q=2(|s|+1)q_{n}$ in both interval estimates of \hyperref[albetween]{Proposition~\ref*{albetween}}, so these estimates apply at both exterior sites. For fixed $\varepsilon>0$, we absorb $\varepsilon^{2}q_{n}+o(q_{n})$ into $C\varepsilon q_{n}$ below for sufficiently large $n$.
We first assume that $m\in J_{1}$. Then $0\in I_{m}$.

\textbf{Case 1: $m\in J_{1}\cap[-\infty,k-q_{n}+2S]$.} Then
\begin{equation*}
    \begin{split}
        x_{1}'&=m-2S\in[-3S,k-q_{n}]\subseteq[-q_{n},k-q_{n}],\\
        x_{2}'&=m+2S\in[S,2S]\subseteq[0,k].
    \end{split}
\end{equation*}
Thus by \hyperref[albetween]{Proposition~\ref*{albetween}},
\begin{equation*}
    \begin{split}
        |\phi(x_{1}')|&\leqslant r_{-1}e^{-(L-\varepsilon)(x_{1}'+q_{n}-\varepsilon q_{n})}+r_{\eta-1}e^{-(L-\varepsilon)(k-q_{n}-x_{1}'-\varepsilon q_{n})},\\
        |\phi(x_{2}')|&\leqslant r_{0}e^{-(L-\varepsilon)(x_{2}'-\varepsilon q_{n})}+r_{\eta}e^{-(L-\varepsilon)(k-x_{2}'-\varepsilon q_{n})}.
    \end{split}
\end{equation*}
Combining \eqref{weakg} with \eqref{ineqSk}, $k-q_{n}-2x_{1}'\geqslant q_{n}-k>2S$ and
\begin{equation*}
    r_{-1}\leqslant r_{\eta-1}e^{Lk+C\varepsilon q_{n}},
\end{equation*}
one has, as $n\to\infty$,
\begin{equation*}
    \begin{split}
        |\phi(0)|&\leqslant\sum_{i=1,2}e^{bq_{n}-(\log|\lambda|)|x_{i}|+\varepsilon^{2}q_{n}}|\phi(x_{i}')|\\
        &\leqslant e^{bq_{n}+C\varepsilon q_{n}+o(q_{n})}\big(r_{\eta-1}e^{-L(q_{n}-k)}+r_{0}e^{-2LS}+r_{\eta}e^{-Lk}\big)\\
        &\leqslant C(1+q_{n})^{p}e^{bq_{n}-2LS+C\varepsilon q_{n}+o(q_{n})}\to0, 
    \end{split}
\end{equation*}
which contradicts $\phi(0)=1$.

\textbf{Case 2: $m\in J_{1}\cap[k-q_{n}+2S+1,k-2S]$.} Then
\begin{equation*}
    \begin{split}
        x_{1}'&=m-2S\in[k-q_{n},-S]\subseteq[k-q_{n},0],\\
        x_{2}'&=m+2S\in[S,k]\subseteq[0,k].
    \end{split}
\end{equation*}
Thus by \hyperref[albetween]{Proposition~\ref*{albetween}},
\begin{equation*}
    \begin{split}
        |\phi(x_{1}')|&\leqslant r_{\eta-1}e^{-(L-\varepsilon)(x_{1}'+q_{n}-k-\varepsilon q_{n})}+r_{0}e^{-(L-\varepsilon)(-x_{1}'-\varepsilon q_{n})},\\
        |\phi(x_{2}')|&\leqslant r_{0}e^{-(L-\varepsilon)(x_{2}'-\varepsilon q_{n})}+r_{\eta}e^{-(L-\varepsilon)(k-x_{2}'-\varepsilon q_{n})}.
    \end{split}
\end{equation*}
Combining \eqref{weakg} with \eqref{ineqSk}, and $-x_{1}',x_{2}'\geqslant S$, one has, as $n\to\infty$,
\begin{equation*}
    \begin{split}
        |\phi(0)|&\leqslant\sum_{i=1,2}e^{bq_{n}-(\log|\lambda|)|x_{i}|+\varepsilon^{2}q_{n}}|\phi(x_{i}')|\\
        &\leqslant e^{bq_{n}+C\varepsilon q_{n}}\big(r_{\eta-1}e^{-L(q_{n}-k)}+r_{0}e^{-2LS}+r_{\eta}e^{-Lk}\big)\\
        &\leqslant C(1+q_{n})^{p}e^{bq_{n}-2LS+C\varepsilon q_{n}}\to0,
    \end{split}
\end{equation*}
which contradicts $\phi(0)=1$.

\textbf{Case 3: $m\in J_{1}\cap[k-2S+1,\infty]$.} Then
\begin{equation*}
    \begin{split}
        x_{1}'&=m-2S\in[-2S,-S]\subseteq[k-q_{n},0],\\
        x_{2}'&=m+2S\in[k,3S]\subseteq[k,q_{n}].
    \end{split}
\end{equation*}
Thus by \hyperref[albetween]{Proposition~\ref*{albetween}},
\begin{equation*}
    \begin{split}
        |\phi(x_{1}')|&\leqslant r_{\eta-1}e^{-(L-\varepsilon)(x_{1}'+q_{n}-k-\varepsilon q_{n})}+r_{0}e^{-(L-\varepsilon)(-x_{1}'-\varepsilon q_{n})},\\
        |\phi(x_{2}')|&\leqslant r_{\eta}e^{-(L-\varepsilon)(x_{2}'-k-\varepsilon q_{n})}+r_{1}e^{-(L-\varepsilon)(q_{n}-x_{2}'-\varepsilon q_{n})}.
    \end{split}
\end{equation*}
Combining \eqref{weakg} with \eqref{ineqSk}, $2x_{2}'-k\geqslant k>2S$, $-x_{1}'\geqslant S$ and
\begin{equation*}
    r_{1}\leqslant r_{\eta}e^{L(q_{n}-k)+C\varepsilon q_{n}},
\end{equation*}
one has, as $n\to\infty$,
\begin{equation*}
    \begin{split}
        |\phi(0)|&\leqslant\sum_{i=1,2}e^{bq_{n}-(\log|\lambda|)|x_{i}|+\varepsilon^{2}q_{n}}|\phi(x_{i}')|\\
        &\leqslant e^{bq_{n}+C\varepsilon q_{n}}\big(r_{\eta-1}e^{-L(q_{n}-k)}+r_{0}e^{-2LS}+r_{\eta}e^{-Lk}\big)\\
        &\leqslant C(1+q_{n})^{p}e^{bq_{n}-2LS+C\varepsilon q_{n}}\to0,
    \end{split}
\end{equation*}
which contradicts $\phi(0)=1$.

It follows from \textbf{Cases 1}, \textbf{2} and \textbf{3} that $m\in J_{2}$.

Fix $x$ with $|x-k-\ell q_{n}|\leqslant10\varepsilon\hat{k}$. Since $10\varepsilon<\kappa/2$, we have $x\in I_{m}$ for sufficiently large $n$.

\textbf{Case 1': $m\in J_{2}\cap[-\infty,\ell q_{n}+2S]$.} Then
\begin{equation*}
    \begin{split}
        x_{1}'&=m-2S\in[k+\ell q_{n}-3S,\ell q_{n}]\subseteq[k+(\ell-1)q_{n},\ell q_{n}],\\
        x_{2}'&=m+2S\in[k+\ell q_{n}+S,k+\ell q_{n}+2S]\subseteq[k+\ell q_{n},(\ell+1)q_{n}].
    \end{split}
\end{equation*}
Thus by \hyperref[albetween]{Proposition~\ref*{albetween}},
\begin{equation*}
    \begin{split}
        |\phi(x_{1}')|&\leqslant r_{\ell-1+\eta}e^{-(L-\varepsilon)(x_{1}'-k-(\ell-1)q_{n}-\varepsilon q_{n})}+r_{\ell}e^{-(L-\varepsilon)(\ell q_{n}-x_{1}'-\varepsilon q_{n})},\\
        |\phi(x_{2}')|&\leqslant r_{\ell+\eta}e^{-(L-\varepsilon)(x_{2}'-k-\ell q_{n}-\varepsilon q_{n})}+r_{\ell+1}e^{-(L-\varepsilon)((\ell+1)q_{n}-x_{2}'-\varepsilon q_{n})}.
    \end{split}
\end{equation*}
Combining \eqref{weakg} with $\ell q_{n}-x_{1}'\geqslant0$, $x_{2}'-k-\ell q_{n}\geqslant S$ and 
\begin{equation*}
    r_{\ell-1+\eta}\leqslant r_{\ell}e^{L(q_{n}-k)+C\varepsilon q_{n}},
\end{equation*}
one has
\begin{equation*}
    |\phi(x)|\leqslant e^{bq_{n}+C\varepsilon q_{n}}\big(r_{\ell}e^{-Lk}+r_{\ell+\eta}e^{-2LS}+r_{\ell+1}e^{-L(q_{n}-k)}\big).
\end{equation*}

\textbf{Case 2': $m\in J_{2}\cap[\ell q_{n}+2S+1,(\ell+1)q_{n}-2S]$.} Then
\begin{equation*}
    \begin{split}
        x_{1}'&=m-2S\in[\ell q_{n},k+\ell q_{n}-S]\subseteq[\ell q_{n},k+\ell q_{n}],\\
        x_{2}'&=m+2S\in[k+\ell q_{n}+S,(\ell+1)q_{n}]\subseteq[k+\ell q_{n},(\ell+1)q_{n}].
    \end{split}
\end{equation*}
Thus by \hyperref[albetween]{Proposition~\ref*{albetween}},
\begin{equation*}
    \begin{split}
        |\phi(x_{1}')|&\leqslant r_{\ell}e^{-(L-\varepsilon)(x_{1}'-\ell q_{n}-\varepsilon q_{n})}+r_{\ell+\eta}e^{-(L-\varepsilon)(k+\ell q_{n}-x_{1}'-\varepsilon q_{n})},\\
        |\phi(x_{2}')|&\leqslant r_{\ell+\eta}e^{-(L-\varepsilon)(x_{2}'-k-\ell q_{n}-\varepsilon q_{n})}+r_{\ell+1}e^{-(L-\varepsilon)((\ell+1)q_{n}-x_{2}'-\varepsilon q_{n})}.
    \end{split}
\end{equation*}
Combining \eqref{weakg} with  $k+\ell q_{n}-x_{1}'\geqslant S,x_{2}'-k-\ell q_{n}\geqslant S$, one has
\begin{equation*}
    |\phi(x)|\leqslant e^{bq_{n}+C\varepsilon q_{n}}\big(r_{\ell}e^{-Lk}+2r_{\ell+\eta}e^{-2LS}+r_{\ell+1}e^{-L(q_{n}-k)}\big).
\end{equation*}

\textbf{Case 3': $m\in J_{2}\cap[(\ell+1)q_{n}-2S+1,\infty]$.} Then
\begin{equation*}
    \begin{split}
        x_{1}'&=m-2S\in[k+\ell q_{n}-2S,k+\ell q_{n}-S]\subseteq[\ell q_{n},k+\ell q_{n}],\\
        x_{2}'&=m+2S\in[(\ell+1)q_{n},k+\ell q_{n}+3S]\subseteq[(\ell+1)q_{n},k+(\ell+1)q_{n}].
    \end{split}
\end{equation*}
Thus by \hyperref[albetween]{Proposition~\ref*{albetween}},
\begin{equation*}
    \begin{split}
        |\phi(x_{1}')|&\leqslant r_{\ell}e^{-(L-\varepsilon)(x_{1}'-\ell q_{n}-\varepsilon q_{n})}+r_{\ell+\eta}e^{-(L-\varepsilon)(k+\ell q_{n}-x_{1}'-\varepsilon q_{n})},\\
        |\phi(x_{2}')|&\leqslant r_{\ell+1}e^{-(L-\varepsilon)(x_{2}'-(\ell+1)q_{n}-\varepsilon q_{n})}+r_{\ell+1+\eta}e^{-(L-\varepsilon)(k+(\ell+1)q_{n}-x_{2}'-\varepsilon q_{n})}.
    \end{split}
\end{equation*}
Combining \eqref{weakg} with  $k+\ell q_{n}-x_{1}'\geqslant S$, $x_{2}'-(\ell+1)q_{n}\geqslant0$ and
\begin{equation*}
    r_{\ell+1+\eta}\leqslant r_{\ell+1}e^{Lk+C\varepsilon q_{n}},
\end{equation*}
one has
\begin{equation*}
    |\phi(x)|\leqslant e^{bq_{n}+C\varepsilon q_{n}}\big(r_{\ell}e^{-Lk}+r_{\ell+\eta}e^{-2LS}+r_{\ell+1}e^{-L(q_{n}-k)}\big).
\end{equation*}

Combining \textbf{Case 1'}, \textbf{Case 2'} and \textbf{Case 3'} and taking the supremum over $|x-k-\ell q_{n}|\leqslant10\varepsilon\hat{k}$, one has
\begin{equation*}
    r_{\ell+\eta}\leqslant e^{bq_{n}+C\varepsilon q_{n}}\big(r_{\ell}e^{-Lk}+2r_{\ell+\eta}e^{-2LS}+r_{\ell+1}e^{-L(q_{n}-k)}\big).
\end{equation*}
Since $S/q_{n}\to\kappa$ and $2\kappa L>b$, for  sufficiently large $n$,
\begin{equation*}
    2e^{bq_{n}-2LS+C\varepsilon q_{n}}\leqslant\frac{1}{2}.
\end{equation*}
Absorbing the $r_{\ell+\eta}$ term and increasing $C$, one has
\begin{equation*}
    r_{\ell+\eta}\leqslant e^{bq_{n}+C\varepsilon q_{n}}\big(r_{\ell}e^{-Lk}+r_{\ell+1}e^{-L(q_{n}-k)}\big).
\end{equation*}
This proves the first statement. The second estimate is similar, so we ignore the proof.
\end{proof}

\begin{proposition}\label{alweak2}
Suppose that $0<b_{n}<L\min\{\eta,1-\eta\}$, $\ell\neq0$ and
\begin{equation*}
    (|\ell|+1)\leqslant 10^{-2}\frac{q_{n+1}}{q_{n}}.
\end{equation*}
Fix sufficiently small $\varepsilon>0$. If $G(\ell q_{n})\leqslant b_{n}q_{n}+o(q_{n})$, then, for sufficiently large $q_{n}$,
\begin{equation*}
    r_{\ell}\leqslant e^{b_{n}q_{n}+C\varepsilon q_{n}}\big(r_{\ell-1+\eta}e^{-L(q_{n}-k)}+r_{\ell+\eta}e^{-Lk}\big).
\end{equation*}
If $L>\zeta(\alpha,\theta)$ or $(L\hat{k}-G(\ell q_{n}))/q_{n}$ has a fixed positive lower bound, then
\begin{equation*}
    r_{\ell}\leqslant e^{G(\ell q_{n})+10L\varepsilon\hat{k}+o(q_{n})}\big(r_{\ell-1+\eta}e^{-L(q_{n}-k)}+r_{\ell+\eta}e^{-Lk}\big).
\end{equation*}
\end{proposition}

\begin{proof}
Write $b=b_{n}$ in the following estimates. Let $\kappa\in\mathbb{R}$ be such that
\begin{equation}\label{kappa2}
    \frac{b}{L}<2\kappa<\min\{\eta,1-\eta\}.
\end{equation}
Fix sufficiently small $0<\varepsilon<\kappa/20$ and denote by $\gamma\coloneqq\log|\lambda|-\varepsilon>0$.

Let $S\coloneqq\lfloor\kappa q_{n}\rfloor$. Define two intervals
\begin{equation*}
    \begin{split}
        J_{1}&=[-S,S-1],\\
        J_{2}&=[\ell q_{n}-S,\ell q_{n}+S-1].
    \end{split}
\end{equation*}
Let $J\coloneqq J_{1}\cup J_{2}$. By \eqref{kappa2} and $\eta=k/q_{n}$, for sufficiently large $n$,
\begin{equation}\label{ineqSk2}
    2S\leqslant2\kappa q_{n}<\min\{k,q_{n}-k\}.
\end{equation}
Since $\ell\neq0$, we have $J_{1}\cap J_{2}=\emptyset$ and $\#J=4S$.

To apply \hyperref[alclasses]{Lemma~\ref*{alclasses}}, we let $Q\coloneqq(2|\ell|+10)q_{n}\geqslant q_{n}$. For any $m,j\in J$, we have
\begin{equation*}
    |m-j|,|m+j|\leqslant2|\ell|q_{n}+2S\leqslant Q.
\end{equation*}
The hypothesis gives
\begin{equation*}
    \bigg(\frac{Q}{q_{n}}+2\bigg)e^{-G(q_{n})}=(2|\ell|+12)e^{-G(q_{n})}\leqslant\frac{1}{8q_{n}}.
\end{equation*}
Since $R(k)=R_{*}(q_{n})$, $J$ consists of two intervals and $\#J=O(q_{n})$, all hypotheses of \hyperref[alclasses]{Lemma~\ref*{alclasses}} hold. Therefore, for $m\in J$,
\begin{equation}\label{wlag2}
    \operatorname{Lag}_{m}\leqslant\sum_{\substack{j\in J\setminus\{m\}\\m-j\in q_{n}\mathbb{Z}}}G(m-j)+\sum_{\substack{j\in J\setminus\{m\}\\m+j\in k+q_{n}\mathbb{Z}}}R(m+j)+o(q_{n}).
\end{equation}

We first estimate $\sum_{j}G(m-j)$. If $m\neq j$ belong to the same interval $J_{1}$ or $J_{2}$, then $0<|m-j|<2S<q_{n}$. If $m\in J_{1}$ and $j\in J_{2}$, then
\begin{equation*}
    |m-j+\ell q_{n}|\leqslant2S<q_{n}.
\end{equation*}
Thus $m-j\in q_{n}\mathbb{Z}$ implies $j=m+\ell q_{n}$. Conversely, for every $m\in J_{1}$, this $j$ belongs to $J_{2}$. Similarly, for $m\in J_{2}$, the only such $j$ is $m-\ell q_{n}\in J_{1}$. Consequently,
\begin{equation*}
    \sum_{\substack{j\in J\setminus\{m\}\\m-j\in q_{n}\mathbb{Z}}}G(m-j)=G(\ell q_{n}).
\end{equation*}

We next estimate $\sum_{j}R(m+j)$. If $m,j\in J_{1}$, then $|m+j|\leqslant2S$. Thus by \eqref{ineqSk2},
\begin{equation*}
    \begin{split}
        \min_{s\in\mathbb{Z}}|m+j-(k+sq_{n})|
        &\geqslant\min_{s\in\mathbb{Z}}|k+sq_{n}|-|m+j|\\
        &\geqslant\min\{k,q_{n}-k\}-2S>0.
    \end{split}
\end{equation*}
If $m,j\in J_{2}$, then $|m+j-2\ell q_{n}|\leqslant2S$. Thus
\begin{equation*}
    \begin{split}
        \min_{s\in\mathbb{Z}}|m+j-(k+sq_{n})|
        &\geqslant\min_{s\in\mathbb{Z}}|k+(s-2\ell)q_{n}|-|m+j-2\ell q_{n}|\\
        &\geqslant\min\{k,q_{n}-k\}-2S>0.
    \end{split}
\end{equation*}
If $m\in J_{1}$ and $j\in J_{2}$, then $|m+j-\ell q_{n}|\leqslant2S$. Thus
\begin{equation*}
    \begin{split}
        \min_{s\in\mathbb{Z}}|m+j-(k+sq_{n})|
        &\geqslant\min_{s\in\mathbb{Z}}|k+(s-\ell)q_{n}|-|m+j-\ell q_{n}|\\
        &\geqslant\min\{k,q_{n}-k\}-2S>0.
    \end{split}
\end{equation*}
Therefore, $m+j\notin k+q_{n}\mathbb{Z}$ for all $m,j\in J$, and hence
\begin{equation*}
    \sum_{\substack{j\in J\setminus\{m\}\\m+j\in k+q_{n}\mathbb{Z}}}R(m+j)=0.
\end{equation*}
By \eqref{wlag2}, we obtain
\begin{equation*}
    \operatorname{Lag}_{m}\leqslant G(\ell q_{n})+o(q_{n})\leqslant bq_{n}+\frac{\varepsilon^{2}q_{n}}{4},\qquad m\in J.
\end{equation*}
Increase the threshold for $n$ so that $\log(4S)\leqslant\varepsilon^{2}q_{n}/4$ and the uniform error in the determinant numerator bound is at most $\varepsilon^{2}q_{n}/2$.

Applying \hyperref[lowlag]{Lemma~\ref*{lowlag}}, there exists $m\in J$ such that, for $I_{m}=[m-2S+1,m+2S-1]\eqqcolon[x_{1},x_{2}]$,
\begin{equation*}
    \begin{split}
        \log|P_{I_{m}}(E)|
        &\geqslant(4S-1)\log|\lambda|-\operatorname{Lag}_{m}-\log(4S)\\
        &\geqslant(4S-1)\log|\lambda|-bq_{n}-\frac{\varepsilon^{2}q_{n}}{2}.
    \end{split}
\end{equation*}
By Green's formula and \eqref{algreen}, for $x\in I_{m}$, we have
\begin{equation}\label{weakg2}
    \begin{split}
        |\phi(x)|
        &\leqslant|G_{I_{m}}(x,x_{1})|\,|\phi(x_{1}-1)|+|G_{I_{m}}(x,x_{2})|\,|\phi(x_{2}+1)|\\
        &\leqslant\sum_{i=1,2}e^{bq_{n}-(\log|\lambda|)|x-x_{i}|+\varepsilon^{2}q_{n}}|\phi(x_{i}')|,
    \end{split}
\end{equation}
where $x_{1}'=x_{1}-1$ and $x_{2}'=x_{2}+1$.

For any $y\in\{x_{1}',x_{2}'\}$, we denote $s\coloneqq\lfloor y/q_{n}\rfloor$ and thus $y\in[sq_{n},(s+1)q_{n}]$. Since $m\in J$, we have
\begin{equation*}
    |s|q_{n}\leqslant|y|+q_{n}\leqslant|\ell|q_{n}+3S+q_{n}\leqslant(|\ell|+3)q_{n}.
\end{equation*}
Hence
\begin{equation*}
    (2|s|+6)e^{-G(q_{n})}\leqslant(2|\ell|+12)e^{-G(q_{n})}\leqslant\frac{1}{8q_{n}}.
\end{equation*}
Since $|s|\leqslant|\ell|+3$, we have $10(2|s|+3)q_{n}\leqslant100(|\ell|+1)q_{n}\leqslant q_{n+1}$. This gives \eqref{limitQ} with $Q=2(|s|+1)q_{n}$ in both interval estimates of \hyperref[albetween]{Proposition~\ref*{albetween}}, so these estimates apply at both exterior sites. For fixed $\varepsilon>0$, we absorb $\varepsilon^{2}q_{n}+o(q_{n})$ into $C\varepsilon q_{n}$ below for sufficiently large $n$.

We first assume that $m\in J_{1}$. Then $0\in I_{m}$.

\textbf{Case 1: $m\in J_{1}\cap[-\infty,k-q_{n}+2S]$.} Then
\begin{equation*}
    \begin{split}
        x_{1}'&=m-2S\in[-3S,k-q_{n}]\subseteq[-q_{n},k-q_{n}],\\
        x_{2}'&=m+2S\in[S,2S]\subseteq[0,k].
    \end{split}
\end{equation*}
Thus by \hyperref[albetween]{Proposition~\ref*{albetween}},
\begin{equation*}
    \begin{split}
        |\phi(x_{1}')|&\leqslant r_{-1}e^{-(L-\varepsilon)(x_{1}'+q_{n}-\varepsilon q_{n})}+r_{\eta-1}e^{-(L-\varepsilon)(k-q_{n}-x_{1}'-\varepsilon q_{n})},\\
        |\phi(x_{2}')|&\leqslant r_{0}e^{-(L-\varepsilon)(x_{2}'-\varepsilon q_{n})}+r_{\eta}e^{-(L-\varepsilon)(k-x_{2}'-\varepsilon q_{n})}.
    \end{split}
\end{equation*}
Combining \eqref{weakg2} with \eqref{ineqSk2}, $k-q_{n}-2x_{1}'\geqslant q_{n}-k>2S$ and
\begin{equation*}
    r_{-1}\leqslant r_{\eta-1}e^{Lk+C\varepsilon q_{n}},
\end{equation*}
one has, as $n\to\infty$,
\begin{equation*}
    \begin{split}
        |\phi(0)|&\leqslant\sum_{i=1,2}e^{bq_{n}-(\log|\lambda|)|x_{i}|+\varepsilon^{2}q_{n}}|\phi(x_{i}')|\\
        &\leqslant e^{bq_{n}+C\varepsilon q_{n}}\big(r_{\eta-1}e^{-L(q_{n}-k)}+r_{0}e^{-2LS}+r_{\eta}e^{-Lk}\big)\\
        &\leqslant C(1+q_{n})^{p}e^{bq_{n}-2LS+C\varepsilon q_{n}}\to0,
    \end{split}
\end{equation*}
which contradicts $\phi(0)=1$.

\textbf{Case 2: $m\in J_{1}\cap[k-q_{n}+2S+1,k-2S]$.} Then
\begin{equation*}
    \begin{split}
        x_{1}'&=m-2S\in[k-q_{n},-S]\subseteq[k-q_{n},0],\\
        x_{2}'&=m+2S\in[S,k]\subseteq[0,k].
    \end{split}
\end{equation*}
Thus by \hyperref[albetween]{Proposition~\ref*{albetween}},
\begin{equation*}
    \begin{split}
        |\phi(x_{1}')|&\leqslant r_{\eta-1}e^{-(L-\varepsilon)(x_{1}'+q_{n}-k-\varepsilon q_{n})}+r_{0}e^{-(L-\varepsilon)(-x_{1}'-\varepsilon q_{n})},\\
        |\phi(x_{2}')|&\leqslant r_{0}e^{-(L-\varepsilon)(x_{2}'-\varepsilon q_{n})}+r_{\eta}e^{-(L-\varepsilon)(k-x_{2}'-\varepsilon q_{n})}.
    \end{split}
\end{equation*}
Combining \eqref{weakg2} with \eqref{ineqSk2} and $-x_{1}',x_{2}'\geqslant S$, one has, as $n\to\infty$,
\begin{equation*}
    \begin{split}
        |\phi(0)|&\leqslant\sum_{i=1,2}e^{bq_{n}-(\log|\lambda|)|x_{i}|+\varepsilon^{2}q_{n}}|\phi(x_{i}')|\\
        &\leqslant e^{bq_{n}+C\varepsilon q_{n}}\big(r_{\eta-1}e^{-L(q_{n}-k)}+r_{0}e^{-2LS}+r_{\eta}e^{-Lk}\big)\\
        &\leqslant C(1+q_{n})^{p}e^{bq_{n}-2LS+C\varepsilon q_{n}}\to0,
    \end{split}
\end{equation*}
which contradicts $\phi(0)=1$.

\textbf{Case 3: $m\in J_{1}\cap[k-2S+1,\infty]$.} Then
\begin{equation*}
    \begin{split}
        x_{1}'&=m-2S\in[-2S,-S]\subseteq[k-q_{n},0],\\
        x_{2}'&=m+2S\in[k,3S]\subseteq[k,q_{n}].
    \end{split}
\end{equation*}
Thus by \hyperref[albetween]{Proposition~\ref*{albetween}},
\begin{equation*}
    \begin{split}
        |\phi(x_{1}')|&\leqslant r_{\eta-1}e^{-(L-\varepsilon)(x_{1}'+q_{n}-k-\varepsilon q_{n})}+r_{0}e^{-(L-\varepsilon)(-x_{1}'-\varepsilon q_{n})},\\
        |\phi(x_{2}')|&\leqslant r_{\eta}e^{-(L-\varepsilon)(x_{2}'-k-\varepsilon q_{n})}+r_{1}e^{-(L-\varepsilon)(q_{n}-x_{2}'-\varepsilon q_{n})}.
    \end{split}
\end{equation*}
Combining \eqref{weakg2} with \eqref{ineqSk2}, $2x_{2}'-k\geqslant k>2S$, $-x_{1}'\geqslant S$ and
\begin{equation*}
    r_{1}\leqslant r_{\eta}e^{L(q_{n}-k)+C\varepsilon q_{n}},
\end{equation*}
one has, as $n\to\infty$,
\begin{equation*}
    \begin{split}
        |\phi(0)|&\leqslant\sum_{i=1,2}e^{bq_{n}-(\log|\lambda|)|x_{i}|+\varepsilon^{2}q_{n}}|\phi(x_{i}')|\\
        &\leqslant e^{bq_{n}+C\varepsilon q_{n}}\big(r_{\eta-1}e^{-L(q_{n}-k)}+r_{0}e^{-2LS}+r_{\eta}e^{-Lk}\big)\\
        &\leqslant C(1+q_{n})^{p}e^{bq_{n}-2LS+C\varepsilon q_{n}}\to0,
    \end{split}
\end{equation*}
which contradicts $\phi(0)=1$.

It follows from \textbf{Case 1}, \textbf{Case 2} and \textbf{Case 3} that $m\in J_{2}$.

Fix $x$ with $|x-\ell q_{n}|\leqslant10\varepsilon\hat{k}$. Since $10\varepsilon<\kappa/2$, we have $x\in I_{m}$ for sufficiently large $n$.

\textbf{Case 1': $m\in J_{2}\cap[-\infty,k+(\ell-1)q_{n}+2S]$.} Then
\begin{equation*}
    \begin{split}
        x_{1}'&=m-2S\in[\ell q_{n}-3S,k+(\ell-1)q_{n}]\subseteq[(\ell-1)q_{n},k+(\ell-1)q_{n}],\\
        x_{2}'&=m+2S\in[\ell q_{n}+S,\ell q_{n}+2S]\subseteq[\ell q_{n},k+\ell q_{n}].
    \end{split}
\end{equation*}
Thus by \hyperref[albetween]{Proposition~\ref*{albetween}},
\begin{equation*}
    \begin{split}
        |\phi(x_{1}')|&\leqslant r_{\ell-1}e^{-(L-\varepsilon)(x_{1}'-(\ell-1)q_{n}-\varepsilon q_{n})}+r_{\ell-1+\eta}e^{-(L-\varepsilon)(k+(\ell-1)q_{n}-x_{1}'-\varepsilon q_{n})},\\
        |\phi(x_{2}')|&\leqslant r_{\ell}e^{-(L-\varepsilon)(x_{2}'-\ell q_{n}-\varepsilon q_{n})}+r_{\ell+\eta}e^{-(L-\varepsilon)(k+\ell q_{n}-x_{2}'-\varepsilon q_{n})}.
    \end{split}
\end{equation*}
Combining \eqref{weakg2} with $k+(\ell-1)q_{n}-x_{1}'\geqslant0$, $x_{2}'-\ell q_{n}\geqslant S$ and
\begin{equation*}
    r_{\ell-1}\leqslant r_{\ell-1+\eta}e^{Lk+C\varepsilon q_{n}},
\end{equation*}
one has
\begin{equation*}
    \begin{split}
        |\phi(x)|
        &\leqslant e^{bq_{n}+C\varepsilon q_{n}}\big(r_{\ell-1}e^{-Lq_{n}}+r_{\ell-1+\eta}e^{-L(q_{n}-k)}+r_{\ell}e^{-2LS}+r_{\ell+\eta}e^{-Lk}\big)\\
        &\leqslant e^{bq_{n}+C\varepsilon q_{n}}\big(r_{\ell-1+\eta}e^{-L(q_{n}-k)}+r_{\ell}e^{-2LS}+r_{\ell+\eta}e^{-Lk}\big).
    \end{split}
\end{equation*}

\textbf{Case 2': $m\in J_{2}\cap[k+(\ell-1)q_{n}+2S+1,k+\ell q_{n}-2S]$.} Then
\begin{equation*}
    \begin{split}
        x_{1}'&=m-2S\in[k+(\ell-1)q_{n},\ell q_{n}-S]\subseteq[k+(\ell-1)q_{n},\ell q_{n}],\\
        x_{2}'&=m+2S\in[\ell q_{n}+S,k+\ell q_{n}]\subseteq[\ell q_{n},k+\ell q_{n}].
    \end{split}
\end{equation*}
Thus by \hyperref[albetween]{Proposition~\ref*{albetween}},
\begin{equation*}
    \begin{split}
        |\phi(x_{1}')|&\leqslant r_{\ell-1+\eta}e^{-(L-\varepsilon)(x_{1}'-k-(\ell-1)q_{n}-\varepsilon q_{n})}+r_{\ell}e^{-(L-\varepsilon)(\ell q_{n}-x_{1}'-\varepsilon q_{n})},\\
        |\phi(x_{2}')|&\leqslant r_{\ell}e^{-(L-\varepsilon)(x_{2}'-\ell q_{n}-\varepsilon q_{n})}+r_{\ell+\eta}e^{-(L-\varepsilon)(k+\ell q_{n}-x_{2}'-\varepsilon q_{n})}.
    \end{split}
\end{equation*}
Combining \eqref{weakg2} with $\ell q_{n}-x_{1}'\geqslant S$ and $x_{2}'-\ell q_{n}\geqslant S$, one has
\begin{equation*}
    |\phi(x)|\leqslant e^{bq_{n}+C\varepsilon q_{n}}\big(r_{\ell-1+\eta}e^{-L(q_{n}-k)}+2r_{\ell}e^{-2LS}+r_{\ell+\eta}e^{-Lk}\big).
\end{equation*}

\textbf{Case 3': $m\in J_{2}\cap[k+\ell q_{n}-2S+1,\infty]$.} Then
\begin{equation*}
    \begin{split}
        x_{1}'&=m-2S\in[\ell q_{n}-2S,\ell q_{n}-S]\subseteq[k+(\ell-1)q_{n},\ell q_{n}],\\
        x_{2}'&=m+2S\in[k+\ell q_{n},\ell q_{n}+3S]\subseteq[k+\ell q_{n},(\ell+1)q_{n}].
    \end{split}
\end{equation*}
Thus by \hyperref[albetween]{Proposition~\ref*{albetween}},
\begin{equation*}
    \begin{split}
        |\phi(x_{1}')|&\leqslant r_{\ell-1+\eta}e^{-(L-\varepsilon)(x_{1}'-k-(\ell-1)q_{n}-\varepsilon q_{n})}+r_{\ell}e^{-(L-\varepsilon)(\ell q_{n}-x_{1}'-\varepsilon q_{n})},\\
        |\phi(x_{2}')|&\leqslant r_{\ell+\eta}e^{-(L-\varepsilon)(x_{2}'-k-\ell q_{n}-\varepsilon q_{n})}+r_{\ell+1}e^{-(L-\varepsilon)((\ell+1)q_{n}-x_{2}'-\varepsilon q_{n})}.
    \end{split}
\end{equation*}
Combining \eqref{weakg2} with $\ell q_{n}-x_{1}'\geqslant S$, $x_{2}'-k-\ell q_{n}\geqslant0$ and
\begin{equation*}
    r_{\ell+1}\leqslant r_{\ell+\eta}e^{L(q_{n}-k)+C\varepsilon q_{n}},
\end{equation*}
one has
\begin{equation*}
    \begin{split}
        |\phi(x)|
        &\leqslant e^{bq_{n}+C\varepsilon q_{n}}\big(r_{\ell-1+\eta}e^{-L(q_{n}-k)}+r_{\ell}e^{-2LS}+r_{\ell+\eta}e^{-Lk}+r_{\ell+1}e^{-Lq_{n}}\big)\\
        &\leqslant e^{bq_{n}+C\varepsilon q_{n}}\big(r_{\ell-1+\eta}e^{-L(q_{n}-k)}+r_{\ell}e^{-2LS}+r_{\ell+\eta}e^{-Lk}\big).
    \end{split}
\end{equation*}

Combining \textbf{Case 1'}, \textbf{Case 2'} and \textbf{Case 3'} and taking the supremum over $|x-\ell q_{n}|\leqslant10\varepsilon\hat{k}$, one has
\begin{equation*}
    r_{\ell}\leqslant e^{bq_{n}+C\varepsilon q_{n}}\big(r_{\ell-1+\eta}e^{-L(q_{n}-k)}+2r_{\ell}e^{-2LS}+r_{\ell+\eta}e^{-Lk}\big).
\end{equation*}
Since $S=\lfloor\kappa q_{n}\rfloor$ and $2\kappa L>b$, for sufficiently small $\varepsilon$ and sufficiently large $n$,
\begin{equation*}
    2e^{bq_{n}-2LS+C\varepsilon q_{n}}\leqslant\frac{1}{2}.
\end{equation*}
Absorbing the $r_{\ell}$ term and increasing $C$, one has
\begin{equation*}
    r_{\ell}\leqslant e^{bq_{n}+C\varepsilon q_{n}}\big(r_{\ell-1+\eta}e^{-L(q_{n}-k)}+r_{\ell+\eta}e^{-Lk}\big).
\end{equation*}
This gives the first estimate. The second estimate is similar, we ignore the proof.
\end{proof}

\subsubsection{Improved iteration}
We combine the numerator estimates with the preceding recurrences.

\begin{proposition}\label{alclip}
Suppose that $0<b<L\min\{\eta,1-\eta\}$ and $b\leqslant a<L-b$. Let $\ell\in\mathbb{Z}\setminus\{0\}$ satisfy
\begin{equation}\label{clipwin}
    (|\ell|+1)\leqslant 10^{-2}\frac{q_{n+1}}{q_{n}}.
\end{equation}
Assume
\begin{equation}\label{clipbase}
    \min\{R(k),G(q_{n})-\log(1+|\ell|)\}\geqslant bq_{n}-o(q_{n}),
\end{equation}
$G(\ell q_{n})\leqslant aq_{n}+o(q_{n})$ and
\begin{equation}\label{clipR}
    R(k+jq_{n})\leqslant bq_{n}+o(q_{n}),\qquad |j|\leqslant2|\ell|+1.
\end{equation}
Then for sufficiently small fixed $\varepsilon>0$ and sufficiently large $q_{n}$, we have
\begin{equation}\label{clipfreq}
    \begin{split}
        r_{\ell}
        &\leqslant e^{-(L-a-b)q_{n}+C\varepsilon q_{n}}(r_{\ell-1}+r_{\ell+1})\\
        &\qquad+e^{-2(L-a-b)q_{n}+C\varepsilon q_{n}}(r_{\ell-2}+r_{\ell+2}).
    \end{split}
\end{equation}
\end{proposition}

\begin{proof}
Let $p=\ell q_{n}+r_{n}$ with $|r_{n}|\leqslant 10\varepsilon\hat{k}$. Define two intervals
\begin{equation*}
    \begin{split}
        J_{1}&=[-\lfloor q_{n}/2\rfloor,q_{n}-1-\lfloor q_{n}/2\rfloor],\\
        J_{2}&=[\ell q_{n}-\lfloor q_{n}/2\rfloor,(\ell+1) q_{n}-1-\lfloor q_{n}/2\rfloor].
    \end{split}
\end{equation*}
Let $J=J_{1}\cup J_{2}$. Since $J_{2}=\ell q_{n}+J_{1}$ and $\ell\neq0$, we have $J_{1}\cap J_{2}=\emptyset$ and $\#J=2q_{n}$. For $m,j\in J$,
\begin{equation*}
    |m-j|,|m+j|\leqslant(2|\ell|+1)q_{n}.
\end{equation*}
By \eqref{clipwin},
\begin{equation*}
    (2|\ell|+2)\leqslant 10^{-1}\frac{q_{n+1}}{q_{n}}.
\end{equation*}
Applying \hyperref[alclasses]{Lemma~\ref*{alclasses}} with $Q=(2|\ell|+1)q_{n}$ gives that for any $m\in J$,
\begin{equation}\label{clipclass}
    \operatorname{Lag}_{m}\leqslant\sum_{\substack{j\in J\setminus\{m\}\\m-j\in q_{n}\mathbb{Z}}}G(m-j)+\sum_{\substack{j\in J\setminus\{m\}\\m+j\in k+q_{n}\mathbb{Z}}}R(m+j)+o(q_{n}).
\end{equation}

We first estimate $\sum_{j}G(m-j)$. For any $m\in J$, there exists a unique $j\in J\setminus \{m\}$ such that $m-j\in q_{n}\mathbb{Z}$. Moreover, $j=m+\ell q_{n}$ when $m\in J_{1}$ and $j=m-\ell q_{n}$ when $m\in J_{2}$.
Hence
\begin{equation*}
    \sum_{\substack{j\in J\setminus\{m\}\\m-j\in q_{n}\mathbb{Z}}}G(m-j)=G(\ell q_{n})\leqslant aq_{n}+o(q_{n}).
\end{equation*}

We next estimate $\sum_{j}R(m+j)$. For any $m\in J$, there are at most $2$ indices $j\in J$ such that $m+j\in k+q_{n}\mathbb{Z}$.
Thus, by \eqref{clipR},
\begin{equation*}
    \sum_{\substack{j\in J\setminus\{m\}\\m+j\in k+q_{n}\mathbb{Z}}}R(m+j)\leqslant2bq_{n}+o(q_{n}).
\end{equation*}
Substituting these estimates into \eqref{clipclass}, we obtain
\begin{equation*}
    \operatorname{Lag}_{m}\leqslant(a+2b)q_{n}+o(q_{n}),\qquad m\in J.
\end{equation*}
By \hyperref[lowlag]{Lemma~\ref*{lowlag}}, there exists $m\in J$ such that, for $I_{m}=[m-q_{n}+1,m+q_{n}-1]\eqqcolon[x_{1},x_{2}]$,
\begin{equation}\label{clipdet}
    \begin{split}
        \log|P_{I_{m}}(E)|&\geqslant(2q_{n}-1)L-\operatorname{Lag}_{m}-\log(2q_{n})\\
        &\geqslant 2q_{n}L-(a+2b+C\varepsilon)q_{n}.
    \end{split}
\end{equation}
By Green's formula, Cramer's rule and \eqref{clipdet}, for $x\in I_{m}$,
\begin{equation}\label{clipgf}
    \begin{split}
        |\phi(x)|&\leqslant|G_{I_{m}}(x,x_{1})|\,|\phi(x_{1}')|+|G_{I_{m}}(x,x_{2})|\,|\phi(x_{2}')|\\
        &\leqslant e^{-2q_{n}L+(a+2b+C\varepsilon)q_{n}} (|P_{[x+1,x_{2}]}|\,|\phi(x_{1}')|+|P_{[x_{1},x-1]}|\,|\phi(x_{2}')|),
    \end{split}
\end{equation}
where $x_{1}'=x_{1}-1=m-q_{n}$ and $x_{2}'=x_{2}+1=m+q_{n}$.

We first assume that $m\in J_{1}$. Then $0\in I_{m}$ and $|m|\leqslant q_{n}/2$. By \eqref{clipgf},
\begin{equation*}
    |\phi(0)|\leqslant e^{-2q_{n}L+(a+2b+C\varepsilon)q_{n}} (|P_{[1,x_{2}]}|\,|\phi(x_{1}')|+|P_{[x_{1},-1]}|\,|\phi(x_{2}')|).
\end{equation*}
We consider $4$ cases.

\textbf{Case 1: $m\in J_{1}\bigcap [-q_{n},k-q_{n}]$.} Then
\begin{equation*}
    x_{1}'=m-q_{n}\in[-2q_{n},-2q_{n}+k]\quad \text{and}\quad x_{2}'=m+q_{n}\in[0,k].
\end{equation*}
By \hyperref[albetween]{Proposition~\ref*{albetween}}, we have
\begin{equation}\label{phi'}
    \begin{split}
        |\phi(x_{1}')|
        &\leqslant e^{C\varepsilon q_{n}}\big(r_{-2}e^{-L(q_{n}+m)}+r_{-2+\eta}e^{-L(k-(q_{n}+m))}\big),\\
        |\phi(x_{2}')|
        &\leqslant e^{C\varepsilon q_{n}}\big(r_{0}e^{-L(q_{n}+m)}+r_{\eta}e^{-L(k-(q_{n}+m))}\big).
    \end{split}
\end{equation}
If $m\in J$ and $t\in I_{m}$ is of the form $t=jq_{n}$ or $t=k+jq_{n}$, then $|j|\leqslant|\ell|+2$. By \eqref{clipbase},
\begin{equation*}
    e^{-R(k)}+(|\ell|+2)e^{-G(q_{n})}\leqslant e^{-bq_{n}+o(q_{n})}.
\end{equation*}
The triangle inequality and the translation and reflection estimates preceding \hyperref[alminor]{Lemma~\ref*{alminor}} give its hypothesis on $W=I_{m}$.
By the assumption $b<L\min \{\eta,1-\eta\}$,  we have $-Lm\geqslant L(q_{n}-k)>bq_{n}$. Applying \hyperref[alminor]{Lemma~\ref*{alminor}}(1) with $X=X'=0$ and $\mu=m/q_{n}\leqslant0$, one has
\begin{equation}\label{clipg1}
    \begin{split}
        \log|P_{[1,x_{2}]}(E)|&\leqslant Lx_{2}-\min\{bq_{n},L(q_{n}+m-k)_{+}\}+C\varepsilon q_{n}\\
        &\leqslant L(m+q_{n})+C\varepsilon q_{n},\\
        \log|P_{[x_{1},-1]}(E)|&\leqslant -Lx_{1}-bq_{n}-\min\{-Lm,bq_{n}\}+C\varepsilon q_{n}\\
        &\leqslant L(q_{n}-m)-2bq_{n}+C\varepsilon q_{n}.
    \end{split}
\end{equation}
Substituting \eqref{phi'} and \eqref{clipg1} into \eqref{clipgf} with $x=0$, we obtain
\begin{equation*}
    \begin{split}
        |\phi(0)|&\leqslant 
        e^{(a+2b-L)q_{n}+Lm+C\varepsilon q_{n}}\big(r_{-2}e^{-L(q_{n}+m)}+r_{-2+\eta}e^{-L(k-(q_{n}+m))}\big)\\
        &\qquad+e^{(a-L)q_{n}-Lm+C\varepsilon q_{n}}\big(r_{0}e^{-L(q_{n}+m)}+r_{\eta}e^{-L(k-(q_{n}+m))}\big)\\
        &\leqslant e^{(a+2b)q_{n}+C\varepsilon q_{n}}(e^{-2Lq_{n}}r_{-2}+e^{2Lm-Lk}r_{-2+\eta})\\
        &\qquad+e^{aq_{n}+C\varepsilon q_{n}}(e^{-2L(q_{n}+m)}r_{0}+e^{-Lk}r_{\eta}).
    \end{split}
\end{equation*}
By \eqref{clipbase}, $e^{-R(k-q_{n})}\leqslant e^{-R(k)}+e^{-G(q_{n})}\leqslant e^{-bq_{n}+o(q_{n})}$. Hence \hyperref[albudget]{Lemma~\ref*{albudget}} and $L>\zeta(\alpha,\theta)$ give
\begin{equation*}
    L\min\{\eta,1-\eta\}-b\geqslant (L-\zeta(\alpha,\theta))\min\{\eta,1-\eta\}-o(1)\geqslant\frac{(L-\zeta(\alpha,\theta))b}{2L}>0
\end{equation*}
for sufficiently large $n$.
Applying \hyperref[alweak]{Proposition~\ref*{alweak}}, we get
\begin{equation*}
    \begin{split}
        r_{\eta}&\leqslant e^{bq_{n}+C\varepsilon q_{n}}\big(e^{-Lk}r_{0}+e^{-L(q_{n}-k)}r_{1}\big),\\
        r_{-2+\eta}&\leqslant e^{bq_{n}+C\varepsilon q_{n}}\big(e^{-Lk}r_{-2}+e^{-L(q_{n}-k)}r_{-1}\big).
    \end{split}
\end{equation*}
Thus
\begin{equation*}
    \begin{split}
        |\phi(0)|&\leqslant
        e^{(a+2b-2L)q_{n}+C\varepsilon q_{n}}r_{-2}+e^{(a+3b)q_{n}-2L(k-m)+C\varepsilon q_{n}} r_{-2}
        \\
        &\qquad +e^{(a+3b-L)q_{n}+2Lm+C\varepsilon q_{n}}r_{-1}+e^{(a+b-L)q_{n}+C\varepsilon q_{n}}r_{1}\\
        &\qquad+ e^{aq_{n}-2L(q_{n}+m)+C\varepsilon q_{n}}r_{0}+e^{(a+b)q_{n}-2Lk+C\varepsilon q_{n}} r_{0}.
    \end{split}
\end{equation*}
Since $k-m\geqslant q_{n}$, $-Lm>bq_{n}$ and $k\geqslant q_{n}+m\geqslant q_{n}/2$, we have
\begin{equation*}
    \begin{split}
        |\phi(0)|&\leqslant e^{(a+b-L)q_{n}+C\varepsilon q_{n}}(r_{-1}+r_{0}+r_{1})+e^{(a+3b-2L)q_{n}+C\varepsilon q_{n}}r_{-2}.
    \end{split}
\end{equation*}
By $|\phi(z)|\leqslant C_{\phi}(1+|z|)$, for any $-2\leqslant j\leqslant2$,
\begin{equation*}
    r_{j}\leqslant C_{\phi}\big(1+(|j|+10\varepsilon)q_{n}\big)\leqslant C(1+q_{n}).
\end{equation*}
Since $a+b-L<0$ and $a+3b<2(a+b)$, for sufficiently small fixed $\varepsilon>0$,
\begin{equation*}
    1=|\phi(0)|\leqslant C(1+q_{n})\big(e^{(a+b-L)q_{n}+C\varepsilon q_{n}}+e^{2(a+b-L)q_{n}+C\varepsilon q_{n}}\big)\to0,
\end{equation*}
which contradicts $\phi(0)=1$.

\textbf{Case 2: $m\in J_{1}\bigcap(k-q_{n},0]$.} Then
\begin{equation*}
    x_{1}'=m-q_{n}\in[-2q_{n}+k,-q_{n}]\quad \text{and}\quad x_{2}'=m+q_{n}\in[k,q_{n}].
\end{equation*}
By \hyperref[albetween]{Proposition~\ref*{albetween}}, we have
\begin{equation}\label{phi2}
    \begin{split}
        |\phi(x_{1}')|
        &\leqslant e^{C\varepsilon q_{n}}\big(r_{-2+\eta}e^{-L(q_{n}+m-k)}+r_{-1}e^{Lm}\big),\\
        |\phi(x_{2}')|
        &\leqslant e^{C\varepsilon q_{n}}\big(r_{\eta}e^{-L(q_{n}+m-k)}+r_{1}e^{Lm}\big).
    \end{split}
\end{equation}
By the assumption $b<L\min\{\eta,1-\eta\}$, we have $Lk<(L-b)q_{n}$. Applying \hyperref[alminor]{Lemma~\ref*{alminor}}(1) with $X=X'=0$ and $\mu=m/q_{n}\leqslant0$, one has
\begin{equation}\label{clipg2}
    \begin{split}
        \log|P_{[1,x_{2}]}(E)|&\leqslant Lx_{2}-\min\{bq_{n},L(q_{n}+m-k)_{+}\}+C\varepsilon q_{n}\\
        &\leqslant L(m+q_{n})-(bq_{n}+Lm)_{+}+C\varepsilon q_{n}\\
        &=\min\{(L-b)q_{n},L(m+q_{n})\}+C\varepsilon q_{n},\\
        \log|P_{[x_{1},-1]}(E)|&\leqslant-Lx_{1}-bq_{n}-\min\{-Lm,bq_{n}\}+C\varepsilon q_{n}\\
        &\leqslant (L-b)q_{n}-Lm-\min\{-Lm,bq_{n}\}+C\varepsilon q_{n}.
    \end{split}
\end{equation}
Substituting \eqref{phi2} and \eqref{clipg2} into \eqref{clipgf} with $x=0$, we obtain
\begin{equation*}
    \begin{split}
        |\phi(0)|&\leqslant e^{-2q_{n}L+(a+2b)q_{n}+C\varepsilon q_{n}} e^{L(m+q_{n})} e^{-L(q_{n}+m-k)}r_{-2+\eta}\\
        &\qquad+ e^{-2q_{n}L+(a+2b)q_{n}+C\varepsilon q_{n}} e^{(L-b)q_{n}} e^{Lm}r_{-1}\\
        &\qquad+ e^{-2q_{n}L+(a+2b)q_{n}+C\varepsilon q_{n}} e^{(L-b)q_{n}-Lm-\min \{-Lm,bq_{n}\}}e^{-L(q_{n}+m-k)} r_{\eta}\\
        &\qquad + e^{-2q_{n}L+(a+2b)q_{n}+C\varepsilon q_{n}} e^{(L-b)q_{n}-Lm-\min \{-Lm,bq_{n}\}}e^{Lm} r_{1}\\
        &\leqslant e^{(a+2b-2L)q_{n}+Lk+C\varepsilon q_{n}}r_{-2+\eta}
        +e^{(a+b-L)q_{n}+Lm+C\varepsilon q_{n}}r_{-1}\\
        &\qquad+e^{(a-L)q_{n}+L\min\{k,q_{n}-k\}+C\varepsilon q_{n}}r_{\eta}
        +e^{(a+b-L)q_{n}+C\varepsilon q_{n}}r_{1}.
    \end{split}
\end{equation*}
Applying \hyperref[alweak]{Proposition~\ref*{alweak}}, we get
\begin{equation*}
    \begin{split}
        r_{\eta}&\leqslant e^{bq_{n}+C\varepsilon q_{n}}\big(e^{-Lk}r_{0}+e^{-L(q_{n}-k)}r_{1}\big),\\
        r_{-2+\eta}&\leqslant e^{bq_{n}+C\varepsilon q_{n}}\big(e^{-Lk}r_{-2}+e^{-L(q_{n}-k)}r_{-1}\big).
    \end{split}
\end{equation*}
Thus
\begin{equation*}
    \begin{split}
        |\phi(0)|&\leqslant e^{(a+3b-2L)q_{n}+C\varepsilon q_{n}}r_{-2}
        +e^{(a+3b-2L)q_{n}+L(2k-q_{n})+C\varepsilon q_{n}}r_{-1}\\
        &\qquad+e^{(a+b-L)q_{n}+Lm+C\varepsilon q_{n}}r_{-1}
        +e^{(a+b-L)q_{n}+C\varepsilon q_{n}}r_{1}\\
        &\qquad+e^{(a+b-L)q_{n}+L\min\{k,q_{n}-k\}-Lk+C\varepsilon q_{n}}r_{0}\\
        &\qquad+e^{(a+b-L)q_{n}+L\min\{k,q_{n}-k\}-L(q_{n}-k)+C\varepsilon q_{n}}r_{1}.
    \end{split}
\end{equation*}
Since $Lm\leqslant0$ and
\begin{equation*}
    \begin{split}
        &(a+3b-2L)q_{n}+L(2k-q_{n})\\
        &=(a+b-L)q_{n}+2bq_{n}-2L(q_{n}-k)<(a+b-L)q_{n},
    \end{split}
\end{equation*}
we have
\begin{equation*}
    |\phi(0)|\leqslant e^{(a+b-L)q_{n}+C\varepsilon q_{n}}(r_{-1}+r_{0}+r_{1})+e^{(a+3b-2L)q_{n}+C\varepsilon q_{n}}r_{-2}.
\end{equation*}
By $|\phi(z)|\leqslant C_{\phi}(1+|z|)$, for any $-2\leqslant j\leqslant2$,
\begin{equation*}
    r_{j}\leqslant C_{\phi}\big(1+(|j|+10\varepsilon)q_{n}\big)\leqslant C(1+q_{n}).
\end{equation*}
Since $a+b-L<0$ and $a+3b-2L=(a+b-L)+(2b-L)<0$, for sufficiently small fixed $\varepsilon>0$,
\begin{equation*}
    1=|\phi(0)|\leqslant C(1+q_{n})\big(e^{(a+b-L)q_{n}+C\varepsilon q_{n}}+e^{(a+3b-2L)q_{n}+C\varepsilon q_{n}}\big)\to0,
\end{equation*}
which contradicts $\phi(0)=1$.

\textbf{Case 3: $m\in J_{1}\bigcap(0,k]$.} Then
\begin{equation*}
    x_{1}'=m-q_{n}\in[-q_{n},-q_{n}+k]\quad \text{and}\quad x_{2}'=m+q_{n}\in[q_{n},q_{n}+k].
\end{equation*}
By \hyperref[albetween]{Proposition~\ref*{albetween}}, we have
\begin{equation}\label{phi3}
    \begin{split}
        |\phi(x_{1}')|
        &\leqslant e^{C\varepsilon q_{n}}\big(r_{-1}e^{-Lm}+r_{-1+\eta}e^{-L(k-m)}\big),\\
        |\phi(x_{2}')|
        &\leqslant e^{C\varepsilon q_{n}}\big(r_{1}e^{-Lm}+r_{1+\eta}e^{-L(k-m)}\big).
    \end{split}
\end{equation}
By the assumption $b<L\min\{\eta,1-\eta\}$, we have $L(q_{n}-k)<(L-b)q_{n}$. Applying \hyperref[alminor]{Lemma~\ref*{alminor}}(1) with $X=X'=0$ and $\mu=m/q_{n}>0$, one has
\begin{equation}\label{clipg3}
    \begin{split}
        \log|P_{[1,x_{2}]}(E)|&\leqslant Lx_{2}-bq_{n}-\min\{Lm,bq_{n}\}+C\varepsilon q_{n}\\
        &\leqslant (L-b)q_{n}+Lm-\min\{Lm,bq_{n}\}+C\varepsilon q_{n},\\
        \log|P_{[x_{1},-1]}(E)|&\leqslant-Lx_{1}-\min\{bq_{n},L(k-m)_{+}\}+C\varepsilon q_{n}\\
        &\leqslant L(q_{n}-m)-(bq_{n}-Lm)_{+}+C\varepsilon q_{n}\\
        &=\min\{(L-b)q_{n},L(q_{n}-m)\}+C\varepsilon q_{n}.
    \end{split}
\end{equation}
Substituting \eqref{phi3} and \eqref{clipg3} into \eqref{clipgf} with $x=0$, we obtain
\begin{equation*}
    \begin{split}
        |\phi(0)|&\leqslant e^{-2q_{n}L+(a+2b)q_{n}+C\varepsilon q_{n}}e^{(L-b)q_{n}+Lm-\min\{Lm,bq_{n}\}}e^{-Lm}r_{-1}\\
        &\qquad+e^{-2q_{n}L+(a+2b)q_{n}+C\varepsilon q_{n}}e^{(L-b)q_{n}+Lm-\min\{Lm,bq_{n}\}}e^{-L(k-m)}r_{-1+\eta}\\
        &\qquad+e^{-2q_{n}L+(a+2b)q_{n}+C\varepsilon q_{n}}e^{(L-b)q_{n}}e^{-Lm}r_{1}\\
        &\qquad+e^{-2q_{n}L+(a+2b)q_{n}+C\varepsilon q_{n}}e^{L(q_{n}-m)}e^{-L(k-m)}r_{1+\eta}\\
        &\leqslant e^{(a+b-L)q_{n}+C\varepsilon q_{n}}r_{-1}
        +e^{(a-L)q_{n}+L\min\{k,q_{n}-k\}+C\varepsilon q_{n}}r_{-1+\eta}\\
        &\qquad+e^{(a+b-L)q_{n}-Lm+C\varepsilon q_{n}}r_{1}
        +e^{(a+2b-2L)q_{n}+L(q_{n}-k)+C\varepsilon q_{n}}r_{1+\eta},
    \end{split}
\end{equation*}
where for the $r_{-1+\eta}$ term we used $m\leqslant\min\{k,q_{n}/2\}$ and $bq_{n}<L\min\{k,q_{n}/2\}$ to obtain
\begin{equation*}
    \begin{split}
        L(2m-k)+bq_{n}-\min\{Lm,bq_{n}\}
        &=L(2m-k)+(bq_{n}-Lm)_{+}\\
        &\leqslant L(m+\min\{k,q_{n}/2\}-k)\\
        &\leqslant L(2\min\{k,q_{n}/2\}-k)=L\min\{k,q_{n}-k\}.
    \end{split}
\end{equation*}
Applying \hyperref[alweak]{Proposition~\ref*{alweak}}, we get
\begin{equation*}
    \begin{split}
        r_{-1+\eta}&\leqslant e^{bq_{n}+C\varepsilon q_{n}}\big(e^{-Lk}r_{-1}+e^{-L(q_{n}-k)}r_{0}\big),\\
        r_{1+\eta}&\leqslant e^{bq_{n}+C\varepsilon q_{n}}\big(e^{-Lk}r_{1}+e^{-L(q_{n}-k)}r_{2}\big).
    \end{split}
\end{equation*}
Thus
\begin{equation*}
    \begin{split}
        |\phi(0)|&\leqslant e^{(a+3b-2L)q_{n}+C\varepsilon q_{n}}r_{2}
        +e^{(a+3b-2L)q_{n}+L(q_{n}-2k)+C\varepsilon q_{n}}r_{1}\\
        &\qquad+e^{(a+b-L)q_{n}-Lm+C\varepsilon q_{n}}r_{1}
        +e^{(a+b-L)q_{n}+C\varepsilon q_{n}}r_{-1}\\
        &\qquad+e^{(a+b-L)q_{n}+L\min\{k,q_{n}-k\}-Lk+C\varepsilon q_{n}}r_{-1}\\
        &\qquad+e^{(a+b-L)q_{n}+L\min\{k,q_{n}-k\}-L(q_{n}-k)+C\varepsilon q_{n}}r_{0}.
    \end{split}
\end{equation*}
Since $-Lm\leqslant0$ and
\begin{equation*}
    \begin{split}
        &(a+3b-2L)q_{n}+L(q_{n}-2k)\\
        &=(a+b-L)q_{n}+2bq_{n}-2Lk<(a+b-L)q_{n},
    \end{split}
\end{equation*}
we have
\begin{equation*}
    |\phi(0)|\leqslant e^{(a+b-L)q_{n}+C\varepsilon q_{n}}(r_{-1}+r_{0}+r_{1})+e^{(a+3b-2L)q_{n}+C\varepsilon q_{n}}r_{2}.
\end{equation*}
By $|\phi(z)|\leqslant C_{\phi}(1+|z|)$, for any $-2\leqslant j\leqslant2$,
\begin{equation*}
    r_{j}\leqslant C_{\phi}\big(1+(|j|+10\varepsilon)q_{n}\big)\leqslant C(1+q_{n}).
\end{equation*}
Since $a+b-L<0$ and $a+3b<2(a+b)$, for sufficiently small fixed $\varepsilon>0$,
\begin{equation*}
    1=|\phi(0)|\leqslant C(1+q_{n})\big(e^{(a+b-L)q_{n}+C\varepsilon q_{n}}+e^{2(a+b-L)q_{n}+C\varepsilon q_{n}}\big)\to0,
\end{equation*}
which contradicts $\phi(0)=1$.

\textbf{Case 4: $m\in J_{1}\bigcap(k,q_{n}]$.} Then
\begin{equation*}
    x_{1}'=m-q_{n}\in[-q_{n}+k,0]\quad \text{and}\quad x_{2}'=m+q_{n}\in[q_{n}+k,2q_{n}].
\end{equation*}
By \hyperref[albetween]{Proposition~\ref*{albetween}}, we have
\begin{equation}\label{phi4}
    \begin{split}
        |\phi(x_{1}')|
        &\leqslant e^{C\varepsilon q_{n}}\big(r_{-1+\eta}e^{-L(m-k)}+r_{0}e^{-L(q_{n}-m)}\big),\\
        |\phi(x_{2}')|
        &\leqslant e^{C\varepsilon q_{n}}\big(r_{1+\eta}e^{-L(m-k)}+r_{2}e^{-L(q_{n}-m)}\big).
    \end{split}
\end{equation}
By the assumption $b<L\min\{\eta,1-\eta\}$, we have $Lm>Lk>bq_{n}$. Applying \hyperref[alminor]{Lemma~\ref*{alminor}}(1) with $X=X'=0$ and $\mu=m/q_{n}>0$, one has
\begin{equation}\label{clipg4}
    \begin{split}
        \log|P_{[1,x_{2}]}(E)|&\leqslant Lx_{2}-bq_{n}-\min\{Lm,bq_{n}\}+C\varepsilon q_{n}\\
        &\leqslant L(q_{n}+m)-2bq_{n}+C\varepsilon q_{n},\\
        \log|P_{[x_{1},-1]}(E)|&\leqslant-Lx_{1}-\min\{bq_{n},L(k-m)_{+}\}+C\varepsilon q_{n}\\
        &\leqslant L(q_{n}-m)+C\varepsilon q_{n}.
    \end{split}
\end{equation}
Substituting \eqref{phi4} and \eqref{clipg4} into \eqref{clipgf} with $x=0$, we obtain
\begin{equation*}
    \begin{split}
        |\phi(0)|&\leqslant e^{(a-L)q_{n}+Lm+C\varepsilon q_{n}}\big(r_{-1+\eta}e^{-L(m-k)}+r_{0}e^{-L(q_{n}-m)}\big)\\
        &\qquad+e^{(a+2b-L)q_{n}-Lm+C\varepsilon q_{n}}\big(r_{1+\eta}e^{-L(m-k)}+r_{2}e^{-L(q_{n}-m)}\big)\\
        &\leqslant e^{(a-L)q_{n}+Lk+C\varepsilon q_{n}}r_{-1+\eta}
        +e^{aq_{n}-2L(q_{n}-m)+C\varepsilon q_{n}}r_{0}\\
        &\qquad+e^{(a+2b-L)q_{n}-2Lm+Lk+C\varepsilon q_{n}}r_{1+\eta}
        +e^{(a+2b-2L)q_{n}+C\varepsilon q_{n}}r_{2}.
    \end{split}
\end{equation*}
Applying \hyperref[alweak]{Proposition~\ref*{alweak}}, we get
\begin{equation*}
    \begin{split}
        r_{-1+\eta}&\leqslant e^{bq_{n}+C\varepsilon q_{n}}\big(e^{-Lk}r_{-1}+e^{-L(q_{n}-k)}r_{0}\big),\\
        r_{1+\eta}&\leqslant e^{bq_{n}+C\varepsilon q_{n}}\big(e^{-Lk}r_{1}+e^{-L(q_{n}-k)}r_{2}\big).
    \end{split}
\end{equation*}
Thus
\begin{equation*}
    \begin{split}
        |\phi(0)|&\leqslant e^{(a+2b-2L)q_{n}+C\varepsilon q_{n}}r_{2}
        +e^{(a+3b-2L)q_{n}-2L(m-k)+C\varepsilon q_{n}}r_{2}\\
        &\qquad+e^{(a+3b-L)q_{n}-2Lm+C\varepsilon q_{n}}r_{1}
        +e^{(a+b-L)q_{n}+C\varepsilon q_{n}}r_{-1}\\
        &\qquad+e^{aq_{n}-2L(q_{n}-m)+C\varepsilon q_{n}}r_{0}
        +e^{(a+b)q_{n}-2L(q_{n}-k)+C\varepsilon q_{n}}r_{0}.
    \end{split}
\end{equation*}
Since $k<m\leqslant q_{n}/2$ and $Lm>bq_{n}$, we have
\begin{equation*}
    |\phi(0)|\leqslant e^{(a+b-L)q_{n}+C\varepsilon q_{n}}(r_{-1}+r_{0}+r_{1})+e^{(a+3b-2L)q_{n}+C\varepsilon q_{n}}r_{2}.
\end{equation*}
By $|\phi(z)|\leqslant C_{\phi}(1+|z|)$, for any $-2\leqslant j\leqslant2$,
\begin{equation*}
    r_{j}\leqslant C_{\phi}\big(1+(|j|+10\varepsilon)q_{n}\big)\leqslant C(1+q_{n}).
\end{equation*}
Since $a+b-L<0$ and $a+3b-2L=(a+b-L)+(2b-L)<0$, for sufficiently small fixed $\varepsilon>0$,
\begin{equation*}
    1=|\phi(0)|\leqslant C(1+q_{n})\big(e^{(a+b-L)q_{n}+C\varepsilon q_{n}}+e^{(a+3b-2L)q_{n}+C\varepsilon q_{n}}\big)\to0,
\end{equation*}
which contradicts $\phi(0)=1$.

It follows from \textbf{Cases 1}, \textbf{2}, \textbf{3} and \textbf{4} that $m\in J_{2}$.

Since $|r_{n}|\leqslant10\varepsilon\hat{k}$ and $|m-\ell q_{n}|\leqslant q_{n}/2$,
\begin{equation*}
    |p-m|\leqslant|r_{n}|+|m-\ell q_{n}|\leqslant(10\varepsilon+1/2)q_{n}<q_{n}-1
\end{equation*}
for sufficiently small $\varepsilon$ and sufficiently large $n$. Thus $p\in I_{m}$. By \eqref{clipgf} with $x=p$,
\begin{equation*}
    |\phi(p)|\leqslant e^{-2q_{n}L+(a+2b+C\varepsilon)q_{n}}\big(|P_{[p+1,x_{2}]}(E)|\,|\phi(x_{1}')|+|P_{[x_{1},p-1]}(E)|\,|\phi(x_{2}')|\big).
\end{equation*}

For $\ell-2\leqslant j\leqslant\ell+1$, we have $|j|\leqslant2|\ell|+1$ and $|k+jq_{n}|<(|\ell|+2)q_{n}$. By \eqref{clipwin},
\begin{equation*}
    \bigg(\frac{2|k+jq_{n}|}{q_{n}}+12\bigg)e^{-G(q_{n})}\leqslant(2|\ell|+16)e^{-G(q_{n})}\leqslant\frac{1}{8q_{n}}.
\end{equation*}
Applying \hyperref[alweak]{Proposition~\ref*{alweak}} and using \eqref{clipR}, we obtain
\begin{equation}\label{clipphase}
    r_{j+\eta}\leqslant e^{bq_{n}+C\varepsilon q_{n}}\big(e^{-Lk}r_{j}+e^{-L(q_{n}-k)}r_{j+1}\big),\qquad\ell-2\leqslant j\leqslant\ell+1.
\end{equation}

\textbf{Case 1': $m\in J_{2}\bigcap[(\ell-1)q_{n},(\ell-1)q_{n}+k]$.} Then
\begin{equation*}
    \begin{split}
        x_{1}'&=m-q_{n}\in[(\ell-2)q_{n},(\ell-2)q_{n}+k],\\
        x_{2}'&=m+q_{n}\in[\ell q_{n},\ell q_{n}+k].
    \end{split}
\end{equation*}
By \hyperref[albetween]{Proposition~\ref*{albetween}}, we have
\begin{equation}\label{phip1}
    \begin{split}
        |\phi(x_{1}')|
        &\leqslant e^{C\varepsilon q_{n}}\big(r_{\ell-2}e^{-L(m-(\ell-1)q_{n})}+r_{\ell-2+\eta}e^{-L((\ell-1)q_{n}+k-m)}\big),\\
        |\phi(x_{2}')|
        &\leqslant e^{C\varepsilon q_{n}}\big(r_{\ell}e^{-L(m-(\ell-1)q_{n})}+r_{\ell+\eta}e^{-L((\ell-1)q_{n}+k-m)}\big).
    \end{split}
\end{equation}
By the assumption $b<L\min\{\eta,1-\eta\}$, we have $-L(m-\ell q_{n})\geqslant L(q_{n}-k)>bq_{n}$. Applying \hyperref[alminor]{Lemma~\ref*{alminor}}(1) with $X=\ell q_{n}$, $X'=p$ and $\mu=(m-\ell q_{n})/q_{n}\leqslant0$, one has
\begin{equation}\label{cliph1}
    \begin{split}
        \log|P_{[p+1,x_{2}]}(E)|&\leqslant L(x_{2}-\ell q_{n})-\min\{bq_{n},L(m-(\ell-1)q_{n}-k)_{+}\}+C\varepsilon q_{n}\\
        &\leqslant L(m-(\ell-1)q_{n})+C\varepsilon q_{n},\\
        \log|P_{[x_{1},p-1]}(E)|&\leqslant L(\ell q_{n}-x_{1})-bq_{n}-\min\{-L(m-\ell q_{n}),bq_{n}\}+C\varepsilon q_{n}\\
        &\leqslant L((\ell+1)q_{n}-m)-2bq_{n}+C\varepsilon q_{n}.
    \end{split}
\end{equation}
Substituting \eqref{phip1} and \eqref{cliph1} into \eqref{clipgf} with $x=p$, we obtain
\begin{equation*}
    \begin{split}
        |\phi(p)|&\leqslant e^{(a+2b-L)q_{n}+L(m-\ell q_{n})+C\varepsilon q_{n}}
        \big(r_{\ell-2}e^{-L(m-(\ell-1)q_{n})}+r_{\ell-2+\eta}e^{-L((\ell-1)q_{n}+k-m)}\big)\\
        &\qquad+e^{(a-L)q_{n}-L(m-\ell q_{n})+C\varepsilon q_{n}}
        \big(r_{\ell}e^{-L(m-(\ell-1)q_{n})}+r_{\ell+\eta}e^{-L((\ell-1)q_{n}+k-m)}\big)\\
        &\leqslant e^{(a+2b-2L)q_{n}+C\varepsilon q_{n}}r_{\ell-2}
        +e^{(a+2b)q_{n}+2L(m-\ell q_{n})-Lk+C\varepsilon q_{n}}r_{\ell-2+\eta}\\
        &\qquad+e^{aq_{n}-2L(m-(\ell-1)q_{n})+C\varepsilon q_{n}}r_{\ell}
        +e^{aq_{n}-Lk+C\varepsilon q_{n}}r_{\ell+\eta}.
    \end{split}
\end{equation*}
Applying \eqref{clipphase} with $j=\ell,\ell-2$, we get
\begin{equation*}
    \begin{split}
        r_{\ell+\eta}&\leqslant e^{bq_{n}+C\varepsilon q_{n}}\big(e^{-Lk}r_{\ell}+e^{-L(q_{n}-k)}r_{\ell+1}\big),\\
        r_{\ell-2+\eta}&\leqslant e^{bq_{n}+C\varepsilon q_{n}}\big(e^{-Lk}r_{\ell-2}+e^{-L(q_{n}-k)}r_{\ell-1}\big).
    \end{split}
\end{equation*}
Thus
\begin{equation*}
    \begin{split}
        |\phi(p)|&\leqslant e^{(a+2b-2L)q_{n}+C\varepsilon q_{n}}r_{\ell-2}
        +e^{(a+3b)q_{n}-2L(\ell q_{n}+k-m)+C\varepsilon q_{n}}r_{\ell-2}\\
        &\qquad+e^{(a+3b-L)q_{n}+2L(m-\ell q_{n})+C\varepsilon q_{n}}r_{\ell-1}
        +e^{(a+b-L)q_{n}+C\varepsilon q_{n}}r_{\ell+1}\\
        &\qquad+e^{aq_{n}-2L(m-(\ell-1)q_{n})+C\varepsilon q_{n}}r_{\ell}
        +e^{(a+b)q_{n}-2Lk+C\varepsilon q_{n}}r_{\ell}.
    \end{split}
\end{equation*}
Since $\ell q_{n}+k-m\geqslant q_{n}$, $-L(m-\ell q_{n})>bq_{n}$ and $k\geqslant m-(\ell-1)q_{n}\geqslant q_{n}/2$, we have
\begin{equation}\label{clipl}
    \begin{split}
        |\phi(p)|&\leqslant e^{(a+b-L)q_{n}+C\varepsilon q_{n}}(r_{\ell-1}+r_{\ell}+r_{\ell+1})\\
        &\qquad+e^{(a+3b-2L)q_{n}+C\varepsilon q_{n}}r_{\ell-2}.
    \end{split}
\end{equation}

\textbf{Case 2': $m\in J_{2}\bigcap((\ell-1)q_{n}+k,\ell q_{n}]$.} Then
\begin{equation*}
    \begin{split}
        x_{1}'&=m-q_{n}\in[(\ell-2)q_{n}+k,(\ell-1)q_{n}],\\
        x_{2}'&=m+q_{n}\in[\ell q_{n}+k,(\ell+1)q_{n}].
    \end{split}
\end{equation*}
By \hyperref[albetween]{Proposition~\ref*{albetween}}, we have
\begin{equation}\label{phip2}
    \begin{split}
        |\phi(x_{1}')|
        &\leqslant e^{C\varepsilon q_{n}}\big(r_{\ell-2+\eta}e^{-L(m-(\ell-1)q_{n}-k)}+r_{\ell-1}e^{L(m-\ell q_{n})}\big),\\
        |\phi(x_{2}')|
        &\leqslant e^{C\varepsilon q_{n}}\big(r_{\ell+\eta}e^{-L(m-(\ell-1)q_{n}-k)}+r_{\ell+1}e^{L(m-\ell q_{n})}\big).
    \end{split}
\end{equation}
By the assumption $b<L\min\{\eta,1-\eta\}$, we have $Lk<(L-b)q_{n}$. Applying \hyperref[alminor]{Lemma~\ref*{alminor}}(1) with $X=\ell q_{n}$, $X'=p$ and $\mu=(m-\ell q_{n})/q_{n}\leqslant0$, one has
\begin{equation}\label{cliph2}
    \begin{split}
        \log|P_{[p+1,x_{2}]}(E)|&\leqslant L(x_{2}-\ell q_{n})-\min\{bq_{n},L((1+\mu)q_{n}-k)_{+}\}+C\varepsilon q_{n}\\
        &\leqslant L(1+\mu)q_{n}-(bq_{n}+L\mu q_{n})_{+}+C\varepsilon q_{n}\\
        &=\min\{(L-b)q_{n},L(1+\mu)q_{n}\}+C\varepsilon q_{n},\\
        \log|P_{[x_{1},p-1]}(E)|&\leqslant L(\ell q_{n}-x_{1})-bq_{n}-\min\{-L\mu q_{n},bq_{n}\}+C\varepsilon q_{n}\\
        &\leqslant (L-b)q_{n}-L\mu q_{n}-\min\{-L\mu q_{n},bq_{n}\}+C\varepsilon q_{n}.
    \end{split}
\end{equation}
Substituting \eqref{phip2} and \eqref{cliph2} into \eqref{clipgf} with $x=p$, we obtain
\begin{equation*}
    \begin{split}
        |\phi(p)|&\leqslant e^{(a+2b-2L)q_{n}+C\varepsilon q_{n}}e^{L(1+\mu)q_{n}}e^{-L((1+\mu)q_{n}-k)}r_{\ell-2+\eta}\\
        &\qquad+e^{(a+2b-2L)q_{n}+C\varepsilon q_{n}}e^{(L-b)q_{n}}e^{L\mu q_{n}}r_{\ell-1}\\
        &\qquad+e^{(a+b-L)q_{n}-L\mu q_{n}-\min\{-L\mu q_{n},bq_{n}\}+C\varepsilon q_{n}}e^{-L((1+\mu)q_{n}-k)}r_{\ell+\eta}\\
        &\qquad+e^{(a+b-L)q_{n}-L\mu q_{n}-\min\{-L\mu q_{n},bq_{n}\}+C\varepsilon q_{n}}e^{L\mu q_{n}}r_{\ell+1}\\
        &\leqslant e^{(a+2b-2L)q_{n}+Lk+C\varepsilon q_{n}}r_{\ell-2+\eta}
        +e^{(a+b-L)q_{n}+L\mu q_{n}+C\varepsilon q_{n}}r_{\ell-1}\\
        &\qquad+e^{(a-L)q_{n}+L\min\{k,q_{n}-k\}+C\varepsilon q_{n}}r_{\ell+\eta}
        +e^{(a+b-L)q_{n}+C\varepsilon q_{n}}r_{\ell+1},
    \end{split}
\end{equation*}
where for the $r_{\ell+\eta}$ term we used $-\mu q_{n}\leqslant\min\{q_{n}-k,q_{n}/2\}$ and $bq_{n}<L\min\{q_{n}-k,q_{n}/2\}$ to obtain
\begin{equation*}
    \begin{split}
        L(k-q_{n}-2\mu q_{n})+bq_{n}-\min\{-L\mu q_{n},bq_{n}\}
        &=L(k-q_{n}-2\mu q_{n})+(bq_{n}+L\mu q_{n})_{+}\\
        &\leqslant L(k-q_{n}-\mu q_{n}+\min\{q_{n}-k,q_{n}/2\})\\
        &\leqslant L(k-q_{n}+2\min\{q_{n}-k,q_{n}/2\})\\
        &=L\min\{k,q_{n}-k\}.
    \end{split}
\end{equation*}
Applying \hyperref[alweak]{Proposition~\ref*{alweak}} with $j=\ell,\ell-2$ and using \eqref{clipwin} and \eqref{clipR}, we get
\begin{equation*}
    \begin{split}
        r_{\ell+\eta}&\leqslant e^{bq_{n}+C\varepsilon q_{n}}\big(e^{-Lk}r_{\ell}+e^{-L(q_{n}-k)}r_{\ell+1}\big),\\
        r_{\ell-2+\eta}&\leqslant e^{bq_{n}+C\varepsilon q_{n}}\big(e^{-Lk}r_{\ell-2}+e^{-L(q_{n}-k)}r_{\ell-1}\big).
    \end{split}
\end{equation*}
Thus
\begin{equation*}
    \begin{split}
        |\phi(p)|&\leqslant e^{(a+3b-2L)q_{n}+C\varepsilon q_{n}}r_{\ell-2}
        +e^{(a+3b-2L)q_{n}+L(2k-q_{n})+C\varepsilon q_{n}}r_{\ell-1}\\
        &\qquad+e^{(a+b-L)q_{n}+L\mu q_{n}+C\varepsilon q_{n}}r_{\ell-1}
        +e^{(a+b-L)q_{n}+C\varepsilon q_{n}}r_{\ell+1}\\
        &\qquad+e^{(a+b-L)q_{n}+L\min\{k,q_{n}-k\}-Lk+C\varepsilon q_{n}}r_{\ell}\\
        &\qquad+e^{(a+b-L)q_{n}+L\min\{k,q_{n}-k\}-L(q_{n}-k)+C\varepsilon q_{n}}r_{\ell+1}.
    \end{split}
\end{equation*}
Since $L\mu q_{n}\leqslant0$ and
\begin{equation*}
    \begin{split}
        (a+3b-2L)q_{n}+L(2k-q_{n})
        &=(a+b-L)q_{n}+2bq_{n}-2L(q_{n}-k)\\
        &<(a+b-L)q_{n},
    \end{split}
\end{equation*}
we obtain \eqref{clipl}.

\textbf{Case 3': $m\in J_{2}\bigcap(\ell q_{n},\ell q_{n}+k]$.} Then
\begin{equation*}
    \begin{split}
        x_{1}'&=m-q_{n}\in[(\ell-1)q_{n},(\ell-1)q_{n}+k],\\
        x_{2}'&=m+q_{n}\in[(\ell+1)q_{n},(\ell+1)q_{n}+k].
    \end{split}
\end{equation*}
By \hyperref[albetween]{Proposition~\ref*{albetween}}, we have
\begin{equation}\label{phip3}
    \begin{split}
        |\phi(x_{1}')|
        &\leqslant e^{C\varepsilon q_{n}}\big(r_{\ell-1}e^{-L(m-\ell q_{n})}+r_{\ell-1+\eta}e^{-L(\ell q_{n}+k-m)}\big),\\
        |\phi(x_{2}')|
        &\leqslant e^{C\varepsilon q_{n}}\big(r_{\ell+1}e^{-L(m-\ell q_{n})}+r_{\ell+1+\eta}e^{-L(\ell q_{n}+k-m)}\big).
    \end{split}
\end{equation}
By the assumption $b<L\min\{\eta,1-\eta\}$, we have $L(q_{n}-k)<(L-b)q_{n}$. Applying \hyperref[alminor]{Lemma~\ref*{alminor}}(1) with $X=\ell q_{n}$, $X'=p$ and $\mu=(m-\ell q_{n})/q_{n}>0$, one has
\begin{equation}\label{cliph3}
    \begin{split}
        \log|P_{[p+1,x_{2}]}(E)|&\leqslant L(x_{2}-\ell q_{n})-bq_{n}-\min\{L\mu q_{n},bq_{n}\}+C\varepsilon q_{n}\\
        &\leqslant (L-b)q_{n}+L\mu q_{n}-\min\{L\mu q_{n},bq_{n}\}+C\varepsilon q_{n},\\
        \log|P_{[x_{1},p-1]}(E)|&\leqslant L(\ell q_{n}-x_{1})-\min\{bq_{n},L(k-\mu q_{n})_{+}\}+C\varepsilon q_{n}\\
        &\leqslant L(1-\mu)q_{n}-(bq_{n}-L\mu q_{n})_{+}+C\varepsilon q_{n}\\
        &=\min\{(L-b)q_{n},L(1-\mu)q_{n}\}+C\varepsilon q_{n}.
    \end{split}
\end{equation}
Substituting \eqref{phip3} and \eqref{cliph3} into \eqref{clipgf} with $x=p$, we obtain
\begin{equation*}
    \begin{split}
        |\phi(p)|&\leqslant e^{(a+b-L)q_{n}+L\mu q_{n}-\min\{L\mu q_{n},bq_{n}\}+C\varepsilon q_{n}}e^{-L\mu q_{n}}r_{\ell-1}\\
        &\qquad+e^{(a+b-L)q_{n}+L\mu q_{n}-\min\{L\mu q_{n},bq_{n}\}+C\varepsilon q_{n}}e^{-L(k-\mu q_{n})}r_{\ell-1+\eta}\\
        &\qquad+e^{(a+2b-2L)q_{n}+C\varepsilon q_{n}}e^{(L-b)q_{n}}e^{-L\mu q_{n}}r_{\ell+1}\\
        &\qquad+e^{(a+2b-2L)q_{n}+C\varepsilon q_{n}}e^{L(1-\mu)q_{n}}e^{-L(k-\mu q_{n})}r_{\ell+1+\eta}\\
        &\leqslant e^{(a+b-L)q_{n}+C\varepsilon q_{n}}r_{\ell-1}
        +e^{(a-L)q_{n}+L\min\{k,q_{n}-k\}+C\varepsilon q_{n}}r_{\ell-1+\eta}\\
        &\qquad+e^{(a+b-L)q_{n}-L\mu q_{n}+C\varepsilon q_{n}}r_{\ell+1}
        +e^{(a+2b-2L)q_{n}+L(q_{n}-k)+C\varepsilon q_{n}}r_{\ell+1+\eta},
    \end{split}
\end{equation*}
where for the $r_{\ell-1+\eta}$ term we used $\mu q_{n}\leqslant\min\{k,q_{n}/2\}$ and $bq_{n}<L\min\{k,q_{n}/2\}$ to obtain
\begin{equation*}
    \begin{split}
        L(2\mu q_{n}-k)+bq_{n}-\min\{L\mu q_{n},bq_{n}\}
        &=L(2\mu q_{n}-k)+(bq_{n}-L\mu q_{n})_{+}\\
        &\leqslant L(\mu q_{n}+\min\{k,q_{n}/2\}-k)\\
        &\leqslant L(2\min\{k,q_{n}/2\}-k)=L\min\{k,q_{n}-k\}.
    \end{split}
\end{equation*}
Applying \hyperref[alweak]{Proposition~\ref*{alweak}} with $j=\ell-1,\ell+1$ and using \eqref{clipwin} and \eqref{clipR}, we get
\begin{equation*}
    \begin{split}
        r_{\ell-1+\eta}&\leqslant e^{bq_{n}+C\varepsilon q_{n}}\big(e^{-Lk}r_{\ell-1}+e^{-L(q_{n}-k)}r_{\ell}\big),\\
        r_{\ell+1+\eta}&\leqslant e^{bq_{n}+C\varepsilon q_{n}}\big(e^{-Lk}r_{\ell+1}+e^{-L(q_{n}-k)}r_{\ell+2}\big).
    \end{split}
\end{equation*}
Thus
\begin{equation*}
    \begin{split}
        |\phi(p)|&\leqslant e^{(a+3b-2L)q_{n}+C\varepsilon q_{n}}r_{\ell+2}
        +e^{(a+3b-2L)q_{n}+L(q_{n}-2k)+C\varepsilon q_{n}}r_{\ell+1}\\
        &\qquad+e^{(a+b-L)q_{n}-L\mu q_{n}+C\varepsilon q_{n}}r_{\ell+1}
        +e^{(a+b-L)q_{n}+C\varepsilon q_{n}}r_{\ell-1}\\
        &\qquad+e^{(a+b-L)q_{n}+L\min\{k,q_{n}-k\}-Lk+C\varepsilon q_{n}}r_{\ell-1}\\
        &\qquad+e^{(a+b-L)q_{n}+L\min\{k,q_{n}-k\}-L(q_{n}-k)+C\varepsilon q_{n}}r_{\ell}.
    \end{split}
\end{equation*}
Since $-L\mu q_{n}\leqslant0$ and
\begin{equation*}
    \begin{split}
        (a+3b-2L)q_{n}+L(q_{n}-2k)
        &=(a+b-L)q_{n}+2bq_{n}-2Lk\\
        &<(a+b-L)q_{n},
    \end{split}
\end{equation*}
we have
\begin{equation}\label{clipr}
    \begin{split}
        |\phi(p)|&\leqslant e^{(a+b-L)q_{n}+C\varepsilon q_{n}}(r_{\ell-1}+r_{\ell}+r_{\ell+1})\\
        &\qquad+e^{(a+3b-2L)q_{n}+C\varepsilon q_{n}}r_{\ell+2}.
    \end{split}
\end{equation}

\textbf{Case 4': $m\in J_{2}\bigcap(\ell q_{n}+k,(\ell+1)q_{n}]$.} Then
\begin{equation*}
    \begin{split}
        x_{1}'&=m-q_{n}\in[(\ell-1)q_{n}+k,\ell q_{n}],\\
        x_{2}'&=m+q_{n}\in[(\ell+1)q_{n}+k,(\ell+2)q_{n}].
    \end{split}
\end{equation*}
By \hyperref[albetween]{Proposition~\ref*{albetween}}, we have
\begin{equation}\label{phip4}
    \begin{split}
        |\phi(x_{1}')|
        &\leqslant e^{C\varepsilon q_{n}}\big(r_{\ell-1+\eta}e^{-L(m-\ell q_{n}-k)}+r_{\ell}e^{-L((\ell+1)q_{n}-m)}\big),\\
        |\phi(x_{2}')|
        &\leqslant e^{C\varepsilon q_{n}}\big(r_{\ell+1+\eta}e^{-L(m-\ell q_{n}-k)}+r_{\ell+2}e^{-L((\ell+1)q_{n}-m)}\big).
    \end{split}
\end{equation}
By the assumption $b<L\min\{\eta,1-\eta\}$, we have $L(m-\ell q_{n})>Lk>bq_{n}$. Applying \hyperref[alminor]{Lemma~\ref*{alminor}}(1) with $X=\ell q_{n}$, $X'=p$ and $\mu=(m-\ell q_{n})/q_{n}>0$, one has
\begin{equation}\label{cliph4}
    \begin{split}
        \log|P_{[p+1,x_{2}]}(E)|&\leqslant L(x_{2}-\ell q_{n})-bq_{n}-\min\{L\mu q_{n},bq_{n}\}+C\varepsilon q_{n}\\
        &\leqslant L(1+\mu)q_{n}-2bq_{n}+C\varepsilon q_{n},\\
        \log|P_{[x_{1},p-1]}(E)|&\leqslant L(\ell q_{n}-x_{1})-\min\{bq_{n},L(k-\mu q_{n})_{+}\}+C\varepsilon q_{n}\\
        &\leqslant L(1-\mu)q_{n}+C\varepsilon q_{n}.
    \end{split}
\end{equation}
Substituting \eqref{phip4} and \eqref{cliph4} into \eqref{clipgf} with $x=p$, we obtain
\begin{equation*}
    \begin{split}
        |\phi(p)|&\leqslant e^{(a-L)q_{n}+L\mu q_{n}+C\varepsilon q_{n}}
        \big(r_{\ell-1+\eta}e^{-L(\mu q_{n}-k)}+r_{\ell}e^{-L(1-\mu)q_{n}}\big)\\
        &\qquad+e^{(a+2b-L)q_{n}-L\mu q_{n}+C\varepsilon q_{n}}
        \big(r_{\ell+1+\eta}e^{-L(\mu q_{n}-k)}+r_{\ell+2}e^{-L(1-\mu)q_{n}}\big)\\
        &\leqslant e^{(a-L)q_{n}+Lk+C\varepsilon q_{n}}r_{\ell-1+\eta}
        +e^{aq_{n}-2L(1-\mu)q_{n}+C\varepsilon q_{n}}r_{\ell}\\
        &\qquad+e^{(a+2b-L)q_{n}-2L\mu q_{n}+Lk+C\varepsilon q_{n}}r_{\ell+1+\eta}
        +e^{(a+2b-2L)q_{n}+C\varepsilon q_{n}}r_{\ell+2}.
    \end{split}
\end{equation*}
Applying \hyperref[alweak]{Proposition~\ref*{alweak}} with $j=\ell-1,\ell+1$ and using \eqref{clipwin} and \eqref{clipR}, we get
\begin{equation*}
    \begin{split}
        r_{\ell-1+\eta}&\leqslant e^{bq_{n}+C\varepsilon q_{n}}\big(e^{-Lk}r_{\ell-1}+e^{-L(q_{n}-k)}r_{\ell}\big),\\
        r_{\ell+1+\eta}&\leqslant e^{bq_{n}+C\varepsilon q_{n}}\big(e^{-Lk}r_{\ell+1}+e^{-L(q_{n}-k)}r_{\ell+2}\big).
    \end{split}
\end{equation*}
Thus
\begin{equation*}
    \begin{split}
        |\phi(p)|&\leqslant e^{(a+2b-2L)q_{n}+C\varepsilon q_{n}}r_{\ell+2}
        +e^{(a+3b-2L)q_{n}-2L(\mu q_{n}-k)+C\varepsilon q_{n}}r_{\ell+2}\\
        &\qquad+e^{(a+3b-L)q_{n}-2L\mu q_{n}+C\varepsilon q_{n}}r_{\ell+1}
        +e^{(a+b-L)q_{n}+C\varepsilon q_{n}}r_{\ell-1}\\
        &\qquad+e^{aq_{n}-2L(1-\mu)q_{n}+C\varepsilon q_{n}}r_{\ell}
        +e^{(a+b)q_{n}-2L(q_{n}-k)+C\varepsilon q_{n}}r_{\ell}.
    \end{split}
\end{equation*}
Since $k<\mu q_{n}\leqslant q_{n}/2$ and $L\mu q_{n}>bq_{n}$, we obtain \eqref{clipr}.

By \eqref{clipl} and \eqref{clipr}, for every $p\in\mathbb{Z}$ with $|p-\ell q_{n}|\leqslant10\varepsilon\hat{k}$,
\begin{equation*}
    \begin{split}
        |\phi(p)|&\leqslant e^{-(L-a-b)q_{n}+C\varepsilon q_{n}}(r_{\ell-1}+r_{\ell}+r_{\ell+1})\\
        &\qquad+e^{-(L-a-3b)q_{n}+C\varepsilon q_{n}}(r_{\ell-2}+r_{\ell+2}).
    \end{split}
\end{equation*}
Using $a+3b<2(a+b)$ and
taking the supremum over $|p-\ell q_{n}|\leqslant10\varepsilon\hat{k}$, we obtain
\begin{equation*}
    \begin{split}
        r_{\ell}&\leqslant e^{-(L-a-b)q_{n}+C\varepsilon q_{n}}(r_{\ell-1}+r_{\ell}+r_{\ell+1})\\
        &\qquad+e^{-2(L-a-b)q_{n}+C\varepsilon q_{n}}(r_{\ell-2}+r_{\ell+2}).
    \end{split}
\end{equation*}
Since $a+b<L$, for sufficiently small $\varepsilon$ and sufficiently large $q_{n}$,
\begin{equation*}
    e^{-(L-a-b)q_{n}+C\varepsilon q_{n}}\leqslant\frac{1}{2}.
\end{equation*}
Absorbing the $r_{\ell}$ term and increasing $C$ proves \eqref{clipfreq}.
\end{proof}

\begin{proposition}\label{alclip2}
Suppose that $0<b<L\min\{\eta,1-\eta\}$ and $b\leqslant a<L-b$. 
Let $\ell\in\mathbb{Z}\setminus\{-2,-1,0,1\}$ satisfy
\begin{equation}\label{pwin}
    (2|\ell+\eta|+16)e^{-G(q_{n})}\leqslant\frac{1}{8q_{n}}.
\end{equation}
Assume
\begin{equation}\label{pbase}
    \min\{R(k),G(q_{n})-\log(1+|\ell+\eta|)\}\geqslant bq_{n}-o(q_{n}),
\end{equation}
and
\begin{equation}\label{clipup4}
    G(\ell q_{n})\leqslant bq_{n}+o(q_{n}),\qquad R(k+\ell q_{n})\leqslant aq_{n}+o(q_{n}).
\end{equation}
Then for sufficiently small fixed $\varepsilon>0$ and sufficiently large $q_{n}$, we have
\begin{equation}\label{clipphase2}
    \begin{split}
        r_{\ell+\eta}
        &\leqslant e^{-(L-a-b)q_{n}+C\varepsilon q_{n}}(r_{\ell-1+\eta}+r_{\ell+1+\eta})\\
        &\qquad+e^{-2(L-a-b)q_{n}+C\varepsilon q_{n}}(r_{\ell-2+\eta}+r_{\ell+2+\eta}).
    \end{split}
\end{equation}
\end{proposition}

\begin{proof}
For $\ell-1\leqslant j\leqslant\ell+2$, we have $j\neq0$, $|\ell|\leqslant3|j|$ and $|j|e^{-G(q_{n})}<1/2$ by \eqref{pwin}. Hence \eqref{clipup4} gives
\begin{equation}\label{clipG}
    G(jq_{n})=G(\ell q_{n})+\log\frac{|\ell|}{|j|}\leqslant bq_{n}+\log3+o(q_{n}).
\end{equation}
If $R(k+\ell q_{n})\leqslant G(\ell q_{n})+\log6$, then $R(k+\ell q_{n})\leqslant bq_{n}+o(q_{n})$. Since $2|j|+12\leqslant2|\ell+\eta|+14$ for $j=\ell,\ell+1$, by \eqref{pwin} and \eqref{clipG}, applying \hyperref[alweak]{Proposition~\ref*{alweak}} to $r_{\ell+\eta}$ and \hyperref[alweak2]{Proposition~\ref*{alweak2}} to $r_{\ell},r_{\ell+1}$ gives
\begin{equation}\label{pweak}
    \begin{split}
        r_{\ell+\eta}&\leqslant e^{(2b-L)q_{n}+C\varepsilon q_{n}}(r_{\ell-1+\eta}+r_{\ell+1+\eta})\\
        &\qquad+2e^{-2(L\min\{\eta,1-\eta\}-b)q_{n}+C\varepsilon q_{n}}r_{\ell+\eta}.
    \end{split}
\end{equation}
For sufficiently small fixed $\varepsilon>0$ and sufficiently large $n$, we have
\begin{equation*}
    2e^{-2(L\min\{\eta,1-\eta\}-b)q_{n}+C\varepsilon q_{n}}\leqslant \frac{1}{2}.
\end{equation*}
Since $b\leqslant a$, this proves \eqref{clipphase2}.

Suppose now that $R(k+\ell q_{n})>G(\ell q_{n})+\log6$. For $j\in\{-2,-1,0,1,2\ell,2\ell+1\}$, we have $|\ell|/3\leqslant|j-\ell|\leqslant|\ell|+2$. By \eqref{pwin} and the triangle inequality,
\begin{equation*}
    e^{-R(k+jq_{n})}\geqslant |j-\ell|e^{-G(q_{n})}-e^{-R(k+\ell q_{n})}\geqslant\frac{1}{6}e^{-G(\ell q_{n})}.
\end{equation*}
Hence, by \eqref{clipup4},
\begin{equation}\label{clipR0}
    R(k+jq_{n})\leqslant G(\ell q_{n})+\log6\leqslant bq_{n}+o(q_{n}),\qquad j\in\{-2,-1,0,1,2\ell,2\ell+1\}.
\end{equation}

Let $p=k+\ell q_{n}+r_{n}$ with $|r_{n}|\leqslant 10\varepsilon\hat{k}$. Define two intervals
\begin{equation*}
    \begin{split}
        J_{1}&=[-\lfloor q_{n}/2\rfloor,q_{n}-1-\lfloor q_{n}/2\rfloor],\\
        J_{2}&=[k+(\ell-1) q_{n}+1+\lfloor q_{n}/2\rfloor,k+\ell q_{n}+\lfloor q_{n}/2\rfloor].
    \end{split}
\end{equation*}
Let $J=J_{1}\cup J_{2}$. Since $0<k<q_{n}$ and $\ell\notin\{-2,-1,0,1\}$, we have $|k+\ell q_{n}|>2q_{n}$. Thus we have $J_{1}\cap J_{2}=\emptyset$ and $\#J=2q_{n}$. For $m,j\in J$,
\begin{equation*}
    |m-j|,|m+j|\leqslant(2|\ell+\eta|+1)q_{n}.
\end{equation*}
By \eqref{pwin},
\begin{equation*}
    (2|\ell+\eta|+3)e^{-G(q_{n})}\leqslant(2|\ell+\eta|+16)e^{-G(q_{n})}\leqslant\frac{1}{8q_{n}}.
\end{equation*}
Applying \hyperref[alclasses]{Lemma~\ref*{alclasses}} with $Q=(2|\ell+\eta|+1)q_{n}$ gives that for any $m\in J$,
\begin{equation}\label{pclass}
    \operatorname{Lag}_{m}\leqslant\sum_{\substack{j\in J\setminus\{m\}\\m-j\in q_{n}\mathbb{Z}}}G(m-j)+\sum_{\substack{j\in J\setminus\{m\}\\m+j\in k+q_{n}\mathbb{Z}}}R(m+j)+o(q_{n}).
\end{equation}

We first estimate $\sum_{j}G(m-j)$. For any $m\in J$, there exists a unique $j\in J\setminus \{m\}$ such that $m-j\in q_{n}\mathbb{Z}$. For $m\in J_{1}$ and $j\in J_{2}$ with $j-m\in q_{n}\mathbb{Z}$, we have
\begin{equation*}
    |j-m-(k+\ell q_{n})|\leqslant|j-(k+\ell q_{n})|+|m|\leqslant q_{n}.
\end{equation*}
Thus $j-m\in\{\ell q_{n},(\ell+1)q_{n}\}$. By \eqref{clipG} and $G(-t)=G(t)$,
\begin{equation*}
    \sum_{\substack{j\in J\setminus\{m\}\\m-j\in q_{n}\mathbb{Z}}}G(m-j)\leqslant bq_{n}+o(q_{n}).
\end{equation*}

We next estimate $\sum_{j}R(m+j)$. For any $m\in J$, each of $J_{1}$ and $J_{2}$ contains exactly one $j$ such that $m+j\in k+q_{n}\mathbb{Z}$. For such a $j$, if $m$ and $j$ belong to different intervals, then
\begin{equation*}
    m+j-k-\ell q_{n}\in q_{n}\mathbb{Z},\qquad |m+j-k-\ell q_{n}|\leqslant\max J_{1}-\min J_{1}=q_{n}-1,
\end{equation*}
so $m+j=k+\ell q_{n}$.  If $m,j\in J_{1}$, then $|m+j|\leqslant q_{n}$. If $m,j\in J_{2}$, then $|m+j-2(k+\ell q_{n})|\leqslant q_{n}$. Thus, for $m+j\in k+q_{n}\mathbb{Z}$,
\begin{equation*}
    \begin{split}
        m+j&\in\{k-q_{n},k\},\qquad m,j\in J_{1},\\
        m+j&\in\{k+2\ell q_{n},k+(2\ell+1)q_{n}\},\qquad m,j\in J_{2}.
    \end{split}
\end{equation*}
Hence \eqref{clipR0} and \eqref{clipup4} give
\begin{equation*}
    \sum_{\substack{j\in J\setminus\{m\}\\m+j\in k+q_{n}\mathbb{Z}}}R(m+j)\leqslant(a+b)q_{n}+o(q_{n}).
\end{equation*}
Substituting these estimates into \eqref{pclass}, we obtain
\begin{equation*}
    \operatorname{Lag}_{m}\leqslant(a+2b)q_{n}+o(q_{n}),\qquad m\in J.
\end{equation*}
By \hyperref[lowlag]{Lemma~\ref*{lowlag}}, there exists $m\in J$ such that, for $I_{m}=[m-q_{n}+1,m+q_{n}-1]\eqqcolon[x_{1},x_{2}]$,
\begin{equation}\label{pdet}
    \begin{split}
        \log|P_{I_{m}}(E)|&\geqslant(2q_{n}-1)L-\operatorname{Lag}_{m}-\log(2q_{n})\\
        &\geqslant 2q_{n}L-(a+2b)q_{n}-C\varepsilon q_{n}.
    \end{split}
\end{equation}
By Green's formula, Cramer's rule and \eqref{pdet}, for $x\in I_{m}$,
\begin{equation}\label{pgf}
    \begin{aligned}
        |\phi(x)|&\leqslant|G_{I_{m}}(x,x_{1})|\,|\phi(x_{1}')|+|G_{I_{m}}(x,x_{2})|\,|\phi(x_{2}')|\\
        &\leqslant e^{-2q_{n}L+(a+2b)q_{n}+C\varepsilon q_{n}} (|P_{[x+1,x_{2}]}|\,|\phi(x_{1}')|+|P_{[x_{1},x-1]}|\,|\phi(x_{2}')|),
    \end{aligned}
\end{equation}
where $x_{1}'=x_{1}-1=m-q_{n}$ and $x_{2}'=x_{2}+1=m+q_{n}$.

We first assume that $m\in J_{1}$. Then $0\in I_{m}$ and $|m|\leqslant q_{n}/2$. By \eqref{pgf},
\begin{equation*}
    |\phi(0)|\leqslant e^{-2q_{n}L+(a+2b+C\varepsilon)q_{n}} (|P_{[1,x_{2}]}|\,|\phi(x_{1}')|+|P_{[x_{1},-1]}|\,|\phi(x_{2}')|).
\end{equation*}
We consider $4$ cases.

\textbf{Case 1: $m\in J_{1}\bigcap [-q_{n},k-q_{n}]$.} Then
\begin{equation*}
    x_{1}'=m-q_{n}\in[-2q_{n},-2q_{n}+k]\quad \text{and}\quad x_{2}'=m+q_{n}\in[0,k].
\end{equation*}
For $y\in\{x_{1}',x_{2}'\}$ and $s\in\mathbb{Z}$ with $sq_{n}\leqslant y\leqslant(s+1)q_{n}$, we have $|s|\leqslant |\ell+\eta|+5/2$ for every $m\in J$. Hence \eqref{pwin} gives
\begin{equation*}
    (2|s|+6)e^{-G(q_{n})}\leqslant(2|\ell+\eta|+11)e^{-G(q_{n})}\leqslant\frac{1}{8q_{n}}.
\end{equation*}
By \hyperref[albetween]{Proposition~\ref*{albetween}}, we have
\begin{equation}\label{po1}
    \begin{split}
        |\phi(x_{1}')|
        &\leqslant e^{C\varepsilon q_{n}}\big(r_{-2}e^{-L(q_{n}+m)}+r_{-2+\eta}e^{-L(k-(q_{n}+m))}\big),\\
        |\phi(x_{2}')|
        &\leqslant e^{C\varepsilon q_{n}}\big(r_{0}e^{-L(q_{n}+m)}+r_{\eta}e^{-L(k-(q_{n}+m))}\big).
    \end{split}
\end{equation}
If $m\in J$ and $t\in I_{m}$ is of the form $t=jq_{n}$ or $t=k+jq_{n}$, then $|j|\leqslant |\ell+\eta|+3$. By \eqref{pbase},
\begin{equation*}
    e^{-R(k)}+(|\ell+\eta|+3)e^{-G(q_{n})}\leqslant e^{-bq_{n}+o(q_{n})}.
\end{equation*}
The triangle inequality and the translation and reflection estimates preceding \hyperref[alminor]{Lemma~\ref*{alminor}} give its hypothesis on $W=I_{m}$.
By the assumption $b<L\min \{\eta,1-\eta\}$,  we have $-Lm\geqslant L(q_{n}-k)>bq_{n}$. Applying \hyperref[alminor]{Lemma~\ref*{alminor}}(1) with $X=X'=0$ and $\mu=m/q_{n}\leqslant0$, one has
\begin{equation}\label{pd1}
    \begin{split}
        \log|P_{[1,x_{2}]}(E)|&\leqslant Lx_{2}-\min\{bq_{n},L(q_{n}+m-k)_{+}\}+C\varepsilon q_{n}\\
        &\leqslant L(m+q_{n})+C\varepsilon q_{n},\\
        \log|P_{[x_{1},-1]}(E)|&\leqslant -Lx_{1}-bq_{n}-\min\{-Lm,bq_{n}\}+C\varepsilon q_{n}\\
        &\leqslant L(q_{n}-m)-2bq_{n}+C\varepsilon q_{n}.
    \end{split}
\end{equation}
Substituting \eqref{po1} and \eqref{pd1} into \eqref{pgf} with $x=0$, we obtain
\begin{equation*}
    \begin{split}
        |\phi(0)|&\leqslant 
        e^{(a+2b-L)q_{n}+Lm+C\varepsilon q_{n}}\big(r_{-2}e^{-L(q_{n}+m)}+r_{-2+\eta}e^{-L(k-(q_{n}+m))}\big)\\
        &\qquad+e^{(a-L)q_{n}-Lm+C\varepsilon q_{n}}\big(r_{0}e^{-L(q_{n}+m)}+r_{\eta}e^{-L(k-(q_{n}+m))}\big)\\
        &\leqslant e^{(a+2b)q_{n}+C\varepsilon q_{n}}(e^{-2Lq_{n}}r_{-2}+e^{2Lm-Lk}r_{-2+\eta})\\
        &\qquad+e^{aq_{n}+C\varepsilon q_{n}}(e^{-2L(q_{n}+m)}r_{0}+e^{-Lk}r_{\eta}).
    \end{split}
\end{equation*}
For $-2\leqslant j\leqslant1$, we have $|k+jq_{n}|<2q_{n}$. By \eqref{pwin},
\begin{equation*}
    \bigg(\frac{2|k+jq_{n}|}{q_{n}}+12\bigg)e^{-G(q_{n})}\leqslant16e^{-G(q_{n})}\leqslant\frac{1}{8q_{n}}.
\end{equation*}
Applying \hyperref[alweak]{Proposition~\ref*{alweak}} and using \eqref{clipR0}, we get
\begin{equation*}
    \begin{split}
        r_{\eta}&\leqslant e^{bq_{n}+C\varepsilon q_{n}}\big(e^{-Lk}r_{0}+e^{-L(q_{n}-k)}r_{1}\big),\\
        r_{-2+\eta}&\leqslant e^{bq_{n}+C\varepsilon q_{n}}\big(e^{-Lk}r_{-2}+e^{-L(q_{n}-k)}r_{-1}\big).
    \end{split}
\end{equation*}
Thus
\begin{equation*}
    \begin{split}
        |\phi(0)|&\leqslant
        e^{(a+2b-2L)q_{n}+C\varepsilon q_{n}}r_{-2}+e^{(a+3b)q_{n}-2L(k-m)+C\varepsilon q_{n}} r_{-2}
        \\
        &\qquad +e^{(a+3b-L)q_{n}+2Lm+C\varepsilon q_{n}}r_{-1}+e^{(a+b-L)q_{n}+C\varepsilon q_{n}}r_{1}\\
        &\qquad+ e^{aq_{n}-2L(q_{n}+m)+C\varepsilon q_{n}}r_{0}+e^{(a+b)q_{n}-2Lk+C\varepsilon q_{n}} r_{0}.
    \end{split}
\end{equation*}
Since $k-m\geqslant q_{n}$, $-Lm>bq_{n}$ and $k\geqslant q_{n}+m\geqslant q_{n}/2$, we have
\begin{equation*}
    \begin{split}
        |\phi(0)|&\leqslant e^{(a+b-L)q_{n}+C\varepsilon q_{n}}(r_{-1}+r_{0}+r_{1})+e^{(a+3b-2L)q_{n}+C\varepsilon q_{n}}r_{-2}.
    \end{split}
\end{equation*}
By $|\phi(z)|\leqslant C_{\phi}(1+|z|)$, for any $-2\leqslant j\leqslant2$,
\begin{equation*}
    r_{j}\leqslant C_{\phi}\big(1+(|j|+10\varepsilon)q_{n}\big)\leqslant C(1+q_{n}).
\end{equation*}
Since $a+b-L<0$ and $a+3b-2L=(a+b-L)+(2b-L)<0$, for sufficiently small fixed $\varepsilon>0$,
\begin{equation*}
    1=|\phi(0)|\leqslant C(1+q_{n})\big(e^{(a+b-L)q_{n}+C\varepsilon q_{n}}+e^{(a+3b-2L)q_{n}+C\varepsilon q_{n}}\big)\to0,
\end{equation*}
which contradicts $\phi(0)=1$.

\textbf{Case 2: $m\in J_{1}\bigcap(k-q_{n},0]$.} Then
\begin{equation*}
    x_{1}'=m-q_{n}\in[-2q_{n}+k,-q_{n}]\quad \text{and}\quad x_{2}'=m+q_{n}\in[k,q_{n}].
\end{equation*}
By \hyperref[albetween]{Proposition~\ref*{albetween}}, we have
\begin{equation}\label{po2}
    \begin{split}
        |\phi(x_{1}')|
        &\leqslant e^{C\varepsilon q_{n}}\big(r_{-2+\eta}e^{-L(q_{n}+m-k)}+r_{-1}e^{Lm}\big),\\
        |\phi(x_{2}')|
        &\leqslant e^{C\varepsilon q_{n}}\big(r_{\eta}e^{-L(q_{n}+m-k)}+r_{1}e^{Lm}\big).
    \end{split}
\end{equation}
By the assumption $b<L\min\{\eta,1-\eta\}$, we have $Lk<(L-b)q_{n}$. Applying \hyperref[alminor]{Lemma~\ref*{alminor}}(1) with $X=X'=0$ and $\mu=m/q_{n}\leqslant0$, one has
\begin{equation}\label{pd2}
    \begin{split}
        \log|P_{[1,x_{2}]}(E)|&\leqslant Lx_{2}-\min\{bq_{n},L(q_{n}+m-k)_{+}\}+C\varepsilon q_{n}\\
        &\leqslant L(m+q_{n})-(bq_{n}+Lm)_{+}+C\varepsilon q_{n}\\
        &=\min\{(L-b)q_{n},L(m+q_{n})\}+C\varepsilon q_{n},\\
        \log|P_{[x_{1},-1]}(E)|&\leqslant-Lx_{1}-bq_{n}-\min\{-Lm,bq_{n}\}+C\varepsilon q_{n}\\
        &\leqslant (L-b)q_{n}-Lm-\min\{-Lm,bq_{n}\}+C\varepsilon q_{n}.
    \end{split}
\end{equation}
Substituting \eqref{po2} and \eqref{pd2} into \eqref{pgf} with $x=0$, we obtain
\begin{equation*}
    \begin{split}
        |\phi(0)|&\leqslant e^{-2q_{n}L+(a+2b)q_{n}+C\varepsilon q_{n}} e^{L(m+q_{n})} e^{-L(q_{n}+m-k)}r_{-2+\eta}\\
        &\qquad+ e^{-2q_{n}L+(a+2b)q_{n}+C\varepsilon q_{n}} e^{(L-b)q_{n}} e^{Lm}r_{-1}\\
        &\qquad+ e^{-2q_{n}L+(a+2b)q_{n}+C\varepsilon q_{n}} e^{(L-b)q_{n}-Lm-\min \{-Lm,bq_{n}\}}e^{-L(q_{n}+m-k)} r_{\eta}\\
        &\qquad + e^{-2q_{n}L+(a+2b)q_{n}+C\varepsilon q_{n}} e^{(L-b)q_{n}-Lm-\min \{-Lm,bq_{n}\}}e^{Lm} r_{1}\\
        &\leqslant e^{(a+2b-2L)q_{n}+Lk+C\varepsilon q_{n}}r_{-2+\eta}
        +e^{(a+b-L)q_{n}+Lm+C\varepsilon q_{n}}r_{-1}\\
        &\qquad+e^{(a-L)q_{n}+L\min\{k,q_{n}-k\}+C\varepsilon q_{n}}r_{\eta}
        +e^{(a+b-L)q_{n}+C\varepsilon q_{n}}r_{1}.
    \end{split}
\end{equation*}
For the $r_{\eta}$ term, $-m\leqslant\min\{q_{n}-k,q_{n}/2\}$ and $bq_{n}<L\min\{q_{n}-k,q_{n}/2\}$ give
\begin{equation*}
    \begin{split}
        &L(k-q_{n}-2m)+bq_{n}-\min\{-Lm,bq_{n}\}\\
        &=L(k-q_{n}-2m)+(bq_{n}+Lm)_{+}\\
        &\leqslant L(k-q_{n}-m+\min\{q_{n}-k,q_{n}/2\})\\
        &\leqslant L(k-q_{n}+2\min\{q_{n}-k,q_{n}/2\})=L\min\{k,q_{n}-k\}.
    \end{split}
\end{equation*}
Applying \hyperref[alweak]{Proposition~\ref*{alweak}}, we get
\begin{equation*}
    \begin{split}
        r_{\eta}&\leqslant e^{bq_{n}+C\varepsilon q_{n}}\big(e^{-Lk}r_{0}+e^{-L(q_{n}-k)}r_{1}\big),\\
        r_{-2+\eta}&\leqslant e^{bq_{n}+C\varepsilon q_{n}}\big(e^{-Lk}r_{-2}+e^{-L(q_{n}-k)}r_{-1}\big).
    \end{split}
\end{equation*}
Thus
\begin{equation*}
    \begin{split}
        |\phi(0)|&\leqslant e^{(a+3b-2L)q_{n}+C\varepsilon q_{n}}r_{-2}
        +e^{(a+3b-2L)q_{n}+L(2k-q_{n})+C\varepsilon q_{n}}r_{-1}\\
        &\qquad+e^{(a+b-L)q_{n}+Lm+C\varepsilon q_{n}}r_{-1}
        +e^{(a+b-L)q_{n}+C\varepsilon q_{n}}r_{1}\\
        &\qquad+e^{(a+b-L)q_{n}+L\min\{k,q_{n}-k\}-Lk+C\varepsilon q_{n}}r_{0}\\
        &\qquad+e^{(a+b-L)q_{n}+L\min\{k,q_{n}-k\}-L(q_{n}-k)+C\varepsilon q_{n}}r_{1}.
    \end{split}
\end{equation*}
Since $Lm\leqslant0$ and
\begin{equation*}
    \begin{split}
        &(a+3b-2L)q_{n}+L(2k-q_{n})\\
        &=(a+b-L)q_{n}+2bq_{n}-2L(q_{n}-k)<(a+b-L)q_{n},
    \end{split}
\end{equation*}
we have
\begin{equation*}
    |\phi(0)|\leqslant e^{(a+b-L)q_{n}+C\varepsilon q_{n}}(r_{-1}+r_{0}+r_{1})+e^{(a+3b-2L)q_{n}+C\varepsilon q_{n}}r_{-2}.
\end{equation*}
By $|\phi(z)|\leqslant C_{\phi}(1+|z|)$, for any $-2\leqslant j\leqslant2$,
\begin{equation*}
    r_{j}\leqslant C_{\phi}\big(1+(|j|+10\varepsilon)q_{n}\big)\leqslant C(1+q_{n}).
\end{equation*}
Since $a+b-L<0$ and $a+3b-2L=(a+b-L)+(2b-L)<0$, for sufficiently small fixed $\varepsilon>0$,
\begin{equation*}
    1=|\phi(0)|\leqslant C(1+q_{n})\big(e^{(a+b-L)q_{n}+C\varepsilon q_{n}}+e^{(a+3b-2L)q_{n}+C\varepsilon q_{n}}\big)\to0,
\end{equation*}
which contradicts $\phi(0)=1$.

\textbf{Case 3: $m\in J_{1}\bigcap(0,k]$.} Then
\begin{equation*}
    x_{1}'=m-q_{n}\in[-q_{n},-q_{n}+k]\quad \text{and}\quad x_{2}'=m+q_{n}\in[q_{n},q_{n}+k].
\end{equation*}
By \hyperref[albetween]{Proposition~\ref*{albetween}}, we have
\begin{equation}\label{po3}
    \begin{split}
        |\phi(x_{1}')|
        &\leqslant e^{C\varepsilon q_{n}}\big(r_{-1}e^{-Lm}+r_{-1+\eta}e^{-L(k-m)}\big),\\
        |\phi(x_{2}')|
        &\leqslant e^{C\varepsilon q_{n}}\big(r_{1}e^{-Lm}+r_{1+\eta}e^{-L(k-m)}\big).
    \end{split}
\end{equation}
By the assumption $b<L\min\{\eta,1-\eta\}$, we have $L(q_{n}-k)<(L-b)q_{n}$. Applying \hyperref[alminor]{Lemma~\ref*{alminor}}(1) with $X=X'=0$ and $\mu=m/q_{n}>0$, one has
\begin{equation}\label{pd3}
    \begin{split}
        \log|P_{[1,x_{2}]}(E)|&\leqslant Lx_{2}-bq_{n}-\min\{Lm,bq_{n}\}+C\varepsilon q_{n}\\
        &\leqslant (L-b)q_{n}+Lm-\min\{Lm,bq_{n}\}+C\varepsilon q_{n},\\
        \log|P_{[x_{1},-1]}(E)|&\leqslant-Lx_{1}-\min\{bq_{n},L(k-m)_{+}\}+C\varepsilon q_{n}\\
        &\leqslant L(q_{n}-m)-(bq_{n}-Lm)_{+}+C\varepsilon q_{n}\\
        &=\min\{(L-b)q_{n},L(q_{n}-m)\}+C\varepsilon q_{n}.
    \end{split}
\end{equation}
Substituting \eqref{po3} and \eqref{pd3} into \eqref{pgf} with $x=0$, we obtain
\begin{equation*}
    \begin{split}
        |\phi(0)|&\leqslant e^{-2q_{n}L+(a+2b)q_{n}+C\varepsilon q_{n}}e^{(L-b)q_{n}+Lm-\min\{Lm,bq_{n}\}}e^{-Lm}r_{-1}\\
        &\qquad+e^{-2q_{n}L+(a+2b)q_{n}+C\varepsilon q_{n}}e^{(L-b)q_{n}+Lm-\min\{Lm,bq_{n}\}}e^{-L(k-m)}r_{-1+\eta}\\
        &\qquad+e^{-2q_{n}L+(a+2b)q_{n}+C\varepsilon q_{n}}e^{(L-b)q_{n}}e^{-Lm}r_{1}\\
        &\qquad+e^{-2q_{n}L+(a+2b)q_{n}+C\varepsilon q_{n}}e^{L(q_{n}-m)}e^{-L(k-m)}r_{1+\eta}\\
        &\leqslant e^{(a+b-L)q_{n}+C\varepsilon q_{n}}r_{-1}
        +e^{(a-L)q_{n}+L\min\{k,q_{n}-k\}+C\varepsilon q_{n}}r_{-1+\eta}\\
        &\qquad+e^{(a+b-L)q_{n}-Lm+C\varepsilon q_{n}}r_{1}
        +e^{(a+2b-2L)q_{n}+L(q_{n}-k)+C\varepsilon q_{n}}r_{1+\eta},
    \end{split}
\end{equation*}
where for the $r_{-1+\eta}$ term we used $m\leqslant\min\{k,q_{n}/2\}$ and $bq_{n}<L\min\{k,\allowbreak q_{n}/2\}$ to obtain
\begin{equation*}
    \begin{split}
        &L(2m-k)+bq_{n}-\min\{Lm,bq_{n}\}\\
        &=L(2m-k)+(bq_{n}-Lm)_{+}\\
        &\leqslant L(m+\min\{k,q_{n}/2\}-k)\\
        &\leqslant L(2\min\{k,q_{n}/2\}-k)=L\min\{k,q_{n}-k\}.
    \end{split}
\end{equation*}
Applying \hyperref[alweak]{Proposition~\ref*{alweak}}, we get
\begin{equation*}
    \begin{split}
        r_{-1+\eta}&\leqslant e^{bq_{n}+C\varepsilon q_{n}}\big(e^{-Lk}r_{-1}+e^{-L(q_{n}-k)}r_{0}\big),\\
        r_{1+\eta}&\leqslant e^{bq_{n}+C\varepsilon q_{n}}\big(e^{-Lk}r_{1}+e^{-L(q_{n}-k)}r_{2}\big).
    \end{split}
\end{equation*}
Thus
\begin{equation*}
    \begin{split}
        |\phi(0)|&\leqslant e^{(a+3b-2L)q_{n}+C\varepsilon q_{n}}r_{2}
        +e^{(a+3b-2L)q_{n}+L(q_{n}-2k)+C\varepsilon q_{n}}r_{1}\\
        &\qquad+e^{(a+b-L)q_{n}-Lm+C\varepsilon q_{n}}r_{1}
        +e^{(a+b-L)q_{n}+C\varepsilon q_{n}}r_{-1}\\
        &\qquad+e^{(a+b-L)q_{n}+L\min\{k,q_{n}-k\}-Lk+C\varepsilon q_{n}}r_{-1}\\
        &\qquad+e^{(a+b-L)q_{n}+L\min\{k,q_{n}-k\}-L(q_{n}-k)+C\varepsilon q_{n}}r_{0}.
    \end{split}
\end{equation*}
Since $-Lm\leqslant0$ and
\begin{equation*}
    \begin{split}
        &(a+3b-2L)q_{n}+L(q_{n}-2k)\\
        &=(a+b-L)q_{n}+2bq_{n}-2Lk<(a+b-L)q_{n},
    \end{split}
\end{equation*}
we have
\begin{equation*}
    |\phi(0)|\leqslant e^{(a+b-L)q_{n}+C\varepsilon q_{n}}(r_{-1}+r_{0}+r_{1})+e^{(a+3b-2L)q_{n}+C\varepsilon q_{n}}r_{2}.
\end{equation*}
By $|\phi(z)|\leqslant C_{\phi}(1+|z|)$, for any $-2\leqslant j\leqslant2$,
\begin{equation*}
    r_{j}\leqslant C_{\phi}\big(1+(|j|+10\varepsilon)q_{n}\big)\leqslant C(1+q_{n}).
\end{equation*}
Since $a+b-L<0$ and $a+3b-2L=(a+b-L)+(2b-L)<0$, for sufficiently small fixed $\varepsilon>0$,
\begin{equation*}
    1=|\phi(0)|\leqslant C(1+q_{n})\big(e^{(a+b-L)q_{n}+C\varepsilon q_{n}}+e^{(a+3b-2L)q_{n}+C\varepsilon q_{n}}\big)\to0,
\end{equation*}
which contradicts $\phi(0)=1$. 

\textbf{Case 4: $m\in J_{1}\bigcap(k,q_{n}]$.} Then
\begin{equation*}
    x_{1}'=m-q_{n}\in[-q_{n}+k,0]\quad \text{and}\quad x_{2}'=m+q_{n}\in[q_{n}+k,2q_{n}].
\end{equation*}
By \hyperref[albetween]{Proposition~\ref*{albetween}}, we have
\begin{equation}\label{po4}
    \begin{split}
        |\phi(x_{1}')|
        &\leqslant e^{C\varepsilon q_{n}}\big(r_{-1+\eta}e^{-L(m-k)}+r_{0}e^{-L(q_{n}-m)}\big),\\
        |\phi(x_{2}')|
        &\leqslant e^{C\varepsilon q_{n}}\big(r_{1+\eta}e^{-L(m-k)}+r_{2}e^{-L(q_{n}-m)}\big).
    \end{split}
\end{equation}
By the assumption $b<L\min\{\eta,1-\eta\}$, we have $Lm>Lk>bq_{n}$. Applying \hyperref[alminor]{Lemma~\ref*{alminor}}(1) with $X=X'=0$ and $\mu=m/q_{n}>0$, one has
\begin{equation}\label{pd4}
    \begin{split}
        \log|P_{[1,x_{2}]}(E)|&\leqslant Lx_{2}-bq_{n}-\min\{Lm,bq_{n}\}+C\varepsilon q_{n}\\
        &\leqslant L(q_{n}+m)-2bq_{n}+C\varepsilon q_{n},\\
        \log|P_{[x_{1},-1]}(E)|&\leqslant-Lx_{1}-\min\{bq_{n},L(k-m)_{+}\}+C\varepsilon q_{n}\\
        &\leqslant L(q_{n}-m)+C\varepsilon q_{n}.
    \end{split}
\end{equation}
Substituting \eqref{po4} and \eqref{pd4} into \eqref{pgf} with $x=0$, we obtain
\begin{equation*}
    \begin{split}
        |\phi(0)|&\leqslant e^{(a-L)q_{n}+Lm+C\varepsilon q_{n}}\big(r_{-1+\eta}e^{-L(m-k)}+r_{0}e^{-L(q_{n}-m)}\big)\\
        &\qquad+e^{(a+2b-L)q_{n}-Lm+C\varepsilon q_{n}}\big(r_{1+\eta}e^{-L(m-k)}+r_{2}e^{-L(q_{n}-m)}\big)\\
        &\leqslant e^{(a-L)q_{n}+Lk+C\varepsilon q_{n}}r_{-1+\eta}
        +e^{aq_{n}-2L(q_{n}-m)+C\varepsilon q_{n}}r_{0}\\
        &\qquad+e^{(a+2b-L)q_{n}-2Lm+Lk+C\varepsilon q_{n}}r_{1+\eta}
        +e^{(a+2b-2L)q_{n}+C\varepsilon q_{n}}r_{2}.
    \end{split}
\end{equation*}
Applying \hyperref[alweak]{Proposition~\ref*{alweak}}, we get
\begin{equation*}
    \begin{split}
        r_{-1+\eta}&\leqslant e^{bq_{n}+C\varepsilon q_{n}}\big(e^{-Lk}r_{-1}+e^{-L(q_{n}-k)}r_{0}\big),\\
        r_{1+\eta}&\leqslant e^{bq_{n}+C\varepsilon q_{n}}\big(e^{-Lk}r_{1}+e^{-L(q_{n}-k)}r_{2}\big).
    \end{split}
\end{equation*}
Thus
\begin{equation*}
    \begin{split}
        |\phi(0)|&\leqslant e^{(a+2b-2L)q_{n}+C\varepsilon q_{n}}r_{2}
        +e^{(a+3b-2L)q_{n}-2L(m-k)+C\varepsilon q_{n}}r_{2}\\
        &\qquad+e^{(a+3b-L)q_{n}-2Lm+C\varepsilon q_{n}}r_{1}
        +e^{(a+b-L)q_{n}+C\varepsilon q_{n}}r_{-1}\\
        &\qquad+e^{aq_{n}-2L(q_{n}-m)+C\varepsilon q_{n}}r_{0}
        +e^{(a+b)q_{n}-2L(q_{n}-k)+C\varepsilon q_{n}}r_{0}.
    \end{split}
\end{equation*}
Since $k<m\leqslant q_{n}/2$ and $Lm>bq_{n}$, we have
\begin{equation*}
    |\phi(0)|\leqslant e^{(a+b-L)q_{n}+C\varepsilon q_{n}}(r_{-1}+r_{0}+r_{1})+e^{(a+3b-2L)q_{n}+C\varepsilon q_{n}}r_{2}.
\end{equation*}
By $|\phi(z)|\leqslant C_{\phi}(1+|z|)$, for any $-2\leqslant j\leqslant2$,
\begin{equation*}
    r_{j}\leqslant C_{\phi}\big(1+(|j|+10\varepsilon)q_{n}\big)\leqslant C(1+q_{n}).
\end{equation*}
Since $a+b-L<0$ and $a+3b-2L=(a+b-L)+(2b-L)<0$, for sufficiently small fixed $\varepsilon>0$,
\begin{equation*}
    1=|\phi(0)|\leqslant C(1+q_{n})\big(e^{(a+b-L)q_{n}+C\varepsilon q_{n}}+e^{(a+3b-2L)q_{n}+C\varepsilon q_{n}}\big)\to0,
\end{equation*}
which contradicts $\phi(0)=1$.

It follows from \textbf{Cases 1}, \textbf{2}, \textbf{3} and \textbf{4} that $m\in J_{2}$.

Since $|r_{n}|\leqslant10\varepsilon\hat{k}$ and $|m-k-\ell q_{n}|\leqslant q_{n}/2$,
\begin{equation*}
    |p-m|\leqslant|r_{n}|+|m-k-\ell q_{n}|\leqslant(10\varepsilon+1/2)q_{n}<q_{n}-1
\end{equation*}
for sufficiently small $\varepsilon$ and sufficiently large $n$. Thus $p\in I_{m}$, and \eqref{pgf} applies with $x=p$.

For $\ell-1\leqslant j\leqslant\ell+2$, we have $|(j-\ell)q_{n}-k|<2q_{n}$ and hence $j\neq0$ since $|k+\ell q_{n}|>2q_{n}$. By \eqref{pwin},
\begin{equation*}
    (2|j|+12)e^{-G(q_{n})}\leqslant(2|\ell+\eta|+16)e^{-G(q_{n})}\leqslant\frac{1}{8q_{n}}.
\end{equation*}
Applying \hyperref[alweak2]{Proposition~\ref*{alweak2}} and using \eqref{clipG}, we obtain
\begin{equation}\label{clipfreqhyp}
    r_{j}\leqslant e^{bq_{n}+C\varepsilon q_{n}}\big(e^{-L(q_{n}-k)}r_{j-1+\eta}+e^{-Lk}r_{j+\eta}\big),\qquad \ell-1\leqslant j\leqslant\ell+2.
\end{equation}

\textbf{Case 1': $m\in J_{2}\bigcap[k+(\ell-1)q_{n},\ell q_{n}]$.} Then
\begin{equation*}
    \begin{split}
        x_{1}'&=m-q_{n}\in[k+(\ell-2)q_{n},(\ell-1)q_{n}],\\
        x_{2}'&=m+q_{n}\in[k+\ell q_{n},(\ell+1)q_{n}].
    \end{split}
\end{equation*}
By \hyperref[albetween]{Proposition~\ref*{albetween}}, we have
\begin{equation}\label{pp1}
    \begin{split}
        |\phi(x_{1}')|
        &\leqslant e^{C\varepsilon q_{n}}\big(r_{\ell-2+\eta}e^{-L(m-k-(\ell-1)q_{n})}+r_{\ell-1}e^{-L(\ell q_{n}-m)}\big),\\
        |\phi(x_{2}')|
        &\leqslant e^{C\varepsilon q_{n}}\big(r_{\ell+\eta}e^{-L(m-k-(\ell-1)q_{n})}+r_{\ell+1}e^{-L(\ell q_{n}-m)}\big).
    \end{split}
\end{equation}
By the assumption $b<L\min\{\eta,1-\eta\}$, we have $-L(m-k-\ell q_{n})\geqslant Lk>bq_{n}$. Applying \hyperref[alminor]{Lemma~\ref*{alminor}}(2) with $X=k+\ell q_{n}$, $X'=p$ and $\mu=(m-k-\ell q_{n})/q_{n}\leqslant0$, one has
\begin{equation}\label{pm1}
    \begin{aligned}
        \log|P_{[p+1,x_{2}]}(E)|&\leqslant L(x_{2}-k-\ell q_{n})-\min\{bq_{n},L(m-\ell q_{n})_{+}\}+C\varepsilon q_{n}\\
        &\leqslant L(1+\mu)q_{n}+C\varepsilon q_{n},\\
        \log|P_{[x_{1},p-1]}(E)|&\leqslant L(k+\ell q_{n}-x_{1})-bq_{n}-\min\{-L\mu q_{n},bq_{n}\}+C\varepsilon q_{n}\\
        &\leqslant L(k+(\ell+1)q_{n}-m)-2bq_{n}+C\varepsilon q_{n}.
    \end{aligned}
\end{equation}
Substituting \eqref{pp1} and \eqref{pm1} into \eqref{pgf} and using Cramer's rule and \eqref{pdet}, we obtain
\begin{equation*}
    \begin{split}
        |\phi(p)|&\leqslant e^{(a+2b-L)q_{n}+L\mu q_{n}+C\varepsilon q_{n}}
        \big(r_{\ell-2+\eta}e^{-L(1+\mu)q_{n}}+r_{\ell-1}e^{L(k+\mu q_{n})}\big)\\
        &\qquad+e^{(a-L)q_{n}-L\mu q_{n}+C\varepsilon q_{n}}
        \big(r_{\ell+\eta}e^{-L(1+\mu)q_{n}}+r_{\ell+1}e^{L(k+\mu q_{n})}\big)\\
        &\leqslant e^{(a+2b-2L)q_{n}+C\varepsilon q_{n}}r_{\ell-2+\eta}
        +e^{(a+2b)q_{n}+2L\mu q_{n}-L(q_{n}-k)+C\varepsilon q_{n}}r_{\ell-1}\\
        &\qquad+e^{aq_{n}-2L(1+\mu)q_{n}+C\varepsilon q_{n}}r_{\ell+\eta}
        +e^{aq_{n}-L(q_{n}-k)+C\varepsilon q_{n}}r_{\ell+1}.
    \end{split}
\end{equation*}
Applying \eqref{clipfreqhyp} with $j=\ell+1,\ell-1$, we get
\begin{equation*}
    \begin{split}
        r_{\ell+1}&\leqslant e^{bq_{n}+C\varepsilon q_{n}}\big(e^{-L(q_{n}-k)}r_{\ell+\eta}+e^{-Lk}r_{\ell+1+\eta}\big),\\
        r_{\ell-1}&\leqslant e^{bq_{n}+C\varepsilon q_{n}}\big(e^{-L(q_{n}-k)}r_{\ell-2+\eta}+e^{-Lk}r_{\ell-1+\eta}\big).
    \end{split}
\end{equation*}
Thus
\begin{equation*}
    \begin{split}
        |\phi(p)|&\leqslant e^{(a+2b-2L)q_{n}+C\varepsilon q_{n}}r_{\ell-2+\eta}
        +e^{(a+3b)q_{n}-2L((\ell+1)q_{n}-m)+C\varepsilon q_{n}}r_{\ell-2+\eta}\\
        &\qquad+e^{(a+3b-L)q_{n}+2L(m-k-\ell q_{n})+C\varepsilon q_{n}}r_{\ell-1+\eta}
        +e^{(a+b-L)q_{n}+C\varepsilon q_{n}}r_{\ell+1+\eta}\\
        &\qquad+e^{aq_{n}-2L(m-k-(\ell-1)q_{n})+C\varepsilon q_{n}}r_{\ell+\eta}
        +e^{(a+b)q_{n}-2L(q_{n}-k)+C\varepsilon q_{n}}r_{\ell+\eta}.
    \end{split}
\end{equation*}
Since $(\ell+1)q_{n}-m\geqslant q_{n}$, $-L(m-k-\ell q_{n})>bq_{n}$ and $q_{n}-k\geqslant m-k-(\ell-1)q_{n}\geqslant q_{n}/2$, we have
\begin{equation}\label{clipl2}
    \begin{split}
        |\phi(p)|&\leqslant e^{(a+b-L)q_{n}+C\varepsilon q_{n}}(r_{\ell-1+\eta}+r_{\ell+\eta}+r_{\ell+1+\eta})\\
        &\qquad+e^{(a+3b-2L)q_{n}+C\varepsilon q_{n}}r_{\ell-2+\eta}.
    \end{split}
\end{equation}

\textbf{Case 2': $m\in J_{2}\bigcap(\ell q_{n},k+\ell q_{n}]$.} Then
\begin{equation*}
    \begin{split}
        x_{1}'&=m-q_{n}\in[(\ell-1)q_{n},k+(\ell-1)q_{n}],\\
        x_{2}'&=m+q_{n}\in[(\ell+1)q_{n},k+(\ell+1)q_{n}].
    \end{split}
\end{equation*}
By \hyperref[albetween]{Proposition~\ref*{albetween}}, we have
\begin{equation}\label{pp2}
    \begin{split}
        |\phi(x_{1}')|
        &\leqslant e^{C\varepsilon q_{n}}\big(r_{\ell-1}e^{-L(m-\ell q_{n})}+r_{\ell-1+\eta}e^{L(m-k-\ell q_{n})}\big),\\
        |\phi(x_{2}')|
        &\leqslant e^{C\varepsilon q_{n}}\big(r_{\ell+1}e^{-L(m-\ell q_{n})}+r_{\ell+1+\eta}e^{L(m-k-\ell q_{n})}\big).
    \end{split}
\end{equation}
By the assumption $b<L\min\{\eta,1-\eta\}$, we have $L(q_{n}-k)<(L-b)q_{n}$. Applying \hyperref[alminor]{Lemma~\ref*{alminor}}(2) with $X=k+\ell q_{n}$, $X'=p$ and $\mu=(m-k-\ell q_{n})/q_{n}\leqslant0$, one has
\begin{equation}\label{pm2}
    \begin{aligned}
        \log|P_{[p+1,x_{2}]}(E)|&\leqslant L(x_{2}-k-\ell q_{n})-\min\{bq_{n},L(k+\mu q_{n})_{+}\}+C\varepsilon q_{n}\\
        &\leqslant L(1+\mu)q_{n}-(bq_{n}+L\mu q_{n})_{+}+C\varepsilon q_{n}\\
        &=\min\{(L-b)q_{n},L(1+\mu)q_{n}\}+C\varepsilon q_{n},\\
        \log|P_{[x_{1},p-1]}(E)|&\leqslant L(k+\ell q_{n}-x_{1})-bq_{n}-\min\{-L\mu q_{n},bq_{n}\}+C\varepsilon q_{n}\\
        &\leqslant (L-b)q_{n}-L\mu q_{n}-\min\{-L\mu q_{n},bq_{n}\}+C\varepsilon q_{n}.
    \end{aligned}
\end{equation}
Substituting \eqref{pp2} and \eqref{pm2} into \eqref{pgf} and using Cramer's rule and \eqref{pdet}, we obtain
\begin{equation*}
    \begin{split}
        |\phi(p)|&\leqslant e^{(a+2b-2L)q_{n}+C\varepsilon q_{n}}e^{L(1+\mu)q_{n}}e^{-L(k+\mu q_{n})}r_{\ell-1}\\
        &\qquad+e^{(a+2b-2L)q_{n}+C\varepsilon q_{n}}e^{(L-b)q_{n}}e^{L\mu q_{n}}r_{\ell-1+\eta}\\
        &\qquad+e^{(a+b-L)q_{n}-L\mu q_{n}-\min\{-L\mu q_{n},bq_{n}\}+C\varepsilon q_{n}}e^{-L(k+\mu q_{n})}r_{\ell+1}\\
        &\qquad+e^{(a+b-L)q_{n}-L\mu q_{n}-\min\{-L\mu q_{n},bq_{n}\}+C\varepsilon q_{n}}e^{L\mu q_{n}}r_{\ell+1+\eta}\\
        &\leqslant e^{(a+2b-2L)q_{n}+L(q_{n}-k)+C\varepsilon q_{n}}r_{\ell-1}
        +e^{(a+b-L)q_{n}+L\mu q_{n}+C\varepsilon q_{n}}r_{\ell-1+\eta}\\
        &\qquad+e^{(a-L)q_{n}+L\min\{k,q_{n}-k\}+C\varepsilon q_{n}}r_{\ell+1}
        +e^{(a+b-L)q_{n}+C\varepsilon q_{n}}r_{\ell+1+\eta},
    \end{split}
\end{equation*}
where for the $r_{\ell+1}$ term we used $-\mu q_{n}\leqslant\min\{k,q_{n}/2\}$ and $bq_{n}<L\min\{k,\allowbreak q_{n}/2\}$ to obtain
\begin{equation*}
    \begin{split}
        L(-k-2\mu q_{n})+bq_{n}-\min\{-L\mu q_{n},bq_{n}\}
        &=L(-k-2\mu q_{n})+(bq_{n}+L\mu q_{n})_{+}\\
        &\leqslant L(-k-\mu q_{n}+\min\{k,q_{n}/2\})\\
        &\leqslant L(-k+2\min\{k,q_{n}/2\})\\
        &=L\min\{k,q_{n}-k\}.
    \end{split}
\end{equation*}
Applying \eqref{clipfreqhyp} with $j=\ell+1,\ell-1$, we get
\begin{equation*}
    \begin{split}
        r_{\ell+1}&\leqslant e^{bq_{n}+C\varepsilon q_{n}}\big(e^{-L(q_{n}-k)}r_{\ell+\eta}+e^{-Lk}r_{\ell+1+\eta}\big),\\
        r_{\ell-1}&\leqslant e^{bq_{n}+C\varepsilon q_{n}}\big(e^{-L(q_{n}-k)}r_{\ell-2+\eta}+e^{-Lk}r_{\ell-1+\eta}\big).
    \end{split}
\end{equation*}
Thus
\begin{equation*}
    \begin{split}
        |\phi(p)|&\leqslant e^{(a+3b-2L)q_{n}+C\varepsilon q_{n}}r_{\ell-2+\eta}
        +e^{(a+3b-2L)q_{n}+L(q_{n}-2k)+C\varepsilon q_{n}}r_{\ell-1+\eta}\\
        &\qquad+e^{(a+b-L)q_{n}+L\mu q_{n}+C\varepsilon q_{n}}r_{\ell-1+\eta}
        +e^{(a+b-L)q_{n}+C\varepsilon q_{n}}r_{\ell+1+\eta}\\
        &\qquad+e^{(a+b-L)q_{n}+L\min\{k,q_{n}-k\}-L(q_{n}-k)+C\varepsilon q_{n}}r_{\ell+\eta}\\
        &\qquad+e^{(a+b-L)q_{n}+L\min\{k,q_{n}-k\}-Lk+C\varepsilon q_{n}}r_{\ell+1+\eta}.
    \end{split}
\end{equation*}
Since $L\mu q_{n}\leqslant0$ and
\begin{equation*}
    \begin{split}
        (a+3b-2L)q_{n}+L(q_{n}-2k)
        &=(a+b-L)q_{n}+2bq_{n}-2Lk\\
        &<(a+b-L)q_{n},
    \end{split}
\end{equation*}
we obtain \eqref{clipl2}.

\textbf{Case 3': $m\in J_{2}\bigcap(k+\ell q_{n},(\ell+1)q_{n}]$.} Then
\begin{equation*}
    \begin{split}
        x_{1}'&=m-q_{n}\in[k+(\ell-1)q_{n},\ell q_{n}],\\
        x_{2}'&=m+q_{n}\in[k+(\ell+1)q_{n},(\ell+2)q_{n}].
    \end{split}
\end{equation*}
By \hyperref[albetween]{Proposition~\ref*{albetween}}, we have
\begin{equation}\label{pp3}
    \begin{split}
        |\phi(x_{1}')|
        &\leqslant e^{C\varepsilon q_{n}}\big(r_{\ell-1+\eta}e^{-L(m-k-\ell q_{n})}+r_{\ell}e^{-L((\ell+1)q_{n}-m)}\big),\\
        |\phi(x_{2}')|
        &\leqslant e^{C\varepsilon q_{n}}\big(r_{\ell+1+\eta}e^{-L(m-k-\ell q_{n})}+r_{\ell+2}e^{-L((\ell+1)q_{n}-m)}\big).
    \end{split}
\end{equation}
By the assumption $b<L\min\{\eta,1-\eta\}$, we have $Lk<(L-b)q_{n}$. Applying \hyperref[alminor]{Lemma~\ref*{alminor}}(2) with $X=k+\ell q_{n}$, $X'=p$ and $\mu=(m-k-\ell q_{n})/q_{n}>0$, one has
\begin{equation}\label{pm3}
    \begin{split}
        \log|P_{[p+1,x_{2}]}(E)|&\leqslant L(x_{2}-k-\ell q_{n})-bq_{n}-\min\{L\mu q_{n},bq_{n}\}+C\varepsilon q_{n}\\
        &\leqslant (L-b)q_{n}+L\mu q_{n}-\min\{L\mu q_{n},bq_{n}\}+C\varepsilon q_{n},\\
        \log|P_{[x_{1},p-1]}(E)|&\leqslant L(k+\ell q_{n}-x_{1})-\min\{bq_{n},L((1-\mu)q_{n}-k)_{+}\}+C\varepsilon q_{n}\\
        &\leqslant L(1-\mu)q_{n}-(bq_{n}-L\mu q_{n})_{+}+C\varepsilon q_{n}\\
        &=\min\{(L-b)q_{n},L(1-\mu)q_{n}\}+C\varepsilon q_{n}.
    \end{split}
\end{equation}
Substituting \eqref{pp3} and \eqref{pm3} into \eqref{pgf} and using Cramer's rule and \eqref{pdet}, we obtain
\begin{equation*}
    \begin{split}
        |\phi(p)|&\leqslant e^{(a+b-L)q_{n}+L\mu q_{n}-\min\{L\mu q_{n},bq_{n}\}+C\varepsilon q_{n}}e^{-L\mu q_{n}}r_{\ell-1+\eta}\\
        &\qquad+e^{(a+b-L)q_{n}+L\mu q_{n}-\min\{L\mu q_{n},bq_{n}\}+C\varepsilon q_{n}}e^{-L((1-\mu)q_{n}-k)}r_{\ell}\\
        &\qquad+e^{(a+2b-2L)q_{n}+C\varepsilon q_{n}}e^{(L-b)q_{n}}e^{-L\mu q_{n}}r_{\ell+1+\eta}\\
        &\qquad+e^{(a+2b-2L)q_{n}+C\varepsilon q_{n}}e^{L(1-\mu)q_{n}}e^{-L((1-\mu)q_{n}-k)}r_{\ell+2}\\
        &\leqslant e^{(a+b-L)q_{n}+C\varepsilon q_{n}}r_{\ell-1+\eta}
        +e^{(a-L)q_{n}+L\min\{k,q_{n}-k\}+C\varepsilon q_{n}}r_{\ell}\\
        &\qquad+e^{(a+b-L)q_{n}-L\mu q_{n}+C\varepsilon q_{n}}r_{\ell+1+\eta}
        +e^{(a+2b-2L)q_{n}+Lk+C\varepsilon q_{n}}r_{\ell+2},
    \end{split}
\end{equation*}
where for the $r_{\ell}$ term we used $\mu q_{n}\leqslant\min\{q_{n}-k,q_{n}/2\}$ and $bq_{n}<L\min\{q_{n}-k,q_{n}/2\}$ to obtain
\begin{equation*}
    \begin{split}
        &L(2\mu q_{n}-q_{n}+k)+bq_{n}-\min\{L\mu q_{n},bq_{n}\}\\
        &=L(2\mu q_{n}-q_{n}+k)+(bq_{n}-L\mu q_{n})_{+}\\
        &\leqslant L(\mu q_{n}+\min\{q_{n}-k,q_{n}/2\}-q_{n}+k)\\
        &\leqslant L(2\min\{q_{n}-k,q_{n}/2\}-q_{n}+k)=L\min\{k,q_{n}-k\}.
    \end{split}
\end{equation*}
Applying \eqref{clipfreqhyp} with $j=\ell,\ell+2$, we get
\begin{equation*}
    \begin{split}
        r_{\ell}&\leqslant e^{bq_{n}+C\varepsilon q_{n}}\big(e^{-L(q_{n}-k)}r_{\ell-1+\eta}+e^{-Lk}r_{\ell+\eta}\big),\\
        r_{\ell+2}&\leqslant e^{bq_{n}+C\varepsilon q_{n}}\big(e^{-L(q_{n}-k)}r_{\ell+1+\eta}+e^{-Lk}r_{\ell+2+\eta}\big).
    \end{split}
\end{equation*}
Thus
\begin{equation*}
    \begin{split}
        |\phi(p)|&\leqslant e^{(a+3b-2L)q_{n}+C\varepsilon q_{n}}r_{\ell+2+\eta}
        +e^{(a+3b-2L)q_{n}+L(2k-q_{n})+C\varepsilon q_{n}}r_{\ell+1+\eta}\\
        &\qquad+e^{(a+b-L)q_{n}-L\mu q_{n}+C\varepsilon q_{n}}r_{\ell+1+\eta}
        +e^{(a+b-L)q_{n}+C\varepsilon q_{n}}r_{\ell-1+\eta}\\
        &\qquad+e^{(a+b-L)q_{n}+L\min\{k,q_{n}-k\}-L(q_{n}-k)+C\varepsilon q_{n}}r_{\ell-1+\eta}\\
        &\qquad+e^{(a+b-L)q_{n}+L\min\{k,q_{n}-k\}-Lk+C\varepsilon q_{n}}r_{\ell+\eta}.
    \end{split}
\end{equation*}
Since $-L\mu q_{n}\leqslant0$ and
\begin{equation*}
    \begin{split}
        (a+3b-2L)q_{n}+L(2k-q_{n})
        &=(a+b-L)q_{n}+2bq_{n}-2L(q_{n}-k)\\
        &<(a+b-L)q_{n},
    \end{split}
\end{equation*}
we have
\begin{equation}\label{clipr2}
    \begin{split}
        |\phi(p)|&\leqslant e^{(a+b-L)q_{n}+C\varepsilon q_{n}}(r_{\ell-1+\eta}+r_{\ell+\eta}+r_{\ell+1+\eta})\\
        &\qquad+e^{(a+3b-2L)q_{n}+C\varepsilon q_{n}}r_{\ell+2+\eta}.
    \end{split}
\end{equation}

\textbf{Case 4': $m\in J_{2}\bigcap((\ell+1)q_{n},k+(\ell+1)q_{n}]$.} Then
\begin{equation*}
    \begin{split}
        x_{1}'&=m-q_{n}\in[\ell q_{n},k+\ell q_{n}],\\
        x_{2}'&=m+q_{n}\in[(\ell+2)q_{n},k+(\ell+2)q_{n}].
    \end{split}
\end{equation*}
By \hyperref[albetween]{Proposition~\ref*{albetween}}, we have
\begin{equation}\label{pp4}
    \begin{split}
        |\phi(x_{1}')|
        &\leqslant e^{C\varepsilon q_{n}}\big(r_{\ell}e^{-L(m-(\ell+1)q_{n})}+r_{\ell+\eta}e^{-L(k+(\ell+1)q_{n}-m)}\big),\\
        |\phi(x_{2}')|
        &\leqslant e^{C\varepsilon q_{n}}\big(r_{\ell+2}e^{-L(m-(\ell+1)q_{n})}+r_{\ell+2+\eta}e^{-L(k+(\ell+1)q_{n}-m)}\big).
    \end{split}
\end{equation}
By the assumption $b<L\min\{\eta,1-\eta\}$, we have $L(m-k-\ell q_{n})>L(q_{n}-k)>bq_{n}$. Applying \hyperref[alminor]{Lemma~\ref*{alminor}}(2) with $X=k+\ell q_{n}$, $X'=p$ and $\mu=(m-k-\ell q_{n})/q_{n}>0$, one has
\begin{equation}\label{pm4}
    \begin{aligned}
        \log|P_{[p+1,x_{2}]}(E)|&\leqslant L(x_{2}-k-\ell q_{n})-bq_{n}-\min\{L\mu q_{n},bq_{n}\}+C\varepsilon q_{n}\\
        &\leqslant L(1+\mu)q_{n}-2bq_{n}+C\varepsilon q_{n},\\
        \log|P_{[x_{1},p-1]}(E)|&\leqslant L(k+\ell q_{n}-x_{1})-\min\{bq_{n},L((1-\mu)q_{n}-k)_{+}\}+C\varepsilon q_{n}\\
        &\leqslant L(1-\mu)q_{n}+C\varepsilon q_{n}.
    \end{aligned}
\end{equation}
Substituting \eqref{pp4} and \eqref{pm4} into \eqref{pgf} and using Cramer's rule and \eqref{pdet}, we obtain
\begin{equation*}
    \begin{split}
        |\phi(p)|&\leqslant e^{(a-L)q_{n}+L\mu q_{n}+C\varepsilon q_{n}}
        \big(r_{\ell}e^{-L(\mu q_{n}-q_{n}+k)}+r_{\ell+\eta}e^{-L(1-\mu)q_{n}}\big)\\
        &\qquad+e^{(a+2b-L)q_{n}-L\mu q_{n}+C\varepsilon q_{n}}
        \big(r_{\ell+2}e^{-L(\mu q_{n}-q_{n}+k)}+r_{\ell+2+\eta}e^{-L(1-\mu)q_{n}}\big)\\
        &\leqslant e^{(a-L)q_{n}+L(q_{n}-k)+C\varepsilon q_{n}}r_{\ell}
        +e^{aq_{n}-2L(1-\mu)q_{n}+C\varepsilon q_{n}}r_{\ell+\eta}\\
        &\qquad+e^{(a+2b-L)q_{n}-2L\mu q_{n}+L(q_{n}-k)+C\varepsilon q_{n}}r_{\ell+2}
        +e^{(a+2b-2L)q_{n}+C\varepsilon q_{n}}r_{\ell+2+\eta}.
    \end{split}
\end{equation*}
Applying \eqref{clipfreqhyp} with $j=\ell,\ell+2$, we get
\begin{equation*}
    \begin{split}
        r_{\ell}&\leqslant e^{bq_{n}+C\varepsilon q_{n}}\big(e^{-L(q_{n}-k)}r_{\ell-1+\eta}+e^{-Lk}r_{\ell+\eta}\big),\\
        r_{\ell+2}&\leqslant e^{bq_{n}+C\varepsilon q_{n}}\big(e^{-L(q_{n}-k)}r_{\ell+1+\eta}+e^{-Lk}r_{\ell+2+\eta}\big).
    \end{split}
\end{equation*}
Thus
\begin{equation*}
    \begin{split}
        |\phi(p)|&\leqslant e^{(a+2b-2L)q_{n}+C\varepsilon q_{n}}r_{\ell+2+\eta}
        +e^{(a+3b-2L)q_{n}-2L(\mu q_{n}-q_{n}+k)+C\varepsilon q_{n}}r_{\ell+2+\eta}\\
        &\qquad+e^{(a+3b-L)q_{n}-2L\mu q_{n}+C\varepsilon q_{n}}r_{\ell+1+\eta}
        +e^{(a+b-L)q_{n}+C\varepsilon q_{n}}r_{\ell-1+\eta}\\
        &\qquad+e^{aq_{n}-2L(1-\mu)q_{n}+C\varepsilon q_{n}}r_{\ell+\eta}
        +e^{(a+b)q_{n}-2Lk+C\varepsilon q_{n}}r_{\ell+\eta}.
    \end{split}
\end{equation*}
Since $q_{n}-k<\mu q_{n}\leqslant q_{n}/2$ and $L\mu q_{n}>bq_{n}$, we obtain \eqref{clipr2}.

Combining \textbf{Case 1'}, \textbf{Case 2'}, \textbf{Case 3'} and \textbf{Case 4'} and taking the supremum over $|p-k-\ell q_{n}|\leqslant10\varepsilon\hat{k}$, we obtain
\begin{equation*}
    \begin{split}
        r_{\ell+\eta}&\leqslant e^{-(L-a-b)q_{n}+C\varepsilon q_{n}}(r_{\ell-1+\eta}+r_{\ell+\eta}+r_{\ell+1+\eta})\\
        &\qquad+e^{-2(L-a-b)q_{n}+C\varepsilon q_{n}}(r_{\ell-2+\eta}+r_{\ell+2+\eta}).
    \end{split}
\end{equation*}
Since $a+b<L$, for sufficiently small $\varepsilon$ and sufficiently large $n$,
\begin{equation*}
    e^{(a+b-L)q_{n}+C\varepsilon q_{n}}\leqslant\frac{1}{2}.
\end{equation*}
Absorbing the $r_{\ell+\eta}$ term and increasing $C$ proves \eqref{clipphase2}.
\end{proof}

\section{Anderson localization}

We prove the following Anderson localization result with sharp exponential decaying rate.
\begin{theorem}\label{thmal}
For every $\alpha\in\mathbb{R}\setminus\mathbb{Q}$ and $\theta\in\mathbb{T}$, the operator $H_{\lambda,\alpha,\theta}$ has Anderson localization if $\log|\lambda|>\zeta(\alpha,\theta)$. Every eigenfunction satisfies
\begin{equation*}
    \limsup_{|n|\to\infty} \frac{\log |\phi(n)|}{|n|}\leqslant -\log |\lambda|+\zeta(\alpha,\theta).
\end{equation*}
\end{theorem}

Suppose that $2\theta\notin\alpha\mathbb{Z}+\mathbb{Z}$.  In the following, we fix $\varepsilon>0$ be sufficiently small. For $y\in\mathbb{Z}\setminus\{0\}$, let $N\coloneqq|y|$ and choose $n$ such that
\begin{equation*}
    q_{n}\leqslant10^{6}N<q_{n+1}.
\end{equation*}
Then $q_{n}\to\infty$ as $N\to\infty$. Following the notation in \cite{MR4950602}, we denote
\begin{equation*}
    \beta_{j}\coloneqq\frac{G(q_{n})-\log(|j|/q_{n})}{q_{n}}\qquad \text{for } j\in\mathbb{Z}\setminus\{0\}.
\end{equation*}

\subsection{No frequency resonances case: \texorpdfstring{$\beta_{N}\leqslant2\varepsilon^{100}$}{No frequency resonances}}

In this case, there are no frequency resonances and at most one phase resonance in $[-CN,CN]$.

\begin{proposition}\label{smallwalk}
Suppose that $\beta_{N}\leqslant2\varepsilon^{100}$. Choose $t^{*}\in[-100N,100N]$ such that $R(t^{*})=\max_{|z|\leqslant100N}R(z)$. Let $S\coloneqq2\lceil\varepsilon^{2}N/2\rceil$.
For sufficiently large $N$, the following estimates hold.
\begin{enumerate}
    \item (Away from resonance) For any $|x|\leqslant 10 N$ satisfying $\min\{|x|,|x-t^{*}|\}>2S$, there exists $z\in\mathbb{Z}$ with $S/2\leqslant|x-z|\leqslant5S/2$ such that
    \begin{equation*}
        |\phi(x)|\leqslant e^{-(L-\varepsilon^{2})|x-z|}|\phi(z)|.
    \end{equation*}
    
    \item (Near resonance) If $\varepsilon^{3/2}N<|t^{*}|\leqslant2N$, the for any $|x-t^{*}|\leqslant 2S$,
    \begin{equation*}
        |\phi(x)|
        \leqslant e^{-L|t^{*}|+R(t^{*})+C\varepsilon^{2} N}.
    \end{equation*}
\end{enumerate}
\end{proposition}

\begin{proof}
For $z\neq t^{*}$ with $|z|\leqslant100N$, we have
$0<|z-t^{*}|\leqslant200N<q_{n+1}$. By the choice of $t^{*}$,
\begin{equation*}
    e^{-G(q_{n})}
    \leqslant\|(z-t^{*})\alpha\|_{\mathbb{R}/\mathbb{Z}}
    \leqslant e^{-R(z)}+e^{-R(t^{*})}
    \leqslant2e^{-R(z)}.
\end{equation*}
Hence
\begin{equation}\label{phother}
    \max_{\substack{|z|\leqslant100N\\z\neq t^{*}}}R(z)
    \leqslant G(q_{n})+\log2.
\end{equation}

We first prove (1). Fix $|x|\leqslant10N$ satisfying
$\min\{|x|,|x-t^{*}|\}>2S$.
\begin{itemize}
    \item If $|t^{*}|\geqslant|2x-t^{*}|$, we define
    \begin{equation*}
        J_{1}=[-S,S-1],\qquad J_{2}=
            \begin{cases}
                [x-S,x-1],&\text{if }2x<t^{*},\\
                [x+1,x+S],&\text{if }2x\geqslant t^{*}.
            \end{cases}
    \end{equation*}

    \item If $|t^{*}|<|2x-t^{*}|$, we define
    \begin{equation*}
        J_{1}=
            \begin{cases}
                [-S,-1],&\text{if }t^{*}>0,\\
                [1,S],&\text{if }t^{*}\leqslant0,
            \end{cases}\qquad J_{2}=[x-S,x+S-1].
    \end{equation*}
\end{itemize}
Let $J\coloneqq J_{1}\cup J_{2}$. Since $|x|>2S$, we have
$J_{1}\cap J_{2}=\emptyset$ and $\#J=3S$.

We claim that $i+j\neq t^{*}$ for $i,j\in J$. Since
$2|x|\leqslant|t^{*}|+|2x-t^{*}|$, we have
$\max\{|t^{*}|,|2x-t^{*}|\}\geqslant|x|>2S$.
If $|t^{*}|\geqslant|2x-t^{*}|$, then for $i,j\in J_{1}$,
\begin{equation*}
    |i+j|\leqslant2S<|t^{*}|.
\end{equation*}
For $i,j\in J_{2}$, we have $i+j\leqslant2x-2<t^{*}$ when $2x<t^{*}$,
and $i+j\geqslant2x+2>t^{*}$ when $2x\geqslant t^{*}$.
If $|t^{*}|<|2x-t^{*}|$, then for $i,j\in J_{2}$,
\begin{equation*}
    |i+j-2x|\leqslant2S<|2x-t^{*}|.
\end{equation*}
For $i,j\in J_{1}$, we have $i+j\leqslant-2<t^{*}$ when $t^{*}>0$,
and $i+j\geqslant2>t^{*}$ when $t^{*}\leqslant0$.
Finally, for $i\in J_{1}$ and $j\in J_{2}$, we have
\begin{equation*}
    |i+j-x|\leqslant2S<|x-t^{*}|.
\end{equation*}
This proves the claim.

We decompose $J$ as disjoint intervals $\cup_{\nu=1}^{s}I_{\nu}$ where $\# I_{\nu}\leqslant q_{n}$ and $s\leqslant \lceil2S/q_{n}\rceil+\lceil S/q_{n}\rceil$. Thus $sq_{n}\leqslant 10^{7}N$.
For $i,j\in J$, by $S\leqslant 2\varepsilon ^{2}N\leqslant 10^{-5}\varepsilon^{2}q_{n+1}$, we have
\begin{equation*}
    |i-j|\leqslant|x|+2S<q_{n+1},\qquad
    |i+j|\leqslant2|x|+2S<100N.
\end{equation*}
By \hyperref[allag]{Lemma~\ref*{allag}}, for every $i\in J$,
\begin{equation}\label{phlag3}
    \operatorname{Lag}_{i}
    \leqslant\sum_{j\in J\cap\Lambda_{1}(i)}G(i-j)
    +\sum_{j\in J\cap\Lambda_{2}(i)}R(i+j)+o(N).
\end{equation}

We first estimate $\sum_{j\in J\cap\Lambda_{1}(i)}G(i-j)$.
For any distinct
$j_{1},j_{2}\in I_{\nu}\cap \Lambda_{1}(i)$, we have $0<|j_{1}-j_{2}| <q_{n}$. Thus
\begin{equation*}
    \frac{1}{2q_{n}}\leqslant \|(j_{1}-j_{2})\alpha\|_{\mathbb{R}/\mathbb{Z}}
    \leqslant\|(i-j_{1})\alpha\|_{\mathbb{R}/\mathbb{Z}}
    +\|(i-j_{2})\alpha\|_{\mathbb{R}/\mathbb{Z}}
    <\frac{2}{100q_{n}},
\end{equation*}
which is a contradiction. Hence $\# I_{\nu}\cap \Lambda_{1}(i)\leqslant 1$ and thus $\#(J\cap\Lambda_{1}(i))\leqslant s$. 

Assume $\#(J\cap\Lambda_{1}(i))\eqqcolon r\geqslant 1$. We write
$d_{1}\leqslant\cdots\leqslant d_{r}$ for the distances
$\|(i-j)\alpha\|_{\mathbb{R}/\mathbb{Z}}$ with $j\in J\cap\Lambda_{1}(i)$
in increasing order. Since $0<|i-j|<q_{n+1}$, we have
$d_{1}\geqslant e^{-G(q_{n})}$. For distinct $j_{1},j_{2}\in J$,
we have $0<|j_{1}-j_{2}|<q_{n+1}$, and hence
\begin{equation*}
    \|(j_{1}-j_{2})\alpha\|_{\mathbb{R}/\mathbb{Z}}
    \geqslant e^{-G(q_{n})}.
\end{equation*}
Thus $2d_{i}\geqslant(i-1)e^{-G(q_{n})}$ for
$2\leqslant i\leqslant r$. In particular,
$d_{i}\geqslant i e^{-G(q_{n})}/4$ for $1\leqslant i\leqslant r$.
By the definition of $\beta_{N}$ and $\beta_{N}\leqslant2\varepsilon^{100}$, we have
\begin{equation}\label{phg}
    \begin{split}
        -\sum_{i=1}^{r}\log d_{i}
        &\leqslant rG(q_{n})-\log(r!)+r\log4\\
        &\leqslant rq_{n}\beta_{N}+r\log\frac{N}{rq_{n}}+Cr\\
        &\leqslant2\varepsilon^{100}rq_{n}
        +\frac{N}{q_{n}}+Cr
        \leqslant 2\varepsilon^{100}sq_{n}+o(N),
    \end{split}
\end{equation}
where we use $r\leqslant s\leqslant 10^{7}N/q_{n}$. Consequently,
\begin{equation*}
    \sum_{j\in J\cap\Lambda_{1}(i)}G(i-j)
    \leqslant2\varepsilon^{100}sq_{n}+o(N).
\end{equation*}

We next estimate $\sum_{j\in J\cap\Lambda_{2}(i)}R(i+j)$.
If distinct $j_{1},j_{2}\in I_{\nu}\cap\Lambda_{2}(i)$, then
\begin{equation*}
    \begin{split}
        \frac{1}{2q_{n}}
        &<\|(j_{1}-j_{2})\alpha\|_{\mathbb{R}/\mathbb{Z}}\\
        &\leqslant\|2\theta+(i+j_{1})\alpha\|_{\mathbb{R}/\mathbb{Z}}
        +\|2\theta+(i+j_{2})\alpha\|_{\mathbb{R}/\mathbb{Z}}
        <\frac{2}{100q_{n}},
    \end{split}
\end{equation*}
which is a contradiction. Hence $\#(J\cap\Lambda_{2}(i))\leqslant s$.
Since $i+j\neq t^{*}$ and $|i+j|\leqslant100N$, by \eqref{phother},
\begin{equation*}
    \|2\theta+(i+j)\alpha\|_{\mathbb{R}/\mathbb{Z}}
    \geqslant\frac{1}{2} e^{-G(q_{n})}.
\end{equation*}
Assume $\# (J\cap \Lambda_{2}(i))\eqqcolon r\geqslant 1$.
We write $d_{1}\leqslant\cdots\leqslant d_{r}$ for the distances
$\|2\theta+(i+j)\alpha\|_{\mathbb{R}/\mathbb{Z}}$ in increasing order,
we again have $2d_{i}\geqslant(i-1)e^{-G(q_{n})}$ for $2\leqslant i\leqslant r$.
Together with the lower bound for $d_{1}$ when $r>0$, this gives
$d_{i}\geqslant i e^{-G(q_{n})}/4$. Thus,
\begin{equation*}
    \sum_{j\in J\cap\Lambda_{2}(i)}R(i+j)
    \leqslant2\varepsilon^{100}sq_{n}+o(N).
\end{equation*}
Combining these estimates with \eqref{phlag3}, we obtain
\begin{equation}\label{phl3}
    \operatorname{Lag}_{i}
    \leqslant 4\varepsilon^{100}sq_{n}+o(N)
    \leqslant\frac{\varepsilon^{2}S}{4},\qquad i\in J,
\end{equation}
for sufficiently small fixed $\varepsilon$ and sufficiently large $N$,
since $sq_{n}\leqslant3S+2q_{n}$, $q_{n}\leqslant10^{6}N$ and
$S\geqslant\varepsilon^{2}N$.


By \hyperref[lowlag]{Lemma~\ref*{lowlag}}, there exists $m\in J$  such that, for $I_{m}=[m-3S/2+1,m+3S/2-1]\eqqcolon [x_{1},x_{2}]$,
\begin{equation*}
    |P_{I_{m}}(E)|\geqslant
    e^{ 3SL-\operatorname{Lag}_{m}-o(N)}.
\end{equation*}
Let $x_{1}'=x_{1}-1$ and $x_{2}'=x_{2}+1$. Thus for any $x\in I_{m}$,
\begin{equation*}
    |\phi(x)|\leqslant \sum_{i=1,2} |G_{I_{m}}(x,x_{i})||\phi(x_{i}')|\leqslant \sum_{i=1,2} e^{-L|x-x_{i}|+\operatorname{Lag}_{m}+o(N)} |\phi(x_{i}')|.
\end{equation*}

If $m\in J_{1}$, then $|m|\leqslant S$, $0\in I_{m}$ and
\begin{equation*}
    \begin{split}
        x_{1}'&=m-3S/2\in[-5S/2,-S/2],\\
        x_{2}'&=m+3S/2\in[S/2,5S/2].
    \end{split}
\end{equation*}
We have $S/2\leqslant|x_{i}'|\leqslant5S/2$.
Since $|\phi(x_{i}')|\leqslant C_{\phi}(1+|x_{i}'|)$, by \eqref{phl3}, we have, as $N\to\infty$,
\begin{equation*}
    \begin{split}
        |\phi(0)|
        &\leqslant\sum_{i=1,2}e^{-L|x_{i}|+\operatorname{Lag}_{m}+o(N)}|\phi(x_{i}')|\\
        &\leqslant2C_{\phi}(1+5S/2)e^{-LS/2+\varepsilon^{2}S/4+o(N)}\to0,
    \end{split}
\end{equation*}
which contradicts $\phi(0)=1$. Hence $m\in J_{2}$.

By the construction of $J_{2}$, we have
\begin{equation*}
    \begin{split}
        x_{1}'&=m-3S/2\in[x-5S/2,x-S/2],\\
        x_{2}'&=m+3S/2\in[x+S/2,x+5S/2].
    \end{split}
\end{equation*}
Thus $x\in I_{m}$ and $S/2\leqslant|x-x_{i}'|\leqslant5S/2$ for $i=1,2$.
Choose $z\in\{x_{1}',x_{2}'\}$ maximizing
$e^{-(L-\varepsilon^{2})|x-z|}|\phi(z)|$.
By \eqref{phl3} and $S\geqslant\varepsilon^{2}N$, we have
\begin{equation*}
    \begin{split}
        |\phi(x)|
        &\leqslant\sum_{i=1,2}
        e^{-L|x-x_{i}|+\operatorname{Lag}_{m}+o(N)}|\phi(x_{i}')|\\
        &\leqslant2e^{-\varepsilon^{2}S/4+o(N)}
        e^{-(L-\varepsilon^{2})|x-z|}|\phi(z)|\\
        &\leqslant  e^{-(L-\varepsilon^{2})|x-z|}|\phi(z)|.
    \end{split}
\end{equation*}
This proves (1).
\medskip

We next prove (2). Suppose that $\varepsilon^{3/2}N<|t^{*}|\leqslant2N$. Let
\begin{equation*}
    J_{1}\coloneqq[-\lfloor|t^{*}|/2\rfloor,|t^{*}|-1-\lfloor|t^{*}|/2\rfloor],\qquad J_{2}\coloneqq t^{*}+J_{1}.
\end{equation*}
Let $J\coloneqq J_{1}\cup J_{2}$. We have $J_{1}\cap J_{2}=\emptyset$ and $\#J=2|t^{*}|$.

We decompose $J$ into disjoint intervals $\bigcup_{\nu=1}^{s}I_{\nu}$ where $\#I_{\nu}\leqslant q_{n}$ and $s=\lceil2|t^{*}|/q_{n}\rceil$. Thus $sq_{n}\leqslant2|t^{*}|+q_{n}\leqslant10^{7}N$. For $i,j\in J$, we have
\begin{equation*}
    |i-j|\leqslant2|t^{*}|-1<q_{n+1},\qquad |i+j|\leqslant3|t^{*}|\leqslant6N<100N.
\end{equation*}
By \hyperref[allag]{Lemma~\ref*{allag}}, for every $i\in J$,
\begin{equation*}
    \operatorname{Lag}_{i}\leqslant\sum_{j\in J\cap\Lambda_{1}(i)}G(i-j)+\sum_{j\in J\cap\Lambda_{2}(i)}R(i+j)+o(N).
\end{equation*}

Since $\#I_{\nu}\leqslant q_{n}$, as in (1), we have $\#(J\cap\Lambda_{1}(i))\leqslant s$ and $\#(J\cap\Lambda_{2}(i))\leqslant s$. Moreover, for $i,j\in J$ with $i+j\neq t^{*}$, by \eqref{phother},
\begin{equation*}
    \|2\theta+(i+j)\alpha\|_{\mathbb{R}/\mathbb{Z}}\geqslant\frac{1}{2}e^{-G(q_{n})}.
\end{equation*}
Thus, by the same argument as in \eqref{phg}, we obtain
\begin{equation*}
    \begin{split}
        &\sum_{j\in J\cap\Lambda_{1}(i)}G(i-j)\leqslant2\varepsilon^{100}sq_{n}+o(N),\\
        &\sum_{\substack{j\in J\cap\Lambda_{2}(i)\\i+j\neq t^{*}}}R(i+j)\leqslant2\varepsilon^{100}sq_{n}+o(N).
    \end{split}
\end{equation*}
Since for each $i\in J$, there is at most one $j\in J\cap\Lambda_{2}(i)$ satisfying $i+j=t^{*}$, we have
\begin{equation*}
    \operatorname{Lag}_{i}\leqslant R(t^{*})+4\varepsilon^{100}sq_{n}+o(N)\leqslant R(t^{*})+\varepsilon^{2}N,\qquad i\in J,
\end{equation*}
for sufficiently small fixed $\varepsilon$ and sufficiently large $N$.

By \hyperref[lowlag]{Lemma~\ref*{lowlag}}, there exists $m\in J$ such that, for $I_{m}=[m-|t^{*}|+1,m+|t^{*}|-1]\eqqcolon[x_{1},x_{2}]$,
\begin{equation*}
    |P_{I_{m}}(E)|\geqslant e^{2|t^{*}|L-\operatorname{Lag}_{m}-o(N)}.
\end{equation*}
Let $x_{1}'=x_{1}-1$ and $x_{2}'=x_{2}+1$. Thus for any $x\in I_{m}$,
\begin{equation*}
    |\phi(x)|\leqslant\sum_{i=1,2}|G_{I_{m}}(x,x_{i})||\phi(x_{i}')|\leqslant\sum_{i=1,2}e^{-L|x-x_{i}'|+R(t^{*})+\varepsilon^{2}N+o(N)}|\phi(x_{i}')|.
\end{equation*}

We next estimate $|\phi(x_{i}')|$ for $i=1,2$. By (1), starting at $z_{0}=x_{i}'$, there exist $z_{1},\ldots,z_{r}$ such that
\begin{equation*}
    |\phi(x_{i}')|\leqslant e^{-(L-\varepsilon^{2})\sum_{j=1}^{r}|z_{j}-z_{j-1}|}|\phi(z_{r})|,
\end{equation*}
where $S/2\leqslant|z_{j}-z_{j-1}|\leqslant5S/2$ for $1\leqslant j\leqslant r$. We iterate until
\begin{equation*}
    \sum_{j=1}^{r}|z_{j}-z_{j-1}|\geqslant\min\{|x_{i}'|,|x_{i}'-t^{*}|\}-2S.
\end{equation*}
Indeed, if
\begin{equation*}
    \sum_{j=1}^{r}|z_{j}-z_{j-1}|<\min\{|x_{i}'|,|x_{i}'-t^{*}|\}-2S,
\end{equation*}
then
\begin{equation*}
    \min\{|z_{r}|,|z_{r}-t^{*}|\}>2S,\qquad |z_{r}|\leqslant2|x_{i}'|\leqslant5|t^{*}|\leqslant10N.
\end{equation*}
Thus we can apply (1) to $z_{r}$. Since $|z_{r}|\leqslant10N+5S/2$ at the last step, by \eqref{alphi}, we obtain
\begin{equation*}
    \begin{split}
        |\phi(x_{i}')|&\leqslant e^{-(L-\varepsilon^{2})(\min\{|x_{i}'|,|x_{i}'-t^{*}|\}-2S)+o(N)}\\
        &\leqslant e^{-L\min\{|x_{i}'|,|x_{i}'-t^{*}|\}+C\varepsilon^{2}N}.
    \end{split}
\end{equation*}
Consequently, for any $x\in I_{m}$,
\begin{equation*}
    |\phi(x)|\leqslant\sum_{i=1,2}e^{-L(|x-x_{i}'|+\min\{|x_{i}'|,|x_{i}'-t^{*}|\})+R(t^{*})+C\varepsilon^{2}N}.
\end{equation*}

If $m\in J_{1}$, then $|m|\leqslant|t^{*}|/2$, $0\in I_{m}$ and $|x_{i}'|\geqslant|t^{*}|/2$ for $i=1,2$. Thus
\begin{equation*}
    |x_{i}'|+\min\{|x_{i}'|,|x_{i}'-t^{*}|\}\geqslant|t^{*}|.
\end{equation*}
Taking $x=0$, we obtain
\begin{equation*}
    |\phi(0)|\leqslant e^{-L|t^{*}|+R(t^{*})+C\varepsilon^{2}N}.
\end{equation*}
Since $\phi(0)=1$, by \eqref{alphi}, for every $|x-t^{*}|\leqslant2S$,
\begin{equation*}
    |\phi(x)|\leqslant C_{\phi}(1+3N)|\phi(0)|\leqslant e^{-L|t^{*}|+R(t^{*})+C\varepsilon^{2}N}.
\end{equation*}

If $m\in J_{2}$, then $|m-t^{*}|\leqslant|t^{*}|/2$ and $|x_{i}'-t^{*}|\geqslant|t^{*}|/2$ for $i=1,2$. Since $|t^{*}|>\varepsilon^{3/2}N$ and $S<\varepsilon^{2}N+2$, for every $|x-t^{*}|\leqslant2S$, we have $x\in I_{m}$ and
\begin{equation*}
    \begin{split}
        |x-x_{i}'|+\min\{|x_{i}'|,|x_{i}'-t^{*}|\}
        &\geqslant|x_{i}'-t^{*}|+\min\{|x_{i}'|,|x_{i}'-t^{*}|\}-2S\\
        &\geqslant|t^{*}|-2S.
    \end{split}
\end{equation*}
Consequently,
\begin{equation*}
    |\phi(x)|\leqslant e^{-L(|t^{*}|-2S)+R(t^{*})+C\varepsilon^{2}N}\leqslant e^{-L|t^{*}|+R(t^{*})+C\varepsilon^{2}N}.
\end{equation*}
This proves (2).
\end{proof}

\begin{proposition}\label{alcase1}
For sufficiently small $\varepsilon>0$, there exists $C_{\varepsilon}>0$ such that
\begin{equation*}
    |\phi(y)|\leqslant C_{\varepsilon}e^{-(L-\zeta(\alpha,\theta)-\varepsilon)|y|}
\end{equation*}
if $\beta_{N}\leqslant2\varepsilon^{100}$.
\end{proposition}

\begin{proof}
Let $t^{*}$ and $S$ be as in \hyperref[smallwalk]{Proposition~\ref*{smallwalk}}. By \hyperref[smallwalk]{Proposition~\ref*{smallwalk}}(1), starting at $z_{0}=y$, there exist $z_{1},\ldots,z_{r}$ such that
\begin{equation*}
    |\phi(y)|\leqslant e^{-(L-\varepsilon^{2})\sum_{i=1}^{r}|z_{i}-z_{i-1}|}|\phi(z_{r})|
    \leqslant e^{-(L-\varepsilon^{2})|y-z_{r}|}|\phi(z_{r})|,
\end{equation*}
where $S/2\leqslant|z_{i}-z_{i-1}|\leqslant5S/2$ for $1\leqslant i\leqslant r$. We iterate until $|y-z_{r}|\geqslant N$ or $\min\{|z_{r}|,|z_{r}-t^{*}|\}\leqslant2S$. Moreover, one has $|z_{r}|\leqslant 2N+5S/2$.

If $|y-z_{r}|\geqslant N$, then 
\begin{equation*}
    |\phi(y)|\leqslant e^{-(L-\varepsilon^{2})N}|\phi(z_{r})|\leqslant e^{-(L-\varepsilon)|y|}.
\end{equation*}

If $|z_{r}|\leqslant2S$, then $|y-z_{r}|\geqslant N-2S$ and 
\begin{equation*}
    |\phi(y)|\leqslant e^{-(L-\varepsilon^{2})(N-2S)}|\phi(z_{r})|\leqslant e^{-(L-\varepsilon)|y|}.
\end{equation*}

If $|z_{r}-t^{*}|\leqslant2S$,  we further consider three cases. If $|t^{*}|\leqslant\varepsilon^{3/2}N$, then $|y-z_{r}|\geqslant N-|t^{*}|-2S\geqslant N-\varepsilon^{3/2}N-2S$. If $|t^{*}|>2N$, then $|y-z_{r}|\geqslant |t^{*}|-2S-N\geqslant N-2S$. Thus
\begin{equation*}
    |\phi(y)|\leqslant e^{-(L-\varepsilon^{2})(N-\varepsilon^{3/2}N-2S)}|\phi(z_{r})|\leqslant e^{-(L-\varepsilon)|y|}.
\end{equation*}

It remains to consider $|z_{r}-t^{*}|\leqslant2S$ and $\varepsilon^{3/2}N<|t^{*}|\leqslant2N$. By \hyperref[smallwalk]{Proposition~\ref*{smallwalk}}(2),
\begin{equation*}
    \begin{split}
        |\phi(y)|&\leqslant e^{-(L-\varepsilon^{2})|y-z_{r}|}|\phi(z_{r})|\leqslant e^{-(L-\varepsilon^{2})|y-z_{r}|-L|t^{*}|+R(t^{*})+C\varepsilon^{2}N}.
    \end{split}
\end{equation*}
Since $R(t^{*})\leqslant(\delta(\alpha,\theta)+\varepsilon^2)|t^{*}|+C$ and $|y-z_{r}|+|t^{*}|\geqslant|y|-|z_{r}-t^{*}|\geqslant N-2S$, we further have
\begin{equation*}
    |\phi(y)|\leqslant e^{-(L-\delta(\alpha,\theta)-\varepsilon^{2})(|y-z_{r}|+|t^{*}|)+C\varepsilon^{2} N}\leqslant  e^{-(L-\delta(\alpha,\theta)-\varepsilon)|y|}.
\end{equation*}
By $\delta(\alpha,\theta)\leqslant\zeta(\alpha,\theta)$, this finishes the proof.
\end{proof}

For $\beta_{N}> 2\varepsilon^{100}$, we distinguish two cases depending on the size of $b_{n}$:

\subsection{No phase resonances case: \texorpdfstring{$\beta_{N}>2\varepsilon^{100}$ and $b_{n}\leqslant \varepsilon^{100}$}{No phase resonances}}

In this case, there are no phase resonances and we only consider the frequency resonances in $[-CN,CN]$.


Since $Ne^{-G(q_{n})}=q_{n}e^{-\beta_{N}q_{n}}$, $q_{n}\leqslant10^{6}N$ and $1/q_{n+1}<2e^{-G(q_{n})}$,
\begin{equation}\label{farwindow}
    \frac{N+q_{n}}{q_{n+1}}
    \leqslant2(N+q_{n})e^{-G(q_{n})}
    \leqslant2(1+10^{6})q_{n}e^{-\beta_{N}q_{n}}=o(1).
\end{equation}

\begin{lemma}\label{alfarphase}
Suppose that $\beta_{N}>2\varepsilon^{100}$ and $b_{n}\leqslant\varepsilon^{100}$. For sufficiently large $N$,
\begin{equation*}
    \max_{|z|\leqslant 4(N+q_{n})}R(z)\leqslant2\varepsilon^{100}q_{n}.
\end{equation*}
\end{lemma}

\begin{proof}
Fix $|z|\leqslant 4(N+q_{n})$ and write $z=r+jq_{n}$ with $1\leqslant r\leqslant q_{n}$. Since $R(r)\leqslant R(k)$ and $|j|\leqslant 4N/q_{n}+5$, we have
\begin{equation*}
    \begin{split}
        e^{-R(z)}&\geqslant e^{-R(r)}-|j|e^{-G(q_{n})}\geqslant e^{-R(k)}-|j|e^{-G(q_{n})}.
    \end{split}
\end{equation*}
To estimate $e^{-R(k)}$, we note that
\begin{equation*}
    \|2\theta+(k-q_{n})\alpha\|\leqslant \|2\theta+k\alpha\|+\|q_{n}\alpha\|=e^{-R(k)}+e^{-G(q_{n})},
\end{equation*}
which means that
\begin{equation*}
    e^{-b_{n}q_{n}}=\max\{e^{-R(k)},e^{-R(k-q_{n})}\}\leqslant e^{-R(k)}+e^{-G(q_{n})}.
\end{equation*}
Thus
\begin{equation*}
    \begin{split}
        e^{-R(k)}-|j|e^{-G(q_{n})}&\geqslant e^{-b_{n}q_{n}}-(|j|+1)e^{-G(q_{n})}\\
        &\geqslant e^{-b_{n}q_{n}}-\bigg(4+\frac{6q_{n}}{N}\bigg)e^{-\beta_{N}q_{n}}.
    \end{split}
\end{equation*}
Since $q_{n}/N\leqslant10^{6}$ and $\beta_{N}-b_{n}>\varepsilon^{100}$, for sufficiently large $N$ we have $e^{-R(z)}\geqslant\frac{1}{2}e^{-b_{n}q_{n}}$. Thus for any $|z|\leqslant 4(N+q_{n})$,
\begin{equation*}
    R(z)\leqslant b_{n}q_{n}+\log2\leqslant2\varepsilon^{100}q_{n}.
\end{equation*}
This proves the lemma.
\end{proof}

\begin{proposition}\label{alcase2}
For sufficiently small $\varepsilon>0$, there exists $C_{\varepsilon}>0$ such that
\begin{equation*}
    |\phi(y)|\leqslant C_{\varepsilon}e^{-(L-\zeta(\alpha,\theta)-C\varepsilon)|y|}
\end{equation*}
if $\beta_{N}>2\varepsilon^{100}$ and $b_{n}\leqslant\varepsilon^{100}$.
\end{proposition}

\begin{proof}
Let $M\coloneqq\max\{1,\lceil2N/q_{n}\rceil-1\}$. Then $M q_{n}\leqslant2N+q_{n}$ and $(2M+1)q_{n}\leqslant4(N+q_{n})$. By \eqref{farwindow} and \hyperref[alfarphase]{Lemma~\ref*{alfarphase}}, for sufficiently large $N$, one has
\begin{equation*}
    10(2M+5)q_{n}\leqslant q_{n+1},\qquad
    \max_{|z|\leqslant4(N+q_{n})}R(z)\leqslant2\varepsilon^{100}q_{n}\leqslant\varepsilon^{2}q_{n}.
\end{equation*}
Consequently, for $|\ell|\leqslant M+1$ and $\ell q_{n}\leqslant y\leqslant(\ell+1)q_{n}$, \hyperref[alfreqint]{Proposition~\ref*{alfreqint}} gives that
\begin{equation*}
    |\phi(y)|\leqslant e^{C\varepsilon q_{n}}
    \big(r_{\ell}e^{-L|y-\ell q_{n}|}
    +r_{\ell+1}e^{-L|y-(\ell+1)q_{n}|}\big).
\end{equation*}
For $1\leqslant|\ell|\leqslant M$, \hyperref[alfreq]{Proposition~\ref*{alfreq}} gives that
\begin{equation}\label{rl2}
    r_{\ell}\leqslant
    e^{-(L-\zeta(\alpha,\theta)-C\varepsilon)q_{n}}(r_{\ell-1}+r_{\ell+1}).
\end{equation}

Choose a frequency center $\ell q_{n}$ at one of the two ends of the cell containing $y$ such that
\begin{equation}\label{phiy}
    |\phi(y)|\leqslant2e^{-L|y-\ell q_{n}|+C\varepsilon q_{n}}r_{\ell},
    \qquad |\ell|\leqslant\lceil N/q_{n}\rceil\leqslant M.
\end{equation}
Combining \eqref{phiy} with \eqref{rl2} and \eqref{alphi} gives
\begin{equation*}
    |\phi(y)|\leqslant C_{\phi}(1+N)
    e^{-(L-\zeta(\alpha,\theta)-C\varepsilon)N+C\varepsilon q_{n}}.
\end{equation*}
Since $q_{n}\leqslant10^{6}N$, we finish the proof.
\end{proof}

\subsection{Mixed resonances case: \texorpdfstring{$\beta_{N}>2\varepsilon^{100}$ and $b_{n}> \varepsilon^{100}$}{Mixed resonances}}

In this case, we have both frequency resonances and phase resonances in $[-CN,CN]$. 

We first identify the strongest phase resonance $K=k+\ell_{*}q_{n}$. We then prove the recurrence estimates at $\ell q_{n}\neq0$ and $k+\ell q_{n}\neq K$, and finally estimate the decay of $|\phi(K)|$.

\subsubsection{Strongest phase resonance}

\begin{lemma}\label{alheight}
There exists $\ell_{*}\in\mathbb{Z}$ such that the following hold.
\begin{enumerate}
    \item\label{alheight1} Let $K\coloneqq k+\ell_{*}q_{n}$. Then $R(K)=\max_{|z-K|<q_{n+1}}R(z)$ and
    \begin{equation*}
        R(K)\geqslant G(q_{n})+\log 2.
    \end{equation*}

    \item\label{alheight2} For $0<|\ell-\ell_{*}|e^{-G(q_{n})}<\frac{1}{2}$,
    \begin{equation*}
        G(q_{n})-\log\bigg(|\ell-\ell_{*}|+\frac{1}{2}\bigg)\leqslant R(k+\ell q_{n})\leqslant G(q_{n})-\log\bigg(|\ell-\ell_{*}|-\frac{1}{2}\bigg).
    \end{equation*}

    \item\label{alheight3} For sufficiently large $q_{n}$,
    \begin{equation*}
        b_{n}q_{n}=G(q_{n})-\log(1+|\ell_{*}|)+O(1).
    \end{equation*}
\end{enumerate}
\end{lemma}

\begin{proof}
(1) Choose $k'\in\mathbb{Z}$ with $|2\theta+k\alpha-k'|=\|2\theta+k\alpha\|_{\mathbb{R}/\mathbb{Z}}$. Since $q_{n}\alpha-p_{n}\neq0$, take $\ell_{*}\in\mathbb{Z}$ nearest to $-(2\theta+k\alpha-k')/(q_{n}\alpha-p_{n})$. Then
\begin{equation}\label{rootnorm2}
    |2\theta+k\alpha-k'+\ell_{*}(q_{n}\alpha-p_{n})|\leqslant\frac{1}{2}|q_{n}\alpha-p_{n}|=\frac{1}{2}e^{-G(q_{n})}.
\end{equation}
Let $K\coloneqq k+\ell_{*}q_{n}$. Then
\begin{equation*}
    \|2\theta+K\alpha\|_{\mathbb{R}/\mathbb{Z}}\leqslant|2\theta+K\alpha-k'-\ell_{*}p_{n}|\leqslant\frac{1}{2}e^{-G(q_{n})},
\end{equation*}
which implies that $R(K)\geqslant G(q_{n})+\log 2$.

Moreover, for any $0<|z-K|<q_{n+1}$, one has
\begin{equation*}
    \begin{split}
        \|2\theta+z\alpha\|_{\mathbb{R}/\mathbb{Z}}&\geqslant \|(z-K)\alpha\|_{\mathbb{R}/\mathbb{Z}}-\|2\theta+K\alpha\|_{\mathbb{R}/\mathbb{Z}}\\
        &\geqslant \|q_{n}\alpha\|_{\mathbb{R}/\mathbb{Z}}-\|2\theta+K\alpha\|_{\mathbb{R}/\mathbb{Z}}\geqslant \|2\theta+K\alpha\|_{\mathbb{R}/\mathbb{Z}}.
    \end{split}
\end{equation*}
This proves that $R(K)=\max_{|z-K|<q_{n+1}}R(z)$.
\medskip

(2) Since $0<|\ell-\ell_{*}|e^{-G(q_{n})}<1/2$, we have $\|(\ell-\ell_{*})q_{n}\alpha\|_{\mathbb{R}/\mathbb{Z}}=|\ell-\ell_{*}|e^{-G(q_{n})}$. By  \eqref{rootnorm2} and $k+\ell q_{n}=K+(\ell-\ell_{*})q_{n}$, 
\begin{equation*}
    \bigg(|\ell-\ell_{*}|-\frac{1}{2}\bigg)e^{-G(q_{n})}\leqslant\|2\theta+(k+\ell q_{n})\alpha\|_{\mathbb{R}/\mathbb{Z}}\leqslant\bigg(|\ell-\ell_{*}|+\frac{1}{2}\bigg)e^{-G(q_{n})}.
\end{equation*}
Since $|\ell-\ell_{*}|\geqslant1$, taking logarithms gives the estimate for $R(k+\ell q_{n})$.
\medskip

(3) Since $p_{n}$ and $q_{n}$ are coprime, there exists $j_{0}\in\{1,\ldots,q_{n}\}$ such that $\|2\theta+j_{0}p_{n}/q_{n}\|_{\mathbb{R}/\mathbb{Z}}\leqslant 1/(2q_{n})$.
According to $R(k)=R_{*}(q_{n})$, we have
\begin{equation}\label{rootnorm1}
    \|2\theta+k\alpha\|_{\mathbb{R}/\mathbb{Z}}\leqslant\|2\theta+j_{0}\alpha\|_{\mathbb{R}/\mathbb{Z}}\leqslant\frac{1}{2q_{n}}+j_{0}\bigg|\alpha-\frac{p_{n}}{q_{n}}\bigg|\leqslant\frac{1}{2q_{n}}+e^{-G(q_{n})}.
\end{equation}
By \eqref{rootnorm2} and \eqref{rootnorm1}, for sufficiently large $q_{n}$,
\begin{equation*}
    (1+|\ell_{*}|)e^{-G(q_{n})}
    \leqslant\|2\theta+k\alpha\|_{\mathbb{R}/\mathbb{Z}}+\frac{3}{2}e^{-G(q_{n})}
    \leqslant\frac{1}{2q_{n}}+\frac{5}{2}e^{-G(q_{n})}<\frac{1}{2}.
\end{equation*}
If $\ell_{*}\notin\{0,-1\}$, we apply \hyperref[alheight2]{Lemma~\ref*{alheight}\,(\ref*{alheight2})}, with $\ell=0,-1$, thus
\begin{equation*}
    \begin{split}
        \min\{R(k),R(k-q_{n})\}&=G(q_{n})-\log\max\{|\ell_{*}|,|\ell_{*}+1|\}+O(1)\\
        &=G(q_{n})-\log (1+|\ell_{*}|)+O(1).
    \end{split}
\end{equation*}
If $\ell_{*}=0$, we have $R(k)\geqslant G(q_{n})+\log2$ by \hyperref[alheight1]{Lemma~\ref*{alheight}\,(\ref*{alheight1})}. And applying \hyperref[alheight2]{Lemma~\ref*{alheight}\,(\ref*{alheight2})} with $\ell=-1$ gives $R(k-q_{n})=G(q_{n})+O(1)$. Thus
\begin{equation*}
    \min\{R(k),R(k-q_{n})\}=G(q_{n})+O(1).
\end{equation*}
Similarly, the case $\ell_{*}=-1$ follows by $R(k-q_{n})\geqslant G(q_{n})+\log 2$ and $R(k)=G(q_{n})+O(1)$. This finishes the proof.
\end{proof}

Based on the definition of $\ell_{*}$ in \hyperref[alheight]{Lemma~\ref*{alheight}}, we derive recurrence estimates for $r_{\ell}$ at $\ell \neq0$ and for $r_{\ell+\eta}$ at $\ell\neq \ell_{*}$. 

\begin{proposition}\label{ordstep}
Assume $b_{n}>\varepsilon^{100}$. Fix $|\ell|\leqslant 2N/q_{n}+1$.
For sufficiently large $q_{n}$, the following hold.

\begin{enumerate}
    \item If $10|\ell|\geqslant (|\ell_{*}|+1)$,
    \begin{equation*}
        r_{\ell}\leqslant
        e^{-(L-\zeta(\alpha,\theta)-C\varepsilon)k}r_{\ell+\eta}
        +e^{-(L-\zeta(\alpha,\theta)-C\varepsilon)(q_{n}-k)}r_{\ell-1+\eta}.
    \end{equation*}

    \item If $0<10|\ell|<(|\ell_{*}|+1)$,
    \begin{equation*}
        \begin{split}
            r_{\ell}
            &\leqslant e^{-(L-\zeta(\alpha,\theta)-C\varepsilon)q_{n}}
            (r_{\ell-1}+r_{\ell+1})\\
            &\qquad+e^{-2(L-\zeta(\alpha,\theta)-C\varepsilon)q_{n}}
            (r_{\ell-2}+r_{\ell+2}).
        \end{split}
    \end{equation*}

    \item If $10|\ell-\ell_{*}|\geqslant (|\ell_{*}|+1)$,
    \begin{equation*}
        r_{\ell+\eta}\leqslant
        e^{-(L-\zeta(\alpha,\theta)-C\varepsilon)k}r_{\ell}
        +e^{-(L-\zeta(\alpha,\theta)-C\varepsilon)(q_{n}-k)}r_{\ell+1}.
    \end{equation*}

    \item If $0<10|\ell-\ell_{*}|< (|\ell_{*}|+1)$,
    \begin{equation*}
        \begin{split}
            r_{\ell+\eta}
            &\leqslant e^{-(L-\zeta(\alpha,\theta)-C\varepsilon)q_{n}}
            (r_{\ell-1+\eta}+r_{\ell+1+\eta})\\
            &\qquad+e^{-2(L-\zeta(\alpha,\theta)-C\varepsilon)q_{n}}
            (r_{\ell-2+\eta}+r_{\ell+2+\eta}).
        \end{split}
    \end{equation*}
\end{enumerate}

\end{proposition}

\begin{proof}

By \hyperref[albudget]{Lemma~\ref*{albudget}} and $b_{n}>\varepsilon^{100}$, one has $\hat{k}/q_{n}\geqslant \frac{\varepsilon^{100}}{2\zeta(\alpha,\theta)}$ for sufficiently large $q_{n}$. Also \hyperref[alheight3]{Lemma~\ref*{alheight}\,(\ref*{alheight3})} gives $G(q_{n})\geqslant b_{n}q_{n}-O(1)$, so $q_{n+1}/q_{n}\to\infty$. In particular, $|\ell|+1\leqslant10^{-2}q_{n+1}/q_{n}$ by $|\ell|q_{n}\leqslant N$ and $10^{6}N<q_{n+1}$.

(1) If $10|\ell|\geqslant|\ell_{*}|+1$, by $10^{6}N<q_{n+1}$ and $|\ell|\leqslant N/q_{n}$, we have
\begin{equation*}
    (2|\ell|+12)\leqslant \frac{q_{n+1}}{10q_{n}}.
\end{equation*}
In particular, $|\ell| \|q_{n}\alpha\|_{\mathbb{R}/\mathbb{Z}}<1/2$, thus $G(\ell q_{n})=G(q_{n})-\log |\ell|$.
By \hyperref[alheight3]{Lemma~\ref*{alheight}\,(\ref*{alheight3})} and $10|\ell|\geqslant|\ell_{*}|+1$,
\begin{equation*}
    G(\ell q_{n})
    =b_{n}q_{n}+\log\frac{1+|\ell_{*}|}{|\ell|}+O(1)
    \leqslant b_{n}q_{n}+o(q_{n}).
\end{equation*}
If $k=q_{n}$, then $b_{n}q_{n}\leqslant R(0)$, which contradicts
$b_{n}>\varepsilon^{100}$ for sufficiently large $q_{n}$. Thus $k<q_{n}$.
Combining \hyperref[albudget]{Lemma~\ref*{albudget}} with \hyperref[alweak2]{Proposition~\ref*{alweak2}} and $L>\zeta(\alpha,\theta)$, we have
\begin{equation*}
    \begin{split}
        r_{\ell}&\leqslant e^{b_{n}q_{n}+10L\varepsilon\hat{k}+o(q_{n})}
        \big(r_{\ell-1+\eta}e^{-L(q_{n}-k)}+r_{\ell+\eta}e^{-Lk}\big)\\
        &\leqslant e^{-(L-\zeta(\alpha,\theta)-C\varepsilon)(q_{n}-k)}r_{\ell-1+\eta}
        +e^{-(L-\zeta(\alpha,\theta)-C\varepsilon)k}r_{\ell+\eta}.
    \end{split}
\end{equation*}

(2) If $0<10|\ell|<|\ell_{*}|+1$, by $10^{6}N<q_{n+1}$ and $1\leqslant|\ell|\leqslant N/q_{n}$, we have
\begin{equation*}
    2|\ell|+16\leqslant\frac{18N}{q_{n}}<\frac{q_{n+1}}{10q_{n}}.
\end{equation*}
In particular, $|\ell|\|q_{n}\alpha\|_{\mathbb{R}/\mathbb{Z}}<1/2$, thus
\begin{equation*}
    G(\ell q_{n})=G(q_{n})-\log|\ell|\leqslant a_{n}q_{n}.
\end{equation*}
By \hyperref[alheight3]{Lemma~\ref*{alheight}\,(\ref*{alheight3})} and $1+|\ell|\leqslant1+|\ell_{*}|$,
\begin{equation*}
    G(q_{n})-\log(1+|\ell|)
    \geqslant G(q_{n})-\log(1+|\ell_{*}|)
    =b_{n}q_{n}+O(1).
\end{equation*}
Also, $R(k)\geqslant b_{n}q_{n}$ by the definition of $b_{n}$.

For $|j|\leqslant2|\ell|+1$, by \hyperref[alheight3]{Lemma~\ref*{alheight}\,(\ref*{alheight3})} and $0<10|\ell|<1+|\ell_{*}|$, we have
\begin{equation*}
    0<|j-\ell_{*}|e^{-G(q_{n})}= \frac{|j-\ell_{*}|}{1+|\ell_{*}|} (1+|\ell_{*}|)e^{-G(q_{n})}\leqslant 2(1+|\ell_{*}|)e^{-G(q_{n})}\to 0.
\end{equation*}
Thus $0<|j-\ell_{*}|e^{-G(q_{n})}<1/2$. By \hyperref[alheight2]{Lemma~\ref*{alheight}\,(\ref*{alheight2})},
\begin{equation*}
    \begin{split}
        R(k+jq_{n})
        &\leqslant G(q_{n})-\log\bigg(|j-\ell_{*}|-\frac{1}{2}\bigg)\\
        &\leqslant G(q_{n})-\log(1+|\ell_{*}|)+\log 3
        =b_{n}q_{n}+O(1).
    \end{split}
\end{equation*}
In particular, it follows from $|\ell_{*}|\geqslant10$ that $b_{n}q_{n}\leqslant R(k)<G(q_{n})=a_{n}q_{n}$.

If $k=q_{n}$, then $b_{n}q_{n}\leqslant R(0)$, which contradicts $b_{n}>\varepsilon^{100}$ for sufficiently large $q_{n}$. Thus $k<q_{n}$.
Combining \hyperref[albudget]{Lemma~\ref*{albudget}} with \hyperref[alclip]{Proposition~\ref*{alclip}} and $L>\zeta(\alpha,\theta)$, we have
\begin{equation*}
    \begin{split}
        r_{\ell}
        &\leqslant e^{(a_{n}+b_{n}-L)q_{n}+C\varepsilon q_{n}}
        (r_{\ell-1}+r_{\ell+1})+e^{2(a_{n}+b_{n}-L)q_{n}+C\varepsilon q_{n}}
        (r_{\ell-2}+r_{\ell+2})\\
        &\leqslant e^{-(L-\zeta)q_{n}+C\varepsilon q_{n}}
        (r_{\ell-1}+r_{\ell+1})+e^{-2(L-\zeta)q_{n}+C\varepsilon q_{n}}
        (r_{\ell-2}+r_{\ell+2}).
    \end{split}
\end{equation*}

(3) If $10|\ell-\ell_{*}|\geqslant|\ell_{*}|+1$, then $\ell\neq\ell_{*}$. By \hyperref[alheight3]{Lemma~\ref*{alheight}\,(\ref*{alheight3})} and $b_{n}>\varepsilon^{100}$,
\begin{equation*}
    (1+|\ell_{*}|)e^{-G(q_{n})}=O(e^{-b_{n}q_{n}})=o(1/q_{n}).
\end{equation*}
By $10^{6}N<q_{n+1}$ and $|\ell|\leqslant N/q_{n}$, we have
\begin{equation*}
    \bigg(\frac{2|k+\ell q_{n}|}{q_{n}}+12\bigg)e^{-G(q_{n})}
    \leqslant\frac{2N}{q_{n}q_{n+1}}+14e^{-G(q_{n})}
    <\frac{1}{8q_{n}}.
\end{equation*}
Also, $0<|\ell-\ell_{*}|e^{-G(q_{n})}\leqslant N/(q_{n}q_{n+1})+|\ell_{*}|e^{-G(q_{n})}<1/2$.
By \hyperref[alheight2]{Lemma~\ref*{alheight}\,(\ref*{alheight2})}, \hyperref[alheight3]{Lemma~\ref*{alheight}\,(\ref*{alheight3})} and $10|\ell-\ell_{*}|\geqslant|\ell_{*}|+1$,
\begin{equation*}
    \begin{split}
        R(k+\ell q_{n})
        &\leqslant G(q_{n})-\log|\ell-\ell_{*}|+\log 2\\
        &=b_{n}q_{n}+\log\frac{1+|\ell_{*}|}{|\ell-\ell_{*}|}+O(1)
        \leqslant b_{n}q_{n}+O(1).
    \end{split}
\end{equation*}
If $k=q_{n}$, then $b_{n}q_{n}\leqslant R(0)$, which contradicts $b_{n}>\varepsilon^{100}$ for sufficiently large $q_{n}$. Thus $k<q_{n}$.
By \hyperref[albudget]{Lemma~\ref*{albudget}},
\begin{equation*}
    b_{n}\leqslant\zeta(\alpha,\theta)\min\{\eta,1-\eta\}+o(1).
\end{equation*}
Since $b_{n}>\varepsilon^{100}$ and $L>\zeta(\alpha,\theta)$, we have $0<b_{n}<L\min\{\eta,1-\eta\}$ for sufficiently large $q_{n}$. By \hyperref[alweak]{Proposition~\ref*{alweak}},
\begin{equation*}
    \begin{split}
        r_{\ell+\eta}
        &\leqslant e^{b_{n}q_{n}+10L\varepsilon\hat{k}+o(q_{n})}
        \big(r_{\ell}e^{-Lk}+r_{\ell+1}e^{-L(q_{n}-k)}\big)\\
        &\leqslant e^{-(L-\zeta(\alpha,\theta)-C\varepsilon)k}r_{\ell}
        +e^{-(L-\zeta(\alpha,\theta)-C\varepsilon)(q_{n}-k)}r_{\ell+1}.
    \end{split}
\end{equation*}

(4) If $0<10|\ell-\ell_{*}|<|\ell_{*}|+1$, then $|\ell_{*}|\geqslant10$ and
\begin{equation*}
    |\ell|\geqslant|\ell_{*}|-|\ell-\ell_{*}|
    \geqslant\frac{1+|\ell_{*}|}{2}>2,\qquad
    1+|\ell+\eta|\leqslant2(1+|\ell_{*}|).
\end{equation*}
By $10^{6}N<q_{n+1}$ and $|\ell|\leqslant N/q_{n}$, we have
\begin{equation*}
    2|\ell+\eta|+16\leqslant20|\ell|
    \leqslant\frac{20N}{q_{n}}<\frac{q_{n+1}}{10q_{n}}.
\end{equation*}
In particular, $|\ell|\|q_{n}\alpha\|_{\mathbb{R}/\mathbb{Z}}<1/2$, thus $G(\ell q_{n})=G(q_{n})-\log|\ell|$.
By \hyperref[alheight3]{Lemma~\ref*{alheight}\,(\ref*{alheight3})},
\begin{equation*}
    \begin{split}
        G(\ell q_{n})
        &=b_{n}q_{n}+\log\frac{1+|\ell_{*}|}{|\ell|}+O(1)
        \leqslant b_{n}q_{n}+O(1),\\
        G(q_{n})-\log(1+|\ell+\eta|)
        &\geqslant G(q_{n})-\log(1+|\ell_{*}|)-\log 2
        \geqslant b_{n}q_{n}-O(1).
    \end{split}
\end{equation*}
Also, $R(k)\geqslant b_{n}q_{n}$ by the definition of $b_{n}$.

For $j=0,\ell$, we have $0<|j-\ell_{*}|\leqslant2|\ell|$, so $|j-\ell_{*}|e^{-G(q_{n})}<1/2$. Applying \hyperref[alheight2]{Lemma~\ref*{alheight}\,(\ref*{alheight2})} and using $|\ell_{*}|\geqslant10$, we obtain
\begin{equation*}
    b_{n}q_{n}\leqslant R(k)
    \leqslant G(q_{n})-\log\bigg(|\ell_{*}|-\frac{1}{2}\bigg)
    <G(q_{n})=a_{n}q_{n}.
\end{equation*}
Applying \hyperref[alheight2]{Lemma~\ref*{alheight}\,(\ref*{alheight2})} again and using $|\ell-\ell_{*}|\geqslant1$, we obtain
\begin{equation*}
    R(k+\ell q_{n})\leqslant G(q_{n})+\log 2=a_{n}q_{n}+\log 2.
\end{equation*}

If $k=q_{n}$, then $b_{n}q_{n}\leqslant R(0)$, which contradicts
$b_{n}>\varepsilon^{100}$ for sufficiently large $q_{n}$. Thus $k<q_{n}$.
Combining \hyperref[albudget]{Lemma~\ref*{albudget}} with \hyperref[alclip2]{Proposition~\ref*{alclip2}} and $L>\zeta(\alpha,\theta)$, we have
\begin{equation*}
    \begin{split}
        r_{\ell+\eta}
        &\leqslant e^{(a_{n}+b_{n}-L)q_{n}+C\varepsilon q_{n}}
        (r_{\ell-1+\eta}+r_{\ell+1+\eta})\\
        &\qquad+e^{2(a_{n}+b_{n}-L)q_{n}+C\varepsilon q_{n}}
        (r_{\ell-2+\eta}+r_{\ell+2+\eta})\\
        &\leqslant e^{-(L-\zeta(\alpha,\theta)-C\varepsilon)q_{n}}
        (r_{\ell-1+\eta}+r_{\ell+1+\eta})\\
        &\qquad+e^{-2(L-\zeta(\alpha,\theta)-C\varepsilon)q_{n}}
        (r_{\ell-2+\eta}+r_{\ell+2+\eta}).
    \end{split}
\end{equation*}
\end{proof}

To relate $\ell_{*}$ to $\zeta(\alpha,\theta)$, we establish an asymptotic expansion of $S(K)$ in terms of $\ell_{*}$.

\begin{lemma}\label{alroot}
Suppose that $b_{n}>\varepsilon^{100}$. Let $K=k+\ell_{*}q_{n}$ be as in \hyperref[alheight]{Lemma~\ref*{alheight}}, with $\ell_{*}\geqslant0$. For sufficiently large $q_{n}$, we have
\begin{equation*}
    S(K)=2\ell_{*}b_{n}q_{n}+R(K)+O(\ell_{*}\log q_{n})+o(q_{n}).
\end{equation*}
\end{lemma}

\begin{proof}
We first consider $[\ell q_{n}+1,(\ell+1)q_{n}]$ for $0\leqslant\ell<\ell_{*}$. By \hyperref[alheight3]{Lemma~\ref*{alheight}\,(\ref*{alheight3})} and $b_{n}>\varepsilon^{100}$, for sufficiently large $q_{n}$,
\begin{equation*}
    (1+\ell_{*})e^{-G(q_{n})}\leqslant Ce^{-b_{n}q_{n}}\leqslant Ce^{-\varepsilon^{100}q_{n}}\leqslant\frac{1}{8q_{n}}.
\end{equation*}
Thus $\|(\ell+1)q_{n}\alpha\|_{\mathbb{R}/\mathbb{Z}}=(\ell+1)e^{-G(q_{n})}\leqslant1/(8q_{n})$. By \hyperref[alheight2]{Lemma~\ref*{alheight}\,(\ref*{alheight2})}, we also have $\|2\theta+(k+\ell q_{n})\alpha\|_{\mathbb{R}/\mathbb{Z}}\leqslant1/(8q_{n})$. Hence the minima of $\|j\alpha\|_{\mathbb{R}/\mathbb{Z}}$ and $\|2\theta+j\alpha\|_{\mathbb{R}/\mathbb{Z}}$ for $j\in [\ell q_{n}+1,(\ell+1)q_{n}]$ are attained at $(\ell+1)q_{n}$ and $k+\ell q_{n}$, respectively. 

Applying \hyperref[av]{Lemma~\ref*{av}} on $[\ell q_{n}+1,(\ell+1)q_{n}]$ with $0\leqslant \ell<\ell_{*}$ gives that
\begin{equation*}
    \begin{split}
        -\sum_{j=\ell q_{n}+1}^{(\ell+1)q_{n}}\big(\log|2\sin\pi j\alpha|+\log|2\sin\pi(2\theta+j\alpha)|\big)=G((\ell+1)q_{n})+R(k+\ell q_{n})+O(\log q_{n}).
    \end{split}
\end{equation*}
By $G((\ell+1)q_{n})=G(q_{n})-\log(\ell+1)$ and \hyperref[alheight2]{Lemma~\ref*{alheight}\,(\ref*{alheight2})},
\begin{equation*}
    -\sum_{j=\ell q_{n}+1}^{(\ell+1)q_{n}}\big(\log|2\sin\pi j\alpha|+\log|2\sin\pi(2\theta+j\alpha)|\big)=2G(q_{n})-\log(\ell+1)-\log(\ell_{*}-\ell)+O(\log q_{n}).
\end{equation*}
Thus, for $\ell_{*}\geqslant1$,
\begin{equation}\label{SK1}
    \begin{split}
        S_{1}(\ell_{*}q_{n})+S_{2}(\ell_{*}q_{n})
        &=\sum_{\ell=0}^{\ell_{*}-1}\Big(2G(q_{n})-\log((\ell+1)(\ell_{*}-\ell))\Big)
        +O(\ell_{*}\log q_{n})\\
        &=2\ell_{*}G(q_{n})-2\log(\ell_{*}!)+O(\ell_{*}\log q_{n}).
    \end{split}
\end{equation}

We next consider $[\ell_{*}q_{n}+1,K]$. Note that $k<q_{n}$ for sufficiently large $q_{n}$ when $b_{n}>\varepsilon^{100}$. For $1\leqslant k'\leqslant k$,
\begin{equation*}
    \|(\ell_{*}q_{n}+k')\alpha\|_{\mathbb{R}/\mathbb{Z}}
    \geqslant\|k'\alpha\|_{\mathbb{R}/\mathbb{Z}}-\ell_{*}e^{-G(q_{n})}
    \geqslant\frac{3}{8q_{n}}.
\end{equation*}
Since $|j-K|\leqslant k-1<q_{n+1}$ for $j\in [\ell_{*}q_{n}+1,K]$, by \hyperref[alheight1]{Lemma~\ref*{alheight}\,(\ref*{alheight1})} and \hyperref[short]{Lemma~\ref*{short}}, we have
\begin{equation}\label{SK2}
    -\sum_{j=\ell_{*}q_{n}+1}^{K}\big(\log|2\sin\pi j\alpha|+\log|2\sin\pi(2\theta+j\alpha)|\big)=R(K)+o(q_{n}).
\end{equation}
Combining \eqref{SK1} with \eqref{SK2}, and by \hyperref[alheight3]{Lemma~\ref*{alheight}\,(\ref*{alheight3})} and $\log(\ell_{*}!)=\ell_{*}\log(1+\ell_{*})+O(\ell_{*})$, we obtain
\begin{equation*}
    S(K)=2\ell_{*}b_{n}q_{n}+R(K)+O(\ell_{*}\log q_{n})+o(q_{n}).
\end{equation*}
This proves the lemma.
\end{proof}


We have the following corollary.

\begin{corollary}\label{alcost}
Suppose that $b_{n}>\varepsilon^{100}$ and let $K=k+\ell_{*}q_{n}>0$ be as in \hyperref[alheight]{Lemma~\ref*{alheight}}. As $q_{n}\to\infty$,
\begin{equation}\label{rtcost}
    \frac{2\ell_{*}b_{n}q_{n}+R(K)}{K}\leqslant\zeta(\alpha,\theta)+o(1).
\end{equation}
\end{corollary}

\begin{proof}
Since $K=k+\ell_{*}q_{n}>0$, we have $\ell_{*}\geqslant0$. By \hyperref[alroot]{Lemma~\ref*{alroot}},
\begin{equation*}
    \frac{2\ell_{*}b_{n}q_{n}+R(K)}{K}
    =\frac{S(K)}{K}+O\bigg(\frac{\ell_{*}\log q_{n}}{K}\bigg)+\frac{o(q_{n})}{K}.
\end{equation*}
Since $K\geqslant \ell_{*}q_{n}$, we have $\frac{\ell_{*}\log q_{n}}{K}\leqslant \frac{\log q_{n}}{q_{n}}\to 0$. By \hyperref[albudget]{Lemma~\ref*{albudget}} and $b_{n}>\varepsilon^{100}$, we have $K\geqslant k> \frac{\varepsilon^{100}}{2\zeta(\alpha,\theta)}q_{n}$ for sufficiently large $q_{n}$, so $\frac{o(q_{n})}{K}\to 0$. Hence
\begin{equation*}
    \frac{2\ell_{*}b_{n}q_{n}+R(K)}{K}
    =\frac{S(K)}{K}+o(1).
\end{equation*}
Finally, \eqref{rtcost} follows from the definition of $\zeta(\alpha,\theta)$.
\end{proof}

\subsubsection{Decay for bounded $\ell_{*}$}

\begin{lemma}\label{bdbulk}
Suppose that $2\theta\notin\alpha\mathbb{Z}+\mathbb{Z}$ and $L>\zeta(\alpha,\theta)>0$. Let $K=k+\ell_{*}q_{n}$ be as in \hyperref[alheight]{Lemma~\ref*{alheight}}. Fix sufficiently small $\varepsilon>0$ and $M_{0}\geqslant1$. Suppose that $b_{n}>\varepsilon^{100}$ and $0\leqslant\ell_{*}\leqslant M_{0}$. For sufficiently large $q_{n}$ and every $|x|\leqslant10(K+q_{n})$, there exists $X\in q_{n}\mathbb{Z}\cup(k+q_{n}\mathbb{Z})$ with $r_{[x,X]}=1$ such that
\begin{equation*}
    \begin{split}
        |\phi(x)|\leqslant e^{-L|x-X|-G(q_{n})+C\varepsilon K}
        \Big(&r_{0}e^{-L|X|+G(q_{n})r_{[0,X]}}\\
        &+r_{\ell_{*}+\eta}e^{-L|X-K|+G(q_{n})r_{[K,X]}}\Big).
    \end{split}
\end{equation*}
\end{lemma}

\begin{proof}
Fix  $|x|\leqslant10(K+q_{n})$. By \hyperref[alheight3]{Lemma~\ref*{alheight}\,(\ref*{alheight3})} and $0\leqslant\ell_{*}\leqslant M_{0}$, we have
\begin{equation}\label{bdfreq}
    G(q_{n})=b_{n}q_{n}+O(1).
\end{equation}
Since $b_{n}>\varepsilon^{100}$, we have $q_{n+1}/q_{n}\to\infty$. By \hyperref[albudget]{Lemma~\ref*{albudget}}, we have $\hat{k}/q_{n}\geqslant\varepsilon^{100}/(2\zeta(\alpha,\theta))$ for sufficiently large $q_{n}$. It follows from \hyperref[albetween]{Proposition~\ref*{albetween}} that there exists $X_{0}\in q_{n}\mathbb{Z}\cup(k+q_{n}\mathbb{Z})$ with $r_{[x,X_{0}]}=1$ such that
\begin{equation}\label{bdphiX0}
    |\phi(x)|\leqslant e^{-L|x-X_{0}|+\varepsilon\hat{k}}r_{X_{0}/q_{n}}.
\end{equation}

In the following, we estimate $r_{X_{0}/q_{n}}$. Let $X\in q_{n}\mathbb{Z}\cup(k+q_{n}\mathbb{Z})$ with $|X|<100(K+q_{n})$ and $X\notin\{0,K\}$. For $X=\ell q_{n}$ or $X=k+\ell q_{n}$, by \eqref{bdfreq} and $b_{n}>\varepsilon^{100}$, we have
\begin{equation*}
    \frac{(|\ell|+1)q_{n}}{q_{n+1}}\leqslant\frac{100(K+q_{n})+2q_{n}}{q_{n+1}}\leqslant C_{M_{0}}q_{n}e^{-b_{n}q_{n}}\to0.
\end{equation*}
Thus $(|\ell|+1)\leqslant10^{-2}\frac{q_{n+1}}{q_{n}}$.

(1) If $X=\ell q_{n}$, then $0<|\ell|e^{-G(q_{n})}<1/2$. By \eqref{bdfreq}, we have
\begin{equation*}
    G(\ell q_{n})=G(q_{n})-\log|\ell|\leqslant b_{n}q_{n}+O_{M_{0}}(1).
\end{equation*}
Applying \hyperref[alweak2]{Proposition~\ref*{alweak2}}, we have
\begin{equation}\label{bdbulkfreq}
    \begin{split}
        r_{\ell}&\leqslant e^{G(\ell q_{n})+10L\varepsilon\hat{k}+o(q_{n})}
        \big(r_{\ell-1+\eta}e^{-L(q_{n}-k)}+r_{\ell+\eta}e^{-Lk}\big)\\
        &\leqslant e^{G(q_{n})+C\varepsilon\hat{k}}
        \big(r_{\ell-1+\eta}e^{-L(q_{n}-k)}+r_{\ell+\eta}e^{-Lk}\big).
    \end{split}
\end{equation}

(2) If $X=k+\ell q_{n}$, then
\begin{equation*}
    0<|\ell-\ell_{*}|e^{-G(q_{n})}\leqslant C_{M_{0}}e^{-G(q_{n})}<\frac{1}{2}.
\end{equation*}
By \hyperref[alheight2]{Lemma~\ref*{alheight}\,(\ref*{alheight2})},
\begin{equation*}
    R(k+\ell q_{n})\leqslant G(q_{n})-\log|\ell-\ell_{*}|+\log2\leqslant G(q_{n})+\log2.
\end{equation*}
By \eqref{bdfreq} and \hyperref[albudget]{Lemma~\ref*{albudget}},
\begin{equation}\label{bdgap}
    L\hat{k}-G(q_{n})\geqslant(L-\zeta(\alpha,\theta)-\varepsilon)\hat{k}
    \geqslant\frac{(L-\zeta(\alpha,\theta)-\varepsilon)\varepsilon^{100}}{2\zeta(\alpha,\theta)}q_{n}.
\end{equation}
Applying \hyperref[alweak]{Proposition~\ref*{alweak}}, we have
\begin{equation}\label{bdbulkphase}
    \begin{split}
        r_{\ell+\eta}&\leqslant e^{bq_{n}+10L\varepsilon\hat{k}+o(q_{n})}
        \big(r_{\ell}e^{-Lk}+r_{\ell+1}e^{-L(q_{n}-k)}\big)\\
        &\leqslant e^{G(q_{n})+C\varepsilon\hat{k}}
        \big(r_{\ell}e^{-Lk}+r_{\ell+1}e^{-L(q_{n}-k)}\big).
    \end{split}
\end{equation}

Combining \eqref{bdbulkfreq} with \eqref{bdbulkphase}, there exists a sequence $Z_{0},Z_{1},\dots,Z_{r}\in q_{n}\mathbb{Z}\cup(k+q_{n}\mathbb{Z})$ such that for $i=1,\dots,r$,
\begin{equation}\label{bdbulkwalk}
    r_{Z_{i-1}/q_{n}}\leqslant e^{-L|Z_{i-1}-Z_{i}|+G(q_{n})+C\varepsilon\hat{k}}r_{Z_{i}/q_{n}}.
\end{equation}
Starting at $Z_{0}=X_{0}$, we iterate \eqref{bdbulkwalk} until $Z_{r}=0$, $Z_{r}=K$ or $|Z_{r}|\geqslant100(K+q_{n})$.

By \eqref{bdgap}, $L\hat{k}-G(q_{n})-C\varepsilon\hat{k}>0$ for sufficiently small $\varepsilon$. Thus $r_{Z_{i-1}/q_{n}}<r_{Z_{i}/q_{n}}$, which implies that $Z_{0},Z_{1},\dots,Z_{r}$ is strictly monotone. Note that $|Z_{i-1}-Z_{i}|$ alternates between $k$ and $q_{n}-k$. Thus
\begin{equation*}
    r=r_{[X_{0},Z_{r}]}-1,\qquad rq_{n}\leqslant2|X_{0}-Z_{r}|+q_{n}.
\end{equation*}
Since $|X_{0}|\leqslant10(K+q_{n})+q_{n}$ and $|Z_{r}|\leqslant100(K+q_{n})+q_{n}$, we have $|X_{0}-Z_{r}|\leqslant200(K+q_{n})$. Consequently,
\begin{equation*}
    r\hat{k}\leqslant\bigg(\frac{400(K+q_{n})}{q_{n}}+1\bigg)\hat{k}\leqslant CK.
\end{equation*}
Iterating \eqref{bdbulkwalk} gives
\begin{equation}\label{bdbulkiter}
    \begin{split}
        r_{X_{0}/q_{n}}&\leqslant e^{-L\sum_{i=1}^{r}|Z_{i-1}-Z_{i}|+rG(q_{n})+Cr\varepsilon\hat{k}}r_{Z_{r}/q_{n}}\\
        &\leqslant e^{-L|X_{0}-Z_{r}|+G(q_{n})(r_{[X_{0},Z_{r}]}-1)+C\varepsilon K}r_{Z_{r}/q_{n}}.
    \end{split}
\end{equation}

If $Z_{r}=0$, then by \eqref{bdbulkiter},
\begin{equation*}
    r_{X_{0}/q_{n}}\leqslant e^{-L|X_{0}|+G(q_{n})(r_{[0,X_{0}]}-1)+C\varepsilon K}r_{0}.
\end{equation*}

If $Z_{r}=K$, then by \eqref{bdbulkiter},
\begin{equation*}
    r_{X_{0}/q_{n}}\leqslant e^{-L|X_{0}-K|+G(q_{n})(r_{[K,X_{0}]}-1)+C\varepsilon K}r_{\ell_{*}+\eta}.
\end{equation*}

If $|Z_{r}|\geqslant100(K+q_{n})$, then $|X_{0}-Z_{r}|\geqslant100(K+q_{n})-|X_{0}|\geqslant|X_{0}|+q_{n}$. Since the lengths of consecutive gaps alternate between $k$ and $q_{n}-k$ and $L\hat{k}>G(q_{n})$, we have
\begin{equation*}
    \begin{split}
        L|X_{0}-Z_{r}|-G(q_{n})(r_{[X_{0},Z_{r}]}-1)&\geqslant\bigg\lfloor\frac{|X_{0}-Z_{r}|}{q_{n}}\bigg\rfloor(Lq_{n}-2G(q_{n}))\\
        &\geqslant\bigg\lceil\frac{|X_{0}|}{q_{n}}\bigg\rceil(Lq_{n}-2G(q_{n}))\\
        &\geqslant L|X_{0}|-G(q_{n})(r_{[0,X_{0}]}-1).
    \end{split}
\end{equation*}
Since $|Z_{r}|\leqslant100(K+q_{n})+q_{n}$ and $r_{0}\geqslant1$, by \eqref{alphi},
\begin{equation*}
    r_{Z_{r}/q_{n}}\leqslant C_{\phi}(1+100(K+q_{n})+2q_{n})\leqslant e^{\varepsilon K}r_{0}.
\end{equation*}
Thus \eqref{bdbulkiter} gives
\begin{equation*}
    r_{X_{0}/q_{n}}\leqslant e^{-L|X_{0}|+G(q_{n})(r_{[0,X_{0}]}-1)+C\varepsilon K}r_{0}.
\end{equation*}

Combining the three cases, we obtain
\begin{equation}\label{bdrX0}
    \begin{split}
        r_{X_{0}/q_{n}}\leqslant e^{-G(q_{n})+C\varepsilon K}
        \Big(&r_{0}e^{-L|X_{0}|+G(q_{n})r_{[0,X_{0}]}}\\
        &+r_{\ell_{*}+\eta}e^{-L|X_{0}-K|+G(q_{n})r_{[K,X_{0}]}}\Big).
    \end{split}
\end{equation}
Finally, substituting \eqref{bdrX0} into \eqref{bdphiX0} proves the lemma.
\end{proof}

\begin{lemma}\label{boundedal}
Suppose that $2\theta\notin\alpha\mathbb{Z}+\mathbb{Z}$ and $L>\zeta(\alpha,\theta)>0$. Let $K=k+\ell_{*}q_{n}$ be as in \hyperref[alheight]{Lemma~\ref*{alheight}}. Fix sufficiently small $\varepsilon>0$ and let $M_{0}\geqslant1$ be arbitrary. For sufficiently large $q_{n}$,
\begin{equation}\label{boundedsource}
    r_{\ell_{*}+\eta}\leqslant e^{-(L-\zeta(\alpha,\theta)-C\varepsilon)K}r_{0}
\end{equation}
if $b_{n}>\varepsilon^{100}$ and $0\leqslant\ell_{*}\leqslant M_{0}$.
\end{lemma}

\begin{proof}
Let $S\coloneqq(\ell_{*}+1)q_{n}$. Define two intervals
\begin{equation*}
    \begin{split}
        J_{1}&\coloneqq[\lfloor K/2\rfloor-S+1,\lfloor K/2\rfloor],\\
        J_{2}&\coloneqq[\lfloor K/2\rfloor+1,\lfloor K/2\rfloor+S].
    \end{split}
\end{equation*}
Let $J\coloneqq J_{1}\cup J_{2}$. We have $\#J=2S$.

By \hyperref[alheight3]{Lemma~\ref*{alheight}\,(\ref*{alheight3})} and $0\leqslant\ell_{*}\leqslant M_{0}$, we have
\begin{equation}\label{bdheight}
    G(q_{n})=b_{n}q_{n}+O_{M_{0}}(1).
\end{equation}
Since $b_{n}>\varepsilon^{100}$, we have $q_{n+1}/q_{n}\to\infty$. For $i,j\in J$, we have $|i-j|,|i+j|\leqslant3S$. Applying \hyperref[alclasses]{Lemma~\ref*{alclasses}} with $Q=3S$, we have for every $i\in J$,
\begin{equation*}
    \operatorname{Lag}_{i}\leqslant
    \sum_{\substack{j\in J\setminus\{i\}\\i-j\in q_{n}\mathbb{Z}}}G(i-j)
    +\sum_{\substack{j\in J\setminus\{i\}\\i+j\in k+q_{n}\mathbb{Z}}}R(i+j)+o(q_{n}).
\end{equation*}

Since $\#J=2(\ell_{*}+1)q_{n}$, there are exactly $2\ell_{*}+1$ integers $j\in J\setminus\{i\}$ satisfying $i-j\in q_{n}\mathbb{Z}$. Thus
\begin{equation*}
    \sum_{\substack{j\in J\setminus\{i\}\\i-j\in q_{n}\mathbb{Z}}}G(i-j)
    \leqslant(2\ell_{*}+1)G(q_{n}).
\end{equation*}

Similarly, there are at most $2(\ell_{*}+1)$ integers $j\in J\setminus\{i\}$ satisfying $i+j\in k+q_{n}\mathbb{Z}$. For $i+j\neq K$, by \hyperref[alheight2]{Lemma~\ref*{alheight}\,(\ref*{alheight2})}, we have $R(i+j)\leqslant G(q_{n})+\log2$. Since $R(K)\geqslant G(q_{n})+\log2$, we obtain
\begin{equation*}
    \sum_{\substack{j\in J\setminus\{i\}\\i+j\in k+q_{n}\mathbb{Z}}}R(i+j)
    \leqslant R(K)+(2\ell_{*}+1)(G(q_{n})+\log2).
\end{equation*}
Combining these estimates, we have
\begin{equation*}
    \operatorname{Lag}_{i}\leqslant R(K)+(4\ell_{*}+2)G(q_{n})+o(q_{n}),\qquad i\in J.
\end{equation*}

By \hyperref[lowlag]{Lemma~\ref*{lowlag}}, there exists $m\in J$ such that, for $I_{m}=[m-S+1,m+S-1]\eqqcolon[x_{1},x_{2}]$,
\begin{equation}\label{boundden}
    |P_{I_{m}}(E)|\geqslant e^{2LS-R(K)-(4\ell_{*}+2)G(q_{n})-o(q_{n})}.
\end{equation}
Let $x_{1}'=x_{1}-1$ and $x_{2}'=x_{2}+1$. By Green's formula and \eqref{boundden}, for any $x\in I_{m}$,
\begin{equation}\label{bdgreen}
    \begin{split}
        |\phi(x)|&\leqslant\sum_{i=1,2}|G_{I_{m}}(x,x_{i})||\phi(x_{i}')|\\
        &\leqslant e^{-2LS+R(K)+(4\ell_{*}+2)G(q_{n})+o(q_{n})}\big(|P_{[x+1,x_{2}]}||\phi(x_{1}')|+|P_{[x_{1},x-1]}||\phi(x_{2}')|\big).
    \end{split}
\end{equation}

We first estimate $|\phi(x_{i}')|$ for $i=1,2$. By \eqref{bdheight}, \hyperref[albudget]{Lemma~\ref*{albudget}} and $b_{n}>\varepsilon^{100}$, for sufficiently large $q_{n}$,
\begin{equation}\label{bdgap2}
    L\hat{k}-G(q_{n})\geqslant(L-\zeta(\alpha,\theta)-\varepsilon)\hat{k}
    \geqslant\frac{(L-\zeta(\alpha,\theta)-\varepsilon)\varepsilon^{100}}{2\zeta(\alpha,\theta)}q_{n}.
\end{equation}
Since $|x_{i}'|\leqslant K/2+2S\leqslant3(K+q_{n})$, by \hyperref[bdbulk]{Lemma~\ref*{bdbulk}}, there exists $X\in q_{n}\mathbb{Z}\cup(k+q_{n}\mathbb{Z})$ with $r_{[x_{i}',X]}=1$ such that
\begin{equation}\label{bdends}
    \begin{split}
        |\phi(x_{i}')|\leqslant e^{-L|x_{i}'-X|-G(q_{n})+C\varepsilon K}
        \Big(&r_{0}e^{-L|X|+G(q_{n})r_{[0,X]}}\\
        &+r_{\ell_{*}+\eta}e^{-L|X-K|+G(q_{n})r_{[K,X]}}\Big).
    \end{split}
\end{equation}

For $Y\in\{0,K\}$ and any integer $j$ between $x_{i}'$ and $Y$, we have
\begin{equation*}
    \big(r_{[Y,X]}-r_{[Y,j]}-1\big)\hat{k}
    \leqslant |x_{i}'-X|+|X-Y|-|j-Y|.
\end{equation*}
Indeed, if $j$ lies between $Y$ and $X$, then
\begin{equation*}
    \big(r_{[Y,X]}-r_{[Y,j]}-1\big)\hat{k}\leqslant|X-j|=|X-Y|-|j-Y|.
\end{equation*}
Otherwise, $X$ lies between $Y$ and $j$ since $r_{[x_{i}',X]}=1$, and thus $r_{[Y,X]}\leqslant r_{[Y,j]}$. Consequently, by \eqref{bdgap2},
\begin{equation}\label{bdcount}
    \begin{split}
        &-L|x_{i}'-X|-L|X-Y|+G(q_{n})(r_{[Y,X]}-1)\\
        &\qquad\leqslant-L|j-Y|+G(q_{n})r_{[Y,j]}.
    \end{split}
\end{equation}
Moreover, since $(r_{[Y,X]}-1)\hat{k}\leqslant|X-Y|$, by \eqref{bdends},
\begin{equation}\label{bdtrivial}
    |\phi(x_{i}')|\leqslant e^{C\varepsilon K}(r_{0}+r_{\ell_{*}+\eta}).
\end{equation}

We next estimate $|P_{[x+1,x_{2}]}|$ and $|P_{[x_{1},x-1]}|$. Let $W\coloneqq[-4S,4S]$ and $\ell\in\mathbb{Z}$. For $t=\ell q_{n}\in W$, take $w(x)=\phi(x-t)$. For $t=k+\ell q_{n}\in W$, take $w(x)=\phi(t-x)$. Since $|\ell|\leqslant4M_{0}+5$, we have
\begin{equation*}
    \|\ell q_{n}\alpha\|_{\mathbb{R}/\mathbb{Z}}\leqslant|\ell|e^{-G(q_{n})}\leqslant C_{M_{0}}e^{-G(q_{n})}.
\end{equation*}
By \hyperref[alheight1]{Lemma~\ref*{alheight}\,(\ref*{alheight1})}, for $k+\ell q_{n}\in W$,
\begin{equation*}
    \|2\theta+(k+\ell q_{n})\alpha\|_{\mathbb{R}/\mathbb{Z}}
    \leqslant\bigg(|\ell-\ell_{*}|+\frac{1}{2}\bigg)e^{-G(q_{n})}\leqslant C_{M_{0}}e^{-G(q_{n})}.
\end{equation*}
Thus $w(t)=1$, $|w(x)|\leqslant C_{\phi}(1+|x-t|)$ and
\begin{equation*}
    |((E-H_{V})w)(x)|\leqslant C_{\phi,M_{0}}e^{-G(q_{n})}(1+|x-t|).
\end{equation*}
Both endpoints of $W$ belong to $q_{n}\mathbb{Z}$. The consecutive gaps in $(q_{n}\mathbb{Z}\cup(k+q_{n}\mathbb{Z}))\cap W$ are $k$ and $q_{n}-k$. Thus by \eqref{bdgap2}, we can apply \hyperref[numerator]{Proposition~\ref*{numerator}} with $\tau=G(q_{n})$. Since $\#W=O_{M_{0}}(q_{n})$ and $r_{W}=O_{M_{0}}(1)$, applying this proposition with arbitrarily small fixed errors gives, for every interval $I\subseteq W$,
\begin{equation}\label{boundnum}
    \log|P_{I}(E)|\leqslant\max_{I'\subseteq I}\big\{L\#I'-G(q_{n})r_{I'}\big\}+o(q_{n}),
\end{equation}
where the maximum includes the empty interval.

If $m\in J_{1}$, then $0\in I_{m}$ and
\begin{equation*}
    \begin{split}
        x_{1}'&=m-S\in[K/2-2S,K/2-S],\\
        x_{2}'&=m+S\in[K/2,K/2+S].
    \end{split}
\end{equation*}

We first estimate $|P_{[1,x_{2}]}||\phi(x_{1}')|$. For $x_{1}'<j\leqslant0$, applying \eqref{bdcount} with $Y=0,K$ respectively, and using $r_{[j,K]}=r_{[j,0]}+2\ell_{*}+1$ and $LK\geqslant(2\ell_{*}+1)L\hat{k}>(2\ell_{*}+1)G(q_{n})$, we obtain from \eqref{bdends}
\begin{equation}\label{bdleft}
    |\phi(x_{1}')|\leqslant e^{-L|j|+G(q_{n})r_{[j,0]}+C\varepsilon K}(r_{0}+r_{\ell_{*}+\eta}).
\end{equation}

Since $x_{1}'+x_{2}'=2m\leqslant K$, we have $[K-x_{2},K-1]\subseteq[x_{1}'+1,K-1]$. Thus by \eqref{boundnum},
\begin{equation*}
    \log|P_{[1,x_{2}]}|\leqslant
    \max_{I'\subseteq[x_{1}'+1,K-1]}\big\{L\#I'-G(q_{n})r_{I'}\big\}+o(q_{n}).
\end{equation*}
Since $K\in k+q_{n}\mathbb{Z}$ and $L\hat{k}>G(q_{n})$, extending the right endpoint of any nonempty interval $I'$ to $K-1$ does not decrease $L\#I'-G(q_{n})r_{I'}$. Thus we may take $I'=[j,K-1]$ with $x_{1}'<j<K$ if the maximum is positive.

If $j\leqslant0$, then
\begin{equation*}
    r_{[j,K-1]}=r_{[j,0]}+2\ell_{*}.
\end{equation*}
Combining \eqref{bdleft} with
\begin{equation*}
    \log|P_{[1,x_{2}]}|\leqslant L(K-j)-G(q_{n})(r_{[j,0]}+2\ell_{*})+o(q_{n}),
\end{equation*}
we obtain
\begin{equation*}
    |P_{[1,x_{2}]}||\phi(x_{1}')|
    \leqslant e^{LK-2\ell_{*}G(q_{n})+C\varepsilon K}(r_{0}+r_{\ell_{*}+\eta}).
\end{equation*}
If $j>0$, extending the left endpoint to $1$ and using $r_{[1,K-1]}=2\ell_{*}$ and \eqref{bdtrivial} gives the same estimate. The estimate also holds if the maximum is attained on the empty interval. Since $L(S-K)=L(q_{n}-k)>G(q_{n})$, we have
\begin{equation}\label{bdprod1}
    \begin{split}
        |P_{[1,x_{2}]}||\phi(x_{1}')|
        &\leqslant e^{LK-2\ell_{*}G(q_{n})+C\varepsilon K}(r_{0}+r_{\ell_{*}+\eta})\\
        &\leqslant e^{L(2S-K)-(2\ell_{*}+2)G(q_{n})+C\varepsilon K}(r_{0}+r_{\ell_{*}+\eta}).
    \end{split}
\end{equation}

We next estimate $|P_{[x_{1},-1]}||\phi(x_{2}')|$. For $x_{2}'<j\leqslant K$, since $x_{2}'\geqslant K/2$, we have $0\leqslant K-j\leqslant x_{2}'$ and $r_{[0,K-j]}=r_{[j,K]}$. Applying \eqref{bdcount} with $Y=0$ at $K-j$ and $Y=K$ at $j$, we obtain from \eqref{bdends}
\begin{equation}\label{bdright}
    |\phi(x_{2}')|\leqslant e^{-L(K-j)+G(q_{n})r_{[j,K]}+C\varepsilon K}(r_{0}+r_{\ell_{*}+\eta}).
\end{equation}

Since $[x_{1},-1]+2S=[x_{2}'+1,2S-1]$ and $2S\in q_{n}\mathbb{Z}$, by \eqref{boundnum},
\begin{equation*}
    \log|P_{[x_{1},-1]}|\leqslant
    \max_{I'\subseteq[x_{2}'+1,2S-1]}\big\{L\#I'-G(q_{n})r_{I'}\big\}+o(q_{n}).
\end{equation*}
Similarly, we may take $I'=[j,2S-1]$ with $x_{2}'<j<2S$ if the maximum is positive.

If $j\leqslant K$, then
\begin{equation*}
    r_{[j,2S-1]}=r_{[j,K]}+r_{[K+1,2S-1]}=r_{[j,K]}+2\ell_{*}+2.
\end{equation*}
Combining \eqref{bdright} with
\begin{equation*}
    \log|P_{[x_{1},-1]}|\leqslant L(2S-j)-G(q_{n})(r_{[j,K]}+2\ell_{*}+2)+o(q_{n}),
\end{equation*}
we obtain
\begin{equation}\label{bdprod2}
    |P_{[x_{1},-1]}||\phi(x_{2}')|
    \leqslant e^{L(2S-K)-(2\ell_{*}+2)G(q_{n})+C\varepsilon K}(r_{0}+r_{\ell_{*}+\eta}).
\end{equation}
If $j>K$, extending the left endpoint to $K+1$ and using \eqref{bdtrivial} gives the same estimate. The estimate also holds if the maximum is attained on the empty interval.

Substituting \eqref{bdprod1} and \eqref{bdprod2} into \eqref{bdgreen} at $x=0$, we obtain
\begin{equation*}
    |\phi(0)|\leqslant e^{-LK+R(K)+2\ell_{*}G(q_{n})+C\varepsilon K}(r_{0}+r_{\ell_{*}+\eta}),
\end{equation*}
where we used $o(q_{n})\leqslant \varepsilon K$ since $K\geqslant\hat{k}\geqslant\varepsilon^{100}q_{n}/(2\zeta(\alpha,\theta))$. By \hyperref[alcost]{Corollary~\ref*{alcost}}, \eqref{bdheight} and $0\leqslant\ell_{*}\leqslant M_{0}$, we have
\begin{equation}\label{bdcost}
    R(K)+2\ell_{*}G(q_{n})\leqslant(\zeta(\alpha,\theta)+o(1))K.
\end{equation}
Thus by \eqref{alphi},
\begin{equation*}
    1=|\phi(0)|\leqslant4C_{\phi}(1+K+10\varepsilon\hat{k})e^{-(L-\zeta(\alpha,\theta)-C\varepsilon)K}\to0,
\end{equation*}
which is a contradiction. Hence $m\in J_{2}$.

By the construction of $J_{2}$, we have
\begin{equation*}
    \begin{split}
        x_{1}'&=m-S\in[K/2-S,K/2],\\
        x_{2}'&=m+S\in[K/2+S,K/2+2S].
    \end{split}
\end{equation*}
Fix any $x$ with $|x-K|\leqslant10\varepsilon\hat{k}$. Then $x\in I_{m}$.

Since $x_{1}'+x_{2}'>K$ and $x_{1}'\leqslant K/2$, by the same arguments as in \eqref{bdleft} and \eqref{bdright}, respectively, we have
\begin{equation*}
    \begin{split}
        |\phi(x_{2}')|&\leqslant e^{-L|j|+G(q_{n})r_{[j,0]}+C\varepsilon K}(r_{0}+r_{\ell_{*}+\eta}),\qquad x_{1}'<j\leqslant0,\\
        |\phi(x_{1}')|&\leqslant e^{-Lj+G(q_{n})r_{[0,j]}+C\varepsilon K}(r_{0}+r_{\ell_{*}+\eta}),\qquad 0\leqslant j<x_{1}'.
    \end{split}
\end{equation*}
Since $[K+1,x_{2}]-2S=[K-2S+1,x_{1}'-1]$ and $2S\in q_{n}\mathbb{Z}$, by \eqref{boundnum},
\begin{equation*}
    \begin{split}
        \log|P_{[x_{1},x-1]}|&\leqslant\max_{I'\subseteq[x_{1}'+1,K-1]}\big\{L\#I'-G(q_{n})r_{I'}\big\}+C\varepsilon K,\\
        \log|P_{[x+1,x_{2}]}|&\leqslant\max_{I'\subseteq[K-2S+1,x_{1}'-1]}\big\{L\#I'-G(q_{n})r_{I'}\big\}+C\varepsilon K,
    \end{split}
\end{equation*}
where we used $L|x-K|\leqslant10L\varepsilon K$ and $o(q_{n})\leqslant\varepsilon K$.

Since $r_{[1,K-1]}=2\ell_{*}$ and $r_{[K-2S+1,-1]}=2\ell_{*}+2$, by the same arguments as in \eqref{bdprod1} and \eqref{bdprod2}, we obtain
\begin{equation*}
    \begin{split}
        |P_{[x_{1},x-1]}||\phi(x_{2}')|&\leqslant e^{LK-2\ell_{*}G(q_{n})+C\varepsilon K}(r_{0}+r_{\ell_{*}+\eta}),\\
        |P_{[x+1,x_{2}]}||\phi(x_{1}')|&\leqslant e^{L(2S-K)-(2\ell_{*}+2)G(q_{n})+C\varepsilon K}(r_{0}+r_{\ell_{*}+\eta}).
    \end{split}
\end{equation*}
Since $L(S-K)>G(q_{n})$, substituting these estimates into \eqref{bdgreen} gives
\begin{equation*}
    |\phi(x)|\leqslant e^{-LK+R(K)+2\ell_{*}G(q_{n})+C\varepsilon K}(r_{0}+r_{\ell_{*}+\eta}).
\end{equation*}
Taking the supremum over $|x-K|\leqslant10\varepsilon\hat{k}$ and using \eqref{bdcost}, we obtain
\begin{equation*}
    \begin{split}
        r_{\ell_{*}+\eta}
        &\leqslant e^{-LK+R(K)+2\ell_{*}G(q_{n})+C\varepsilon K}(r_{0}+r_{\ell_{*}+\eta})\\
        &\leqslant e^{-(L-\zeta(\alpha,\theta)-C\varepsilon)K}(r_{0}+r_{\ell_{*}+\eta}).
    \end{split}
\end{equation*}
Since $L>\zeta(\alpha,\theta)$, for sufficiently small $\varepsilon$ and sufficiently large $q_{n}$,
\begin{equation*}
    e^{-(L-\zeta(\alpha,\theta)-C\varepsilon)K}\leqslant\frac{1}{2}
\end{equation*}
which proves the lemma.
\end{proof}

\subsubsection{Decay for large $\ell_{*}$}

The following estimate will be used repeatedly. By \hyperref[alheight3]{Lemma~\ref*{alheight}\,(\ref*{alheight3})} and $K/q_{n}=\ell_{*}+\eta$, for  $\ell_{*}\geqslant 1$, 
\begin{equation}\label{betaKbn}
    \begin{split}
        \beta_{K}q_{n}&=G(q_{n})-\log (\ell_{*}+\eta)\\
        &=b_{n}q_{n}+\log\frac{1+\ell_{*}}{\ell_{*}+\eta}+O(1)\\
        &=b_{n}q_{n}+O(1).
    \end{split}
\end{equation}

\begin{lemma}\label{albulk}
Suppose that $2\theta\notin\alpha\mathbb{Z}+\mathbb{Z}$ and $L>\zeta(\alpha,\theta)>0$. Let $K=k+\ell_{*}q_{n}$ be as in \hyperref[alheight]{Lemma~\ref*{alheight}}. For sufficiently small $\varepsilon>0$, there exists $M_{0}\geqslant1/\varepsilon$ such that for sufficiently large $q_{n}$ and every $|x|\leqslant10K$,
\begin{equation*}
    |\phi(x)|\leqslant e^{C\varepsilon K}
    \big(r_{0}e^{-(L-2\beta_{K})|x|}
    +r_{\ell_{*}+\eta}e^{-(L-2\beta_{K})|x-K|}\big)
\end{equation*}
if $b_{n}>\varepsilon^{100}$ and $\ell_{*}>M_{0}$.
\end{lemma}

\begin{proof}
Fix $x\in\mathbb{Z}$ with $|x|\leqslant10K$ and choose $X_{0}\in q_{n}\mathbb{Z}\cup(k+q_{n}\mathbb{Z})$ nearest to $x$. Since $|x-X_{0}|\leqslant q_{n}/2\leqslant\varepsilon K$ for sufficiently large $\ell_{*}$, we have
\begin{equation}\label{phiX0}
    |\phi(x)|\leqslant e^{Cq_{n}}r_{X_{0}/q_{n}}\leqslant e^{C\varepsilon K}r_{X_{0}/q_{n}}.
\end{equation}

In the following, we estimate $r_{X_{0}/q_{n}}$. Let $X\in q_{n}\mathbb{Z}\cup(k+q_{n}\mathbb{Z})$ with $|X|<100K$ and $\min\{|X|,|X-K|\}>\varepsilon K$. For $X=\ell q_{n}$ or $X=k+\ell q_{n}$, by \hyperref[alheight3]{Lemma~\ref*{alheight}\,(\ref*{alheight3})} and $b_{n}>\varepsilon^{100}$, we have
\begin{equation*}
    \frac{(|\ell|+1)q_{n}}{q_{n+1}}\leqslant\frac{100K+2q_{n}}{q_{n+1}}\leqslant Cq_{n}(1+\ell_{*})e^{-G(q_{n})}\leqslant Cq_{n}e^{-b_{n}q_{n}} \to 0.
\end{equation*}
Thus $(|\ell|+1)\leqslant 10^{-2}\frac{q_{n+1}}{q_{n}}$.
By \hyperref[albudget]{Lemma~\ref*{albudget}} and $b_{n}>\varepsilon^{100}$, we have $\hat{k}/q_{n}\geqslant\varepsilon^{100}/(2\zeta(\alpha,\theta))$ for sufficiently large $q_{n}$.

(1) If $X=\ell q_{n}$, then $|\ell|e^{-G(q_{n})}<1/2$. By $|X|>\varepsilon K$ and \eqref{betaKbn}, we have
\begin{equation*}
    G(\ell q_{n})=G(q_{n})-\log|\ell|=\beta_{K}q_{n}+\log\frac{K}{|X|}\leqslant b_{n}q_{n}+C_{\varepsilon}.
\end{equation*}
Applying \hyperref[alweak2]{Proposition~\ref*{alweak2}}, we have
\begin{equation}\label{bulkfreq}
    \begin{split}
        r_{\ell}&\leqslant e^{G(\ell q_{n})+10L\varepsilon\hat{k}+o(q_{n})}
        \big(r_{\ell-1+\eta}e^{-L(q_{n}-k)}+r_{\ell+\eta}e^{-Lk}\big)\\
        &\leqslant e^{\beta_{K}q_{n}+C\varepsilon\hat{k}}
        \big(r_{\ell-1+\eta}e^{-L(q_{n}-k)}+r_{\ell+\eta}e^{-Lk}\big).
    \end{split}
\end{equation}

(2) If $X=k+\ell q_{n}$, then
\begin{equation*}
    0<|\ell-\ell_{*}|e^{-G(q_{n})}=\frac{|X-K|}{K}e^{-\beta_{K}q_{n}}\leqslant101e^{-\beta_{K}q_{n}}<\frac{1}{2}.
\end{equation*}
Since $|X-K|>\varepsilon K$, by \hyperref[alheight2]{Lemma~\ref*{alheight}\,(\ref*{alheight2})},
\begin{equation*}
    \begin{split}
        R(k+\ell q_{n})&\leqslant G(q_{n})-\log|\ell-\ell_{*}|+\log2\\
        &=\beta_{K}q_{n}+\log\frac{2K}{|X-K|}\leqslant\beta_{K}q_{n}+C_{\varepsilon}.
    \end{split}
\end{equation*}
By \eqref{betaKbn} and \hyperref[albudget]{Lemma~\ref*{albudget}},
\begin{equation*}
    L\hat{k}-\beta_{K}q_{n}\geqslant(L-\zeta(\alpha,\theta)-\varepsilon)\hat{k}
    \geqslant\frac{(L-\zeta(\alpha,\theta)-\varepsilon)\varepsilon^{100}}{2\zeta(\alpha,\theta)}q_{n}.
\end{equation*}
Applying \hyperref[alweak]{Proposition~\ref*{alweak}} with $b=\beta_{K}$, we have
\begin{equation}\label{bulkphase}
    \begin{split}
        r_{\ell+\eta}&\leqslant e^{\beta_{K}q_{n}+10L\varepsilon\hat{k}+o(q_{n})}
        \big(r_{\ell}e^{-Lk}+r_{\ell+1}e^{-L(q_{n}-k)}\big)\\
        &\leqslant e^{\beta_{K}q_{n}+C\varepsilon\hat{k}}
        \big(r_{\ell}e^{-Lk}+r_{\ell+1}e^{-L(q_{n}-k)}\big).
    \end{split}
\end{equation}

Combining \eqref{bulkfreq} with \eqref{bulkphase}, there exists a sequence $Z_{0}, Z_{1},\dots, Z_{r}\in q_{n}\mathbb{Z}\cup(k+q_{n}\mathbb{Z})$ such that for $i=1,\dots, r$,
\begin{equation}\label{bulkwalk}
    r_{Z_{i-1}/q_{n}}\leqslant e^{-L|Z_{i-1}-Z_{i}|+\beta_{K}q_{n}+C\varepsilon\hat{k}}r_{Z_{i}/q_{n}}.
\end{equation}
Starting at $Z_{0}=X_{0}$, we iterate \eqref{bulkwalk} until  $\min\{|Z_{r}|,|Z_{r}-K|\}\leqslant\varepsilon K$ or $|Z_{r}|\geqslant 100K$.

Note that $|Z_{i-1}-Z_{i}|$ alternates between $k$ and $q_{n}-k$. Thus
\begin{equation*}
    r\hat{k}\leqslant|X_{0}-Z_{r}|,\qquad rq_{n}\leqslant2|X_{0}-Z_{r}|+q_{n}.
\end{equation*}
Since $|X_{0}|\leqslant10K+q_{n}/2$ and $|Z_{r}|\leqslant100K+q_{n}$, we have $|X_{0}-Z_{r}|\leqslant 200K$. Iterating \eqref{bulkwalk} gives
\begin{equation}\label{bulkiter}
    \begin{split}
        r_{X_{0}/q_{n}}&\leqslant e^{-L\sum_{i=1}^{r}|Z_{i-1}-Z_{i}|+r\beta_{K}q_{n}+Cr\varepsilon\hat{k}}r_{Z_{r}/q_{n}}\\
        &\leqslant e^{-L|X_{0}-Z_{r}|+r\beta_{K}q_{n}+Cr\varepsilon\hat{k}}r_{Z_{r}/q_{n}}\\
        &\leqslant e^{-(L-2\beta_{K})|X_{0}-Z_{r}|+\beta_{K}q_{n}+C\varepsilon K}r_{Z_{r}/q_{n}}\\
        &\leqslant e^{-(L-2\beta_{K})|X_{0}-Z_{r}|+C\varepsilon K}r_{Z_{r}/q_{n}},
    \end{split}
\end{equation}
where the last step uses $2\beta_{K}\leqslant\zeta(\alpha,\theta)+\varepsilon<L$ and $q_{n}\leqslant\varepsilon K$ for sufficiently large $\ell_{*}$.

If $|Z_{r}|\leqslant\varepsilon K$, then $|X_{0}-Z_{r}|\geqslant|X_{0}|-\varepsilon K$. By $r_{Z_{r}/q_{n}}\leqslant e^{C\varepsilon K}r_{0}$ and
\eqref{bulkiter}, 
\begin{equation*}
    r_{X_{0}/q_{n}}\leqslant e^{-(L-2\beta_{K})|X_{0}|+C\varepsilon K}r_{0}.
\end{equation*}

If $|Z_{r}-K|\leqslant\varepsilon K$, then $|X_{0}-Z_{r}|\geqslant|X_{0}-K|-\varepsilon K$. By $r_{Z_{r}/q_{n}}\leqslant e^{C\varepsilon K}r_{\ell_{*}+\eta}$ and \eqref{bulkiter},
\begin{equation*}
    r_{X_{0}/q_{n}}\leqslant e^{-(L-2\beta_{K})|X_{0}-K|+C\varepsilon K}r_{\ell_{*}+\eta}.
\end{equation*}

If $|Z_{r}|\geqslant100K$, then $|X_{0}-Z_{r}|\geqslant100K-|X_{0}|\geqslant|X_{0}|$. Since $|Z_{r}|\leqslant100K+q_{n}$ and $r_{0}\geqslant1$, by \eqref{alphi},
\begin{equation*}
    r_{Z_{r}/q_{n}}\leqslant C_{\phi}(1+100K+2q_{n})\leqslant e^{\varepsilon K}r_{0}.
\end{equation*}
Thus \eqref{bulkiter} gives
\begin{equation*}
    r_{X_{0}/q_{n}}\leqslant e^{-(L-2\beta_{K})|X_{0}|+C\varepsilon K}r_{0}.
\end{equation*}

Combining the three cases, we obtain
\begin{equation}\label{rX0}
    r_{X_{0}/q_{n}}\leqslant e^{C\varepsilon K}
    \big(r_{0}e^{-(L-2\beta_{K})|X_{0}|}
    +r_{\ell_{*}+\eta}e^{-(L-2\beta_{K})|X_{0}-K|}\big).
\end{equation}
Finally, substituting \eqref{rX0} into \eqref{phiX0}
proves the lemma.
\end{proof}

\begin{lemma}\label{alstrong}
Suppose that $2\theta\notin\alpha\mathbb{Z}+\mathbb{Z}$ and $L>\zeta(\alpha,\theta)>0$. Let $K=k+\ell_{*}q_{n}$ be as in \hyperref[alheight]{Lemma~\ref*{alheight}}. For sufficiently small $\varepsilon>0$, there exists $M_{0}\geqslant1/\varepsilon$ such that for sufficiently large $q_{n}$,
\begin{equation*}
    r_{\ell_{*}+\eta}\leqslant e^{-(L-\zeta(\alpha,\theta)-C\varepsilon)K}r_{0}
\end{equation*}
if $b_{n}>\varepsilon^{100}$ and $\ell_{*}>M_{0}$.
\end{lemma}

\begin{proof}
Define two intervals
\begin{equation*}
    \begin{split}
        J_{1}&\coloneqq[\lfloor K/2\rfloor-(\ell_{*}+1)q_{n}+1,\lfloor K/2\rfloor],\\
        J_{2}&\coloneqq[\lfloor K/2\rfloor+1,\lfloor K/2\rfloor+(\ell_{*}+1)q_{n}].
    \end{split}
\end{equation*}
Let $J\coloneqq J_{1}\cup J_{2}$. We have $\#J=2(\ell_{*}+1)q_{n}$.

We decompose $J$ into disjoint intervals $J=\bigcup_{\nu=1}^{2(\ell_{*}+1)}I_{\nu}$ with $\#I_{\nu}=q_{n}$. By \hyperref[allag]{Lemma~\ref*{allag}}, for every $i\in J$,
\begin{equation*}
    \operatorname{Lag}_{i}\leqslant\sum_{j\in J\cap\Lambda_{1}(i)}G(i-j)
    +\sum_{j\in J\cap\Lambda_{2}(i)}R(i+j)+o(K).
\end{equation*}

We first estimate $\sum_{j\in J\cap\Lambda_{1}(i)}G(i-j)$. For any distinct $j_{1},j_{2}\in I_{\nu}\cap\Lambda_{1}(i)$, we have $0<|j_{1}-j_{2}|<q_{n}$. Thus
\begin{equation*}
    \frac{1}{2q_{n}}\leqslant\|(j_{1}-j_{2})\alpha\|_{\mathbb{R}/\mathbb{Z}}
    \leqslant\|(i-j_{1})\alpha\|_{\mathbb{R}/\mathbb{Z}}+\|(i-j_{2})\alpha\|_{\mathbb{R}/\mathbb{Z}}
    <\frac{2}{100q_{n}},
\end{equation*}
which is a contradiction. Hence $\#(I_{\nu}\cap\Lambda_{1}(i))\leqslant1$ and thus $\#(J\cap\Lambda_{1}(i))\leqslant2(\ell_{*}+1)$.

By \hyperref[alheight3]{Lemma~\ref*{alheight}\,(\ref*{alheight3})} and $b_{n}>\varepsilon^{100}$,
\begin{equation*}
    \frac{\#J}{q_{n+1}}\leqslant4(\ell_{*}+1)q_{n}e^{-G(q_{n})}\leqslant Cq_{n}e^{-b_{n}q_{n}}\to0.
\end{equation*}
Assume $\#(J\cap\Lambda_{1}(i))\eqqcolon r\geqslant1$. We write $d_{1}\leqslant\cdots\leqslant d_{r}$ for the distances $\|(i-j)\alpha\|_{\mathbb{R}/\mathbb{Z}}$ with $j\in J\cap\Lambda_{1}(i)$ in increasing order. Since $0<|i-j|\leqslant\#J-1<q_{n+1}$, we have $d_{1}\geqslant e^{-G(q_{n})}$. For distinct $j_{1},j_{2}\in J$, we have $0<|j_{1}-j_{2}|<q_{n+1}$, and hence
\begin{equation*}
    \|(j_{1}-j_{2})\alpha\|_{\mathbb{R}/\mathbb{Z}}\geqslant e^{-G(q_{n})}.
\end{equation*}
Thus $2d_{j}\geqslant(j-1)e^{-G(q_{n})}$ for $2\leqslant j\leqslant r$. In particular, $d_{j}\geqslant je^{-G(q_{n})}/4$ for $1\leqslant j\leqslant r$. By the definition of $\beta_{K}$, we have
\begin{equation}\label{strongg}
    \begin{split}
        -\sum_{j=1}^{r}\log d_{j}
        &\leqslant rG(q_{n})-\log(r!)+r\log4\\
        &\leqslant rq_{n}\beta_{K}+r\log\frac{K}{rq_{n}}+Cr\\
        &\leqslant rq_{n}\beta_{K}+\frac{K}{q_{n}}+Cr \leqslant2(\ell_{*}+1)\beta_{K}q_{n}+o(K),
    \end{split}
\end{equation}
where we use $r\leqslant2(\ell_{*}+1)=O(K/q_{n})$ and $\beta_{K}>0$ since $K<q_{n+1}$. Consequently,
\begin{equation*}
    \sum_{j\in J\cap\Lambda_{1}(i)}G(i-j)\leqslant2(\ell_{*}+1)\beta_{K}q_{n}+o(K).
\end{equation*}

We next estimate $\sum_{j\in J\cap\Lambda_{2}(i)}R(i+j)$.  Similarly, $\#(J\cap\Lambda_{2}(i))\leqslant2(\ell_{*}+1)$. For $i,j\in J$, we have $0<|i+j-K|\leqslant\#J<q_{n+1}$ whenever $i+j\neq K$. By \hyperref[alheight1]{Lemma~\ref*{alheight}\,(\ref*{alheight1})},
\begin{equation*}
    \begin{split}
        \|2\theta+(i+j)\alpha\|_{\mathbb{R}/\mathbb{Z}}
        &\geqslant\|(i+j-K)\alpha\|_{\mathbb{R}/\mathbb{Z}}-\|2\theta+K\alpha\|_{\mathbb{R}/\mathbb{Z}}\\
        &\geqslant e^{-G(q_{n})}-\frac{1}{2}e^{-G(q_{n})}=\frac{1}{2}e^{-G(q_{n})}.
    \end{split}
\end{equation*}
For distinct $j_{1},j_{2}\in J$, the corresponding points have distance $\|(j_{1}-j_{2})\alpha\|_{\mathbb{R}/\mathbb{Z}}\geqslant e^{-G(q_{n})}$. 
As in \eqref{strongg}, we have
\begin{equation*}
    \sum_{\substack{j\in J\cap\Lambda_{2}(i)\\i+j\neq K}}R(i+j)
    \leqslant2(\ell_{*}+1)\beta_{K}q_{n}+o(K).
\end{equation*}
For each $i\in J$, there is at most one $j\in J\cap\Lambda_{2}(i)$ satisfying $i+j=K$. Hence
\begin{equation*}
    \operatorname{Lag}_{i}\leqslant R(K)+2\beta_{K}\#J+o(K),\qquad i\in J.
\end{equation*}

By \hyperref[lowlag]{Lemma~\ref*{lowlag}}, there exists $m\in J$ such that, for $I_{m}=[m-(\ell_{*}+1)q_{n}+1,m+(\ell_{*}+1)q_{n}-1]\eqqcolon[x_{1},x_{2}]$,
\begin{equation}\label{longden}
    |P_{I_{m}}(E)|\geqslant e^{(L-2\beta_{K})\#I_{m}-R(K)-\varepsilon K}.
\end{equation}
Let $x_{1}'=x_{1}-1$ and $x_{2}'=x_{2}+1$. By Green's formula  and \eqref{longden}, for any $x\in I_{m}$,
\begin{equation}\label{x}
    \begin{split}
        |\phi(x)|&\leqslant \sum_{i=1,2}|G_{I_{m}}(x,x_{i})||\phi(x_{i}')|\\
        &\leqslant e^{-(L-2\beta_{K})\#I_{m}+R(K)+\varepsilon K}\big(|P_{[x+1,x_{2}]}| |\phi(x_{1}')|+|P_{[x_{1},x-1]}||\phi(x_{2}')|\big).
    \end{split}
\end{equation}
Since $|x_{i}'|\leqslant K/2+2(\ell_{*}+1)q_{n}\leqslant3K$,
by \hyperref[albulk]{Lemma~\ref*{albulk}}, for $i=1,2$,
\begin{equation}\label{phis}
    |\phi(x_{i}')|\leqslant e^{C\varepsilon K}\big(r_{0}e^{-(L-2\beta_{K})|x_{i}'|}+r_{\ell_{*}+\eta}e^{-(L-2\beta_{K})|x_{i}'-K|}\big).
\end{equation}

We estimate $|P_{[x+1,x_{2}]}|$ and $|P_{[x_{1},x-1]}|$. Let $W\coloneqq[-4(\ell_{*}+1)q_{n},4(\ell_{*}+1)q_{n}]$ and $\ell\in\mathbb{Z}$. For $t=\ell q_{n}\in W$, take $w(x)=\phi(x-t)$. For $t=k+\ell q_{n}\in W$, take $w(x)=\phi(t-x)$. Since $(K/q_{n})e^{-G(q_{n})}=e^{-\beta_{K}q_{n}}$, for $\ell q_{n}\in W$,
\begin{equation*}
    \|\ell q_{n}\alpha\|_{\mathbb{R}/\mathbb{Z}}\leqslant |\ell|e^{-G(q_{n})}\leqslant 8e^{-\beta_{K}q_{n}}.
\end{equation*}
By \hyperref[alheight1]{Lemma~\ref*{alheight}\,(\ref*{alheight1})}, for $k+\ell q_{n}\in W$,
\begin{equation*}
    \|2\theta+(k+\ell q_{n})\alpha\|_{\mathbb{R}/\mathbb{Z}}
    \leqslant\bigg(|\ell-\ell_{*}|+\frac{1}{2}\bigg)e^{-G(q_{n})}\leqslant 10 e^{-\beta_{K}q_{n}}.
\end{equation*}
Thus $w(t)=1$, $|w(x)|\leqslant C_{\phi}(1+|x-t|)$ and
\begin{equation*}
    |((E-H_{V})w)(x)|\leqslant Ce^{-\beta_{K}q_{n}}(1+|x-t|).
\end{equation*}
The consecutive gaps in $(q_{n}\mathbb{Z}\cup(k+q_{n}\mathbb{Z}))\cap W$ are $k$ and $q_{n}-k$. By \hyperref[albudget]{Lemma~\ref*{albudget}} and $b_{n}>\varepsilon^{100}$, we have $\hat{k}\geqslant\varepsilon^{100}q_{n}/(2\zeta(\alpha,\theta))$ for sufficiently large $q_{n}$. Moreover, combining \hyperref[albudget]{Lemma~\ref*{albudget}} with \eqref{betaKbn} implies
\begin{equation*}
    \beta_{K}q_{n}\leqslant\zeta(\alpha,\theta)\hat{k}+o(q_{n})\leqslant(\zeta(\alpha,\theta)+\varepsilon)\hat{k}.
\end{equation*}
Thus 
\begin{equation*}
    (L+\varepsilon)\hat{k}-\beta_{K}q_{n}\geqslant(L-\zeta(\alpha,\theta))\hat{k}\geqslant\frac{(L-\zeta(\alpha,\theta))\varepsilon^{100}}{2\zeta(\alpha,\theta)}q_{n}.
\end{equation*}
Applying \hyperref[numerator2]{Corollary~\ref*{numerator2}} with $\tau=\beta_{K}q_{n}$, we have, for every $I\subseteq I_{m}$,
\begin{equation*}
    \begin{split}
        \log|P_{I}(E)|
        &\leqslant(L-2\beta_{K}+\varepsilon)\#I+(L+\varepsilon)q_{n}+C_{\varepsilon}\frac{K}{q_{n}}\log q_{n}\\
        &\leqslant(L-2\beta_{K})\#I+C\varepsilon K,
    \end{split}
\end{equation*}
where we use $q_{n}\leqslant\varepsilon K$ for $\ell_{*}>M_{0}\geqslant1/\varepsilon$. Since $\#[x+1,x_{2}]=\#I_{m}-|x-x_{1}'|$ and $\#[x_{1},x-1]=\#I_{m}-|x-x_{2}'|$, we have
\begin{equation}\label{Ps}
    \begin{split}
        |P_{[x_{1},x-1]}|&\leqslant e^{(L-2\beta_{K})(\#I_{m}-|x-x_{2}'|)+C\varepsilon K},\\
        |P_{[x+1,x_{2}]}|&\leqslant e^{(L-2\beta_{K})(\#I_{m}-|x-x_{1}'|)+C\varepsilon K}.
    \end{split}
\end{equation}

Thus, substituting \eqref{Ps} and \eqref{phis} into \eqref{x} shows
\begin{equation}\label{strgreen}
        |\phi(x)|\leqslant e^{R(K)+C\varepsilon K}(r_{0}+r_{\ell_{*}+\eta})\sum_{i=1,2}e^{-(L-2\beta_{K})(|x-x_{i}'|+\min\{|x_{i}'|,|x_{i}'-K|\})}.
\end{equation}

If $m\in J_{1}$, then $0\in I_{m}$ and
\begin{equation*}
    \begin{split}
        x_{1}'&=m-(\ell_{*}+1)q_{n}\in[-3K,-K/2],\\
        x_{2}'&=m+(\ell_{*}+1)q_{n}\in[K/2,3K].
    \end{split}
\end{equation*}
Taking $x=0$ in \eqref{strgreen}, we obtain
\begin{equation*}
    |\phi(0)|\leqslant e^{-(L-2\beta_{K})K+R(K)+C\varepsilon K}(r_{0}+r_{\ell_{*}+\eta}).
\end{equation*}
By \hyperref[alcost]{Corollary~\ref*{alcost}}, \eqref{betaKbn} and $k<q_{n}\leqslant\varepsilon K$, we have
\begin{equation}\label{strongcond}
    \begin{split}
        2\beta_{K}+\frac{R(K)}{K}
        &\leqslant \frac{2\ell_{*}b_{n}q_{n}+R(K)}{K}+\frac{2kb_{n}}{K}+C\varepsilon \leqslant\zeta(\alpha,\theta)+C\varepsilon.
    \end{split}
\end{equation}
Thus by \eqref{alphi},
\begin{equation*}
    1=|\phi(0)|\leqslant4C_{\phi}(1+K+10\varepsilon\hat{k})e^{-(L-\zeta(\alpha,\theta)-C\varepsilon)K}\to0,
\end{equation*}
which is a contradiction. Hence $m\in J_{2}$.

By the construction of $J_{2}$, we have
\begin{equation*}
    \begin{split}
        x_{1}'&=m-(\ell_{*}+1)q_{n}\in[-3K,K/2],\\
        x_{2}'&=m+(\ell_{*}+1)q_{n}\in[3K/2,3K].
    \end{split}
\end{equation*}
Fix any $x$ with $|x-K|\leqslant 10\varepsilon\hat{k}$. Then $x\in I_{m}$ and $|x-x_{i}'|+\min \{|x_{i}'|, |x_{i}'-K|\}\geqslant K-10\varepsilon\hat{k}$ for $i=1,2$. By \eqref{strgreen},
\begin{equation*}
    |\phi(x)|\leqslant e^{-(L-2\beta_{K})(K-10\varepsilon\hat{k})+R(K)+C\varepsilon K}(r_{0}+r_{\ell_{*}+\eta}).
\end{equation*}
Taking the supremum over $|x-K|\leqslant10\varepsilon\hat{k}$ and using \eqref{strongcond}, we obtain
\begin{equation*}
    \begin{split}
        r_{\ell_{*}+\eta}
        &\leqslant e^{-(L-2\beta_{K})K+R(K)+C\varepsilon K}(r_{0}+r_{\ell_{*}+\eta})\\
        &\leqslant e^{-(L-\zeta(\alpha,\theta)-C\varepsilon)K}(r_{0}+r_{\ell_{*}+\eta}).
    \end{split}
\end{equation*}
Since $L>\zeta(\alpha,\theta)$, for sufficiently small $\varepsilon$ and sufficiently large $q_{n}$, 
\begin{equation*}
    e^{-(L-\zeta(\alpha,\theta)-C\varepsilon)K}\leqslant \frac{1}{2},
\end{equation*}
which proves the lemma.
\end{proof}

\subsubsection{Sharp decay rate}

\begin{proposition}\label{alcase3}
Suppose that $2\theta\notin\alpha\mathbb{Z}+\mathbb{Z}$ and $L>\zeta(\alpha,\theta)>0$.  For sufficiently small $\varepsilon>0$, there exists $C_{\varepsilon}>0$ such that
\begin{equation*}
    |\phi(y)|\leqslant C_{\varepsilon}e^{-(L-\zeta(\alpha,\theta)-C\varepsilon)|y|}
\end{equation*}
if $\beta_{N}>2\varepsilon^{100}$ and $b_{n}>\varepsilon^{100}$.
\end{proposition}

\begin{proof}
Let $\ell q_{n}\leqslant y<(\ell+1)q_{n}$. Since $N=|y|$, by \eqref{farwindow} we have
\begin{equation*}
    (|\ell|+1)q_{n}\leqslant N+2q_{n}\leqslant10^{-2}q_{n+1}
\end{equation*}
for sufficiently large $N$. If $\min\{\eta,1-\eta\}>\varepsilon$, we apply \hyperref[albetween]{Proposition~\ref*{albetween}}. If $\min\{\eta,1-\eta\}\leqslant\varepsilon$, we apply \hyperref[alfreqint]{Proposition~\ref*{alfreqint}}. In both cases, there exists $X_{0}\in\{\ell q_{n},\ell q_{n}+k,(\ell+1)q_{n}\}$ such that
\begin{equation}\label{phiY0}
    |\phi(y)|\leqslant e^{-(L-\varepsilon)|y-X_{0}|+10L\varepsilon q_{n}}r_{X_{0}/q_{n}}.
\end{equation}

In the following, we estimate $r_{X_{0}/q_{n}}$. Without loss of generality, we only consider $K>0$. Let $X\in q_{n}\mathbb{Z}\cup(k+q_{n}\mathbb{Z})$ with $|y-X|<N$ and $X\neq K$. Then $0<|X|<2N$. For $X=\ell q_{n}$ or $X=k+\ell q_{n}$, we have $|\ell|\leqslant2N/q_{n}+1$.

By \hyperref[ordstep]{Proposition~\ref*{ordstep}}, there exists a sequence $Z_{0}, Z_{1},\dots, Z_{r}\in q_{n}\mathbb{Z}\cup(k+q_{n}\mathbb{Z})$ such that for $i=1,\dots, r$,
\begin{equation}\label{ordstepest}
    r_{Z_{i-1}/q_{n}}\leqslant e^{-(L-\zeta(\alpha,\theta)-C\varepsilon)|Z_{i-1}-Z_{i}|}r_{Z_{i}/q_{n}}.
\end{equation}
Starting at $Z_{0}=X_{0}$, we iterate \eqref{ordstepest} until $|y-Z_{r}|\geqslant N$ or $Z_{r}=K$. Note that $\hat{k}\leqslant|Z_{i-1}-Z_{i}|\leqslant2q_{n}$. Iterating \eqref{ordstepest} gives
\begin{equation}\label{orditer}
    \begin{split}
        r_{X_{0}/q_{n}}
        &\leqslant e^{-(L-\zeta(\alpha,\theta)-C\varepsilon)\sum_{i=1}^{r}|Z_{i-1}-Z_{i}|}r_{Z_{r}/q_{n}}\\
        &\leqslant e^{-(L-\zeta(\alpha,\theta)-C\varepsilon)|X_{0}-Z_{r}|}r_{Z_{r}/q_{n}}.
    \end{split}
\end{equation}

If $|y-Z_{r}|\geqslant N$, then $|X_{0}-Z_{r}|\geqslant N-|y-X_{0}|$. Since $|Z_{r}|\leqslant2N+2q_{n}$ and $q_{n}\leqslant10^{6}N$, by \eqref{alphi} and \eqref{orditer},
\begin{equation*}
    r_{X_{0}/q_{n}}\leqslant C_{\varepsilon}(1+N)e^{-(L-\zeta(\alpha,\theta)-C\varepsilon)(N-|y-X_{0}|)}.
\end{equation*}

If $Z_{r}=K$, we have $\ell_{*}\geqslant0$ by $K>0$. Choose $M_{0}$ as in \hyperref[alstrong]{Lemma~\ref*{alstrong}}. Applying \hyperref[boundedal]{Lemma~\ref*{boundedal}} for $0\leqslant\ell_{*}\leqslant M_{0}$ and \hyperref[alstrong]{Lemma~\ref*{alstrong}} for $\ell_{*}>M_{0}$, we obtain
\begin{equation*}
    r_{Z_{r}/q_{n}}=r_{\ell_{*}+\eta}\leqslant e^{-(L-\zeta(\alpha,\theta)-C\varepsilon)K}r_{0}.
\end{equation*}
Since $|X_{0}-K|+K\geqslant|X_{0}|\geqslant N-|y-X_{0}|$, by \eqref{alphi} and \eqref{orditer},
\begin{equation*}
    \begin{split}
        r_{X_{0}/q_{n}}
        &\leqslant e^{-(L-\zeta(\alpha,\theta)-C\varepsilon)(|X_{0}-K|+K)}r_{0}\\
        &\leqslant C_{\varepsilon}(1+N)e^{-(L-\zeta(\alpha,\theta)-C\varepsilon)(N-|y-X_{0}|)}.
    \end{split}
\end{equation*}

Finally, combining the two cases with \eqref{phiY0} and $q_{n}\leqslant10^{6}N$, we get
\begin{equation*}
    |\phi(y)|\leqslant C_{\varepsilon}(1+N)e^{-(L-\zeta(\alpha,\theta)-C\varepsilon)N+10L\varepsilon q_{n}}\leqslant C_{\varepsilon}e^{-(L-\zeta(\alpha,\theta)-C\varepsilon)N}.
\end{equation*} 
\end{proof}

\subsection{Completion of the proof}
\begin{proof}[Proof of {\hyperref[thmal]{Theorem~\ref*{thmal}}}]
Suppose first that $2\theta\notin\alpha\mathbb{Z}+\mathbb{Z}$. If $\zeta(\alpha,\theta)=0$, by \hyperref[marginal]{Proposition~\ref*{marginal}}, we have $\beta(\alpha)=\delta(\alpha,\theta)=0$. Then Anderson localization was already proved in \cite{MR1740982,MR3779957,MR4756946,MR4836219}. If $\zeta(\alpha,\theta)>0$, we
choose $\varepsilon>0$ sufficiently small.
For $N=|y|$ sufficiently large, we have
\begin{equation}\label{ALexp}
    |\phi(y)|\leqslant C_{\varepsilon}e^{-(L-\zeta(\alpha,\theta)-C\varepsilon)|y|}.
\end{equation}
Indeed, \hyperref[alcase1]{Proposition~\ref*{alcase1}} gives \eqref{ALexp} if $\beta_{N}\leqslant2\varepsilon^{100}$, \hyperref[alcase2]{Proposition~\ref*{alcase2}} gives \eqref{ALexp} if $\beta_{N}>2\varepsilon^{100}$ and $b_{n}\leqslant\varepsilon^{100}$, and \hyperref[alcase3]{Proposition~\ref*{alcase3}} gives \eqref{ALexp} if $\beta_{N}>2\varepsilon^{100}$ and $b_{n}>\varepsilon^{100}$.
The three cases cover every sufficiently large $N$. 
Since $\varepsilon>0$ is arbitrarily small, we have
\begin{equation}\label{ALsharp}
    \limsup_{|y|\to\infty}\frac{\log|\phi(y)|}{|y|}\leqslant-(L-\zeta(\alpha,\theta)).
\end{equation}

Finally, if $2\theta\in\alpha\mathbb{Z}+\mathbb{Z}$, \hyperref[doubleres]{Proposition~\ref*{doubleres}} gives $\zeta(\alpha,\theta)=2\beta(\alpha)$. Thus $L>\zeta(\alpha,\theta)$ implies $\beta(\alpha)<\infty$ and $L>2\beta(\alpha)$.  In the completely resonant case, \eqref{ALexp} and \eqref{ALsharp} were proved in \cite[Theorem 1.1]{MR4950602} where the decay rate is $L-2\beta(\alpha)$. 
\end{proof}

\section*{Acknowledgments}
Jiawei He was supported by NSFC  (Grant No. 12501247), the Natural Science Foundation of Fujian Province (Grant No. 2025J08232), the  Startup Fund for Advanced Talents of Putian University (Grant No. 2023120), and the Fujian Alliance of Mathematics (Grant No. 2025SXLMMS07). 
Jiangong You is supported by NSFC  (Grant No. 12531006, No. 12526201) and Nankai Zhide Foundation.

\section*{Statements and Declarations}
{\bf Conflict of Interest} 
The authors declare no conflicts of interest.
				
\vspace{0.1in}
{\bf Data Availability}
Data sharing is not applicable to this article as no new data were created or analyzed in this study.
				
\vspace{0.1in}				
{\bf Declaration of AI Use}
The authors declare that the main ideas of this paper are their own. ChatGPT 6 Astra was used for language editing, reference checking, routine calculation and reviewing the proofs for clarity and internal consistency. The authors take full responsibility for all mathematical arguments and conclusions in the manuscript.

\bibliography{main}
\end{document}